\documentclass[10pt,a4paper]{article}
\usepackage[margin=23mm]{geometry}
\usepackage{amsmath,amssymb,amsfonts,amsthm,mathtools}
\usepackage{indentfirst,needspace}
\usepackage{microtype}
\usepackage{cite,etoolbox}
\usepackage[colorlinks=true,linkcolor=blue,citecolor=blue,urlcolor=blue]{hyperref}
\apptocmd{\thebibliography}{\setlength{\itemsep}{2pt plus 1pt minus 1pt}\setlength{\parskip}{0pt}}{}{}
\allowdisplaybreaks[1]
\numberwithin{equation}{section}
\newtheorem{theorem}{Theorem}[section]
\newtheorem{lemma}{Lemma}[section]
\newtheorem{proposition}[theorem]{Proposition}
\theoremstyle{definition}
\newtheorem{remark}{Remark}[section]

\title{Stability of viscous shocks in planar non-isentropic radiative magnetohydrodynamics on the half-line with large initial perturbations}
\author{
	Chenghao Guo$^{a}$,\quad
	Xin Song$^{a}$\thanks{
		\parbox[t]{\dimexpr\linewidth-2em\relax}{
			Corresponding author.\\[2pt]
			Email addresses:\quad
			guochenghao821@email.ncu.edu.cn (C. H. Guo),\quad
			songxin2357@email.ncu.edu.cn (X. Song).
		}
	}\\[2pt]
	\textsuperscript{a} School of Mathematics and Computer Sciences,\\
	Nanchang University, Nanchang, Jiangxi, 330031, P. R. China.
}\date{}
\begin{document}
\maketitle
\begin{abstract}
We consider the initial-boundary value problem on the half-line for the
one-dimensional planar non-isentropic compressible radiative magnetohydrodynamic equations
with viscosity and positive temperature-dependent
heat conductivity bounded away from zero at high temperatures, under
thermally insulated no-slip wall conditions and either homogeneous Neumann
or Dirichlet magnetic boundary conditions. For viscosity depending
on the specific volume and bounded away from zero, or positive
temperature-dependent viscosity with sufficiently small relative variation,
we establish the global existence, uniqueness, and large-time behavior of
strong solutions for large initial perturbations of sufficiently weak
outgoing fast Lax shocks with nonzero far-field transverse magnetic fields.
Moreover, for each fixed shock,
the solution converges to the shock profile up to a time-dependent
translation whose speed tends to the shock speed. For shocks with linear or
quadratic contact along the fast Hugoniot curve, this translation can be
chosen so that the $L^2$ error is bounded uniformly in time and shock
strength. For cubic contact, we construct a family of shocks for which no
continuous translation starting at the prescribed initial position yields
such a bound.
\end{abstract}


\section{Introduction}\label{1}

In Lagrangian coordinates the one-dimensional equations for planar
compressible radiative magnetohydrodynamics are
\begin{align}\label{2}
	\left\{\begin{aligned}
		&v_t=u_x,\\
		&u_t+\left(P+\frac{1}{2}|\mathbf b|^2\right)_x
		=\left(\mu\frac{u_x}{v}\right)_x,\\
		&\mathbf w_t-\mathbf b_x=\left(\lambda\frac{\mathbf w_x}{v}\right)_x,\\
		&(v\mathbf b)_t-\mathbf w_x
		=\left(\nu\frac{\mathbf b_x}{v}\right)_x,\\
		&\begin{aligned}
			&\left(e+\frac{u^2+|\mathbf w|^2+v|\mathbf b|^2}{2}\right)_t
			+\left[u\left(P+\frac{|\mathbf b|^2}{2}\right)
			-\mathbf w\cdot\mathbf b\right]_x\\
			={}&\left(\kappa\frac{\theta_x}{v}+\mu\frac{uu_x}{v}
			+\lambda\frac{\mathbf w\cdot\mathbf w_x}{v}
			+\nu\frac{\mathbf b\cdot\mathbf b_x}{v}\right)_x,
		\end{aligned}
	\end{aligned}\right.
\end{align}
where $x\in\Omega=(0,\infty)$ and $t>0$. The specific volume $v$
and absolute temperature $\theta$ are positive. The longitudinal velocity
is $u$, and the transverse velocity $\mathbf w$ and magnetic field
$\mathbf b$ take values in $\mathbb R^2$. We denote the longitudinal and transverse viscosities
by $\mu$ and $\lambda$, the heat conductivity by $\kappa$, and the
magnetic diffusivity by $\nu$. The pressure and specific internal energy are
\begin{align}\label{3}
	P={}&\frac{R\theta}{v}+\frac{a}{3}\theta^4,\qquad e=c_v\theta+av\theta^4,
\end{align}
where $R,c_v,a,\lambda,\nu>0$ are constants. We state the coefficient assumptions using
the scalar argument $r$. The heat conductivity satisfies
\begin{align}\label{4}
	\kappa\in& C^1((0,\infty)),\quad \kappa(0)=0,\quad
	\kappa(r)>0\ (r>0),\quad
	\liminf_{r\to\infty}\kappa(r)>0.
\end{align}
For the viscosity, we choose one of the following two cases:

1) Density-dependent viscosity
\begin{align}\label{5}
	\mu\in& C^1((0,\infty)),\qquad \inf_{r>0}\mu(r)>0;
\end{align}

2) Temperature-dependent viscosity
\begin{align}\label{6}
	\mu\in& C^1((0,\infty)),\quad \mu(0)=0,\quad
	\mu(r)>0\ (r>0),\quad
	\sup_{r>0}\left|\frac{r\mu'(r)}{\mu(r)}\right|\le\delta_0,
\end{align}

In \eqref{2}, we take $\kappa=\kappa(\theta)$ and $\mu=\mu(v)$ or $\mu=\mu(\theta)$ according to \eqref{5} or \eqref{6}.

For the viscous $p$-system on the half-line, Matsumura--Mei~\cite{MatsumuraMei1999}
proved convergence to a fixed translate of an outgoing shock at an impermeable wall.
They assumed negative far-field velocity, small integrated perturbations, a restriction
on the volume jump and pressure exponent, and large initial separation from the wall.
For weak shocks initially far from the boundary, Huang--Kang--Kim--Lee~\cite{HuangKangKimLee2025}
proved stability up to a shift under small $H^1$ perturbations at an impermeable wall or
an inflow boundary. Huang--Lee--Oh~\cite{HuangLeeOh2025} treated a heat-conducting gas
with prescribed temperature at an impermeable wall or an outflow boundary, also for
small perturbations and large initial separation.

In radiative magnetohydrodynamics, Qin--Yao~\cite{QinYao2013} proved global existence
for large data with a free boundary. Xiao--Lu~\cite{XiaoLu2021} obtained global strong
solutions on the line and half-line with density-dependent viscosity and power-law heat
conductivity. In the half-line problem they prescribed zero transverse magnetic field
at the wall. With zero normal derivative of the field at an insulated wall,
Cheng--Li--Zhang~\cite{ChengLiZhang2026} proved global existence for large perturbations
of a constant state at rest with zero transverse field. For large perturbations of
constant states on the line or half-line, Li--Liang~\cite{LiLiang2016} obtained uniform
upper and positive lower bounds on temperature and convergence to equilibrium in a
heat-conducting gas. In nonradiative planar magnetohydrodynamics,
Li--Liu~\cite{LiLiuMHD2026} bounded both specific volume and temperature for
heat conductivity proportional to a nonnegative power of temperature. Their viscosity
is a positive constant plus a nonnegative power of density, or a power of temperature
with nonnegative exponent sufficiently small for the given data.

On the line, Lax~\cite{Lax1957} described the local shock curves and admissible speeds
of genuinely nonlinear fields. Majda--Pego~\cite{MajdaPego1985} gave viscosity
conditions for the existence of smooth weak profiles. With positive definite viscosity,
Goodman~\cite{Goodman1986} proved stability for small perturbations of zero integral.
Mascia--Zumbrun~\cite{MasciaZumbrun2004} proved stability up to translation of weak Lax shocks in dissipative systems, including compressible magnetohydrodynamics, for small $L^1(\mathbb R)\cap H^3(\mathbb R)$ perturbations.
For magnetohydrodynamic shocks, Falle--Komissarov~\cite{FalleKomissarov2001} related
the evolutionary conditions to existence and uniqueness of dissipative profiles.
Freist\"uhler--Rohde~\cite{FreistuhlerRohde2003} classified the perfect-gas jump
relations. Evans function computations by Barker--Humpherys--Zumbrun~\cite{BarkerHumpherysZumbrun2010}
gave numerical evidence of stability for parallel isentropic shocks.
Ding--Yin~\cite{DingYin2021} proved nonlinear stability of weak right-going
barotropic shocks with zero transverse endstates, subject to restrictions on speed
and small perturbations of zero integral in the conserved variables.

For isentropic flow, Matsumura--Nishihara~\cite{MatsumuraNishihara1985} used small
$H^2$ antiderivatives under a zero-integral condition and a restriction on shock
strength and pressure exponent. Kawashima--Matsumura~\cite{KawashimaMatsumura1985}
treated a heat-conducting gas under corresponding restrictions.
Liu~\cite{Liu1986} used conserved mass, momentum and energy to estimate the shock shift
and diffusion wave strengths. For weak gas shocks, Tang--Zhang~\cite{TangZhang2018}
allowed large second derivatives of small integrated perturbations.
Huang--Tang--Zhang~\cite{HuangTangZhang2018} allowed variable transport coefficients
and large density oscillations for adiabatic exponent close to one.
For isentropic flow with specific volume initially bounded away from zero,
Zhang--Zhao~\cite{ZhangZhao2026} prescribed an arbitrary $H^1$ perturbation bound
before choosing the shock sufficiently weak.

Leger--Vasseur~\cite{LegerVasseur2011} proved stability up to a shift for extremal
inviscid shocks among bounded entropy solutions with strong traces.
For weak extremal shocks, Golding--Krupa--Vasseur~\cite{GoldingKrupaVasseur2023}
took the jump in the entropy weight proportional to shock strength.
For barotropic pressure and viscosity proportional to the same power of density,
Kang--Vasseur~\cite{KangVasseur2021} obtained contraction of the weighted relative
entropy up to a shift for large perturbations of weak shocks.
Han--Kang--Lee~\cite{HanKangLee2026} proved stability for small $H^1$ perturbations
of specific volume and velocity. For small perturbations of composite waves,
Kang--Vasseur--Wang~\cite{KangVasseurWang2023} treated a barotropic shock and
rarefaction, and Han--Kang--Kim~\cite{HanKangKim2023} treated two independently
small shocks with separate shifts. In a heat-conducting gas,
Kang--Vasseur--Wang~\cite{KangVasseurWang2025} treated a shock, a contact wave and
a rarefaction, and Huang--Lee~\cite{HuangLee2025} a contact wave between two
independently small shocks.

Here the nonzero transverse field at infinity enters both the transverse and energy
jump relations. These relations determine which right states can be joined to the
wall state by an outgoing fast shock. We prescribe its initial distance from the
wall before choosing its strength.

Denote the total specific energy and the vector of conserved variables by
\begin{align*}
	E={}&c_v\theta+av\theta^4+
	\frac{u^2+|\mathbf w|^2+v|\mathbf b|^2}{2},
	\qquad Q=(v,u,\mathbf w,v\mathbf b,E).
\end{align*}
The inviscid and diffusive fluxes are
\begin{align*}
	\mathcal F(Q)={}&\biggl(-u,\frac{R\theta}{v}+\frac{a}{3}\theta^4
	+\frac{|\mathbf b|^2}{2},-\mathbf b,-\mathbf w,
	u\left(\frac{R\theta}{v}+\frac{a}{3}\theta^4
	+\frac{|\mathbf b|^2}{2}\right)-\mathbf w\cdot\mathbf b\biggr),\\
	\mathcal G(Q,Q_x)={}&\frac{1}{v}
	\bigl(0,\mu u_x,\lambda\mathbf w_x,\nu\mathbf b_x,
	\kappa(\theta)\theta_x+\mu uu_x
	+\lambda\mathbf w\cdot\mathbf w_x+\nu\mathbf b\cdot\mathbf b_x\bigr),
\end{align*}
respectively. Thus \eqref{2} can be written as
\begin{align}\label{7}
	Q_t+\mathcal F(Q)_x={}&\mathcal G(Q,Q_x)_x.
\end{align}

We consider \eqref{2} with initial data
\begin{align}\label{8}
	(v,u,\theta,\mathbf b,\mathbf w)(x,0)
	={}&(v_0,u_0,\theta_0,\mathbf b_0,\mathbf w_0)(x),
	\qquad x\in\Omega.
\end{align}
We fix the right state $(v_+,u_+,\theta_+,\mathbf b_+,\mathbf w_+)$, with $v_+,\theta_+>0$ and $\mathbf b_+\ne\mathbf0$. We impose one of the following two sets of boundary and far-field conditions.

1) The magnetic Neumann problem:
\begin{align}\label{9}
	&u(0,t)=0,\;\mathbf w(0,t)=\mathbf0,\;
	\theta_x(0,t)=0,\;\mathbf b_x(0,t)=\mathbf0,\nonumber\\
	&\lim_{x\to\infty}(v,u,\theta,\mathbf b,\mathbf w)(x,t)
	=(v_+,u_+,\theta_+,\mathbf b_+,\mathbf w_+),\;t>0.
\end{align}

2) The magnetic Dirichlet problem:
\begin{align}\label{10}
	&u(0,t)=0,\;\mathbf w(0,t)=\mathbf0,\;
	\theta_x(0,t)=0,\;\mathbf b(0,t)=\mathbf b_-,\nonumber\\
	&\lim_{x\to\infty}(v,u,\theta,\mathbf b,\mathbf w)(x,t)
	=(v_+,u_+,\theta_+,\mathbf b_+,\mathbf w_+),\;t>0,
\end{align}
where the magnetic value $\mathbf b_-$ is defined by \eqref{17}.

We seek a single right-going fast Lax shock \cite{Lax1957,FalleKomissarov2001} connecting a left state
$(v_-,u_-,\theta_-,\mathbf b_-,\mathbf w_-)$ to the right state
$(v_+,u_+,\theta_+,\mathbf b_+,\mathbf w_+)$. Below, we show that
$(v_-,u_-,\theta_-,\mathbf b_-,\mathbf w_-)$ is uniquely determined by the
following conditions. Let $Q_-$ and $Q_+$ denote their
conserved variables, respectively. The shock speed $\sigma>0$ and endstates
satisfy the Rankine--Hugoniot relation \cite{FreistuhlerRohde2003}
\begin{align}\label{11}
	\mathcal F(Q_+)-\mathcal F(Q_-)={}&\sigma(Q_+-Q_-).
\end{align}
Expanding \eqref{11} gives
\begin{align}\label{12}
	\left\{\begin{aligned}
		&\sigma(v_+-v_-)=-(u_+-u_-),\\
		&\sigma(u_+-u_-)
		=P(v_+,\theta_+)-P(v_-,\theta_-)
		+\frac{|\mathbf b_+|^2-|\mathbf b_-|^2}{2},\\
		&\sigma(\mathbf w_+-\mathbf w_-)
		=-(\mathbf b_+-\mathbf b_-),\\
		&\sigma(v_+\mathbf b_+-v_-\mathbf b_-)
		=-(\mathbf w_+-\mathbf w_-),\\
		&\begin{aligned}
			\sigma(E_+-E_-)={}&
			u_+\left(P(v_+,\theta_+)+\frac{|\mathbf b_+|^2}{2}\right)
			-u_-\left(P(v_-,\theta_-)+\frac{|\mathbf b_-|^2}{2}\right)\\
			&-\mathbf w_+\cdot\mathbf b_+
			+\mathbf w_-\cdot\mathbf b_-,
		\end{aligned}
	\end{aligned}\right.
\end{align}
where $E_\pm$ denote the total specific energies at the two endstates. For
conditions \eqref{9} and \eqref{10}, $u_-=0$ and $\mathbf w_-=\mathbf0$, and
\eqref{12}$_1$ gives
\begin{align}\label{14}
	\sigma=-\frac{u_+}{v_+-v_-}.
\end{align}

Let $D\mathcal F(Q)=\frac{\partial\mathcal F}{\partial Q}(Q)$ denote the Jacobian matrix of $\mathcal F$ with respect to $Q$, and let $c_{\mathrm f}(Q)$ denote the largest eigenvalue of $D\mathcal F(Q)$. By Lemma~\ref{50}, the strict fast Lax shock condition takes the form
\begin{align}\label{13}
	\max\bigl\{v_-^{-\frac{1}{2}},v_+^{-\frac{1}{2}}\bigr\}<\sigma,\qquad
	c_{\mathrm f}(Q_+)<\sigma<c_{\mathrm f}(Q_-).
\end{align}

From \eqref{12}$_3$ with $\mathbf w_-=\mathbf0$, we have
\begin{align}\label{17}
	\mathbf b_-=\mathbf b_++\sigma\mathbf w_+.
\end{align}
Using \eqref{14} and \eqref{17} in \eqref{12}$_4$ gives
\begin{align}\label{18}
u_+\mathbf b_++(\sigma^2v_--1)\mathbf w_+={}&\mathbf0 .
\end{align}
For a nontrivial shock, $u_+\ne0$ by the proof of Lemma~\ref{50}. Taking the scalar product of \eqref{18} with $\mathbf b_+$ and using \eqref{13} and \eqref{14} gives $\mathbf b_+\cdot\mathbf w_+\ne0$ and
\begin{align}\label{20}
\frac{u_+^2v_-}{(v_+-v_-)^2}
 ={}&1-\frac{u_+|\mathbf b_+|^2}{\mathbf b_+\cdot\mathbf w_+}>1 .
\end{align}
By \eqref{12}$_1$ with $u_-=0$ and $\sigma>0$, we take $0<v_-<v_+$ for $u_+<0$ and $v_->v_+$ for $u_+>0$, and \eqref{20} then uniquely determines $v_-$. With $v_-$ determined, compute $\sigma$ and $\mathbf b_-$ from
\eqref{14} and \eqref{17}. Setting $u_-=0$ in \eqref{12}$_2$
and using \eqref{3}, we obtain
\begin{align}\label{21}
\frac{R\theta_-}{v_-}+\frac{a}{3}\theta_-^4={}&
 P(v_+,\theta_+)+\frac{|\mathbf b_+|^2-|\mathbf b_-|^2}{2}
 -\sigma u_+ .
\end{align}
Since $P(v_+,\theta_+)>0$, the right-hand side of \eqref{21} is positive along
the fast Hugoniot curve of Lemma~\ref{50} when the shock strength $\varepsilon$
defined in \eqref{eq:strength} is sufficiently small, hence, by direct
computation, \eqref{21} admits a unique positive solution $\theta_-$.
Combining $u_-=0$ and $\mathbf w_-=\mathbf0$, we obtain the left state
\begin{align}\label{eq:left-state}
	(v_-,u_-,\theta_-,\mathbf b_-,\mathbf w_-)=(v_-,0,\theta_-,\mathbf b_++\sigma\mathbf w_+,\mathbf0).
\end{align}
Moreover, \eqref{12}$_5$ gives
\begin{align}\label{22}
	\sigma(E_+-E_-)={}&u_+\left(P(v_+,\theta_+)
	+\frac{|\mathbf b_+|^2}{2}\right)-\mathbf w_+\cdot\mathbf b_+ .
\end{align}
The right state is compatible if and only if the left state
\eqref{eq:left-state} and the shock speed \eqref{14} satisfy \eqref{18},
\eqref{22}, and the fast Lax condition \eqref{13}. Indeed, \eqref{14},
\eqref{21}, and \eqref{17} ensure \eqref{12}$_1$, \eqref{12}$_2$, and
\eqref{12}$_3$, respectively. Given \eqref{14} and \eqref{17}, \eqref{18} is
equivalent to \eqref{12}$_4$, and \eqref{22} gives \eqref{12}$_5$. Hence, for a
given compatible right state, both conditions \eqref{9} and \eqref{10}
yield the same left state and shock speed.

The shock strength is given by
\begin{align}\label{eq:strength}
	\varepsilon
	={}&\bigl|(v_+-v_-,u_+-u_-,\theta_+-\theta_-,
	\mathbf b_+-\mathbf b_-,\mathbf w_+-\mathbf w_-)\bigr|.
\end{align}
Combining \eqref{2} and using \eqref{3}, we obtain
\begin{align}\label{24}
	(c_v+4av\theta^3)\theta_t
	+\left(\frac{R\theta}{v}+\frac{4a}{3}\theta^4\right)u_x
	={}&\left(\frac{\kappa(\theta)\theta_x}{v}\right)_x
	+\frac{\mu u_x^2+\lambda|\mathbf w_x|^2+\nu|\mathbf b_x|^2}{v}.
\end{align}
For sufficiently small $\varepsilon$, Lemma~\ref{61} yields a positive $C^2$
viscous shock profile $\bar Q(x-\sigma t)$ of \eqref{26}, and we write
$(V,U,\Theta,\bar{\mathbf b},\bar{\mathbf w})$ for its physical components.
Substituting $\bar Q(x-\sigma t)$ into \eqref{2} and \eqref{24},
we obtain
\begin{align}\label{25}
	\left\{\begin{aligned}
		&-\sigma V'-U'=0,\\
		&-\sigma U'+\left(\frac{R\Theta}{V}+\frac{a}{3}\Theta^4
		+\frac{|\bar{\mathbf b}|^2}{2}\right)'
		=\left(\frac{\left.\mu\right|_{\bar Q}U'}{V}\right)',\\
		&-\sigma\bar{\mathbf w}'-\bar{\mathbf b}'
		=\left(\frac{\lambda\bar{\mathbf w}'}{V}\right)',\\
		&-\sigma(V\bar{\mathbf b})'-\bar{\mathbf w}'
		=\left(\frac{\nu\bar{\mathbf b}'}{V}\right)',\\
		&\begin{aligned}
			&-\sigma(c_v+4aV\Theta^3)\Theta'
			+\left(\frac{R\Theta}{V}+\frac{4a}{3}\Theta^4\right)U'\\
			={}&\left(\frac{\kappa(\Theta)\Theta'}{V}\right)'
			+\frac{\left.\mu\right|_{\bar Q}(U')^2
				+\lambda|\bar{\mathbf w}'|^2+\nu|\bar{\mathbf b}'|^2}{V},
		\end{aligned}\\
		&\lim_{\xi\to\pm\infty}
		(V,U,\Theta,\bar{\mathbf b},\bar{\mathbf w})(\xi)
		=(v_\pm,u_\pm,\theta_\pm,\mathbf b_\pm,\mathbf w_\pm),
	\end{aligned}\right.
\end{align}
where $\xi=x-\sigma t$ and $\left.\mu\right|_{\bar Q}$ is $\mu(V)$ in case
\eqref{5} and $\mu(\Theta)$ in case \eqref{6}. Using \eqref{7} to rewrite
\eqref{25}, we obtain
\begin{align}\label{26}
	-\sigma\bar Q'+\mathcal F(\bar Q)'
	={}&\mathcal G(\bar Q,\bar Q')',\qquad
	\bar Q(\pm\infty)=Q_\pm.
\end{align}
Fixing constants $M_0,V_0>0$ and an initial shock position $s_0>0$, we require the initial data to satisfy
\begin{align}\label{27}
	&\|v_0-V\|_{H^1(\Omega)}
	+\|(u_0-U,\theta_0-\Theta,\mathbf b_0-\bar{\mathbf b},
	\mathbf w_0-\bar{\mathbf w})\|_{H^1(\Omega)}
	\le M_0,\nonumber\\
	&v_0(x),\theta_0(x)\ge V_0,\qquad x\in\Omega,
\end{align}
where the translation of $\bar Q$ is fixed by \eqref{62} and every initial
profile is evaluated at $x-s_0$.
If \eqref{9} or \eqref{10} holds, the initial data satisfy
\begin{align}\label{28}
	u_0(0)=0,\qquad \mathbf w_0(0)=\mathbf0,
\end{align}
and, in particular, if \eqref{10} holds,
\begin{align}\label{eq:init-b}
	\mathbf b_0(0)=\mathbf b_-.
\end{align}
Moreover, for almost every $t>0$, the Neumann boundary trace satisfies
$\theta_x(0,t)=0$ in both cases \eqref{9} and \eqref{10}, and
$\mathbf b_x(0,t)=\mathbf0$ in case \eqref{9}.

We now state our main result.
\Needspace{9\baselineskip}
\begin{theorem}\label{29}
Let $M_0,V_0,s_0>0$, $v_+,\theta_+>0$, $\mathbf b_+\ne\mathbf0$, and the
coefficients $R,c_v,a,\lambda,\nu,\kappa$ in \eqref{3}--\eqref{4} be fixed.
Let $\mu$ be any viscosity satisfying \eqref{5}, or satisfying \eqref{6} and a sufficiently small constant
$\delta_0=\delta_0(M_0,V_0,s_0,v_+,\theta_+,\mathbf b_+,R,c_v,a,\lambda,\nu,\kappa,\mu(1))>0$.
In either case, there exists a constant
$\varepsilon_0=\varepsilon_0(M_0,V_0,s_0,v_+,\theta_+,\mathbf b_+,R,c_v,a,\lambda,\nu,\kappa,\mu)>0$, such that for every right state $Q_+$ connected to a left state with $u_-=0$ and $\mathbf w_-=\mathbf0$ by an outgoing fast Lax
shock satisfying \eqref{11} with strength $\varepsilon$ as in \eqref{eq:strength} in the range
$0<\varepsilon\le\varepsilon_0$, the initial-boundary value problem \eqref{2},
\eqref{8}--\eqref{9} with initial data satisfying \eqref{27}--\eqref{28}, or
\eqref{2}, \eqref{8}, \eqref{10} with initial data satisfying
\eqref{27}--\eqref{eq:init-b}, admits a unique global strong solution
$(v,u,\theta,\mathbf b,\mathbf w)$ such that, for every $T>0$,
\begin{align}\label{eq:X}
	\left\{\begin{aligned}
		&(v-V,u-U,\theta-\Theta,\mathbf b-\bar{\mathbf b},\mathbf w-\bar{\mathbf w})
		\in C([0,T];H^1(\Omega)),\\
		&v_t\in C([0,T];L^2(\Omega))\cap L^2(0,T;H^1(\Omega)),\\
		&(u-U,\theta-\Theta,\mathbf b-\bar{\mathbf b},\mathbf w-\bar{\mathbf w})
		\in L^2(0,T;H^2(\Omega)),\\
		&(u_t,\theta_t,\mathbf b_t,\mathbf w_t)\in L^2(0,T;L^2(\Omega)),
	\end{aligned}\right.
\end{align}
where the profiles are evaluated at $x-s_0-\sigma t$.
Moreover, for each fixed shock of contact order $m\in\{1,2,3\}$ as in
Lemma~\ref{50}, there exists a function $s\in C^1([0,\infty))$ with $s(0)=s_0$
such that, for every $2<p\le\infty$,
\begin{align}\label{30}
	&C^{-1}\le v,\theta\le C,\qquad
	\sup_{t\ge0}\|(v-V,u-U,\mathbf w-\bar{\mathbf w},
	\mathbf b-\bar{\mathbf b},\theta-\Theta)(t)\|_{H^1(\Omega)}\le C,\nonumber\\
	&\lim_{t\to+\infty}\bigl(\|(v-V,u-U,\mathbf w-\bar{\mathbf w},
	\mathbf b-\bar{\mathbf b},\theta-\Theta)(t)\|_{L^p(\Omega)}\nonumber\\
	&\qquad\qquad+\|\partial_x(v-V,u-U,\mathbf w-\bar{\mathbf w},
	\mathbf b-\bar{\mathbf b},\theta-\Theta)(t)\|_{L^2(\Omega)}\bigr)=0
\end{align}
and
\begin{align}\label{eq:shift-limit}
	\lim_{t\to+\infty}|\dot X(t)|=0,
\end{align}
where $X(t)=s(t)-s_0-\sigma t$, the profiles in \eqref{30} are evaluated at
$x-s(t)$, and $C>0$ is a constant independent of $t$ that may depend on the
fixed shock and the given data.
\end{theorem}
\begin{remark}
Let $h$ be the positive shock-strength parameter of Lemma~\ref{50},
which is comparable to $\varepsilon$. For linear and quadratic contact,
with the initial bounds and reference data fixed, the center in
Theorem~\ref{29} can be chosen so that the $L^2(\Omega)$ distance to the
translated profile is bounded uniformly in time and in $h$.
Appendix~\ref{app:cubic} constructs a family with cubic contact and
initial perturbations of size $O(h)$ in $H^1(\Omega)$ for which no
continuous center starting at $s_0$ gives such a bound, even for $(v,u)$.
\end{remark}

\begin{remark}
Cutting off a translated shock at its left state enforces the wall
conditions. For cubic contact at fixed $s_0$, the upper bound in
\eqref{101} for the time integral of the squared residual of the cutoff
profile grows like $h^{-1}$. On the initial interval we therefore use
the time-dependent comparison profile $q^w$, which satisfies the wall
conditions. Lemma~\ref{33} bounds the error relative to $q^w$ uniformly
in $h$.
\end{remark}

\begin{remark}
The assumptions \eqref{4}--\eqref{6} on the heat conductivity and viscosity cover the three commonly used models
\begin{alignat*}{2}
	\kappa(\theta)&=\theta^{\beta_0},&&\enspace\beta_0>0,\\
	\mu(v)&=\mu_1+\mu_2v^{-\alpha_1},&&\enspace\mu_1>0,\;\mu_2,\alpha_1\ge0,\\
	\mu(\theta)&=\mu_1\theta^{\alpha_2},&&\enspace\mu_1>0,\;0<\alpha_2\le\delta_0,
\end{alignat*}
which are widely considered in the literature, see \cite{QinYao2013,HuangTangZhang2018,XiaoLu2021,LiLiuMHD2026}.
\end{remark}

We now make some comments on the analysis of this paper. Note that for initial
data satisfying \eqref{27}--\eqref{28} or \eqref{27}--\eqref{eq:init-b}, the
local existence and uniqueness of strong solutions to \eqref{2},
\eqref{8}--\eqref{9} or \eqref{2}, \eqref{8}, \eqref{10} are established in
Lemma~\ref{35}. Thus, to extend the strong solution globally in time and obtain
the large-time behavior \eqref{30}--\eqref{eq:shift-limit}, the key issue is to
derive global-in-time \textit{a priori} estimates on the positive bounds of
$v,\theta$, the $H^1(\Omega)$ perturbations, and the relative entropy
dissipation. While some basic ideas of the method of $a$-contraction with shifts
\cite{KangVasseur2021,GoldingKrupaVasseur2023} and half-line energy methods
\cite{LiLiang2016,LiLiuMHD2026} can be adapted here, several essential new
difficulties arise in the present half-line radiative MHD problem. Indeed,
unlike the whole-line problem or half-line studies with large initial shock
separation \cite{MatsumuraMei1999,HuangKangKimLee2025,HuangLeeOh2025}, the
initial shock position $s_0>0$ is fixed, and the radiation pressure permits
inflection points along the fast Hugoniot curve, so weak fast shocks can have
linear, quadratic, or cubic contact $m\in\{1,2,3\}$ (see Lemma~\ref{50}). For
$m=3$, a direct wall cutoff fails to give a uniform bound in the shock strength
$h$ (see \eqref{101} and Proposition~\ref{31}). Moreover, genuine nonlinearity
fails for $m\in\{2,3\}$, where standard $a$-contraction in physical variables
breaks down and an indefinite cubic fast flux appears when $m=2$. In addition,
for large initial perturbations, the strong radiative nonlinearity, the
magnetic pressure, and the general viscosity in \eqref{5} or \eqref{6}
complicate both the pointwise bounds on $v,\theta$ and the time-independent
$H^1(\Omega)$ estimates, while the dissipation controls only the parabolic
gradients rather than $v_x$. To overcome these difficulties, first, on an
initial layer $[0,T_0]$ we construct a time-dependent wall comparison profile
from a scalar viscous equation (see Lemma~\ref{lem:wall-profile}), which yields
uniform-in-$h$ relative entropy and dissipation bounds under both magnetic wall
conditions (see Lemma~\ref{lem:initial-entropy}). Next, to obtain
time-independent positive bounds on $v$ and $\theta$, we separate the bounded
measure set of times with large dissipation from the remaining times, where
unit-cell radiative entropy bounds the temperature and keeps the radiative and
magnetic pressure oscillations small so that the ideal gas pressure controls
$v$ (see Lemmas~\ref{lem:pointwise} and \ref{lem:low-order}). Then, to avoid
time growth in the derivative bounds, we estimate spatial derivatives on unit
time intervals by combining high-temperature thermal tests with a damped
effective volume-gradient estimate, obtaining uniform $H^1(\Omega)$ bounds and
upper bounds on $\theta$ (see Lemmas~\ref{lem:gradients} and
\ref{lem:temperature}). The next main step is to extend the weighted relative
entropy dissipation to all $t\ge T_0$. For $m=1$, we apply a weighted
coercivity inequality directly in physical variables (see
Lemma~\ref{lem:linear}). For $m\in\{2,3\}$, we introduce a state transformation
coupled with a nonlinear spatial coordinate and moving center (see
Lemmas~\ref{lem:coordinates} and \ref{lem:transformed-balance}): when $m=3$, an
evolving transformed comparison profile closes the estimate (see
Lemmas~\ref{lem:cubic-comparison} and \ref{lem:cubic}); when $m=2$, we control
the remaining indefinite cubic flux on a rescaled time window by a compactness
argument toward a scalar cubic Burgers limit (see Lemma~\ref{lem:quadratic}).
Finally, closing these \textit{a priori} estimates first on $[0,T_0]$ (see
Lemma~\ref{33}) and then for all $t\ge T_0$ yields global existence, and
combining the global parabolic dissipation with a coordinate comparison and
damped equations for the specific volume gradient (see \eqref{300}--\eqref{303})
establishes the large-time behavior \eqref{30}--\eqref{eq:shift-limit}.

The rest of the paper is organized as follows.
Section~\ref{34} presents the local existence result, the fast Hugoniot curve,
the viscous shock profiles, the weighted inequalities, the relative entropy and
the change of state variables.
In Section~\ref{98}, we construct the wall comparisons and spatial coordinates
and establish the \textit{a priori} estimates independent of $T$.
Theorem~\ref{29} is proved in Section~\ref{290}, and Appendix~\ref{app:cubic}
constructs the cubic-contact family proving Proposition~\ref{31}.
Unless otherwise indicated, spatial norms and integrals are over $\Omega$.

\section{Preliminaries}\label{34}

Adapting the $H^1$ Galerkin construction of Li--Liu
\cite[Lemma~1.1 and Appendix~A]{LiLiuMHD2026} to the radiative
system with either magnetic wall condition, using a cutoff
of the viscous shock profile as the reference state, we have
the following local existence lemma.

\begin{lemma}\label{35}
For initial data satisfying \eqref{27}--\eqref{28} in case \eqref{9}, or
\eqref{27}--\eqref{eq:init-b} in case \eqref{10}, there exists $T>0$ such that
the initial-boundary value problem \eqref{2}, \eqref{8}--\eqref{9} or
\eqref{2}, \eqref{8}, \eqref{10}, respectively, admits a unique local strong
solution $(v,u,\theta,\mathbf b,\mathbf w)$ satisfying
\begin{align*}
	\left\{\begin{aligned}
		&\inf_{\Omega\times[0,T]}v,\quad \inf_{\Omega\times[0,T]}\theta>0,\\
		&(v-V,u-U,\theta-\Theta,\mathbf b-\bar{\mathbf b},\mathbf w-\bar{\mathbf w})
		\in C([0,T];H^1(\Omega)),\\
		&v_t\in C([0,T];L^2(\Omega))\cap L^2(0,T;H^1(\Omega)),\\
		&(u-U,\theta-\Theta,\mathbf b-\bar{\mathbf b},\mathbf w-\bar{\mathbf w})
		\in L^2(0,T;H^2(\Omega)),\\
		&(u_t,\theta_t,\mathbf b_t,\mathbf w_t)\in L^2(0,T;L^2(\Omega)),
	\end{aligned}\right.
\end{align*}
where the profiles are evaluated at $x-s_0-\sigma t$. Moreover, the local existence time $T$ depends only on $M_0$, $V_0$, the coefficients $R,c_v,a,\lambda,\nu,\mu,\kappa$, and the shock profile $\bar Q$, independently of the center $s_0>0$, so the same time $T$ applies upon restarting if these bounds are preserved.
\end{lemma}

We next introduce the physical entropy and study the fast Hugoniot curve and
the associated viscous shock profiles. In the profile estimates the constants are uniform on a sufficiently short branch of \eqref{11} satisfying \eqref{13},
with the right thermodynamic state and magnetic field fixed. The Gibbs relation $\theta\,\mathrm d\mathcal S=\mathrm
de+P\,\mathrm dv$ and \eqref{3} give
\begin{align}\label{36}
	\mathcal S(v,\theta)={}&c_v\log\theta+R\log v+\frac{4a}{3}v\theta^3,
	\qquad
	\eta(Q)=-\mathcal S(v,\theta).
\end{align}
For each $v>0$, since $\mathcal S_\theta=(c_v+4av\theta^3)/\theta>0$ and
$\mathcal S(v,\theta)$ ranges over $\mathbb R$, for every $\mathcal S_0\in\mathbb R$
$\mathcal S(v,\theta)=\mathcal S_0$ together with \eqref{3} defines
positive real analytic functions $\theta(v,\mathcal S_0)$ and $P(v,\mathcal S_0)$
for $v>0$. \eqref{36} gives
\begin{align}\label{37}
	\theta D\eta(Q)
	={}&\left(-P-\frac{|\mathbf b|^2}{2},u,\mathbf w,\mathbf b,-1\right),
	\nonumber\\
	\theta\,\mathrm dQ^TD^2\eta(Q)\,\mathrm dQ
	={}&\frac{R\theta}{v^2}(\mathrm dv)^2
	+\frac{c_v+4av\theta^3}{\theta}(\mathrm d\theta)^2
	+(\mathrm du)^2+|\mathrm d\mathbf w|^2+v|\mathrm d\mathbf b|^2.
\end{align}
By \eqref{7} and \eqref{37}, we have
\begin{align}\label{38}
	D\eta(Q)D\mathcal F(Q)={}&0,\qquad
	D^2\eta(Q)D\mathcal F(Q)=\bigl(D^2\eta(Q)D\mathcal F(Q)\bigr)^T.
\end{align}

\begin{lemma}\label{39}
Let $\mathcal S_0\in\mathbb R$ and $c_1,c_2>0$. Then every zero of the function
\begin{align}\label{eq:inflection}
	\partial_v^2 P(v,\mathcal S_0)+\frac{c_2}{(v-c_1)^4},\qquad v>c_1,
\end{align}
has multiplicity at most two.
\end{lemma}

\begin{proof}
We set
\begin{align}\label{eq:fg-def}
	f={}&\frac{4av\theta^3}{3R},\qquad
	g=\frac{1+f}{c_v/R+3f}.
\end{align}
Dividing $\mathcal S(v,\theta)=\mathcal S_0$ in \eqref{36} by $R$ gives
\begin{align}\label{eq:isentrope-scaled}
	\frac{\mathcal S_0}{R}=\frac{c_v}{R}\log\theta+\log v+f .
\end{align}
Differentiating \eqref{eq:isentrope-scaled} with respect to $v$ at fixed $\mathcal S_0$ and using \eqref{eq:fg-def}, we obtain
\begin{align}\label{eq:isentrope-log}
	\frac{\mathrm d\log\theta}{\mathrm d\log v}={}&-g,\qquad
	\frac{\mathrm d\log f}{\mathrm d\log v}=1-3g,
\end{align}
and
\begin{align}\label{eq:isentrope-Pv}
	-\partial_v P(v,\mathcal S_0)
	={}&\frac{R\theta}{v^2}-\left(\frac{R}{v}+\frac{4a}{3}\theta^3\right)\theta_v
	=\frac{R\theta}{v^2}\bigl(1+(1+f)g\bigr)>0.
\end{align}
Differentiating the logarithm of \eqref{eq:isentrope-Pv} with respect to $\log v$, and using \eqref{eq:fg-def} and \eqref{eq:isentrope-log}, yields
\begin{align}\label{40}
	\frac{v(-\partial_v^2P)}{-\partial_vP}
	={}&-(2+g)+\frac{(1+f)g}{1+(1+f)g}\left(\frac{2f}{1+f}-\frac{3f}{c_v/R+3f}\right)
	\frac{\mathrm d\log f}{\mathrm d\log v}\nonumber\\
	={}&-(2+g)+\frac{fg}{1+(1+f)g}(1-3g)(2-3g).
\end{align}
At any zero of \eqref{eq:inflection} on $v>c_1$, we have $-\partial_v^2 P(v,\mathcal S_0)>0$. On $\{v>c_1 : -\partial_v^2 P(v,\mathcal S_0)>0\}$, this together with \eqref{eq:isentrope-Pv} implies that the left-hand side of \eqref{40} is positive, which yields
\begin{align}\label{eq:g-lower}
	g>\frac{10}{9}.
\end{align}
Combining \eqref{eq:fg-def} with \eqref{eq:g-lower} gives
\begin{align}\label{41}
	f={}&\frac{1-(c_v/R)g}{3g-1}.
\end{align}
Substituting \eqref{41} into \eqref{eq:isentrope-Pv} and \eqref{40}, we obtain
\begin{align}\label{42}
	-\partial_v^2 P(v,\mathcal S_0)
	={}&\frac{R\theta}{v^3}\frac{L(g)}{3g-1},
\end{align}
where
\begin{align*}
	L(g)={}&(c_v/R)g^3(10-9g)+6g^2(g-3)-3g+2.
\end{align*}
Since $L(g)>0$, \eqref{eq:g-lower}--\eqref{42} and $f>0$ imply $3<g<\frac{R}{c_v}$. Direct evaluation gives $L(-1)<0$, $L(0)>0$, $L(\frac{1}{3})<0$, $L(3)<0$ and $L(\frac{R}{c_v})<0$, so the four roots of $L$ satisfy
\begin{align}\label{43}
	-1<r_1<0<r_2<\frac{1}{3}<3<r_3<g<r_4<\frac{R}{c_v}.
\end{align}
By \eqref{41}--\eqref{43}, $-\partial_v^2 P(v,\mathcal S_0)>0$ holds precisely for $f_{\min}<f<f_{\max}$, where
\begin{align}\label{44}
	0<f_{\min}={}&\frac{1-(c_v/R)r_4}{3r_4-1},\qquad
	f_{\max}=\frac{1-(c_v/R)r_3}{3r_3-1}<\frac{1}{8}.
\end{align}
Substituting \eqref{eq:fg-def} into \eqref{42} and using \eqref{43}--\eqref{44},
we obtain a constant $C>0$ such that
\begin{align}\label{46}
	\bigl(-\partial_v^2 P(v,\mathcal S_0)\bigr)(v-c_1)^4
	={}&C(\theta v)\left(1-\frac{c_1}{v}\right)^4
	\frac{(f-f_{\min})(f_{\max}-f)}{(c_v/R+3f)^3}\nonumber\\
	&\times\prod_{i=1}^2\bigl[1-(c_v/R)r_i+(1-3r_i)f\bigr].
\end{align}
By \eqref{eq:fg-def}, \eqref{eq:isentrope-log} and \eqref{44}, we have
\begin{align}\label{47}
	\frac{\mathrm d^2\log(\theta v)}{(\mathrm d\log f)^2}
	={}&-\frac{2f}{3-c_v/R}<0,\nonumber\\
	\frac{\mathrm d^2\log(f-f_{\min})}{(\mathrm d\log f)^2}
	={}&-\frac{ff_{\min}}{(f-f_{\min})^2}<0,\nonumber\\
	-\frac{\mathrm d^2\log(c_v/R+3f)}{(\mathrm d\log f)^2}
	={}&-\frac{3(c_v/R)f}{(c_v/R+3f)^2}<0,\nonumber\\
	\frac{\mathrm d^2\log(1-c_1/v)}{(\mathrm d\log f)^2}
	={}&-\frac{3f(c_1/v)}{(3-c_v/R)(1-c_1/v)}
	-\frac{(c_1/v)(c_v/R+3f)^2}{(3-c_v/R)^2(1-c_1/v)^2}<0.
\end{align}
Using \eqref{43}, we obtain
\begin{align}\label{48}
	\sum_{i=1}^2\frac{\mathrm d^2}{(\mathrm d\log f)^2}
	\log\bigl[1-(c_v/R)r_i+(1-3r_i)f\bigr]
	={}&\sum_{i=1}^2
	\frac{\bigl(1-(c_v/R)r_i\bigr)(1-3r_i)f}
	{\bigl[1-(c_v/R)r_i+(1-3r_i)f\bigr]^2}\nonumber\\
	\le{}&\sum_{i=1}^2\frac{1-3r_i}{1-(c_v/R)r_i}\,f\nonumber\\
	<{}&5f,
\end{align}
whereas \eqref{44} yields
\begin{align}\label{49}
	\frac{\mathrm d^2\log(f_{\max}-f)}{(\mathrm d\log f)^2}
	={}&-\frac{ff_{\max}}{(f_{\max}-f)^2}<-\frac{f}{f_{\max}}<-8f.
\end{align}
Combining \eqref{46}--\eqref{49}, we deduce that
\begin{align}\label{eq:log-concave}
	\frac{\mathrm d^2}{(\mathrm d\log f)^2}
	\log\Bigl[\bigl(-\partial_v^2 P(v,\mathcal S_0)\bigr)(v-c_1)^4\Bigr]<0.
\end{align}
Moreover, \eqref{eq:isentrope-log} and \eqref{eq:g-lower} give $\frac{\mathrm d\log f}{\mathrm dv}=\frac{1-3g}{v}<0$. At any point where \eqref{eq:inflection} and its first derivative with respect to $v$ vanish, multiplying \eqref{eq:inflection} by $(v-c_1)^4$ yields
\begin{align}\label{eq:double-zero}
	\bigl(-\partial_v^2 P(v,\mathcal S_0)\bigr)(v-c_1)^4={}&c_2,\nonumber\\
	\partial_v\Bigl[\bigl(-\partial_v^2 P(v,\mathcal S_0)\bigr)(v-c_1)^4\Bigr]={}&0.
\end{align}
It follows from \eqref{eq:log-concave}, \eqref{eq:double-zero} and $\frac{\mathrm d\log f}{\mathrm dv}<0$ that
\begin{align*}
	&(v-c_1)^4\,\partial_v^2\left(\partial_v^2 P(v,\mathcal S_0)+\frac{c_2}{(v-c_1)^4}\right)\\
	&\qquad=-\partial_v^2\Bigl[\bigl(-\partial_v^2 P(v,\mathcal S_0)\bigr)(v-c_1)^4\Bigr]\\
	&\qquad=-c_2\,\frac{\mathrm d^2}{(\mathrm d\log f)^2}
	\log\Bigl[\bigl(-\partial_v^2 P(v,\mathcal S_0)\bigr)(v-c_1)^4\Bigr]
	\left(\frac{\mathrm d\log f}{\mathrm dv}\right)^2\\
	&\qquad>0.
\end{align*}
Hence the second derivative of \eqref{eq:inflection} with respect to $v$ cannot vanish at such a point, which completes the proof.
\end{proof}

Using Lemma~\ref{39} together with \eqref{37}--\eqref{38}, we next determine the characteristic speeds of $D\mathcal F(Q)$ and the local structure of the fast Hugoniot locus of \eqref{11}.

\begin{lemma}\label{50}
Let $v,\theta>0$ and $\mathbf b\ne\mathbf0$. Then $D\mathcal F(Q)$ has seven real and distinct eigenvalues
\begin{align*}
	-c_{\mathrm f}<-v^{-\frac{1}{2}}<-c_{\mathrm s}<0
	<c_{\mathrm s}<v^{-\frac{1}{2}}<c_{\mathrm f},
\end{align*}
where $c_{\mathrm s}^2<c_{\mathrm f}^2$ are the two simple positive roots $\chi$ of
\begin{align}\label{51}
	(\chi-a_s)(v\chi-1)-\chi|\mathbf b|^2=0,\qquad
	a_s=-\partial_v P(v,\mathcal S)>0,
\end{align}
with $c_{\mathrm f}^2>\max\{a_s,v^{-1}\}$. Let $c=c_{\mathrm f}(Q_+)$. Near $Q_+$ with $v_+,\theta_+>0$ and $\mathbf b_+\ne\mathbf0$, the fast Hugoniot locus of \eqref{11} is a real analytic curve through $Q_+$; in any regular real analytic coordinate $\varsigma$ vanishing at $Q_+$, there exist $m\in\{1,2,3\}$ and $c_m\ne0$ such that
\begin{align}\label{52}
	\sigma=c+c_m\varsigma^m+O(\varsigma^{m+1}),
\end{align}
and \eqref{13} holds locally if and only if $c_m\varsigma^m>0$. On each such branch, let $r_{\mathrm f}$ be the unit right eigenvector of $D\mathcal F(Q_+)$ for $c$ oriented so that $h>0$, where
\begin{align*}
	\ell=\frac{r_{\mathrm f}^TD^2\eta(Q_+)}{r_{\mathrm f}^TD^2\eta(Q_+)r_{\mathrm f}},\qquad
	h=\ell(Q_--Q_+).
\end{align*}
Then there exist constants $C,\gamma_m>0$ such that
\begin{align*}
	C^{-1}\varepsilon\le h\le C\varepsilon,\qquad
	\sigma=c+\gamma_mh^m+O(h^{m+1}).
\end{align*}
\end{lemma}

\begin{proof}
Let $\tau\in\mathbb R$ and $\mathrm dQ\ne0$ satisfy $(D\mathcal F(Q)-\tau\mathbb I_7)\mathrm dQ=0$, where $\mathbb I_7$ is the $7\times7$ identity matrix. For $\tau=0$, the first six components give
\begin{align*}
	\mathrm du=\mathrm dP=0,\qquad
	\mathrm d\mathbf w=\mathrm d\mathbf b=\mathbf0,
\end{align*}
and $\partial_\theta P=\frac{R}{v}+\frac{4a}{3}\theta^3>0$ from \eqref{3} yields a one-dimensional eigenspace. For $\tau\ne0$, by \eqref{36}, \eqref{38}, and \eqref{eq:isentrope-Pv}, we obtain $\mathrm d\mathcal S=0$, $a_s>0$, and
\begin{align}\label{eq:eig-lin}
	\mathbf b\cdot\mathrm d\mathbf b=(a_s-\tau^2)\,\mathrm dv,\qquad
	(v\tau^2-1)\mathrm d\mathbf b=-\tau^2\mathbf b\,\mathrm dv.
\end{align}
For $\tau=\pm v^{-\frac{1}{2}}$, \eqref{eq:eig-lin} yields
\begin{align*}
	\mathrm dv=\mathrm du=\mathrm dP=0,\qquad
	\mathbf b\cdot\mathrm d\mathbf b=0,
\end{align*}
so each eigenspace is one-dimensional. For $\tau\notin\{0,\pm v^{-\frac{1}{2}}\}$, \eqref{eq:eig-lin} gives \eqref{51} with $\chi=\tau^2$. Evaluating \eqref{51} at $\chi=0,a_s,v^{-1}$ and as $\chi\to\infty$, we deduce that \eqref{51} has two simple positive roots $c_{\mathrm s}^2<c_{\mathrm f}^2$ satisfying
\begin{align*}
	0<c_{\mathrm s}^2<\min\{a_s,v^{-1}\}
	\le\max\{a_s,v^{-1}\}<c_{\mathrm f}^2.
\end{align*}
Taking square roots yields the seven distinct eigenvalues of $D\mathcal F(Q)$.

For $(v,\tau)$ near $(v_+,c)$, we have $v>\tau^{-2}$. We set $\mathcal S_+=\mathcal S(v_+,\theta_+)$. The first six components of $\mathcal F(Q)-\mathcal F(Q_+)-\tau(Q-Q_+)=0$ yield
\begin{align}\label{53}
	u={}&u_+-\tau(v-v_+),\qquad
	\mathbf b=\mathbf b_+\frac{v_+-\tau^{-2}}{v-\tau^{-2}},\nonumber\\
	\mathbf w={}&\mathbf w_+-\frac{\mathbf b-\mathbf b_+}{\tau},\qquad
	P+\frac{|\mathbf b|^2}{2}=P(v_+,\theta_+)+\frac{|\mathbf b_+|^2}{2}-\tau^2(v-v_+).
\end{align}
Since $\partial_\theta P>0$, \eqref{53} uniquely determines $\theta=\theta(v,\tau)$ near $(v_+,c)$. We set $\mathcal S_*(v,\tau)=\mathcal S(v,\theta(v,\tau))$, denote by $\mathcal U(v,\tau)$ the seventh component of $\mathcal F(Q)-\mathcal F(Q_+)-\tau(Q-Q_+)$, and define
\begin{align}\label{54}
	\mathcal R_\tau(v)
	=P(v,\mathcal S_+)-P(v_+,\theta_+)
	+\frac{|\mathbf b_+|^2}{2}
	\left[\frac{(v_+-\tau^{-2})^2}{(v-\tau^{-2})^2}-1\right]
	+\tau^2(v-v_+).
\end{align}
Combining \eqref{53} with \eqref{54}, we deduce that
\begin{align}\label{55}
	\bigl(\mathcal S_*(v,\tau)-\mathcal S_+\bigr)
	\int_0^1 \partial_{\mathcal S}P\bigl(v,\mathcal S_++r(\mathcal S_*(v,\tau)-\mathcal S_+)\bigr)\,\mathrm dr
	=-\mathcal R_\tau(v),
\end{align}
where $\partial_{\mathcal S}P=\partial_\theta P/\partial_\theta\mathcal S>0$. Using \eqref{36}--\eqref{38}, we obtain
\begin{align}\label{56}
	\partial_v\mathcal U(v,\tau)=-\tau\theta(v,\tau)\partial_v\mathcal S_*(v,\tau).
\end{align}
Differentiating \eqref{54}, we get
\begin{align}\label{57}
	\mathcal R_\tau'(v_+)={}&\tau^2-a_s(Q_+)-\frac{|\mathbf b_+|^2\tau^2}{v_+\tau^2-1},\nonumber\\
	\left.\partial_\tau\mathcal R_\tau'(v_+)\right|_{\tau=c}={}&2c\left(1+\frac{|\mathbf b_+|^2}{(v_+c^2-1)^2}\right)>0.
\end{align}
Since $\mathcal U(v_+,\tau)=0$, the quotient $G(v,\tau)=\mathcal U(v,\tau)/(v-v_+)$ is real analytic near $(v_+,c)$. Due to \eqref{51} and \eqref{55}--\eqref{57}, we have
\begin{align}\label{58}
	G(v_+,c)={}&0,\nonumber\\
	\partial_\tau G(v_+,c)={}&\frac{c\theta_+}{\partial_{\mathcal S}P(v_+,\mathcal S_+)}
	\left.\partial_\tau\mathcal R_\tau'(v_+)\right|_{\tau=c}>0.
\end{align}
By the implicit function theorem, $G(v,\tau)=0$ defines a unique real analytic curve $\tau=\sigma(v)$ near $(v_+,c)$ with $\sigma(v_+)=c$, which with \eqref{53} gives the local fast Hugoniot curve.

Differentiating \eqref{54} twice at $\tau=c$ yields
\begin{align}\label{59}
	\mathcal R_c''(v)
	=\partial_v^2 P(v,\mathcal S_+)+\frac{3|\mathbf b_+|^2(v_+-c^{-2})^2}{(v-c^{-2})^4}.
\end{align}
By Lemma~\ref{39}, \eqref{51}, \eqref{54}, \eqref{57}, and \eqref{59}, there exist $m\in\{1,2,3\}$ and $a_m\ne0$ such that
\begin{align*}
	\mathcal R_c(v)=a_m(v-v_+)^{m+1}+O(|v-v_+|^{m+2}).
\end{align*}
Integrating \eqref{56} at $\tau=c$ by parts and using \eqref{55}, we obtain
\begin{align}\label{60}
	G(v,c)=\frac{c\theta_+a_m}{\partial_{\mathcal S}P(v_+,\mathcal S_+)}(v-v_+)^m
	+O(|v-v_+|^{m+1}).
\end{align}
It follows from $G(v,\sigma(v))=0$, \eqref{58}, and \eqref{60} that
\begin{align*}
	\sigma(v)-c=-\frac{a_m}{\left.\partial_\tau\mathcal R_\tau'(v_+)\right|_{\tau=c}}(v-v_+)^m+O(|v-v_+|^{m+1}),
\end{align*}
which yields \eqref{52} in any regular real analytic coordinate $\varsigma$ vanishing at $Q_+$.

Let $\ell_{\mathrm f}(Q)$ be a smooth nonzero left eigenvector of $D\mathcal F(Q)$ for $c_{\mathrm f}(Q)$ near $Q_+$. Differentiating \eqref{11} in $\varsigma$ and multiplying on the left by $\ell_{\mathrm f}(Q_-)$, we deduce from \eqref{52} that
\begin{align*}
	c_{\mathrm f}(Q_-)-\sigma
	={}\partial_\varsigma\sigma\,\frac{\ell_{\mathrm f}(Q_-)(Q_--Q_+)}{\ell_{\mathrm f}(Q_-)\partial_\varsigma Q_-}
	={}mc_m\varsigma^m+O(\varsigma^{m+1}),
\end{align*}
where $\ell_{\mathrm f}(Q_+)\partial_\varsigma Q_-|_{\varsigma=0}\ne0$. By \eqref{52} and $c^2>v_+^{-1}$, \eqref{13} holds locally if and only if $c_m\varsigma^m>0$. On each such branch, $h=\ell(Q_--Q_+)>0$ defines a regular real analytic coordinate, so \eqref{eq:strength} and \eqref{52} yield constants $C,\gamma_m>0$ satisfying
\begin{align*}
	C^{-1}\varepsilon\le h\le C\varepsilon
\end{align*}
and
\begin{align*}
	\sigma=c+\gamma_mh^m+O(h^{m+1}).
\end{align*}
\end{proof}

Based on the local fast Hugoniot curve characterized in Lemma~\ref{50}, we next establish the existence, decay estimates, and leading-order structure of the viscous shock profile solving \eqref{26}.

\begin{lemma}\label{61}
For a shock of Lemma~\ref{50} with $\varepsilon>0$ sufficiently small, \eqref{26} admits a positive $C^2$ solution $\bar Q$. With
\begin{align}\label{62}
	Y=\frac{\ell(\bar Q-Q_+)}{h},\qquad
	Y(0)=\frac{1}{2},
\end{align}
there exist constants $C,c_1>0$ independent of $h$ such that uniformly on $\mathbb R$,
\begin{align}\label{63}
	-Y'
	={}&v_+\theta_+\,r_{\mathrm f}^TD^2\eta(Q_+)r_{\mathrm f}\,\gamma_mh^mY(1-Y^m)\bigl(1+O(h)\bigr)\nonumber\\
	&\times\Bigl\{\bigl[D_Q(u,\mathbf w,\mathbf b,\theta)(Q_+)r_{\mathrm f}\bigr]^T
	\operatorname{diag}\!\left(\left.\mu\right|_{Q_+},\lambda,\lambda,\nu,\nu,\frac{\kappa(\theta_+)}{\theta_+}\right)
	D_Q(u,\mathbf w,\mathbf b,\theta)(Q_+)r_{\mathrm f}\Bigr\}^{-1},
\end{align}
where $D_Q$ denotes the derivative with respect to $Q$, and
\begin{align}
	|\bar Q(\xi)-Q_\pm|\le{}& Che^{-c_1h^m|\xi|},\qquad \pm\xi\ge0,\nonumber\\
	|\bar Q'(\xi)|\le{}&Ch^{m+1}e^{-c_1h^m|\xi|},\qquad \xi\in\mathbb R,\label{64}\\
	|\bar Q''(\xi)|+\bigl|(D\mathcal F(\bar Q(\xi))-\sigma\mathbb I_7)\bar Q'(\xi)\bigr|
	\le{}&Ch^m|\bar Q'(\xi)|,\qquad \xi\in\mathbb R.\label{65}
\end{align}
Moreover, let $r_{\mathrm f}(Q)$ be the fast right eigenvector of $D\mathcal F(Q)$ near $Q_+$ and let $Q_{\mathrm r}(\varsigma)$ satisfy
\begin{align*}
	\ell r_{\mathrm f}(Q)=1,\qquad
	\frac{\mathrm dQ_{\mathrm r}}{\mathrm d\varsigma}=r_{\mathrm f}(Q_{\mathrm r}),\qquad
	Q_{\mathrm r}(0)=Q_+.
\end{align*}
Then uniformly on $\mathbb R$, we have
\begin{align}\label{66}
	\bigl|\bar Q(\xi)-Q_{\mathrm r}\bigl(hY(\xi)\bigr)\bigr|\le Ch^{m+1}.
\end{align}
\end{lemma}

\begin{proof}
For $\tau$ near $c$, we restrict $Q$ to $v=v_+-(u-u_+)/\tau$ with coordinates $(u,\mathbf w,\mathbf b,\theta)\in\mathbb R^6$. Integrating \eqref{26} yields
\begin{align}\label{eq:profile-int}
	\mathcal G(\bar Q,\bar Q')=\mathcal F(\bar Q)-\mathcal F(Q_+)-\sigma(\bar Q-Q_+),
\end{align}
where
\begin{align}\label{eq:G-lin}
	\mathcal G(Q,Q')=D_{(u',\mathbf w',\mathbf b',\theta')}\mathcal G(Q)\,(u,\mathbf w,\mathbf b,\theta)'.
\end{align}
By \eqref{37} and \eqref{eq:G-lin}, direct computation yields
\begin{align}\label{eq:TC-Dph}
	\left(\frac{\partial Q}{\partial(u,\mathbf w,\mathbf b,\theta)}\right)^T
	D^2\eta(Q)\,D_{(u',\mathbf w',\mathbf b',\theta')}\mathcal G(Q)
	=\frac{1}{v\theta}\operatorname{diag}\!\left(
	\mu,\lambda,\lambda,\nu,\nu,\frac{\kappa(\theta)}{\theta}\right)>0.
\end{align}
Thus $D_{(u',\mathbf w',\mathbf b',\theta')}\mathcal G(Q)$ maps $\mathbb R^6$ bijectively onto the six-dimensional subspace of vectors with zero first component, on which its inverse acts below.

Combining Lemma~\ref{50}, \eqref{37}--\eqref{38}, and \eqref{eq:TC-Dph}, at $(Q_+,c)$ we obtain
\begin{align}\label{eq:lin-neg}
	&\frac{1}{v_+\theta_+}\operatorname{diag}\!\left(
	\left.\mu\right|_{Q_+},\lambda,\lambda,\nu,\nu,\frac{\kappa(\theta_+)}{\theta_+}\right)
	\bigl(D_{(u',\mathbf w',\mathbf b',\theta')}\mathcal G(Q_+)\bigr)^{-1}\nonumber\\
	&\qquad\times\bigl(D\mathcal F(Q_+)-c\mathbb I_7\bigr)
	\left.\frac{\partial Q}{\partial(u,\mathbf w,\mathbf b,\theta)}\right|_{(Q_+,c)}\nonumber\\
	&\quad=\left(\left.\frac{\partial Q}{\partial(u,\mathbf w,\mathbf b,\theta)}\right|_{(Q_+,c)}\right)^T
	D^2\eta(Q_+)\bigl(D\mathcal F(Q_+)-c\mathbb I_7\bigr)
	\left.\frac{\partial Q}{\partial(u,\mathbf w,\mathbf b,\theta)}\right|_{(Q_+,c)}\le0,
\end{align}
which is symmetric with one-dimensional kernel $\mathbb R\,D_Q(u,\mathbf w,\mathbf b,\theta)(Q_+)r_{\mathrm f}$. Using \eqref{eq:TC-Dph} and \eqref{eq:lin-neg}, in the basis of $\mathbb R^6$ formed by $D_Q(u,\mathbf w,\mathbf b,\theta)(Q_+)r_{\mathrm f}$ and an orthonormal eigenbasis on its orthogonal complement in the inner product induced by \eqref{eq:TC-Dph} at $Q_+$, we write
\begin{align*}
	(u-u_+,\mathbf w-\mathbf w_+,\mathbf b-\mathbf b_+,\theta-\theta_+)={}&(p,n)\in\mathbb R\times\mathbb R^5,\\
	\bigl(D_{(u',\mathbf w',\mathbf b',\theta')}\mathcal G(Q_+)\bigr)^{-1}
	\bigl(\mathcal F(Q)-\mathcal F(Q_+)-\tau(Q-Q_+)\bigr)={}&\bigl(G_p(p,n,\tau),G_n(p,n,\tau)\bigr)\in\mathbb R\times\mathbb R^5.
\end{align*}
It follows from \eqref{eq:lin-neg} and the definition of $(G_p,G_n)$ that
\begin{align}\label{eq:G-at-0}
	G_p(0,0,\tau)=0,\qquad G_n(0,0,\tau)=0,\qquad
	\partial_nG_p(0,0,c)=0,\qquad \partial_pG_n(0,0,c)=0,
\end{align}
and $\partial_nG_n(0,0,c)$ is a negative diagonal matrix. By \eqref{eq:G-at-0} and the implicit function theorem, $G_n(p,n,\tau)=0$ uniquely determines a real analytic function $n=n_0(p,\tau)$ near $(0,c)$ satisfying
\begin{align}\label{eq:n0}
	n_0(0,\tau)=0,\qquad \partial_pn_0(p,\tau)=O(|p|+|\tau-c|).
\end{align}
Let $\widehat\sigma(p)$ be the shock speed along the fast Hugoniot curve in Lemma~\ref{50} parameterized by $p$, and we set $g(p,\tau)=G_p(p,n_0(p,\tau),\tau)$. From Lemma~\ref{50}, \eqref{38}, \eqref{eq:TC-Dph}, and \eqref{eq:G-at-0}--\eqref{eq:n0}, we deduce that there exists a real analytic function $K(p,\tau)$ near $(0,c)$ such that
\begin{align}\label{67}
	g(p,\tau)={}&p\bigl(\widehat\sigma(p)-\tau\bigr)K(p,\tau),\nonumber\\
	K(0,c)={}&v_+\theta_+\,r_{\mathrm f}^TD^2\eta(Q_+)r_{\mathrm f}\nonumber\\
	&\times\Bigl\{\bigl[D_Q(u,\mathbf w,\mathbf b,\theta)(Q_+)r_{\mathrm f}\bigr]^T
	\operatorname{diag}\!\left(\left.\mu\right|_{Q_+},\lambda,\lambda,\nu,\nu,\frac{\kappa(\theta_+)}{\theta_+}\right)
	D_Q(u,\mathbf w,\mathbf b,\theta)(Q_+)r_{\mathrm f}\Bigr\}^{-1}>0.
\end{align}

Let $p_-$ denote the value of $p$ at $Q_-$, and we set $Y_p=p/p_-$, $J_p=p_-^{m+1}Y_p(1-Y_p^m)$, and $\zeta=n-n_0(p,\sigma)$. Combining Lemma~\ref{50} with \eqref{67}, we obtain $p_->0$ and, for $0\le Y_p\le1$,
\begin{align}\label{68}
	h=p_-+O(p_-^2),\qquad
	g(p,\sigma)=-K(0,c)\gamma_mJ_p\bigl(1+O(p_-)\bigr),
\end{align}
together with $|\partial_pg(p,\sigma)|+|\partial_pJ_p|\le Cp_-^m$. For $K_1>0$, we set
\begin{align*}
	\Omega_{K_1}=\bigl\{(p,n):0\le p\le p_-,\ |\zeta|\le K_1p_-J_p\bigr\}.
\end{align*}
Using \eqref{eq:profile-int}--\eqref{eq:G-lin}, \eqref{eq:lin-neg}--\eqref{eq:n0}, and \eqref{68}, we find constants $\delta,C>0$ independent of $K_1$ such that, for sufficiently small $p_-$ and $(p,n)\in\Omega_{K_1}$,
\begin{align}\label{69}
	p'=g(p,\sigma)+O(p_-)(J_p+|\zeta|)
\end{align}
and, for $\zeta\ne0$,
\begin{align*}
	|\zeta|'\le-\delta|\zeta|+Cp_-J_p.
\end{align*}
Setting $K_1=2C/\delta$, by \eqref{68}--\eqref{69} and the preceding inequality for $|\zeta|'$, we deduce on $|\zeta|=K_1p_-J_p$ with $0<p<p_-$ that, for sufficiently small $p_-$,
\begin{align*}
	\frac{\mathrm d}{\mathrm d\xi}\bigl(|\zeta|-K_1p_-J_p\bigr)
	\le\bigl(-C+O(p_-^m)\bigr)p_-J_p<0,
\end{align*}
which shows that $\Omega_{K_1}$ is positively invariant. Due to \eqref{68} and \eqref{69}, on $\Omega_{K_1}$ we have
\begin{align*}
	C^{-1}J_p\le -p'\le CJ_p.
\end{align*}
Starting on $n=n_0(p,\sigma)$ with $p<p_-$ approaching $p_-$, translating the trajectories so that $Y_p(0)=\frac{1}{2}$, and passing to a limit, we obtain a global $C^2$ orbit in $\Omega_{K_1}$ with strictly decreasing $p$ satisfying
\begin{align*}
	\lim_{\xi\to-\infty}p(\xi)=p_-,\qquad \lim_{\xi\to+\infty}p(\xi)=0,
\end{align*}
which yields $\bar Q(\pm\infty)=Q_\pm$.

Along this orbit, \eqref{62}, \eqref{eq:n0}, and \eqref{68}--\eqref{69} yield
\begin{align}\label{eq:dQ-dY}
	\frac{\mathrm d\bar Q}{\mathrm dp}=r_{\mathrm f}+O(p_-),\qquad
	\frac{\mathrm dY}{\mathrm dY_p}=1+O(h).
\end{align}
Integrating \eqref{eq:dQ-dY} from $Y_p=0$ and $Y_p=1$, we obtain
\begin{align}\label{70}
	\frac{Y}{Y_p}=1+O(h),\qquad \frac{1-Y^m}{1-Y_p^m}=1+O(h).
\end{align}
Translating the orbit so that $Y(0)=\frac{1}{2}$, substituting \eqref{70} into \eqref{69}, and using \eqref{62}, \eqref{68}, and \eqref{eq:dQ-dY}, we derive \eqref{63}. Integrating \eqref{63} over $\pm\xi\ge0$ and using \eqref{68} and \eqref{eq:dQ-dY}, we deduce \eqref{64}.

On the subspace of vectors with zero first component, we define
\begin{align*}
	L(Q)=\bigl(D\mathcal F(Q)-\sigma\mathbb I_7\bigr)
	\frac{\partial Q}{\partial(u,\mathbf w,\mathbf b,\theta)}
	\bigl(D_{(u',\mathbf w',\mathbf b',\theta')}\mathcal G(Q)\bigr)^{-1}.
\end{align*}
By \eqref{38}, \eqref{eq:TC-Dph}, and \eqref{eq:lin-neg}, $L(Q)$ is self-adjoint in the metric
\begin{align*}
	\bigl(D_{(u',\mathbf w',\mathbf b',\theta')}\mathcal G(Q)\bigr)^{-T}
	\left(\frac{\partial Q}{\partial(u,\mathbf w,\mathbf b,\theta)}\right)^T
	D^2\eta(Q),
\end{align*}
with one simple eigenvalue $\rho(Q)$ near $0$ and five eigenvalues bounded above by $-2\delta_1$ for a constant $\delta_1>0$. Moreover, evaluating $L(Q)$ along $n=n_0(p,\sigma)$ using \eqref{68} and using $|\zeta|\le K_1p_-J_p$ on $\Omega_{K_1}$, we obtain
\begin{align*}
	|\rho(\bar Q)|\le Ch^m.
\end{align*}
In a $C^1$ orthonormal frame for this metric aligned with $\rho(\bar Q)$, let $(\alpha,\beta_{\mathrm{st}})$ be the components of $\mathcal G(\bar Q,\bar Q')$. Differentiating \eqref{eq:profile-int} and using \eqref{eq:G-lin}, we derive
\begin{align}\label{71}
	\begin{pmatrix}\alpha\\\beta_{\mathrm{st}}\end{pmatrix}'
	=\left[\begin{pmatrix}\rho(\bar Q)&0\\0&L_{\mathrm{st}}\end{pmatrix}
	+O(|\bar Q'|)\right]
	\begin{pmatrix}\alpha\\\beta_{\mathrm{st}}\end{pmatrix},
\end{align}
where $L_{\mathrm{st}}=L_{\mathrm{st}}^T\le-2\delta_1\mathbb I_5$ is the $5\times5$ matrix block of $L(\bar Q)$ in the remaining five stable directions and $\mathbb I_5$ is the $5\times5$ identity matrix. Combining \eqref{64}, \eqref{eq:G-lin}, \eqref{eq:dQ-dY}, and \eqref{71}, we deduce that $\alpha\ne0$, $|\alpha'/\alpha|\le Ch^m$, and, for $\beta_{\mathrm{st}}\ne0$,
\begin{align}\label{72}
	\frac{\mathrm d}{\mathrm d\xi}\left|\frac{\beta_{\mathrm{st}}}{\alpha}\right|
	\le-\delta_1\left|\frac{\beta_{\mathrm{st}}}{\alpha}\right|+C|\bar Q'|.
\end{align}
Integrating \eqref{72} over $(-\infty,\xi]$ and using \eqref{64}, we get
\begin{align*}
	\left|\frac{\beta_{\mathrm{st}}}{\alpha}\right|\le Ch^{m+1},
\end{align*}
which, combined with \eqref{eq:profile-int}--\eqref{eq:G-lin}, \eqref{71}, and $|\rho(\bar Q)|\le Ch^m$, implies \eqref{65}. Finally, from Lemma~\ref{50}, \eqref{62}, and \eqref{65}, we have
\begin{align*}
	\left|\frac{\mathrm d\bar Q}{\mathrm d(hY)}
	-r_{\mathrm f}(\bar Q)\right|\le Ch^m,
\end{align*}
and applying Gr\"onwall's inequality on $[0,h]$ from $\bar Q(+\infty)=Q_+$ yields \eqref{66}.
\end{proof}

Motivated by \eqref{63} in Lemma~\ref{61}, we next establish weighted Poincar\'e-type coercivity inequalities on $(0,Y_0)$ for $Y_0\in(0,1]$ associated with the weights $Y(1-Y^i)$ for $i\in\{1,2,3\}$.

\begin{lemma}\label{73}
Let $i\in\{1,2,3\}$ and $Y_0\in(0,1]$. There exists an absolute constant $C\ge1$ such that for any bounded, locally absolutely continuous function $g$ on $(0,Y_0)$ satisfying
\begin{align*}
	\int_0^{Y_0}Y(1-Y^i)|g'(Y)|^2\,\mathrm dY<\infty,
\end{align*}
we have, for $i=1,3$,
\begin{align}\label{82}
	&\int_0^{Y_0}Y(1-Y^i)|g'(Y)|^2\,\mathrm dY
	-\frac{i(i+1)}{2}\int_0^{Y_0}Y^{i-1}g(Y)^2\,\mathrm dY
	+\frac{C}{Y_0^2}\left(\int_0^{Y_0}g(Y)\,\mathrm dY\right)^2\nonumber\\
	&\qquad\ge C^{-1}\left(\int_0^{Y_0}Y(1-Y^i)|g'(Y)|^2\,\mathrm dY
	+\frac{1}{Y_0}\int_0^{Y_0}g(Y)^2\,\mathrm dY\right),
\end{align}
and for $i=2$,
\begin{align}\label{83}
	&\int_0^{Y_0}Y(1-Y^2)|g'(Y)|^2\,\mathrm dY
	-\int_0^{Y_0}\left(3Y+\frac{5}{4}\right)g(Y)^2\,\mathrm dY
	+\frac{C}{Y_0^2}\left(\int_0^{Y_0}g(Y)\,\mathrm dY\right)^2\nonumber\\
	&\qquad\ge C^{-1}\left(\int_0^{Y_0}Y(1-Y^2)|g'(Y)|^2\,\mathrm dY
	+\frac{1}{Y_0}\int_0^{Y_0}g(Y)^2\,\mathrm dY\right).
\end{align}
\end{lemma}

\begin{proof}
Changing variables $Y=Y_0y$ yields
\begin{align}\label{81}
	\int_0^{Y_0}Y(1-Y^i)|g'(Y)|^2\,\mathrm dY
	=\int_0^1y(1-Y_0^iy^i)\left|\frac{\mathrm d}{\mathrm dy}g(Y_0y)\right|^2\mathrm dy
	\ge\int_0^1y(1-y^i)\left|\frac{\mathrm d}{\mathrm dy}g(Y_0y)\right|^2\mathrm dy.
\end{align}
Using \eqref{81} with $Y_0\le1$ and $C\ge1$ reduces \eqref{82}--\eqref{83} to the case $Y_0=1$.

Let $\{P_n\}_{n\ge0}$ be the orthonormal shifted Legendre polynomials on $(0,1)$, satisfying
\begin{align}\label{eq:leg}
	-\bigl(Y(1-Y)P_n'(Y)\bigr)'=n(n+1)P_n(Y),\qquad n\ge0.
\end{align}
Testing \eqref{eq:leg} with $g$, integrating by parts, and applying Bessel's inequality and Parseval's identity in $L^2(0,1)$, we obtain
\begin{align}\label{76}
	\int_0^1Y(1-Y)|g'(Y)|^2\,\mathrm dY\ge{}&2\int_0^1g(Y)^2\,\mathrm dY
	\quad\text{if }\int_0^1g(Y)\,\mathrm dY=0,\nonumber\\
	\int_0^1Y(1-Y)|g'(Y)|^2\,\mathrm dY\ge{}&6\int_0^1g(Y)^2\,\mathrm dY
	\quad\text{if }\int_0^1g(Y)\,\mathrm dY=\int_0^1Yg(Y)\,\mathrm dY=0.
\end{align}
For $i=1$ with $\int_0^1g(Y)\,\mathrm dY=0$, \eqref{76} gives
\begin{align*}
	\int_0^1Y(1-Y)|g'(Y)|^2\,\mathrm dY-\int_0^1g(Y)^2\,\mathrm dY
	\ge\frac{1}{4}\left(\int_0^1Y(1-Y)|g'(Y)|^2\,\mathrm dY+\int_0^1g(Y)^2\,\mathrm dY\right).
\end{align*}
For $i=3$ with $\int_0^1g(Y)\,\mathrm dY=0$, integrating by parts and applying the Cauchy--Schwarz inequality with $4(1+Y+Y^2)-3(1+Y)^2=(1-Y)^2\ge0$, we derive
\begin{align}\label{eq:i3-mean}
	\left|3\int_0^1Y^2g(Y)\,\mathrm dY\right|^2
	={}&\left|\int_0^1Y(1-Y^2)g'(Y)\,\mathrm dY\right|^2\nonumber\\
	\le{}&\left(\int_0^1Y(1-Y^3)|g'(Y)|^2\,\mathrm dY\right)
	\int_0^1\frac{Y(1-Y)(1+Y)^2}{1+Y+Y^2}\,\mathrm dY\nonumber\\
	\le{}&\frac{2}{9}\int_0^1Y(1-Y^3)|g'(Y)|^2\,\mathrm dY.
\end{align}
Applying \eqref{76} to $z\mapsto g(z^{\frac{1}{3}})-3\int_0^1Y^2g(Y)\,\mathrm dY$ together with \eqref{eq:i3-mean} and $Y(1-Y^3)\ge Y(1-Y)$, we deduce that
\begin{align*}
	6\int_0^1Y^2g(Y)^2\,\mathrm dY
	\le{}&\frac{7}{9}\int_0^1Y(1-Y^3)|g'(Y)|^2\,\mathrm dY,\\
	2\int_0^1g(Y)^2\,\mathrm dY
	\le{}&\int_0^1Y(1-Y^3)|g'(Y)|^2\,\mathrm dY.
\end{align*}
For general $g$, applying these bounds to $g-\int_0^1g(Y)\,\mathrm dY$ and using Young's inequality yields \eqref{82} for $Y_0=1$.

For $i=2$, the polynomial $P_1(Y)=\sqrt{12}\bigl(Y-\frac{1}{2}\bigr)$ satisfies
\begin{align}\label{eq:P1-i2}
	-\bigl(Y(1-Y^2)P_1'(Y)\bigr)'-3YP_1(Y)=\frac{3}{2}P_1(Y)-\frac{\sqrt{12}}{4}.
\end{align}
We define
\begin{align*}
	g_0=g-\int_0^1g(Y)\,\mathrm dY,\qquad
	g_\perp=g_0-\left(\int_0^1g_0(Y)P_1(Y)\,\mathrm dY\right)P_1,
\end{align*}
so that $\int_0^1g_\perp(Y)\,\mathrm dY=\int_0^1Yg_\perp(Y)\,\mathrm dY=0$. Combining \eqref{76}, \eqref{eq:P1-i2}, and $Y(1-Y^2)\ge Y(1-Y)$, we obtain
\begin{align}\label{77}
	&\int_0^1Y(1-Y^2)|g_0'(Y)|^2\,\mathrm dY-3\int_0^1Yg_0(Y)^2\,\mathrm dY\nonumber\\
	&\qquad=\frac{3}{2}\left(\int_0^1g_0(Y)P_1(Y)\,\mathrm dY\right)^2
	+\int_0^1Y(1-Y^2)|g_\perp'(Y)|^2\,\mathrm dY
	-3\int_0^1Yg_\perp(Y)^2\,\mathrm dY\nonumber\\
	&\qquad\ge\frac{3}{2}\left(\int_0^1g_0(Y)P_1(Y)\,\mathrm dY\right)^2
	+3\int_0^1g_\perp(Y)^2\,\mathrm dY
	\ge\frac{3}{2}\int_0^1g_0(Y)^2\,\mathrm dY.
\end{align}
Substituting $g=g_0+\int_0^1g(Y)\,\mathrm dY$ into \eqref{77} and applying Young's inequality, we deduce that
\begin{align}\label{78}
	\int_0^1Y(1-Y^2)|g'(Y)|^2\,\mathrm dY-3\int_0^1Yg(Y)^2\,\mathrm dY
	\ge\frac{23}{16}\int_0^1g(Y)^2\,\mathrm dY-C\left(\int_0^1g(Y)\,\mathrm dY\right)^2.
\end{align}
Multiplying \eqref{78} by $\frac{63}{64}$, bounding the remaining potential term using $0\le Y\le1$, and subtracting $\frac{5}{4}\int_0^1g(Y)^2\,\mathrm dY$, we derive
\begin{align*}
	&\int_0^1Y(1-Y^2)|g'(Y)|^2\,\mathrm dY-\int_0^1\left(3Y+\frac{5}{4}\right)g(Y)^2\,\mathrm dY
	+C\left(\int_0^1g(Y)\,\mathrm dY\right)^2\\
	&\qquad\ge\frac{1}{64}\int_0^1Y(1-Y^2)|g'(Y)|^2\,\mathrm dY
	+\frac{121}{1024}\int_0^1g(Y)^2\,\mathrm dY,
\end{align*}
which yields \eqref{83} for $Y_0=1$.
\end{proof}

Next, we introduce the relative entropy used in the stability estimates. Following \cite[Section~2]{LegerVasseur2011} and \cite[(1.19)]{LiLiuMHD2026}, if $Q$ and $q$ are positive states with physical variables $(v,u,\theta,\mathbf b,\mathbf w)$ and $(v_q,u_q,\theta_q,\mathbf b_q,\mathbf w_q)$, respectively, we define
\begin{align}\label{84}
	\eta(Q\mid q)=\eta(Q)-\eta(q)-D\eta(q)\cdot(Q-q),\qquad
	\Phi(r)=r-\log r-1,\quad r>0.
\end{align}

\begin{lemma}\label{85}
If $Q$ and $q$ are positive states, then the relative entropy in \eqref{84} satisfies
\begin{align}\label{86}
	\theta_q\eta(Q\mid q)
	={}&R\theta_q\Phi\left(\frac{v}{v_q}\right)
	+c_v\theta_q\Phi\left(\frac{\theta}{\theta_q}\right)
	+\frac{a}{3}v(\theta-\theta_q)^2(3\theta^2+2\theta\theta_q+\theta_q^2)\nonumber\\
	&+\frac{1}{2}\bigl[(u-u_q)^2+|\mathbf w-\mathbf w_q|^2
	+v|\mathbf b-\mathbf b_q|^2\bigr].
\end{align}
Moreover, if $Q$ and $q$ lie in a compact set of positive states, then there exists a constant $C\ge1$ depending only on this compact set such that
\begin{align*}
	C^{-1}|Q-q|^2\le\eta(Q\mid q)\le C|Q-q|^2.
\end{align*}
\end{lemma}

\begin{proof}
Combining \eqref{3}, \eqref{36}--\eqref{37}, and \eqref{84}, we obtain
\begin{align*}
	\theta_q\eta(Q\mid q)
	={}&R\theta_q\left(\frac{v}{v_q}-\log\frac{v}{v_q}-1\right)
	+c_v\theta_q\left(\frac{\theta}{\theta_q}-\log\frac{\theta}{\theta_q}-1\right)\\
	&+\frac{a}{3}v\bigl(3\theta^4-4\theta_q\theta^3+\theta_q^4\bigr)
	+\frac{1}{2}\bigl[(u-u_q)^2+|\mathbf w-\mathbf w_q|^2
	+v|\mathbf b-\mathbf b_q|^2\bigr],
\end{align*}
and factoring $3\theta^4-4\theta_q\theta^3+\theta_q^4$ directly gives \eqref{86}. On any compact set of positive states, using $\Phi(1)=\Phi'(1)=0$ and $\Phi''(r)=r^{-2}>0$ in \eqref{86}, together with \eqref{3}, we deduce that
\begin{align*}
	C^{-1}\bigl|(v-v_q,u-u_q,\theta-\theta_q,\mathbf b-\mathbf b_q,\mathbf w-\mathbf w_q)\bigr|^2
	\le\eta(Q\mid q)
	\le C\bigl|(v-v_q,u-u_q,\theta-\theta_q,\mathbf b-\mathbf b_q,\mathbf w-\mathbf w_q)\bigr|^2
\end{align*}
and
\begin{align*}
	C^{-1}|Q-q|^2
	\le\bigl|(v-v_q,u-u_q,\theta-\theta_q,\mathbf b-\mathbf b_q,\mathbf w-\mathbf w_q)\bigr|^2
	\le C|Q-q|^2,
\end{align*}
which yields $C^{-1}|Q-q|^2\le\eta(Q\mid q)\le C|Q-q|^2$.
\end{proof}

For degenerate shocks of Lemma~\ref{50} with $m\in\{2,3\}$, genuine nonlinearity fails at $Q_+$; to handle the flux and relative entropy estimates in Lemma~\ref{lem:degenerate-flux} below, we choose a row vector $\beta$ satisfying
\begin{align}\label{87}
	\beta\bigl(D\mathcal F(Q_+)-c\mathbb I_7\bigr)=Dc_{\mathrm f}(Q_+),\qquad
	\beta\partial_vQ(Q_+)=-\frac{\partial_vc_{\mathrm f}(Q_+)}{2c},
\end{align}
where the derivatives with respect to $v$ hold $(u,\mathbf w,\mathbf b,\theta)$ fixed and the existence of $\beta$ is verified in Lemma~\ref{lem:degenerate-flux}. We set
\begin{align}\label{88}
	p=\frac{Q-Q_+}{1+\beta(Q-Q_+)}.
\end{align}
Since $1+\beta(Q-Q_+)=1$ at $Q=Q_+$, the change of state variables $Q\mapsto p$ in \eqref{88} is smooth and invertible near $Q_+$, with $1-\beta p=\bigl(1+\beta(Q-Q_+)\bigr)^{-1}$. In terms of $p$, we define the transformed flux and entropy by
\begin{align*}
	F(p)=(\mathbb I_7-p\beta)\bigl(\mathcal F(Q)-\mathcal F(Q_+)\bigr),\qquad
	\eta_*(p)=\frac{\eta(Q)}{1+\beta(Q-Q_+)}.
\end{align*}
For states $p$ and $p_0$ near $0$ corresponding to $Q$ and $Q_0$, respectively, we define the transformed relative entropy $\eta_*(p\mid p_0)$ as in \eqref{84} and the corresponding relative entropy flux by
\begin{align}\label{93}
	j_*(p,p_0)={}&-\eta_*(p)\beta\bigl(\mathcal F(Q)-\mathcal F(Q_+)\bigr)
	+\eta_*(p_0)\beta\bigl(\mathcal F(Q_0)-\mathcal F(Q_+)\bigr)\nonumber\\
	&-D_p\eta_*(p_0)\bigl(F(p)-F(p_0)\bigr).
\end{align}

\begin{lemma}\label{lem:degenerate-flux}
For $m\in\{2,3\}$, there exists a row vector $\beta$ satisfying \eqref{87}. Near $p=0$, let $\lambda_{\mathrm f}(p)$ be the fast eigenvalue of $D_pF(p)$ with left and right eigenvectors $\ell(p),r(p)$ normalized by $\ell(p)r_{\mathrm f}=\ell(p)r(p)=1$. For each fixed $C_0>0$, there exist constants $\varsigma_0,h_0,C>0$ independent of $h$ such that for all $0<h\le h_0$ and $|p_0|\le C_0h$, the solution $p(\varsigma)$ of
\begin{align*}
	\frac{\mathrm dp}{\mathrm d\varsigma}=r(p),\qquad p(0)=p_0,
\end{align*}
exists on $[-\varsigma_0,\varsigma_0]$ and satisfies, for all $|\varsigma|\le\varsigma_0$ and $n\in\mathbb R^7$,
\begin{align}
	\Bigl|D_p\bigl(j_*(p,p_0)-\sigma\eta_*(p\mid p_0)\bigr)\big|_{p=p(\varsigma)}n\Bigr|
	&\le C\bigl(|\varsigma||\lambda_{\mathrm f}(p(\varsigma))-\sigma|+\varsigma^2(h+|\varsigma|)\bigr)|n|,\label{94}\\
	\bigl|\ell(p_0)\bigl(D_pF(p(\varsigma))-D_pF(p_0)\bigr)n\bigr|
	&\le C|\varsigma|(h+|\varsigma|)|n|.\label{95}
\end{align}
If $m=3$, let $p_H(z)$ and $p_{\mathrm r}(z)$ be the transformed fast Hugoniot curve and the fast integral curve through $0$ with $z=\ell(0)p_H(z)=\ell(0)p_{\mathrm r}(z)$ near $z=0$; then we have
\begin{align}\label{97}
	|p_H(z)-p_{\mathrm r}(z)|\le C|z|^4.
\end{align}
Moreover, there exists a neighborhood of $(u_+,\mathbf w_+,\mathbf b_+,\theta_+)$ such that for every $v>0$,
\begin{align*}
	1+\beta(Q-Q_+)\ge\frac{1}{5},\qquad
	\sigma+\beta\bigl(\mathcal F(Q)-\mathcal F(Q_+)\bigr)\ge\frac{1}{C}\left(1+\frac{1}{v}\right),
\end{align*}
where $C>0$ is independent of $v$ and $h$.
\end{lemma}

\begin{proof}
By Lemma~\ref{50}, \eqref{11}, \eqref{52} with $m\in\{2,3\}$, \eqref{eq:eig-lin}, and \eqref{86}, we have
\begin{align*}
	Dc_{\mathrm f}(Q_+)r_{\mathrm f}={}&\ell D^2\mathcal F(Q_+)[r_{\mathrm f},r_{\mathrm f}]=0,\\
	\ell\,\partial_vQ(Q_+)={}&\frac{R(r_{\mathrm f})_v}{v_+^2\,r_{\mathrm f}^TD^2\eta(Q_+)r_{\mathrm f}}\ne0,
\end{align*}
where $(r_{\mathrm f})_v$ is the first component of $r_{\mathrm f}$. Since $\ker\bigl(D\mathcal F(Q_+)-c\mathbb I_7\bigr)=\mathbb R r_{\mathrm f}$ and $\ell\bigl(D\mathcal F(Q_+)-c\mathbb I_7\bigr)=0$, these two relations yield a row vector $\beta$ satisfying \eqref{87}.

For $(u,\mathbf w,\mathbf b,\theta)=(u_+,\mathbf w_+,\mathbf b_+,\theta_+)$, applying \eqref{87} to $\partial_vQ(Q_+)$ and using \eqref{2}--\eqref{3} yield
\begin{align*}
	1+\beta(Q-Q_+)={}&1+\frac{v_+\partial_vc_{\mathrm f}(Q_+)}{2c}\left(1-\frac{v}{v_+}\right),\\
	\sigma+\beta\bigl(\mathcal F(Q)-\mathcal F(Q_+)\bigr)={}&\sigma+\frac{v_+\partial_vc_{\mathrm f}(Q_+)}{2}\left(1-\frac{v_+}{v}\right).
\end{align*}
With $f$ and $g$ in \eqref{eq:fg-def}, we have $v\partial_vf=f$ at fixed $\theta$, so \eqref{eq:isentrope-Pv} gives
\begin{align*}
	\frac{v\partial_va_s}{a_s}
	=-2+\frac{(1+f)g}{1+(1+f)g}
	\left(\frac{2f}{1+f}-\frac{3f}{c_v/R+3f}\right)\in(-3,0).
\end{align*}
Differentiating \eqref{51} in $v$ at fixed $(\theta,\mathbf b)$, and using Lemma~\ref{50} together with the bound above, we obtain
\begin{align*}
	-\frac{v\partial_v(c_{\mathrm f}^2)}{c_{\mathrm f}^2}
	=\frac{(-v\partial_va_s)(vc_{\mathrm f}^2-1)+vc_{\mathrm f}^2(c_{\mathrm f}^2-a_s)}
	{a_s(vc_{\mathrm f}^2-1)+vc_{\mathrm f}^2(c_{\mathrm f}^2-a_s)}\in(0,3).
\end{align*}
Evaluating at $Q_+$ and using $\sigma=c+O(h^m)$ from Lemma~\ref{50}, we deduce for sufficiently small $h>0$ that
\begin{align*}
	-\frac{3}{4}<\frac{v_+\partial_vc_{\mathrm f}(Q_+)}{2c}<0,\qquad
	1+\frac{v_+\partial_vc_{\mathrm f}(Q_+)}{2c}>\frac{1}{4},\qquad
	\sigma+\frac{v_+\partial_vc_{\mathrm f}(Q_+)}{2}>\frac{c}{5}.
\end{align*}
By \eqref{2}--\eqref{3}, $1+\beta(Q-Q_+)$ is affine in $v$ and $\sigma+\beta\bigl(\mathcal F(Q)-\mathcal F(Q_+)\bigr)$ is affine in $v^{-1}$, with coefficients depending continuously on $(u,\mathbf w,\mathbf b,\theta)$. Since all four coefficients are strictly positive at $(u_+,\mathbf w_+,\mathbf b_+,\theta_+)$ by the preceding estimates, continuity in $(u,\mathbf w,\mathbf b,\theta)$ yields the last two inequalities of the lemma uniformly for all $v>0$.

Differentiating \eqref{88} and $F(p)$ yields
\begin{align}
	D_Qp={}&\frac{\mathbb I_7-p\beta}{1+\beta(Q-Q_+)},\nonumber\\
	D_pF={}&\bigl(1+\beta(Q-Q_+)\bigr)(\mathbb I_7-p\beta)D_Q\mathcal F(\mathbb I_7-p\beta)^{-1}
	-\beta\bigl(\mathcal F(Q)-\mathcal F(Q_+)\bigr)\mathbb I_7.\label{89}
\end{align}
Combining \eqref{87} with \eqref{89}, we obtain
\begin{align}
	\lambda_{\mathrm f}(p)={}&\bigl(1+\beta(Q-Q_+)\bigr)c_{\mathrm f}(Q)-\beta\bigl(\mathcal F(Q)-\mathcal F(Q_+)\bigr),\nonumber\\
	D_p\lambda_{\mathrm f}(0)={}&c\beta+D_Qc_{\mathrm f}(Q_+)-\beta D_Q\mathcal F(Q_+)=0,\nonumber\\
	|D_p\lambda_{\mathrm f}(p)|\le{}&C|p|.\label{90}
\end{align}
Using $\bigl(1+\beta(Q-Q_+)\bigr)^{-1}=1-\beta p$, \eqref{37}--\eqref{38}, and \eqref{89}, we also derive that
\begin{align*}
	D_p\eta_*={}&D_Q\eta(\mathbb I_7-p\beta)^{-1}-\eta\beta,\\
	D_p^2\eta_*={}&\bigl(1+\beta(Q-Q_+)\bigr)(\mathbb I_7-p\beta)^{-T}D^2\eta(Q)(\mathbb I_7-p\beta)^{-1}>0,\\
	D_p\eta_*D_pF={}&D_p\bigl(-\eta_*\beta(\mathcal F(Q)-\mathcal F(Q_+))\bigr).
\end{align*}

We fix a sufficiently small $r_0>0$ such that on $\{p\in\mathbb R^7:|p|\le r_0\}$, $\lambda_{\mathrm f}(p)$ is a simple eigenvalue of $D_pF(p)$, $r(p)$ and $\ell(p)$ are smooth and bounded, $D_pF(p)-\lambda_{\mathrm f}(p)\mathbb I_7$ has a uniformly bounded inverse on $\ker\ell(p)$, and \eqref{90} holds. On $\{|p|\le r_0\}$, we have
\begin{align}
	\ell(p)\bigl(D_pF(p)-\lambda_{\mathrm f}(p)\mathbb I_7\bigr)&=0,\nonumber\\
	\bigl(D_pF(p)-\lambda_{\mathrm f}(p)\mathbb I_7\bigr)r(p)&=0,\nonumber\\
	\ell(p)r_{\mathrm f}=\ell(p)r(p)&=1.\label{eq:eig-ball}
\end{align}

For any $n\in\mathbb R^7$, differentiating \eqref{eq:eig-ball} along $r(p)$ and $n$, we obtain
\begin{align}
	\bigl(D_p\ell[r]\bigr)(D_pF-\lambda_{\mathrm f}\mathbb I_7)n
	&=(D_p\lambda_{\mathrm f}\,r)\ell n-D_p\lambda_{\mathrm f}\,n,\nonumber\\
	(D_p\ell[r])r_{\mathrm f}&=0.\label{eq:ell-r-id}
\end{align}

Since $n-r_{\mathrm f}\ell n\in\ker\ell(p)$ by \eqref{eq:eig-ball}, for all $|p|\le r_0$ and $n\in\mathbb R^7$, \eqref{90} and \eqref{eq:ell-r-id} yield
\begin{align}
	\bigl|(D_p\ell[r])n\bigr|
	=\bigl|(D_p\ell[r])(n-r_{\mathrm f}\ell n)\bigr|
	&\le C|p||n|,\nonumber\\
	|D_p\lambda_{\mathrm f}(p)|+|D_p\ell(p)[r(p)]|
	&\le C|p|.\label{eq:ell-r-est}
\end{align}

For fixed $C_0>0$, we choose $\varsigma_0>0$ and $h_0>0$ independent of $h$ such that
\begin{align}\label{eq:s0-h0}
	\varsigma_0\sup_{|p|\le r_0}|r(p)|\le\frac{r_0}{2},\qquad C_0h_0\le\frac{r_0}{2}.
\end{align}

Let $0<h\le h_0$ and $|p_0|\le C_0h$. By \eqref{eq:s0-h0}, the solution $p(\varsigma)$ of $\frac{\mathrm dp}{\mathrm d\varsigma}=r(p)$ with $p(0)=p_0$ exists on $[-\varsigma_0,\varsigma_0]$ and satisfies
\begin{align}\label{eq:p-ball}
	|p(\varsigma)|\le C_0h+|\varsigma|\sup_{|p|\le r_0}|r(p)|\le r_0,\qquad |\varsigma|\le\varsigma_0.
\end{align}

Integrating \eqref{eq:ell-r-est} along $p$ and using \eqref{eq:p-ball}, for all $|\varsigma|\le\varsigma_0$ and all $\tilde\varsigma$ between $0$ and $\varsigma$, we get
\begin{gather}
	|p(\varsigma)|\le C(h+|\varsigma|),\nonumber\\
	|\lambda_{\mathrm f}(p(\varsigma))-\lambda_{\mathrm f}(p_0)|
	+|\ell(p(\varsigma))-\ell(p_0)|
	+|\ell(p(\tilde\varsigma))-\ell(p(\varsigma))|\le C|\varsigma|(h+|\varsigma|).\label{91}
\end{gather}

Since $D_p\eta_*D_pF$ is a gradient, $D_p^2\eta_*D_pF$ is symmetric on $\{|p|\le r_0\}$. It follows from \eqref{eq:eig-ball} that
\begin{align*}
	r^TD_p^2\eta_*=(r^TD_p^2\eta_*r)\ell,
\end{align*}
and hence, along $p(\varsigma)$,
\begin{align}\label{eq:eta-left}
	\frac{\mathrm d}{\mathrm d\varsigma}D_p\eta_*\bigl(p(\varsigma)\bigr)
	=r\bigl(p(\varsigma)\bigr)^TD_p^2\eta_*\bigl(p(\varsigma)\bigr)
	=\bigl(r^TD_p^2\eta_*r\bigr)\bigl(p(\varsigma)\bigr)\ell\bigl(p(\varsigma)\bigr).
\end{align}

Integrating \eqref{eq:eta-left}, we deduce that
\begin{align}
	D_p\eta_*\bigl(p(\varsigma)\bigr)-D_p\eta_*(p_0)
	&=\ell\bigl(p(\varsigma)\bigr)\int_0^\varsigma\bigl(r^TD_p^2\eta_*r\bigr)\bigl(p(\tilde\varsigma)\bigr)\,\mathrm d\tilde\varsigma\nonumber\\
	&\quad+\int_0^\varsigma\bigl(r^TD_p^2\eta_*r\bigr)\bigl(p(\tilde\varsigma)\bigr)
	\bigl(\ell(p(\tilde\varsigma))-\ell(p(\varsigma))\bigr)\,\mathrm d\tilde\varsigma,\label{92}
\end{align}
where the second integral is bounded by $C\varsigma^2(h+|\varsigma|)$ by \eqref{91} and the boundedness of $r^TD_p^2\eta_*r$ on $\{|p|\le r_0\}$. Differentiating \eqref{93} and using $D_p\eta_*D_pF=D_p\bigl(-\eta_*\beta(\mathcal F(Q)-\mathcal F(Q_+))\bigr)$, we obtain
\begin{align*}
	D_p\bigl(j_*(p,p_0)-\sigma\eta_*(p\mid p_0)\bigr)\big|_{p=p(\varsigma)}n
	=\bigl(D_p\eta_*(p(\varsigma))-D_p\eta_*(p_0)\bigr)\bigl(D_pF(p(\varsigma))-\sigma\mathbb I_7\bigr)n.
\end{align*}
Substituting \eqref{92} into this identity and using \eqref{91} together with $\ell(p(\varsigma))\bigl(D_pF(p(\varsigma))-\sigma\mathbb I_7\bigr)=\bigl(\lambda_{\mathrm f}(p(\varsigma))-\sigma\bigr)\ell(p(\varsigma))$, we derive \eqref{94} for all $|\varsigma|\le\varsigma_0$ and $n\in\mathbb R^7$. Finally, substituting \eqref{91} into
\begin{align*}
	\ell(p_0)\bigl(D_pF(p(\varsigma))-D_pF(p_0)\bigr)n
	&=\bigl(\ell(p_0)-\ell(p(\varsigma))\bigr)\bigl(D_pF(p(\varsigma))-\lambda_{\mathrm f}(p(\varsigma))\mathbb I_7\bigr)n\\
	&\quad+\bigl(\lambda_{\mathrm f}(p(\varsigma))-\lambda_{\mathrm f}(p_0)\bigr)\ell(p_0)n
\end{align*}
yields \eqref{95} for all $|\varsigma|\le\varsigma_0$ and $n\in\mathbb R^7$.

For $m=3$, \eqref{11} and \eqref{88} give $F(p_H)=\sigma p_H$, while \eqref{52} gives $\sigma'(z)=O(|z|^2)$. Differentiating $F(p_H)=\sigma p_H$ with respect to $z$ yields
\begin{align}\label{96}
	\bigl(D_pF(p_H)-\sigma\mathbb I_7\bigr)p_H'=\sigma'p_H=O(|z|^3).
\end{align}
Since $D_pF-\sigma\mathbb I_7$ has a uniformly bounded inverse on $\ker\ell(p_H)$ near $z=0$ and $\ell(0)p_H'=\ell(0)p_{\mathrm r}'=1$, projecting \eqref{96} onto $\ker\ell(p_H)$ yields
\begin{align*}
	\left|p_H'-\frac{r(p_H)}{\ell(0)r(p_H)}\right|\le C|z|^3,\qquad
	p_{\mathrm r}'=\frac{r(p_{\mathrm r})}{\ell(0)r(p_{\mathrm r})}.
\end{align*}
Since $p_H(0)=p_{\mathrm r}(0)=0$, applying Gr\"onwall's inequality gives \eqref{97}.
\end{proof}

\section{A priori estimates}\label{98}

In this section, we establish the \textit{a priori} estimates for a strong solution $Q$ of \eqref{2} on its interval of existence under \eqref{9} or \eqref{10}. Specifically, we first construct boundary-adapted comparison profiles and derive the relative entropy estimate on the initial layer $[0,T_0]$, next obtain uniform positive pointwise bounds on $(v,\theta)$ together with higher-order derivative estimates, and finally prove the large-time weighted relative entropy and dissipation estimates for all three contact orders $m\in\{1,2,3\}$. Throughout this section, $C_N>0$ denotes a generic constant depending on the state bound $N$ in \eqref{eq:state-range} and, in the case of \eqref{6}, on $\mu(1)$.

We begin by introducing a cutoff comparison profile near the wall. Let $\tilde\chi\in C^\infty(\mathbb R)$ satisfy $0\le\tilde\chi\le1$, $\tilde\chi=0$ on $(-\infty,1]$, and $\tilde\chi=1$ on $[2,\infty)$, and we define
\begin{align}\label{99}
	q(x,s)=Q_-+\tilde\chi(x)\bigl(\bar Q(x-s)-Q_-\bigr),\qquad x\ge0.
\end{align}
Its wall compatibility and cutoff errors are given in the following lemma.

\begin{lemma}\label{lem:cutoff}
For a shock of Lemma~\ref{61} and $s\ge0$, the comparison profile $q(x,s)$ in \eqref{99} satisfies both \eqref{9} and \eqref{10}, and
\begin{align}\label{100}
	\|q-\bar Q(\cdot-s)\|_{H^1(\Omega)}
	+\|\sigma q_s+\mathcal F(q)_x-\mathcal G(q,q_x)_x\|_{L^2(\Omega)}
	\le Che^{-c_1h^ms}.
\end{align}
\end{lemma}

\begin{proof}
By \eqref{eq:left-state}, \eqref{26}, and \eqref{99}, since $\tilde\chi=0$ on $[0,1]$ and $\tilde\chi=1$ on $[2,\infty)$, we have $q(0,s)=Q_-$, $q_x(0,s)=0$, and $\lim_{x\to\infty}q(x,s)=Q_+$, so $q$ satisfies \eqref{9} and \eqref{10}. Moreover, by \eqref{26} and \eqref{99}, both $q-\bar Q(\cdot-s)$ and $\sigma q_s+\mathcal F(q)_x-\mathcal G(q,q_x)_x$ vanish on $[2,\infty)$. Differentiating \eqref{99} on $[0,2]$, we obtain
\begin{alignat*}{2}
	q-\bar Q&=(1-\tilde\chi)(Q_--\bar Q),&\qquad
	q_s&=-\tilde\chi\bar Q',\\
	q_x&=\tilde\chi'(\bar Q-Q_-)+\tilde\chi\bar Q',&\qquad
	q_{xx}&=\tilde\chi''(\bar Q-Q_-)+2\tilde\chi'\bar Q'+\tilde\chi\bar Q'',
\end{alignat*}
where $\bar Q$ and its derivatives are evaluated at $x-s$. Combining these identities with \eqref{64}--\eqref{65} on $[0,2]$ gives
\begin{align*}
	|q-\bar Q|+|q_x-\bar Q'|
	\le{}&C\bigl(|\bar Q-Q_-|+|\bar Q'|\bigr)
	\le Che^{-c_1h^ms},\\
	|\sigma q_s+\mathcal F(q)_x-\mathcal G(q,q_x)_x|
	\le{}&C\bigl(|q_s|+|q_x|+|q_x|^2+|q_{xx}|\bigr)
	\le Che^{-c_1h^ms},
\end{align*}
and integrating over $[0,2]$ yields \eqref{100}.
\end{proof}

For $s_0>0$ and $s(\tau)\ge s_0+\frac{\sigma}{2}\tau$, squaring \eqref{100} and integrating over $\tau\in[0,\infty)$ yields
\begin{align}\label{101}
	\int_0^\infty\bigl\|\bigl(\sigma q_s+\mathcal F(q)_x-\mathcal G(q,q_x)_x\bigr)(\cdot,s(\tau))\bigr\|_{L^2(\Omega)}^2\,\mathrm d\tau
	\le Ch^{2-m}e^{-2c_1h^ms_0}.
\end{align}
For $m=3$ and fixed $s_0>0$, the right-hand side of \eqref{101} grows like $h^{-1}$ as $h\to0$. We therefore construct a time-dependent comparison profile in the following lemma.

\begin{lemma}\label{lem:wall-profile}
For $s_0>0$ and a sufficiently weak shock of Lemma~\ref{61}, there exists a positive profile $q^w(x,t)$ satisfying both \eqref{9} and \eqref{10}, $q^w(x,t)=Q_-$ for $x\in[0,1]$, $\lim_{x\to\infty}q^w(x,t)=Q_+$, and
\begin{align}\label{134}
	&q^w_t+\mathcal F(q^w)_x-\mathcal G(q^w,q^w_x)_x=\partial_x J_1+J_2,\qquad (J_1)_v=0,\qquad J_1(0,t)=0,\nonumber\\
	&\|J_1\|_{L^2((0,\infty)\times\Omega)}
	+\int_0^\infty\bigl(\|J_1\|_{L^\infty(\Omega)}+\|J_2\|_{L^2(\Omega)}\bigr)\,\mathrm d\tau
	\le C\bigl(h+h^{2-\frac{m}{2}}\bigr).
\end{align}
Moreover, we have
\begin{align}
	\|q^w(\cdot,0)-\bar Q(\cdot-s_0)\|_{H^1(\Omega)}\le{}&Ch,\nonumber\\
	\sup_{t\ge0}\|q^w(\cdot,t)-\bar Q(\cdot-\sigma t-s_0)\|_{L^2(\Omega)}\le{}&Ch\bigl(1+h^{-\frac{m}{2}}\bigr),
	\label{eq:wall-translate}
\end{align}
and there exists $d_0\in[0,Ch^{-m}]$ such that
\begin{align*}
	\lim_{t\to\infty}\|q^w(\cdot,t)-\bar Q(\cdot-\sigma t-s_0-d_0)\|_{H^1(\Omega)}=0,
\end{align*}
where $C>0$ is independent of $h$.
\end{lemma}

\begin{proof}
Since $Y$ in \eqref{62} is strictly decreasing from $1$ to $0$ by \eqref{63}, we write $\bar Q=q(Y)$ and $Y'=\tilde p(Y)$ on $(0,1)$. By \eqref{62}--\eqref{65} and $\tilde p'(Y)=\frac{\ell\bar Q''}{\ell\bar Q'}$, for all $y\in(0,1)$, we have
\begin{align}\label{106}
	&C^{-1}h^my(1-y)\le -\tilde p(y)\le Ch^my(1-y),\nonumber\\
	&|\tilde p'(y)|\le Ch^m,\qquad |q_y(y)-hr_{\mathrm f}|\le Ch^2.
\end{align}
We set $\xi=x-\sigma t$ and write $\mathcal G(Q,Q_x)=D(Q)Q_x$. By Lemma~\ref{50}, \eqref{2}, and \eqref{37}, we define
\begin{align*}
	b={}&\ell D(Q_+)r_{\mathrm f}\\
	={}&\bigl(v_+\theta_+\,r_{\mathrm f}^TD^2\eta(Q_+)r_{\mathrm f}\bigr)^{-1}
	\bigl[D_Q(u,\mathbf w,\mathbf b,\theta)(Q_+)r_{\mathrm f}\bigr]^T\\
	&\times\operatorname{diag}\!\left(\left.\mu\right|_{Q_+},\lambda,\lambda,\nu,\nu,\frac{\kappa(\theta_+)}{\theta_+}\right)
	D_Q(u,\mathbf w,\mathbf b,\theta)(Q_+)r_{\mathrm f}>0.
\end{align*}
We choose $\phi_0\in C^\infty(\mathbb R)$ satisfying $\phi_0\ge0$, $-1\le\phi_0'\le0$, $\phi_0'=-1$ on $(-\infty,0]$, and $\phi_0=0$ on $[1,\infty)$, and consider
\begin{align}\label{109}
	\tilde z_t=\tilde F_\xi,\qquad
	\tilde F=b\bigl(\tilde z_\xi-\tilde p(\tilde z)\bigr),\qquad
	\tilde z(\xi,0)=Y\bigl(\xi-s_0-h^{-m}\phi_0(\xi)\bigr).
\end{align}
We extend $\tilde p$ by $0$ outside $[0,1]$ so that $\|\tilde p'\|_{L^\infty(\mathbb R)}\le Ch^m$ by \eqref{106}, and set $H_\tau(\xi)=(4\pi\tau)^{-\frac{1}{2}}e^{-\frac{\xi^2}{4\tau}}$ for $\tau>0$. For \eqref{109}, Duhamel's formula and \eqref{106} give
\begin{align}\label{110}
	&\tilde z(t)=H_{bt}*\tilde z(0)-b\int_0^t\partial_\xi H_{b(t-r)}*\tilde p\bigl(\tilde z(r)\bigr)\,\mathrm dr,\nonumber\\
	&b\int_0^t\|\partial_\xi H_{b(t-r)}\|_{L^1(\mathbb R)}\|\tilde p'\|_{L^\infty(\mathbb R)}\,\mathrm dr
	\le Ch^m\sqrt{bt}.
\end{align}
Applying Young's convolution inequality to \eqref{110} yields a global bounded solution of \eqref{109}. Since
\begin{align*}
	\int_{\mathbb R}H_\tau(\xi)\,\mathrm d\xi=1,\qquad
	\int_{\mathbb R}\partial_\xi H_\tau(\xi)\,\mathrm d\xi=0,
\end{align*}
\eqref{110} and the comparison principle for \eqref{109} give, for all $\xi\in\mathbb R$, $t\ge0$, and $\delta>0$,
\begin{align*}
	\lim_{\xi\to-\infty}\tilde z(\xi,t)=1,\qquad
	\lim_{\xi\to\infty}\tilde z(\xi,t)=0,\qquad
	0<\tilde z(\xi+\delta,t)\le \tilde z(\xi,t)<1.
\end{align*}

Differentiating \eqref{109} yields
\begin{align}\label{111}
	\tilde F_t=b\tilde F_{\xi\xi}-b\tilde p'(\tilde z)\tilde F_\xi,\qquad
	\tilde F(\xi,0)=-bh^{-m}\phi_0'(\xi)\tilde p\bigl(\tilde z(\xi,0)\bigr)\le0.
\end{align}
By the maximum principle for \eqref{111} together with \eqref{106} and \eqref{109}, we have
\begin{align*}
	\tilde F\le0,\qquad \tilde z_\xi=\tilde p(\tilde z)+\frac{\tilde F}{b}\le \tilde p(\tilde z)<0.
\end{align*}
For any $C^1$ function $M(t)>0$, at a point where $-\tilde F=M\sqrt{\tilde z(1-\tilde z)}$, \eqref{106} and \eqref{109} yield
\begin{align}\label{112}
	(\partial_t-b\partial_{\xi\xi}+b\tilde p'(\tilde z)\partial_\xi)\bigl(M\sqrt{\tilde z(1-\tilde z)}\bigr)
	&=M'\sqrt{\tilde z(1-\tilde z)}+\frac{bM}{4\bigl(\tilde z(1-\tilde z)\bigr)^{\frac{3}{2}}}\left(\tilde p(\tilde z)-\frac{M}{b}\sqrt{\tilde z(1-\tilde z)}\right)^2\nonumber\\
	&\ge\sqrt{\tilde z(1-\tilde z)}\bigl(M'+2c(h^{2m}M+M^3)\bigr)
\end{align}
for a constant $c>0$ independent of $h$. We choose $M(t)$ satisfying
\begin{align*}
	M'=-c(M^3+h^{2m}M),\qquad M(0)=C,\qquad
	-\tilde F(\cdot,0)\le C\sqrt{\tilde z(\cdot,0)\bigl(1-\tilde z(\cdot,0)\bigr)},
\end{align*}
where the initial bound holds by \eqref{106} and \eqref{111}, so we obtain
\begin{align}\label{114}
	(M^{-2})'=2c(1+h^{2m}M^{-2})\ge2c,\qquad
	(\log M)'=-c(M^2+h^{2m})\le -ch^{2m}.
\end{align}
Integrating \eqref{114} on $[0,\min(t,h^{-2m})]$ and $[\min(t,h^{-2m}),t]$, and applying the comparison principle to \eqref{111}--\eqref{112}, we deduce that
\begin{align}\label{113}
	0\le -\tilde F\le M(t)\sqrt{\tilde z(1-\tilde z)},\qquad
	M(t)\le\frac{Ce^{-ch^{2m}t}}{\sqrt{1+\min(t,h^{-2m})}}.
\end{align}
Since $\tilde z_\xi=\tilde p(\tilde z)+\frac{\tilde F}{b}\le\frac{\tilde F}{b}\le0$, $\lim_{\xi\to-\infty}\tilde z=1$, and $\lim_{\xi\to\infty}\tilde z=0$, we have
\begin{align}\label{115}
	\|\tilde F\|_{L^1(\mathbb R)}\le b\int_{\mathbb R}(-\tilde z_\xi)\,\mathrm d\xi=b.
\end{align}
From \eqref{106}, \eqref{109}, \eqref{113}, and \eqref{115}, we get $\|\tilde z_\xi\|_{L^\infty(\mathbb R)}\le C(h^m+M)$ and
\begin{align}\label{116}
	\|\tilde z_\xi \tilde F\|_{L^2(\mathbb R)}^2
	\le\|\tilde z_\xi\|_{L^\infty(\mathbb R)}\|\tilde F\|_{L^\infty(\mathbb R)}^2\int_{\mathbb R}(-\tilde z_\xi)\,\mathrm d\xi
	\le C(h^m+M)M^2,\qquad
	\int_0^\infty\|\tilde z_\xi \tilde F\|_{L^2(\mathbb R)}\,\mathrm d\tau\le Ch^{-\frac{m}{2}}.
\end{align}
Multiplying \eqref{111} by $\tilde F$, integrating over $\mathbb R$, and applying \eqref{106} and Young's inequality, we obtain
\begin{align}\label{117}
	\frac{1}{2}\frac{\mathrm d}{\mathrm dt}\|\tilde F\|_{L^2(\mathbb R)}^2+b\|\tilde F_\xi\|_{L^2(\mathbb R)}^2
	={}&-b\int_{\mathbb R}\tilde p'(\tilde z)\tilde F\tilde F_\xi\,\mathrm d\xi\nonumber\\
	\le{}&\frac{b}{2}\|\tilde F_\xi\|_{L^2(\mathbb R)}^2+Ch^{2m}\|\tilde F\|_{L^2(\mathbb R)}^2.
\end{align}
Since $\|\tilde F\|_{L^2(\mathbb R)}^2\le\|\tilde F\|_{L^\infty(\mathbb R)}\|\tilde F\|_{L^1(\mathbb R)}\le bM(t)$ by \eqref{113} and \eqref{115}, multiplying \eqref{117} by $e^{ch^{2m}t}$ with $c>0$ sufficiently small and integrating over $[0,\infty)$ gives
\begin{align}\label{118}
	\int_0^\infty e^{ch^{2m}\tau}\bigl(h^m\|\tilde F\|_{L^2(\mathbb R)}^2+\|\tilde F_\xi\|_{L^2(\mathbb R)}^2\bigr)\,\mathrm d\tau\le C.
\end{align}

Next, since $\ell\bigl(\frac{1}{b}D(Q_+)r_{\mathrm f}-r_{\mathrm f}\bigr)=0$ and $(r_{\mathrm f})_v\ne0$ by Lemma~\ref{50} and \eqref{eq:eig-lin}, there is a unique $\tilde n_0\in\mathbb R^7$ solving
\begin{align}\label{119}
	\bigl(D\mathcal F(Q_+)-c_{\mathrm f}(Q_+)\mathbb I_7\bigr)\tilde n_0
	=h\left(\frac{1}{b}D(Q_+)r_{\mathrm f}-r_{\mathrm f}\right),\qquad
	(\tilde n_0)_v=0,
\end{align}
which satisfies $|\tilde n_0|\le Ch$ and $(\tilde n_0)_u=h(r_{\mathrm f})_v$. We define $\tilde n(y)$ to agree with $\tilde n_0$ in all components except $\tilde n_u(y)=(q_y(y))_v$. By \eqref{62}, \eqref{65}, \eqref{71}, and \eqref{106}, we have
\begin{align*}
	C^{-1}|\bar Q'|\le|\alpha|\le C|\bar Q'|,\qquad
	C^{-1}|\bar Q'|\le|\ell\bar Q'|\le C|\bar Q'|,\qquad
	|(\log|\alpha|)'|\le Ch^m.
\end{align*}
Integrating \eqref{72} over $(-\infty,\xi]$ and dividing \eqref{71} by $\alpha$, we obtain
\begin{align*}
	\left|\frac{\beta_{\mathrm{st}}}{\alpha}(\xi)\right|
	\le C|\bar Q'(\xi)|\int_0^\infty e^{-(\delta_1-Ch^m)r}\,\mathrm dr
	\le C|\bar Q'(\xi)|,\qquad
	\left|\left(\frac{\beta_{\mathrm{st}}}{\alpha}\right)'\right|\le C|\bar Q'|.
\end{align*}
Since
\begin{align*}
	\bar Q'=\left.\frac{\partial Q}{\partial(u,\mathbf w,\mathbf b,\theta)}\right|_{\bar Q}
	\bigl(D_{(u',\mathbf w',\mathbf b',\theta')}\mathcal G(\bar Q)\bigr)^{-1}\mathcal G(\bar Q,\bar Q'),
\end{align*}
the quotient $\frac{\bar Q'}{\ell\bar Q'}$ is a $C^1$ function of $(\bar Q,\frac{\beta_{\mathrm{st}}}{\alpha})$ with bounded first derivatives. Differentiating $q_y(Y)=\frac{h\bar Q'}{\ell\bar Q'}$ with respect to $\xi$ gives
\begin{align*}
	|q_{yy}|
	=\frac{h^2}{|\ell\bar Q'|}\left|\partial_\xi\left(\frac{\bar Q'}{\ell\bar Q'}\right)\right|
	\le\frac{Ch^2}{|\ell\bar Q'|}\left(|\bar Q'|+\left|\left(\frac{\beta_{\mathrm{st}}}{\alpha}\right)'\right|\right)
	\le Ch^2,
\end{align*}
and hence, by \eqref{106},
\begin{align}\label{120}
	\tilde n_v=0,\qquad \tilde n_u=(q_y)_v,\qquad |q_{yy}|+|\tilde n-\tilde n_0|+|\tilde n_y|\le Ch^2.
\end{align}

By \eqref{106}, \eqref{113}, and \eqref{120}, $q^a=q(\tilde z)+\tilde n(\tilde z)\tilde F$ lies in a compact set of positive states for sufficiently small $h$. Integrating \eqref{26} over $[\xi,\infty)$ yields
\begin{align}\label{122}
	\mathcal F(q)-\sigma q-\mathcal F(Q_+)+\sigma Q_+=D(q)q_y\tilde p(\tilde z).
\end{align}
Using \eqref{109} and \eqref{111}, we have $D(q)q_y\bigl(\tilde p(\tilde z)-\tilde z_\xi\bigr)=-\frac{1}{b}D(q)q_y\tilde F$ and
\begin{align*}
	q^a_t
	={}&q_y\tilde F_\xi+\tilde n_y\tilde F\tilde F_\xi+\tilde n\bigl(b\tilde F_{\xi\xi}-b\tilde p'(\tilde z)\tilde F_\xi\bigr)\\
	={}&\partial_\xi(q_y\tilde F+b\tilde n\tilde F_\xi)-q_{yy}\tilde z_\xi \tilde F+\tilde n_y\tilde F\tilde F_\xi-b\tilde n_y\tilde z_\xi \tilde F_\xi-b\tilde n\tilde p'(\tilde z)\tilde F_\xi.
\end{align*}
Combining this identity with \eqref{120} and \eqref{122}, we deduce that
\begin{align}\label{121}
	&q^a_t+\bigl[\mathcal F(q^a)-\sigma q^a-\mathcal G(q^a,q^a_\xi)\bigr]_\xi
	=\partial_\xi J_1^a+J_2^a,\qquad (J_1^a)_v=0,\nonumber\\
	&J_1^a=\left(q_y-\frac{1}{b}D(q)q_y\right)\tilde F+\mathcal F(q^a)-\mathcal F(q)-\sigma \tilde n\tilde F
	+b\tilde n\tilde F_\xi-\bigl[\mathcal G(q^a,q^a_\xi)-\mathcal G(q,q_\xi)\bigr],\nonumber\\
	&J_2^a=-q_{yy}\tilde z_\xi \tilde F+\tilde n_y\tilde F\tilde F_\xi-b\tilde n_y\tilde z_\xi \tilde F_\xi-b\tilde n\tilde p'(\tilde z)\tilde F_\xi.
\end{align}
Applying the Cauchy--Schwarz inequality in time together with \eqref{113} and \eqref{118}, we obtain
\begin{align}\label{124}
	\int_0^\infty\|\tilde F_\xi\|_{L^2(\mathbb R)}\,\mathrm d\tau\le Ch^{-m},\qquad
	\int_0^\infty M\|\tilde F_\xi\|_{L^2(\mathbb R)}\,\mathrm d\tau\le C\sqrt{1+m|\log h|}.
\end{align}
From \eqref{106}, \eqref{109}, \eqref{113}, \eqref{116}, \eqref{120}, and \eqref{124}, we derive
\begin{align}\label{123}
	\int_0^\infty\|J_2^a\|_{L^2(\mathbb R)}\,\mathrm d\tau
	\le{}&\int_0^\infty\Bigl(Ch^2\|\tilde z_\xi \tilde F\|_{L^2(\mathbb R)}+C\bigl(h^2(M+h^m)+h^{m+1}\bigr)\|\tilde F_\xi\|_{L^2(\mathbb R)}\Bigr)\,\mathrm d\tau\nonumber\\
	\le{}&C\bigl(h+h^{2-\frac{m}{2}}\bigr).
\end{align}

We set $q^w(x,t)=Q_-+\tilde\chi(x)\bigl(q^a(x-\sigma t,t)-Q_-\bigr)$ for $x\ge0$ with $\tilde\chi$ from \eqref{99}. By \eqref{106}, \eqref{109}, \eqref{111}, and \eqref{120}, $q^w$ satisfies \eqref{9}--\eqref{10} and
\begin{align*}
	&q^w(x,t)=Q_-\quad (x\in[0,1]),\qquad
	\lim_{x\to\infty}q^w(x,t)=Q_+,\\
	&q^w(x,0)=\bar Q(x-s_0)\quad (x\ge2),\qquad
	\|q^w(\cdot,0)-\bar Q(\cdot-s_0)\|_{H^1(\Omega)}\le Ch.
\end{align*}
By \eqref{63}, \eqref{106}, and \eqref{109}, for $c_0,h>0$ sufficiently small, we have
\begin{align*}
	&1-\tilde z(\xi,0)\le Ce^{c_0\xi},\qquad
	(\partial_t-b\partial_{\xi\xi}+b\tilde p'(\tilde z)\partial_\xi)(1-\tilde z)=0,\\
	&(\partial_t-b\partial_{\xi\xi}+b\tilde p'(\tilde z)\partial_\xi)e^{c_0(\xi+\frac{\sigma}{2}t)}
	=c_0\left(\frac{\sigma}{2}-bc_0+b\tilde p'(\tilde z)\right)e^{c_0(\xi+\frac{\sigma}{2}t)}>0.
\end{align*}
By the comparison principle together with \eqref{106}, \eqref{109}, and \eqref{113}, we get
\begin{align*}
	|1-\tilde z|+|\tilde F|+|\tilde z_\xi|\le Ce^{-ct},\qquad -1<x<3.
\end{align*}
For $\chi_1\in C_c^\infty(-1,3)$ with $\chi_1=1$ on $[0,2]$ evaluated at $\xi+\sigma t$, multiplying \eqref{111} by $\chi_1^2\tilde F$, integrating over $\mathbb R$, and applying \eqref{106} and Young's inequality yields
\begin{align*}
	\frac{1}{2}\frac{\mathrm d}{\mathrm dt}\|\chi_1\tilde F\|_{L^2(\mathbb R)}^2+b\|\chi_1\tilde F_\xi\|_{L^2(\mathbb R)}^2
	={}&\int_{\mathbb R}\bigl(\sigma\chi_1\chi_1'\tilde F^2-2b\chi_1\chi_1'\tilde F\tilde F_\xi-b\chi_1^2\tilde p'(\tilde z)\tilde F\tilde F_\xi\bigr)\,\mathrm d\xi\\
	\le{}&\frac{b}{2}\|\chi_1\tilde F_\xi\|_{L^2(\mathbb R)}^2+C\int_{-1-\sigma t}^{3-\sigma t}\tilde F^2\,\mathrm d\xi.
\end{align*}
Integrating over $[j,j+1]$ gives, on $-1<x<3$,
\begin{align}\label{125}
	&|1-\tilde z|+|\tilde F|+|\tilde z_\xi|\le Ce^{-ct},\nonumber\\
	&\int_j^{j+1}\int_0^2|\tilde F_\xi(x-\sigma\tau,\tau)|^2\,\mathrm dx\,\mathrm d\tau
	\le Ce^{-cj},\qquad j=0,1,\ldots.
\end{align}
Next, we estimate the higher derivatives of $\tilde F$. Multiplying \eqref{111} by $-\tilde F_{\xi\xi}$, integrating over $\mathbb R$, and applying \eqref{106} and Young's inequality yields
\begin{align}\label{129}
	\frac{1}{2}\frac{\mathrm d}{\mathrm dt}\|\tilde F_\xi\|_{L^2(\mathbb R)}^2+b\|\tilde F_{\xi\xi}\|_{L^2(\mathbb R)}^2
	={}&b\int_{\mathbb R}\tilde p'(\tilde z)\tilde F_\xi \tilde F_{\xi\xi}\,\mathrm d\xi\nonumber\\
	\le{}&\frac{b}{2}\|\tilde F_{\xi\xi}\|_{L^2(\mathbb R)}^2+Ch^{2m}\|\tilde F_\xi\|_{L^2(\mathbb R)}^2.
\end{align}
Differentiating $\tilde F(\xi,0)$ in \eqref{111} and using \eqref{106}, we have
\begin{align*}
	\tilde F_\xi(\xi,0)=-bh^{-m}\bigl[\phi_0''(\xi)\tilde p\bigl(\tilde z(\xi,0)\bigr)+\phi_0'(\xi)\tilde p'\bigl(\tilde z(\xi,0)\bigr)\tilde z_\xi(\xi,0)\bigr],\qquad
	\|\tilde F_\xi(0)\|_{L^2(\mathbb R)}\le C.
\end{align*}
Integrating \eqref{129} over $[0,\infty)$ and using \eqref{118} gives
\begin{align}\label{131}
	\|\tilde F_\xi\|_{L^2(0,\infty;H^1(\mathbb R))}\le C.
\end{align}
For $1\le t\le h^{-2m}$, integrating \eqref{117} over $[\frac{t}{2},2t]$ together with $\|\tilde F\|_{L^2(\mathbb R)}^2\le bM$ and \eqref{113} gives
\begin{align*}
	\int_{\frac{t}{2}}^{2t}\|\tilde F_\xi\|_{L^2(\mathbb R)}^2\,\mathrm dr\le Ct^{-\frac{1}{2}}.
\end{align*}
Hence there exists $t_1\in[\frac{t}{2},t]$ such that $\|\tilde F_\xi(t_1)\|_{L^2(\mathbb R)}^2\le Ct^{-\frac{3}{2}}$. Integrating \eqref{129} over $[t_1,2t]$ with $t\le h^{-2m}$ and applying the Cauchy--Schwarz inequality in time, we derive
\begin{align}\label{130}
	&\int_t^{2t}\|\tilde F_{\xi\xi}\|_{L^2(\mathbb R)}^2\,\mathrm dr
	\le C\bigl(t^{-\frac{3}{2}}+h^{2m}t^{-\frac{1}{2}}\bigr)\le Ct^{-\frac{3}{2}},\nonumber\\
	&\int_t^{2t}\|\tilde F_\xi\|_{L^2(\mathbb R)}\,\mathrm dr\le Ct^{\frac{1}{4}},\qquad
	\int_t^{2t}\|\tilde F_{\xi\xi}\|_{L^2(\mathbb R)}\,\mathrm dr\le Ct^{-\frac{1}{4}}.
\end{align}
For $j=0,1,\ldots$, integrating \eqref{117} and \eqref{129} on $[(j+1)h^{-2m},(j+2)h^{-2m}]$ from an averaging time in $[(j+\frac{1}{2})h^{-2m},(j+1)h^{-2m}]$ and applying \eqref{113} and the Cauchy--Schwarz inequality gives
\begin{align*}
	\int_{(j+1)h^{-2m}}^{(j+2)h^{-2m}}\|\tilde F_\xi\|_{L^2(\mathbb R)}\,\mathrm d\tau
	\le Ch^{-\frac{m}{2}}e^{-cj},\qquad
	\int_{(j+1)h^{-2m}}^{(j+2)h^{-2m}}\|\tilde F_{\xi\xi}\|_{L^2(\mathbb R)}\,\mathrm d\tau
	\le Ch^{\frac{m}{2}}e^{-cj}.
\end{align*}
Summing \eqref{130} over dyadic intervals in $[1,h^{-2m}]$ and the above bounds over $j\ge0$, and applying the Cauchy--Schwarz inequality to \eqref{131} on $[0,1]$, we obtain
\begin{align}\label{128}
	\int_0^\infty\|\tilde F_\xi\|_{L^2(\mathbb R)}\,\mathrm d\tau\le Ch^{-\frac{m}{2}},\qquad
	\int_0^\infty\|\tilde F_{\xi\xi}\|_{L^2(\mathbb R)}\,\mathrm d\tau\le C.
\end{align}

By \eqref{106}, \eqref{119}, and \eqref{120}, we have
\begin{align}
	\left|\partial_\xi\left[\left(q_y-\frac{1}{b}D(q)q_y\right)\tilde F+\mathcal F(q^a)-\mathcal F(q)-\sigma \tilde n\tilde F\right]\right|
	\le{}&Ch^2(|\tilde F_\xi|+|\tilde z_\xi \tilde F|),\nonumber\\
	\bigl|\partial_\xi\bigl[\bigl(b\mathbb I_7-D(q^a)\bigr)\tilde n\tilde F_\xi\bigr]\bigr|
	\le{}&Ch|\tilde F_{\xi\xi}|+Ch^2(|\tilde z_\xi|+|\tilde F_\xi|)|\tilde F_\xi|.\label{132}
\end{align}
Applying the Sobolev inequality together with \eqref{106}, \eqref{109}, \eqref{113}, \eqref{116}, \eqref{124}, \eqref{128}, \eqref{131}, and \eqref{132}, we obtain
\begin{align}\label{eq:Jdiff-L1}
	&\int_0^\infty\|\tilde F_\xi\|_{L^\infty(\mathbb R)}\|\tilde F_\xi\|_{L^2(\mathbb R)}\,\mathrm d\tau
	\le C\int_0^\infty\|\tilde F_\xi\|_{H^1(\mathbb R)}^2\,\mathrm d\tau\le C,\nonumber\\
	&\int_0^\infty\left\|\partial_\xi\left[\left(q_y-\frac{1}{b}D(q)q_y\right)\tilde F+\mathcal F(q^a)-\mathcal F(q)-\sigma \tilde n\tilde F
	+\bigl(b\mathbb I_7-D(q^a)\bigr)\tilde n\tilde F_\xi\right]\right\|_{L^2(\mathbb R)}\,\mathrm d\tau
	\le C\bigl(h+h^{2-\frac{m}{2}}\bigr).
\end{align}
By \eqref{2} and \eqref{121}, $q^w$ satisfies $q^w_t+\mathcal F(q^w)_x-\mathcal G(q^w,q^w_x)_x=\partial_xJ_1+J_2$ with $(J_1)_v=0$ and $J_1(0,t)=0$, where
\begin{align}
	J_1={}&\tilde\chi\Bigl(-D(q^a)\tilde n_y\tilde z_\xi \tilde F-\bigl[D(q^a)-D(q)\bigr]q_y\tilde z_\xi\Bigr)\nonumber\\
	&+\mathcal F(q^w)-\mathcal F(Q_-)-\tilde\chi\bigl[\mathcal F(q^a)-\mathcal F(Q_-)\bigr]
	+\tilde\chi\mathcal G(q^a,q^a_x)-\mathcal G(q^w,q^w_x),\label{133}\\
	J_2={}&\tilde\chi J_2^a+\tilde\chi\,\partial_\xi\!\left[\left(q_y-\frac{1}{b}D(q)q_y\right)\tilde F+\mathcal F(q^a)-\mathcal F(q)-\sigma \tilde n\tilde F
	+\bigl(b\mathbb I_7-D(q^a)\bigr)\tilde n\tilde F_\xi\right]\nonumber\\
	&+\tilde\chi'\Bigl(\mathcal F(q^a)-\mathcal F(Q_-)-\mathcal G(q^a,q^a_x)
	+D(q^a)\tilde n_y\tilde z_\xi \tilde F+\bigl[D(q^a)-D(q)\bigr]q_y\tilde z_\xi\Bigr).\nonumber
\end{align}
From \eqref{106}, \eqref{109}, \eqref{113}, \eqref{120}, and \eqref{125}, we derive
\begin{align*}
	&\bigl|-D(q^a)\tilde n_y\tilde z_\xi \tilde F-\bigl[D(q^a)-D(q)\bigr]q_y\tilde z_\xi\bigr|\le Ch^2|\tilde z_\xi \tilde F|,\\
	&\int_0^\infty\|\tilde z_\xi \tilde F\|_{L^\infty(\mathbb R)}\,\mathrm d\tau
	\le C\int_0^\infty(h^m+M)M\,\mathrm d\tau
	\le C(1+m|\log h|),\\
	&\bigl|\tilde\chi\bigl[D(q^a)-D(q^w)\bigr]\tilde n\bigr|\le Ch^2e^{-ct},\qquad 0<x<2.
\end{align*}
Applying the Sobolev and Cauchy--Schwarz inequalities together with \eqref{125} and \eqref{131} gives
\begin{align*}
	\int_0^\infty h^2e^{-c\tau}\|\tilde F_\xi\|_{L^\infty(\mathbb R)}\,\mathrm d\tau\le Ch^2,\qquad
	\sum_{j=0}^\infty\int_j^{j+1}\|\tilde F_\xi(\cdot-\sigma\tau,\tau)\|_{L^2([0,2])}\,\mathrm d\tau\le C.
\end{align*}
Combining these bounds with \eqref{113}, \eqref{116}, \eqref{123}, \eqref{125}, and \eqref{eq:Jdiff-L1} yields \eqref{134}.

Since $\phi_0\ge0$ and $Y'<0$, the comparison principle for \eqref{109} yields $\tilde z(\xi,t)\ge Y(\xi-s_0)$. Integrating $(\tilde z-Y(\cdot-s_0))_t=\tilde F_\xi$ over $\mathbb R$ with \eqref{115}, we deduce from \eqref{63} and \eqref{109} that
\begin{align}\label{135}
	\int_{\mathbb R}\bigl(\tilde z(\xi,t)-Y(\xi-s_0)\bigr)\,\mathrm d\xi
	=\int_{\mathbb R}\bigl(\tilde z(\xi,0)-Y(\xi-s_0)\bigr)\,\mathrm d\xi
	=d_0\in[0,Ch^{-m}].
\end{align}
By \eqref{106}, \eqref{113}, \eqref{115}, \eqref{120}, and \eqref{135}, since $0\le \tilde z-Y(\cdot-s_0)\le1$ and $\|\tilde F(t)\|_{L^2(\mathbb R)}^2\le bM(t)\le C$, we get
\begin{align*}
	\|q^w(\cdot,t)-\bar Q(\cdot-\sigma t-s_0)\|_{L^2(\Omega)}
	\le{}&Ch\bigl(1+\|\tilde F(t)\|_{L^2(\mathbb R)}+\|\tilde z(\cdot,t)-Y(\cdot-s_0)\|_{L^2(\mathbb R)}\bigr)\\
	\le{}&Ch\bigl(1+\|\tilde F(t)\|_{L^2(\mathbb R)}+\sqrt{d_0}\bigr)
	\le Ch\bigl(1+h^{-\frac{m}{2}}\bigr),
\end{align*}
which yields \eqref{eq:wall-translate}.

Finally, we set $d(y,t)=\tilde z(\cdot,t)^{-1}(y)-Y^{-1}(y)$ for $y\in(0,1)$. By Fubini's theorem and \eqref{135}, we obtain
\begin{align}\label{136}
	\int_0^1\bigl(d(y,t)-s_0\bigr)\,\mathrm dy
	=\int_{\mathbb R}\int_0^1\bigl(\mathbf 1_{\{y<\tilde z(\xi,t)\}}-\mathbf 1_{\{y<Y(\xi-s_0)\}}\bigr)\,\mathrm dy\,\mathrm d\xi
	=d_0.
\end{align}
Differentiating the inverse functions and applying \eqref{106}, \eqref{109}, and \eqref{113}, we have
\begin{align*}
	0\le d_y(y,t)
	=\frac{|\tilde F|/b}{|\tilde p(y)|\bigl(|\tilde p(y)|+|\tilde F|/b\bigr)}
	\le Ch^{-2m}M(t)\bigl[y(1-y)\bigr]^{-\frac{3}{2}}.
\end{align*}
Using \eqref{136} and integrating $|d(y,t)-d(r,t)|$ over $(0,1)^2$, we deduce that
\begin{align}\label{137}
	\int_0^1|d(y,t)-s_0-d_0|\,\mathrm dy
	\le2\int_0^1y(1-y)d_y(y,t)\,\mathrm dy
	\le Ch^{-2m}M(t).
\end{align}
Integrating over the level sets and using \eqref{106} and \eqref{109} yields
\begin{align}\label{138}
	\|\tilde z-Y(\cdot-s_0-d_0)\|_{L^2(\mathbb R)}^2
	\le{}&\|\tilde z-Y(\cdot-s_0-d_0)\|_{L^1(\mathbb R)}
	=\int_0^1|d(y,t)-s_0-d_0|\,\mathrm dy,\nonumber\\
	\|\tilde z_\xi-Y'(\cdot-s_0-d_0)\|_{L^2(\mathbb R)}
	\le{}&Ch^m\|\tilde z-Y(\cdot-s_0-d_0)\|_{L^2(\mathbb R)}+\frac{1}{b}\|\tilde F\|_{L^2(\mathbb R)}.
\end{align}
For $t\ge2h^{-2m}$, we choose $r\in[t-h^{-2m},t-\frac{1}{2}h^{-2m}]$ such that
\begin{align}\label{139}
	\|\tilde F_\xi(r)\|_{L^2(\mathbb R)}^2
	\le2h^{2m}\int_{t-h^{-2m}}^{t-\frac{1}{2}h^{-2m}}\|\tilde F_\xi\|_{L^2(\mathbb R)}^2\,\mathrm d\tau.
\end{align}
For $\tau\ge h^{-2m}$, \eqref{113} and \eqref{115} give $\|\tilde F(\tau)\|_{L^2(\mathbb R)}^2\le Ch^me^{-ch^{2m}\tau}$. Integrating \eqref{117} over $[t-h^{-2m},t-\frac{1}{2}h^{-2m}]$, using \eqref{139}, and applying Gr\"onwall's inequality to \eqref{129} on $[r,t]$, we derive
\begin{align*}
	\|\tilde F_\xi(t)\|_{L^2(\mathbb R)}^2
	\le C\|\tilde F_\xi(r)\|_{L^2(\mathbb R)}^2
	\le Ch^{3m}e^{-ch^{2m}t}.
\end{align*}
Combining this bound with \eqref{106}, \eqref{113}, \eqref{120}, \eqref{125}, \eqref{137}, \eqref{138}, and $\|\tilde\chi \tilde n\tilde F_\xi\|_{L^2(\Omega)}\le Ch\|\tilde F_\xi\|_{L^2(\mathbb R)}$, we conclude that for $t\ge2h^{-2m}$,
\begin{align*}
	\|q^w(\cdot,t)-\bar Q(\cdot-\sigma t-s_0-d_0)\|_{H^1(\Omega)}
	\le Ch^{1-\frac{m}{2}}e^{-ch^{2m}t},
\end{align*}
which tends to $0$ as $t\to\infty$.
\end{proof}

To derive the weighted relative entropy estimate relative to $q^w$ from Lemma~\ref{lem:wall-profile}, we set
\begin{align*}
	W(x,t)={}&1+h^{\frac{1}{3}}\bigl(1-\tilde z(x-\sigma t,t)\bigr),\\
	l={}&(l_u,l_{\mathbf w},l_{\mathbf b},l_\theta)=(u,\mathbf w,\mathbf b,\theta)-(u,\mathbf w,\mathbf b,\theta)_{q^w},
\end{align*}
where $W$ is smooth and satisfies $1\le W\le 1+h^{\frac{1}{3}}$ by \eqref{109} and $0<\tilde z<1$, and we define
\begin{align}\label{140}
	J_3=\int_\Omega\left(\frac{\mu|l_{u,x}|^2+\lambda|l_{\mathbf w,x}|^2+\nu|l_{\mathbf b,x}|^2}{v\theta}
	+\frac{\kappa(\theta)|l_{\theta,x}|^2}{v\theta^2}\right)\mathrm dx.
\end{align}

\begin{lemma}\label{lem:initial-entropy}
Let $s_0,N,T>0$, and let $A=1$ for $m=1$ and $A\ge1$ for $m=2,3$. If, on $[0,T]$, we have
\begin{align*}
	v,\theta\ge N^{-1},\qquad
	\|Q_x(t)\|_{L^2(\Omega)}+\|Q(t)-q^w(t)\|_{L^2(\Omega)}\le N,
\end{align*}
then for $h>0$ sufficiently small depending on $N$ and $A$, and for all $0\le t\le\min\{T,Ah^{-m}|\log h|\}$, we obtain
\begin{align}\label{141}
	\int_\Omega W\eta(Q\mid q^w)(t)\,\mathrm dx
	+\frac{1}{4}\int_0^t J_3(\tau)\,\mathrm d\tau
	\le 1+\int_\Omega W\eta(Q\mid q^w)(0)\,\mathrm dx.
\end{align}
Moreover, if \eqref{27} holds, then $\int_\Omega W\eta(Q\mid q^w)(0)\,\mathrm dx\le C$ for a constant $C>0$ independent of $N,h,T,A$.
\end{lemma}

\begin{proof}
First, for any smooth bounded weight $W$ and any smooth positive profile $q$ with $q(0,t)=Q_-$ and $\lim_{x\to\infty}q(x,t)=Q_+$, we set $j(Q,q)=-D\eta(q)\bigl(\mathcal F(Q)-\mathcal F(q)\bigr)$. At $x=0$, \eqref{37} and either \eqref{9} or \eqref{10} yield
\begin{align}\label{102}
	j(Q,Q_-)=0,\qquad
	\bigl(D\eta(Q)-D\eta(Q_-)\bigr)\mathcal G(Q,Q_x)
	=\frac{\nu}{v\theta_-}(\mathbf b-\mathbf b_-)\cdot\mathbf b_x=0.
\end{align}
Multiplying \eqref{7} by $W\bigl(D\eta(Q)-D\eta(q)\bigr)$, integrating over $\Omega$ with a spatial cutoff at infinity, and using \eqref{37}--\eqref{38}, \eqref{84}, and \eqref{102}, we obtain
\begin{align}\label{103}
	&\frac{\mathrm d}{\mathrm dt}\int_\Omega W\eta(Q\mid q)\,\mathrm dx
	+\int_\Omega W\,Q_x^TD^2\eta(Q)\mathcal G(Q,Q_x)\,\mathrm dx\nonumber\\
	&\quad=\int_\Omega\Bigl[W_t\eta(Q\mid q)
	+W_x\bigl(j(Q,q)-\bigl(D\eta(Q)-D\eta(q)\bigr)\mathcal G(Q,Q_x)\bigr)\Bigr]\mathrm dx\nonumber\\
	&\qquad-\int_\Omega W\,q_t^TD^2\eta(q)(Q-q)\,\mathrm dx
	-\int_\Omega W\,q_x^TD^2\eta(q)\bigl[\mathcal F(Q)-\mathcal F(q)-\mathcal G(Q,Q_x)\bigr]\mathrm dx,
\end{align}
where, by \eqref{37},
\begin{align*}
	Q_x^TD^2\eta(Q)\mathcal G(Q,Q_x)
	=\frac{\mu u_x^2+\lambda|\mathbf w_x|^2+\nu|\mathbf b_x|^2}{v\theta}
	+\frac{\kappa(\theta)\theta_x^2}{v\theta^2}.
\end{align*}

We now take $q=q^w$ and the weight $W(x,t)=1+h^{\frac{1}{3}}\bigl(1-\tilde z(x-\sigma t,t)\bigr)$ in \eqref{103}. By \eqref{109}, we have
\begin{align*}
	W_t+\sigma W_x=-h^{\frac{1}{3}}\tilde F_\xi.
\end{align*}
Applying Duhamel's formula with the heat kernel $H_\tau$ and Young's convolution inequality to \eqref{111} together with \eqref{106}, we obtain, for $t_0\ge0$ and $0<\tau\le\tau_0$,
\begin{align}\label{142}
	\|\tilde F_\xi(t_0+\tau)\|_{L^\infty(\mathbb R)}
	\le{}&C\tau^{-\frac{1}{2}}\|\tilde F(t_0)\|_{L^\infty(\mathbb R)}
	+Ch^m\int_0^\tau\frac{\|\tilde F_\xi(t_0+r)\|_{L^\infty(\mathbb R)}}{\sqrt{\tau-r}}\,\mathrm dr,\nonumber\\
	\int_0^\tau\frac{\mathrm dr}{\sqrt{r(\tau-r)}}={}&\pi.
\end{align}
Multiplying \eqref{142} by $\sqrt{\tau}$ and taking the supremum over $0<\tau\le\tau_0$, we get
\begin{align*}
	\sup_{0<\tau\le\tau_0}\sqrt{\tau}\,\|\tilde F_\xi(t_0+\tau)\|_{L^\infty(\mathbb R)}
	\le C\|\tilde F(t_0)\|_{L^\infty(\mathbb R)}
	+C\pi h^m\sqrt{\tau_0}\sup_{0<r\le\tau_0}\sqrt{r}\,\|\tilde F_\xi(t_0+r)\|_{L^\infty(\mathbb R)}.
\end{align*}
Choosing $\tau_0=\min\{\frac{t}{2},ch^{-2m}\}$ with $c>0$ sufficiently small and setting $t_0=t-\tau_0$, we deduce from \eqref{113} that
\begin{align*}
	\|\tilde F_\xi(t)\|_{L^\infty(\mathbb R)}\le
	\begin{cases}
		Ct^{-1},&1\le t\le 2ch^{-2m},\\
		Ch^{2m}e^{-ch^{2m}t},&t>2ch^{-2m}.
	\end{cases}
\end{align*}
Integrating over $[1,\infty)$ and applying the Sobolev and Cauchy--Schwarz inequalities to \eqref{131} on $[0,1]$ yields
\begin{align}\label{143}
	\int_0^\infty\|\tilde F_\xi\|_{L^\infty(\mathbb R)}\,\mathrm d\tau\le C(1+m|\log h|),\qquad
	\int_0^\infty\|\tilde F_\xi\|_{L^\infty(\mathbb R)}^2\,\mathrm d\tau\le C.
\end{align}

For the residual in \eqref{134}, integrating by parts with $J_1(0,t)=0$ and applying the Cauchy--Schwarz inequality gives
\begin{align}\label{145}
	&\left|\int_\Omega W(Q-q^w)^TD^2\eta(q^w)(\partial_xJ_1+J_2)\,\mathrm dx\right|\nonumber\\
	&\quad=\left|-\int_\Omega\bigl[W(Q-q^w)^TD^2\eta(q^w)\bigr]_xJ_1\,\mathrm dx
	+\int_\Omega W(Q-q^w)^TD^2\eta(q^w)J_2\,\mathrm dx\right|\nonumber\\
	&\quad\le\bigl\|\bigl[W(Q-q^w)^TD^2\eta(q^w)\bigr]_x\bigr\|_{L^2(\Omega)}\|J_1\|_{L^2(\Omega)}
	+\bigl\|W(Q-q^w)^TD^2\eta(q^w)\bigr\|_{L^2(\Omega)}\|J_2\|_{L^2(\Omega)}.
\end{align}
By \eqref{116}, \eqref{125}, \eqref{131}, \eqref{133}, and the Cauchy--Schwarz inequality, we have
\begin{align}\label{144}
	\int_0^\infty\|J_1\|_{L^2(\Omega)}\,\mathrm d\tau\le C\bigl(h+h^{2-\frac{m}{2}}\bigr),
\end{align}
so \eqref{134}, \eqref{145}, and \eqref{144} bound the time integral of \eqref{145} over $[0,t]$ by $C_N(h+h^{2-\frac{m}{2}})$.
In \eqref{103}, we write $(u,\mathbf w,\mathbf b,\theta)_x=l_x+(u,\mathbf w,\mathbf b,\theta)_{q^w,x}$. By \eqref{37} and \eqref{140}, the leading diffusion term yields $J_3$ since $W\ge1$ and
\begin{align*}
	l_x^T\frac{1}{v\theta}\operatorname{diag}\!\left(\mu,\lambda,\lambda,\nu,\nu,\frac{\kappa(\theta)}{\theta}\right)l_x
	=\frac{\mu|l_{u,x}|^2+\lambda|l_{\mathbf w,x}|^2+\nu|l_{\mathbf b,x}|^2}{v\theta}
	+\frac{\kappa(\theta)|l_{\theta,x}|^2}{v\theta^2}.
\end{align*}
Applying Young's inequality to the remaining diffusion products in \eqref{103}, we obtain
\begin{align}\label{146}
	&C_N\int_\Omega(|q^w_x|+|W_x|)|Q-q^w|\,|l_x|\,\mathrm dx
	+C_N\int_\Omega(|q^w_x|^2+|W_x|^2)|Q-q^w|^2\,\mathrm dx\nonumber\\
	&\quad\le\frac{1}{4}J_3+C_N\int_\Omega(|q^w_x|^2+|W_x|^2)|Q-q^w|^2\,\mathrm dx.
\end{align}

By \eqref{106}, \eqref{109}, \eqref{113}, and \eqref{120}, we have
\begin{align*}
	\int_\Omega\bigl(-\tilde z_\xi(x-\sigma t,t)\bigr)\,\mathrm dx\le1,\qquad
	\|\tilde z_\xi\|_{L^\infty(\mathbb R)}\le C(M+h^m),
\end{align*}
and splitting $\mathcal G(q^w,q^w_x)$ at $D(q)q_y\tilde z_\xi$ gives
\begin{align}\label{147}
	\bigl\|\partial_x\bigl(D(q)q_y\tilde z_\xi\bigr)\bigr\|_{L^\infty(\Omega)}
	\le{}&C\bigl[h^2\|\tilde z_\xi\|_{L^\infty(\mathbb R)}^2+h\bigl(\|\tilde F_\xi\|_{L^\infty(\mathbb R)}+h^m\|\tilde z_\xi\|_{L^\infty(\mathbb R)}\bigr)\bigr],\nonumber\\
	\bigl\|\mathcal G(q^w,q^w_x)-D(q)q_y\tilde z_\xi\bigr\|_{L^\infty(\Omega)}
	\le{}&C\bigl(h\|\tilde F_\xi\|_{L^\infty(\mathbb R)}+h^2M\|\tilde z_\xi\|_{L^\infty(\mathbb R)}+he^{-ct}\bigr).
\end{align}
For the second difference in \eqref{147}, integrating by parts and applying the Cauchy--Schwarz inequality yields
\begin{align}\label{148}
	&\bigl\|\partial_x\bigl\{W\bigl[D\eta(Q)-D\eta(q^w)-(Q-q^w)^TD^2\eta(q^w)\bigr]\bigr\}\bigr\|_{L^1(\Omega)}\nonumber\\
	&\quad\le C_N\bigl(\|Q-q^w\|_{L^2(\Omega)}^2+\|Q-q^w\|_{L^2(\Omega)}\|(Q-q^w)_x\|_{L^2(\Omega)}\bigr)\le C_N,
\end{align}
with boundary contribution at $x=0$ bounded by $C_Nhe^{-ct}$ by \eqref{125}. Similarly, by \eqref{106}, \eqref{113}, \eqref{120}, and \eqref{125}, we have
\begin{align}\label{149}
	\|q^w_x-q_y\tilde z_\xi\|_{L^\infty(\Omega)}
	\le C\bigl(h\|\tilde F_\xi\|_{L^\infty(\mathbb R)}+h^2M\|\tilde z_\xi\|_{L^\infty(\mathbb R)}+he^{-ct}\bigr).
\end{align}
Integrating $\|\tilde z_\xi\|_{L^\infty(\mathbb R)}\le C(M+h^m)$ from \eqref{113} over $[0,Ah^{-m}|\log h|]$ gives
\begin{align}\label{186}
	\int_0^{Ah^{-m}|\log h|}\|\tilde z_\xi\|_{L^\infty(\mathbb R)}\,\mathrm d\tau
	&\le C\bigl(\sqrt{Ah^{-m}|\log h|}+A|\log h|\bigr),\nonumber\\
	\int_0^{Ah^{-m}|\log h|}\|\tilde z_\xi\|_{L^\infty(\mathbb R)}^2\,\mathrm d\tau
	&\le C_A(1+|\log h|).
\end{align}
By \eqref{134}, \eqref{143}--\eqref{149}, and \eqref{186}, all terms in \eqref{103} except $\frac{1}{4}J_3$ from \eqref{146} and the integral against $(-\tilde z_\xi)\,\mathrm dx$ vanish as $h\to0$ for fixed $N,A$, leaving the integrand
\begin{align}\label{150}
	h^{\frac{1}{3}}\bigl[j(Q,q^w)-\sigma\eta(Q\mid q^w)\bigr]
	+Wq_y^TD^2\eta(q^w)\bigl[\mathcal F(Q)-\mathcal F(q^w)-D\mathcal F(q^w)(Q-q^w)\bigr].
\end{align}

For $|Q-q^w|$ sufficiently small, let $\ell_{\mathrm f}(Q)$ be the fast left eigenvector of $D\mathcal F(Q)$ with $\ell_{\mathrm f}(Q)r_{\mathrm f}(Q)=1$; we decompose $Q$ by
\begin{align*}
	R'=r_{\mathrm f}(R),\qquad R(0)=q^w,\qquad Q=R(a)+\hat n,\qquad \ell_{\mathrm f}(q^w)\hat n=0.
\end{align*}
Since $\ell_{\mathrm f}(q^w)R'(0)=1$ and $(r_{\mathrm f})_u\ne0$, $a$ is uniquely determined, and by \eqref{66}, \eqref{113}, \eqref{120}, and \eqref{125}, we have
\begin{align*}
	|a|\le C(|l|+|\hat n|),\qquad
	\operatorname{dist}(q^w,Q_{\mathrm r})\le C(h^{m+1}+hM+he^{-ct}).
\end{align*}
Along the fast Hugoniot curve $Q_H(\varsigma)$ of \eqref{11} with speed $\sigma_H(\varsigma)$ from Lemma~\ref{50}, differentiating \eqref{11} and using Lemma~\ref{50} yields
\begin{align*}
	&\bigl(D\mathcal F(Q_H)-\sigma_H\mathbb I_7\bigr)Q_H'=\sigma_H'(Q_H-Q_+)=O(|\varsigma|^m),\qquad
	|Q_H(\varsigma)-Q_{\mathrm r}(\varsigma)|\le C|\varsigma|^{m+1},\\
	&c_{\mathrm f}\bigl(Q_{\mathrm r}(\varsigma)\bigr)=c+O(|\varsigma|^m),\qquad
	\partial_\varsigma c_{\mathrm f}\bigl(Q_{\mathrm r}(\varsigma)\bigr)=O(|\varsigma|^{m-1}).
\end{align*}
Hence, for $r$ between $0$ and $a$, we obtain
\begin{align}\label{151}
	|c_{\mathrm f}(R(r))-\sigma|\le{}&C(h^m+|r|^m+hM+he^{-ct}),\nonumber\\
	\bigl|(c_{\mathrm f}(R(r)))'\bigr|\le{}&C(h^{m-1}+|r|^{m-1}+hM+he^{-ct}).
\end{align}
Differentiating $j(Q,q^w)-\sigma\eta(Q\mid q^w)$ and using \eqref{38} and $\ell_{\mathrm f}(q^w)\hat n=0$, we obtain
\begin{align}
	\partial_r\bigl[j(R,q^w)-\sigma\eta(R\mid q^w)\bigr]
	&=\bigl(c_{\mathrm f}(R)-\sigma\bigr)\bigl(D\eta(R)-D\eta(q^w)\bigr)R',\nonumber\\
	D_Q\bigl(j(Q,q^w)-\sigma\eta(Q\mid q^w)\bigr)\big|_{Q=R(a)}\hat n
	&=\bigl[ar_{\mathrm f}(q^w)^TD^2\eta(q^w)+O(a^2)\bigr]\bigl(D\mathcal F(R(a))-\sigma\mathbb I_7\bigr)\hat n=O(a^2|\hat n|),\label{152}
\end{align}
and
\begin{align}\label{153}
	\hat n^TD^2\eta(q^w)\bigl(D\mathcal F(q^w)-\sigma\mathbb I_7\bigr)\hat n\le -c|\hat n|^2.
\end{align}
Integrating the first identity in \eqref{152} using \eqref{151}, combining with \eqref{152}--\eqref{153}, and applying Young's inequality $Ca^2|\hat n|\le\frac{c}{4}|\hat n|^2+Ca^4$, we deduce that
\begin{align}\label{154}
	j(Q,q^w)-\sigma\eta(Q\mid q^w)
	\le -c|\hat n|^2+C\bigl[(h^m+hM+he^{-ct})a^2+|a|^{m+2}+a^4\bigr].
\end{align}
By \eqref{38}, \eqref{65}, \eqref{106}, \eqref{113}, \eqref{120}, and \eqref{125}, we have
\begin{align}\label{155}
	&\bigl|h^{-1}q_y^TD^2\eta(q^w)-\bigl(r_{\mathrm f}(q^w)^TD^2\eta(q^w)r_{\mathrm f}(q^w)\bigr)\ell_{\mathrm f}(q^w)\bigr|
	\le C(h^m+hM+he^{-ct}),\nonumber\\
	&\ell_{\mathrm f}(q^w)\bigl[\mathcal F(R(a))-\mathcal F(q^w)-D\mathcal F(q^w)(R(a)-q^w)\bigr]
	=\int_0^a\bigl[c_{\mathrm f}(R(r))-c_{\mathrm f}(q^w)\bigr]\ell_{\mathrm f}(q^w)R'(r)\,\mathrm dr.
\end{align}
Multiplying \eqref{154} by $h^{\frac{1}{3}}$, combining with \eqref{151} and \eqref{155}, and applying Young's inequality $Ch|a||\hat n|\le\frac{c}{4}h^{\frac{1}{3}}|\hat n|^2+Ch^{\frac{5}{3}}a^2$, we bound \eqref{150} for $|Q-q^w|$ sufficiently small by
\begin{align}\label{156}
	C\bigl[h^m+h^{\frac{5}{3}}+(h^{\frac{4}{3}}+h^2)(M+e^{-ct})\bigr]|Q-q^w|^2
	+C\bigl[h|l|^{m+1}+h^{\frac{1}{3}}(|l|^{m+2}+|l|^4)\bigr].
\end{align}

For $m=1$, we have $h|l|^2\le Ch^m|Q-q^w|^2$. Since $j(Q,q^w)=0$ at $l=0$ by \eqref{37}, \eqref{86} yields a constant $\rho_N>0$ depending only on $N$ such that, outside the small neighborhood of $q^w$,
\begin{align}\label{157}
	|l|\le\rho_N\quad\Longrightarrow\quad j(Q,q^w)-\sigma\eta(Q\mid q^w)\le -c_N|Q-q^w|^2.
\end{align}
Combining \eqref{106} with \eqref{157} gives, for sufficiently small $h>0$ and $|l|\le\rho_N$ outside this neighborhood,
\begin{align*}
	h^{\frac{1}{3}}\bigl[j(Q,q^w)-\sigma\eta(Q\mid q^w)\bigr]
	+Wq_y^TD^2\eta(q^w)\bigl[\mathcal F(Q)-\mathcal F(q^w)-D\mathcal F(q^w)(Q-q^w)\bigr]\le 0.
\end{align*}
When $\|l\|_{L^\infty(\Omega)}>\rho_N$, applying the Gagliardo--Nirenberg inequality together with \eqref{140} gives, for sufficiently small $h>0$,
\begin{align}\label{158}
	\rho_N^4<\|l\|_{L^\infty(\Omega)}^4\le 4\|l\|_{L^2(\Omega)}^2\|l_x\|_{L^2(\Omega)}^2\le C_NJ_3,\qquad
	C_Nh^{\frac{1}{3}}\le\frac{1}{4}J_3.
\end{align}
When $\|l\|_{L^\infty(\Omega)}\le\rho_N$, for $0\le t\le Ah^{-m}|\log h|$, \eqref{113} and $\int_\Omega(-\tilde z_\xi)\,\mathrm dx\le1$ yield
\begin{align*}
	&\int_\Omega(-\tilde z_\xi)|Q-q^w|^2\,\mathrm dx\le N^2\|\tilde z_\xi\|_{L^\infty(\mathbb R)},\qquad
	\int_0^t(M+e^{-c\tau})\|\tilde z_\xi\|_{L^\infty(\mathbb R)}\,\mathrm d\tau\le C_A(1+|\log h|),\\
	&(h^m+h^{\frac{5}{3}})\int_0^t\|\tilde z_\xi\|_{L^\infty(\mathbb R)}\,\mathrm d\tau
	\le C(h^m+h^{\frac{5}{3}})(\sqrt{t}+h^mt).
\end{align*}
Moreover, by \eqref{158} and Young's inequality, the higher-order terms in \eqref{156} satisfy
\begin{align}\label{159}
	&h^{\frac{1}{3}}\int_\Omega(-\tilde z_\xi)(|l|^4+|l|^5)\,\mathrm dx
	\le C_Nh^{\frac{1}{3}}\|l\|_{L^\infty(\Omega)}^4\le C_Nh^{\frac{1}{3}}J_3,\nonumber\\
	&C_Nh^{\frac{1}{3}}\|l\|_{L^\infty(\Omega)}^3\le\frac{1}{8}J_3+C_Nh^{\frac{4}{3}}\quad (m=1),\qquad
	C_Nh\|l\|_{L^\infty(\Omega)}^3\le\frac{1}{8}J_3+C_Nh^4\quad (m=2).
\end{align}

Integrating \eqref{103} over $[0,t]$ and combining \eqref{134}, \eqref{143}--\eqref{149}, \eqref{186}, and \eqref{156}--\eqref{159}, we obtain, for sufficiently small $h>0$,
\begin{align*}
	&\int_\Omega W\eta(Q\mid q^w)(t)\,\mathrm dx
	+\frac{1}{4}\int_0^t J_3(\tau)\,\mathrm d\tau
	-\int_\Omega W\eta(Q\mid q^w)(0)\,\mathrm dx\\
	&\quad\le C_N\Bigl[h+h^{2-\frac{m}{2}}+h^{\frac{1}{3}}(1+m|\log h|)
	+(h^m+h^{\frac{5}{3}})(\sqrt{t}+h^mt)
	+(h^{\frac{4}{3}}\mathbf 1_{\{m=1\}}+h^4\mathbf 1_{\{m=2\}})t\Bigr].
\end{align*}
For $0\le t\le\min\{T,Ah^{-m}|\log h|\}$, since
\begin{align*}
	(h^m+h^{\frac{5}{3}})\sqrt{Ah^{-m}|\log h|}\le C_Ah^{\frac{1}{6}}\sqrt{|\log h|}\quad (m=2,3),\qquad
	Ah^{4-m}|\log h|\to0\quad (m=2,3),
\end{align*}
the right-hand side tends to $0$ as $h\to0$, which yields \eqref{141}. Finally, under \eqref{27}, Lemma~\ref{lem:wall-profile} and \eqref{86} give
\begin{align*}
	\int_\Omega W\eta(Q\mid q^w)(0)\,\mathrm dx
	\le C\bigl(\|Q(\cdot,0)-\bar Q(\cdot-s_0)\|_{H^1(\Omega)}^2
	+\|q^w(\cdot,0)-\bar Q(\cdot-s_0)\|_{H^1(\Omega)}^2\bigr)\le C.
\end{align*}
\end{proof}

Using \eqref{141} from Lemma~\ref{lem:initial-entropy}, we next establish gradient bounds on $q^w$ together with pointwise bounds on $\theta$ and $\mathbf b$ controlled by $J_3(t)$.

\begin{lemma}\label{lem:cell}
Under \eqref{27} and the hypotheses of Lemma~\ref{lem:initial-entropy}, the profile $q^w$ from Lemma~\ref{lem:wall-profile} satisfies
\begin{align}\label{204}
	\sup_{t\ge0}\bigl(\|q^w_x(\cdot,t)\|_{L^2(\Omega)}+\|q^w_x(\cdot,t)\|_{L^\infty(\Omega)}\bigr)
	&\le Ch,\nonumber\\
	\sup_{j\ge0}\int_0^\infty\!\int_j^{j+1}\bigl(-\tilde z_\xi(x-\sigma\tau,\tau)\bigr)\,\mathrm dx\,\mathrm d\tau
	&\le C,\nonumber\\
	\sup_{j\ge0}\int_0^\infty\!\int_j^{j+1}|q^w_x(x,\tau)|\,\mathrm dx\,\mathrm d\tau
	&\le Ch(1+m|\log h|).
\end{align}
Moreover, on $[0,\min\{T,Ah^{-m}|\log h|\}]$, there exist constants $C,d_1>0$ independent of $N,h,T,A$ such that
\begin{align*}
	\|\theta(\cdot,t)\|_{L^\infty(\Omega)}^4+\|\mathbf b(\cdot,t)\|_{L^\infty(\Omega)}^2\le C\bigl(1+J_3(t)\bigr),
\end{align*}
and if $J_3(t)\le d_1$, then $C^{-1}\le\theta(x,t)\le C$ for all $x\in\Omega$.
\end{lemma}

\begin{proof}
We first prove \eqref{204}. By \eqref{106} and \eqref{111}, we have
\begin{align*}
	\|\tilde F_\xi(0)\|_{L^\infty(\mathbb R)}
	\le C\bigl(\|\phi_0''\|_{L^\infty(\mathbb R)}+\|\tilde z_\xi(0)\|_{L^\infty(\mathbb R)}\bigr)\le C.
\end{align*}
Applying Duhamel's formula and Young's convolution inequality to \eqref{111} with $\|\tilde p'\|_{L^\infty(\mathbb R)}\le Ch^m$ from \eqref{106}, we obtain, for $0<t\le1$,
\begin{align*}
	\sup_{0\le r\le t}\|\tilde F_\xi(r)\|_{L^\infty(\mathbb R)}
	\le C+Ch^m\sqrt{t}\sup_{0\le r\le t}\|\tilde F_\xi(r)\|_{L^\infty(\mathbb R)}.
\end{align*}
Absorbing the last term for sufficiently small $h>0$, and combining \eqref{106}, \eqref{109}, \eqref{120}, \eqref{129}, \eqref{131}, \eqref{142}, and \eqref{149}, we get
\begin{align*}
	&\sup_{t\ge0}\|q^w_x(\cdot,t)\|_{L^\infty(\Omega)}\le Ch,\qquad
	\|\tilde z_\xi(\cdot,t)\|_{L^2(\mathbb R)}^2\le\|\tilde z_\xi(\cdot,t)\|_{L^\infty(\mathbb R)}\le C,\\
	&\sup_{t\ge0}\|q^w_x(\cdot,t)\|_{L^2(\Omega)}
	\le Ch\sup_{t\ge0}\bigl(1+\|\tilde z_\xi(\cdot,t)\|_{L^2(\mathbb R)}+\|\tilde F_\xi(\cdot,t)\|_{L^2(\mathbb R)}\bigr)\le Ch,
\end{align*}
which proves the first estimate in \eqref{204}.

Next, differentiating \eqref{109} in physical coordinates with $-\tilde z_\xi$ evaluated at $(x-\sigma t,t)$ gives
\begin{align*}
	(-\tilde z_\xi)_t+\bigl[\bigl(\sigma+b\tilde p'(\tilde z)\bigr)(-\tilde z_\xi)\bigr]_x=b(-\tilde z_\xi)_{xx},\qquad
	-\tilde z_\xi\ge0,\qquad \int_{\mathbb R}(-\tilde z_\xi)\,\mathrm dx=1.
\end{align*}
For a fixed $\epsilon\in(0,\frac{\sigma}{4b})$ and each integer $j\ge0$, we define
\begin{align*}
	\phi_j(x)=\int_{-\infty}^x e^{-\epsilon\sqrt{1+(r-j)^2}}\,\mathrm dr,\qquad
	|\phi_j''(x)|\le\epsilon\phi_j'(x).
\end{align*}
Multiplying the equation for $-\tilde z_\xi$ by $\phi_j$ and integrating by parts over $\mathbb R$, we deduce from \eqref{106} that, for sufficiently small $h>0$,
\begin{align*}
	\frac{\mathrm d}{\mathrm dt}\int_{\mathbb R}(-\tilde z_\xi)\phi_j\,\mathrm dx
	=\int_{\mathbb R}\bigl[\bigl(\sigma+b\tilde p'(\tilde z)\bigr)\phi_j'+b\phi_j''\bigr](-\tilde z_\xi)\,\mathrm dx
	\ge\frac{\sigma}{4}\int_{\mathbb R}(-\tilde z_\xi)\phi_j'\,\mathrm dx.
\end{align*}
Integrating over $[0,\infty)$ and using $\int_{\mathbb R}(-\tilde z_\xi)\,\mathrm dx=1$ gives
\begin{align*}
	\frac{\sigma}{4}\int_0^\infty\!\int_{\mathbb R}(-\tilde z_\xi)e^{-\epsilon\sqrt{1+(x-j)^2}}\,\mathrm dx\,\mathrm d\tau
	\le\|\phi_j\|_{L^\infty(\mathbb R)}\le C,
\end{align*}
which, together with \eqref{106}, \eqref{143}, and \eqref{149}, yields the remaining two bounds in \eqref{204}.

We now derive the pointwise bounds on $\theta$ and $\mathbf b$ for $0\le t\le\min\{T,Ah^{-m}|\log h|\}$. Applying Jensen's inequality to \eqref{86} together with \eqref{141}, we obtain, for every integer $j\ge0$,
\begin{align}\label{161}
	&C^{-1}\le\int_j^{j+1}v\,\mathrm dx\le C,\qquad
	C^{-1}\le\int_j^{j+1}\theta\,\mathrm dx\le C,\nonumber\\
	&\int_j^{j+1}v(\theta^4+|\mathbf b|^2)\,\mathrm dx\le C.
\end{align}

We choose $k_1>0$ smaller than half the lower bound on $\int_j^{j+1}\theta\,\mathrm dx$ in \eqref{161}. Integrating $\partial_x\bigl(\max\{\theta,k_1\}^2\bigr)$ over $[j,j+1]$ and applying the Cauchy--Schwarz inequality together with \eqref{4}, \eqref{140}, and \eqref{161}, we get
\begin{align}\label{162}
	\operatorname{osc}_{[j,j+1]}\max\{\theta,k_1\}^2
	&\le 2\left(\int_{[j,j+1]\cap\{\theta>k_1\}}\frac{v\theta^4}{\kappa(\theta)}\,\mathrm dx\right)^{\frac{1}{2}}J_3^{\frac{1}{2}}
	+2\sup_{[j,j+1]}\theta\int_j^{j+1}|(\theta_{q^w})_x|\,\mathrm dx\nonumber\\
	&\le CJ_3^{\frac{1}{2}}+2\sup_{[j,j+1]}\theta\int_j^{j+1}|(\theta_{q^w})_x|\,\mathrm dx.
\end{align}
By \eqref{161}, each cell $[j,j+1]$ contains a point where $2k_1\le\theta\le C$. Using \eqref{204} and applying Young's inequality to the last term of \eqref{162}, we obtain
\begin{align*}
	\|\theta(\cdot,t)\|_{L^\infty(\Omega)}^4\le C\bigl(1+J_3(t)\bigr),
\end{align*}
and choosing $d_1>0$ and then $h>0$ sufficiently small in \eqref{162} yields $C^{-1}\le\theta(x,t)\le C$ for all $x\in\Omega$ if $J_3(t)\le d_1$.

Finally, applying H\"older's inequality to \eqref{161} gives
\begin{align*}
	\int_j^{j+1}v\theta\,\mathrm dx
	\le\left(\int_j^{j+1}v\,\mathrm dx\right)^{\frac{3}{4}}
	\left(\int_j^{j+1}v\theta^4\,\mathrm dx\right)^{\frac{1}{4}}\le C.
\end{align*}
Integrating $\mathbf b_x$ over $[j,j+1]$ and applying the Cauchy--Schwarz inequality with \eqref{140}, we deduce that
\begin{align}\label{164}
	\operatorname{osc}_{[j,j+1]}\mathbf b
	\le\left(\int_j^{j+1}\frac{v\theta}{\nu}\,\mathrm dx\right)^{\frac{1}{2}}J_3^{\frac{1}{2}}
	+\int_j^{j+1}|(\mathbf b_{q^w})_x|\,\mathrm dx.
\end{align}
Since each cell $[j,j+1]$ contains a point with $|\mathbf b|\le C$ by \eqref{161}, combining \eqref{204}, \eqref{164}, and the above bound yields
\begin{align*}
	\|\mathbf b(\cdot,t)\|_{L^\infty(\Omega)}^2\le C\bigl(1+J_3(t)\bigr),
\end{align*}
which completes the proof.
\end{proof}

We next establish local-in-time second-derivative estimates and uniform positive pointwise bounds on $v$ and $\theta$ under \eqref{5} or \eqref{6} relative to a general positive comparison profile $P$ on an existence interval $[t_1,T]$ with $0\le t_1<T$. In \eqref{140}, we set
\begin{align*}
	l=(u,\mathbf w,\mathbf b,\theta)-(u,\mathbf w,\mathbf b,\theta)_P.
\end{align*}
For constants $N,C_0>0$, we consider the bounds on $[t_1,T]$ given by
\begin{gather}
	v(\cdot,t),\,\theta(\cdot,t)\ge N^{-1},\nonumber\\
	\bigl\|(v,u,\mathbf w,\mathbf b,\theta)(\cdot,t)-(v,u,\mathbf w,\mathbf b,\theta)_P(\cdot,t)\bigr\|_{H^1(\Omega)}\le N,\nonumber\\
	\|P(\cdot,t)-Q_+\|_{L^\infty(\Omega)}+\|P_x(\cdot,t)\|_{L^2(\Omega)}+\|P_x(\cdot,t)\|_{L^\infty(\Omega)}\le C_Nh,\label{eq:state-range}
\end{gather}
together with
\begin{align}\label{eq:comparison-entropy}
	\sup_{t_1\le t\le T}\int_\Omega\eta\bigl(Q(x,t)\mid P(x,t)\bigr)\,\mathrm dx
	+\int_{t_1}^T J_3(\tau)\,\mathrm d\tau\le C_0.
\end{align}

\begin{lemma}\label{lem:pointwise}
Under \eqref{eq:state-range}, let $h>0$ be sufficiently small depending on $N$, and let $\delta_0\le1$ in \eqref{6}. For either \eqref{5} or \eqref{6} and every interval $I\subset[t_1,T]$ with $|I|\le1$, we have
\begin{gather}
	\frac{\mathrm d}{\mathrm dt}\|(u_x,\mathbf w_x,\mathbf b_x,\theta_x)\|_{L^2(\Omega)}^2
	+C_N^{-1}\|(u_{xx},\mathbf w_{xx},\mathbf b_{xx},\theta_{xx})\|_{L^2(\Omega)}^2\le C_N,\nonumber\\
	\int_I\bigl(\|(u_{xx},\mathbf w_{xx},\mathbf b_{xx},\theta_{xx})\|_{L^2(\Omega)}^2
	+\|(u_t,\mathbf w_t,\mathbf b_t,\theta_t)\|_{L^2(\Omega)}^2
	+\|(u_x,\mathbf w_x,\mathbf b_x,\theta_x)\|_{L^\infty(\Omega)}^2\bigr)\,\mathrm d\tau\le C_N.\label{203}
\end{gather}
If, in addition, \eqref{eq:comparison-entropy} holds and $\delta_0>0$ is sufficiently small depending on $N$ in \eqref{6}, then there exists a constant $C>0$ independent of $N,h,T$ such that
\begin{align}\label{206}
	C^{-1}\le v(x,t)\le C,\qquad \theta(x,t)\ge C^{-1},\qquad (x,t)\in\Omega\times[t_1,T],
\end{align}
where $C$ depends only on $C_0$, the coefficients, $Q_\pm$, and the bounds on $v,v^{-1},\theta^{-1}$ at $t=t_1$.
\end{lemma}

\begin{proof}
We first prove \eqref{203}. Applying the Sobolev inequality to \eqref{eq:state-range}, we obtain, on $\Omega\times[t_1,T]$,
\begin{align}\label{eq:state-linfty}
	N^{-1}\le v,\theta\le C_N,\qquad
	|u|,|\mathbf w|,|\mathbf b|\le C_N,\qquad
	\|(v_x,u_x,\mathbf w_x,\mathbf b_x,\theta_x)\|_{L^2(\Omega)}\le C_N.
\end{align}
In case \eqref{6}, integrating \eqref{6} between $1$ and $\theta$ together with \eqref{eq:state-linfty} yields
\begin{align}\label{eq:mu-log}
	\left|\log\frac{\mu(\theta)}{\mu(1)}\right|
	\le\left|\int_1^\theta\frac{\delta_0}{r}\,\mathrm dr\right|
	\le\delta_0\max_{N^{-1}\le r\le C_N}|\log r|\le C_N\delta_0.
\end{align}
By \eqref{4}--\eqref{6}, \eqref{eq:state-linfty}, and \eqref{eq:mu-log}, we have
\begin{align}\label{eq:parab-coerc}
	\min\left\{\frac{\mu}{v},\,\frac{\lambda}{v},\,\frac{\nu}{v^2},\,
	\frac{\kappa(\theta)}{v(c_v+4av\theta^3)}\right\}\ge C_N^{-1}.
\end{align}

Let $\varphi$ be any component of $(u-u_+,\mathbf w-\mathbf w_+,\mathbf b-\mathbf b_+,\theta-\theta_+)$. Mollifying $\varphi$ in time on interior subintervals gives smooth approximations $\varphi^\epsilon$ satisfying, by \eqref{9}--\eqref{10},
\begin{align*}
	(\varphi^\epsilon)_t(0,t)=0\qquad\text{or}\qquad (\varphi^\epsilon)_x(0,t)=0.
\end{align*}
Integrating by parts over $\Omega$ and letting $\epsilon\to0$, we obtain, in distributions,
\begin{align}\label{205}
	\frac{1}{2}\frac{\mathrm d}{\mathrm dt}\|\varphi_x\|_{L^2(\Omega)}^2
	=-\int_\Omega \varphi_t \varphi_{xx}\,\mathrm dx.
\end{align}

Applying the Gagliardo--Nirenberg inequality gives
\begin{align}\label{eq:gn-ux}
	\|(u_x,\mathbf w_x,\mathbf b_x,\theta_x)\|_{L^\infty(\Omega)}^2
	\le 2\|(u_x,\mathbf w_x,\mathbf b_x,\theta_x)\|_{L^2(\Omega)}
	\|(u_{xx},\mathbf w_{xx},\mathbf b_{xx},\theta_{xx})\|_{L^2(\Omega)}.
\end{align}
Dividing \eqref{2}$_2$--\eqref{2}$_4$ and \eqref{24} by $1,1,v,c_v+4av\theta^3$, respectively, and using \eqref{eq:state-linfty} and \eqref{eq:mu-log}, we obtain
\begin{align}\label{eq:parab-rhs}
	\left|u_t-\frac{\mu}{v}u_{xx}\right|
	+\left|\mathbf w_t-\frac{\lambda}{v}\mathbf w_{xx}\right|
	+\left|\mathbf b_t-\frac{\nu}{v^2}\mathbf b_{xx}\right|
	&+\left|\theta_t-\frac{\kappa(\theta)}{v(c_v+4av\theta^3)}\theta_{xx}\right|\nonumber\\
	&\le C_N\bigl(1+|(u_x,\mathbf w_x,\mathbf b_x,\theta_x)|\bigr)
	|(v_x,u_x,\mathbf w_x,\mathbf b_x,\theta_x)|.
\end{align}
Testing the divided equations with $-(u_{xx},\mathbf w_{xx},\mathbf b_{xx},\theta_{xx})$, using \eqref{eq:parab-coerc}, \eqref{205}, and \eqref{eq:parab-rhs}, and applying the Cauchy--Schwarz and Young inequalities with \eqref{eq:state-linfty} and \eqref{eq:gn-ux}, we obtain
\begin{align*}
	&\frac{1}{2}\frac{\mathrm d}{\mathrm dt}\|(u_x,\mathbf w_x,\mathbf b_x,\theta_x)\|_{L^2(\Omega)}^2
	+C_N^{-1}\|(u_{xx},\mathbf w_{xx},\mathbf b_{xx},\theta_{xx})\|_{L^2(\Omega)}^2\\
	&\quad\le C_N\bigl(1+\|(u_x,\mathbf w_x,\mathbf b_x,\theta_x)\|_{L^\infty(\Omega)}\bigr)
	\|(v_x,u_x,\mathbf w_x,\mathbf b_x,\theta_x)\|_{L^2(\Omega)}
	\|(u_{xx},\mathbf w_{xx},\mathbf b_{xx},\theta_{xx})\|_{L^2(\Omega)}\\
	&\quad\le\frac{1}{2}C_N^{-1}\|(u_{xx},\mathbf w_{xx},\mathbf b_{xx},\theta_{xx})\|_{L^2(\Omega)}^2+C_N.
\end{align*}
This yields the first bound in \eqref{203}. Integrating it over $I\subset[t_1,T]$ with $|I|\le1$ and using \eqref{eq:state-linfty}, \eqref{eq:gn-ux}, and \eqref{eq:parab-rhs}, we obtain the second bound in \eqref{203}.

We now assume \eqref{eq:comparison-entropy} and let $j\ge0$ be an integer. Applying Jensen's inequality to \eqref{86} together with \eqref{eq:state-range} and \eqref{eq:comparison-entropy} for sufficiently small $h>0$ depending on $N$, we obtain
\begin{align}\label{eq:cell-P}
	&C^{-1}\le\int_j^{j+1}v\,\mathrm dx\le C,\qquad
	C^{-1}\le\int_j^{j+1}\theta\,\mathrm dx\le C,\nonumber\\
	&\int_j^{j+1}\bigl(v(1+\theta^4+|\mathbf b|^2)+u^2\bigr)\,\mathrm dx\le C.
\end{align}
Applying H\"older's and the Cauchy--Schwarz inequalities to \eqref{eq:cell-P}, we get, for all $x',x''\in[j,j+1]$,
\begin{align}\label{eq:u-L2-P}
	\int_j^{j+1}v\theta\,\mathrm dx
	\le\left(\int_j^{j+1}v\,\mathrm dx\right)^{\frac{3}{4}}
	\left(\int_j^{j+1}v\theta^4\,\mathrm dx\right)^{\frac{1}{4}}\le C,\qquad
	\left|\int_{x'}^{x''}u(y,t)\,\mathrm dy\right|
	\le\|u(\cdot,t)\|_{L^2(j,j+1)}\le C.
\end{align}

We choose $k_1>0$ smaller than half the lower bound on $\int_j^{j+1}\theta\,\mathrm dx$ in \eqref{eq:cell-P}. Integrating $\partial_x\bigl(\max\{\theta,k_1\}^2\bigr)$ and $\mathbf b_x$ over $[j,j+1]$ with $(\theta_x,\mathbf b_x)=(l_{\theta,x},l_{\mathbf b,x})+(\theta_P,\mathbf b_P)_x$, and applying the Cauchy--Schwarz inequality together with \eqref{4}, \eqref{140}, \eqref{eq:state-range}, \eqref{eq:cell-P}, and \eqref{eq:u-L2-P}, we obtain
\begin{align}\label{eq:osc-theta-b-P}
	\operatorname{osc}_{[j,j+1]}\max\{\theta,k_1\}^2
	&\le 2\left(\int_{[j,j+1]\cap\{\theta>k_1\}}\frac{v\theta^4}{\kappa(\theta)}\,\mathrm dx\right)^{\frac{1}{2}}J_3^{\frac{1}{2}}
	+2\sup_{[j,j+1]}\theta\int_j^{j+1}|(\theta_P)_x|\,\mathrm dx\nonumber\\
	&\le CJ_3^{\frac{1}{2}}+C_Nh\sup_{[j,j+1]}\theta,\nonumber\\
	\operatorname{osc}_{[j,j+1]}\mathbf b(\cdot,t)
	&\le\left(\int_j^{j+1}\frac{v\theta}{\nu}\,\mathrm dx\right)^{\frac{1}{2}}J_3^{\frac{1}{2}}
	+\int_j^{j+1}|(\mathbf b_P)_x|\,\mathrm dx
	\le CJ_3^{\frac{1}{2}}+C_Nh.
\end{align}
By \eqref{eq:cell-P}, each cell $[j,j+1]$ contains a point with $2k_1\le\theta\le C$ and a point with $|\mathbf b|\le C$. Applying Young's inequality to the last term of the first estimate in \eqref{eq:osc-theta-b-P} for sufficiently small $h>0$ depending on $N$, we obtain
\begin{align}\label{eq:theta-b-P}
	\|\theta(\cdot,t)\|_{L^\infty(\Omega)}^4+\|\mathbf b(\cdot,t)\|_{L^\infty(\Omega)}^2
	\le C\bigl(1+J_3(t)\bigr).
\end{align}
For sufficiently small $d_1>0$ independent of $N,h,T$ and then sufficiently small $h>0$ depending on $N$, if $J_3(t)\le d_1$, then \eqref{eq:cell-P}--\eqref{eq:theta-b-P} yield
\begin{gather}
	C^{-1}\le\theta(x,t)\le C,\qquad x\in\Omega,\nonumber\\
	\operatorname{osc}_{[j,j+1]}\left(\frac{a}{3}\theta^4+\frac{1}{2}|\mathbf b|^2\right)(\cdot,t)
	\le C\sqrt{d_1}+C_Nh.\label{eq:osc-P-small}
\end{gather}

For $(x,t)\in[j,j+1]\times[t_1,T]$, we define $J_4(x,t)$ by
\begin{align*}
	J_4(x,t)=\int_1^{v(x,t)}\frac{\mu(r)}{r}\,\mathrm dr-\int_j^x u(y,t)\,\mathrm dy
\end{align*}
if \eqref{5} holds, and by
\begin{align}\label{eq:I5-temp}
	J_4(x,t)=\mu(1)\log v(x,t)-\int_j^x u(y,t)\,\mathrm dy
\end{align}
if \eqref{6} holds. Integrating \eqref{2}$_2$ over $[j,x]$ and using \eqref{2}$_1$, we obtain, for all $x_1,x_2\in[j,j+1]$: if \eqref{5} holds,
\begin{align}\label{199}
	\partial_t\bigl(J_4(x_1,t)-J_4(x_2,t)\bigr)
	=\left(P+\frac{1}{2}|\mathbf b|^2\right)(x_1,t)
	-\left(P+\frac{1}{2}|\mathbf b|^2\right)(x_2,t),
\end{align}
and if \eqref{6} holds, by \eqref{eq:I5-temp},
\begin{align}\label{eq:I5-temp-dt}
	\partial_t\bigl(J_4(x_1,t)-J_4(x_2,t)\bigr)
	=\left(P+\frac{1}{2}|\mathbf b|^2\right)(x_1,t)
	-\left(P+\frac{1}{2}|\mathbf b|^2\right)(x_2,t)
	+\frac{\mu(1)-\mu(\theta)}{v}\,u_x\Big|_{x_2}^{x_1}.
\end{align}

By \eqref{203}, \eqref{eq:state-linfty}, \eqref{199}, and \eqref{eq:I5-temp-dt}, $t\mapsto\operatorname{osc}_{[j,j+1]}J_4(\cdot,t)$ is absolutely continuous on $[t_1,T]$. For almost every $t\in[t_1,T]$, we have, if \eqref{5} holds,
\begin{align}\label{eq:osc-I5-dt}
	\frac{\mathrm d}{\mathrm dt}\operatorname{osc}_{[j,j+1]}J_4(\cdot,t)
	\le\max\Biggl\{&\left(P+\frac{1}{2}|\mathbf b|^2\right)(x_1,t)
	-\left(P+\frac{1}{2}|\mathbf b|^2\right)(x_2,t):\nonumber\\
	&x_1,x_2\in[j,j+1],\; J_4(x_1,t)-J_4(x_2,t)=\operatorname{osc}_{[j,j+1]}J_4(\cdot,t)\Biggr\},
\end{align}
and if \eqref{6} holds,
\begin{align}\label{eq:osc-I5-dt-6}
	\frac{\mathrm d}{\mathrm dt}\operatorname{osc}_{[j,j+1]}J_4(\cdot,t)
	&\le\max\Biggl\{\left(P+\frac{1}{2}|\mathbf b|^2\right)(x_1,t)
	-\left(P+\frac{1}{2}|\mathbf b|^2\right)(x_2,t):\nonumber\\
	&\qquad\qquad x_1,x_2\in[j,j+1],\; J_4(x_1,t)-J_4(x_2,t)=\operatorname{osc}_{[j,j+1]}J_4(\cdot,t)\Biggr\}\nonumber\\
	&\quad+2\left\|\frac{\bigl(\mu(1)-\mu(\theta)\bigr)u_x}{v}(\cdot,t)\right\|_{L^\infty(\Omega)}.
\end{align}

We choose $x_*,x_1,x_2\in[j,j+1]$ satisfying
\begin{align*}
	v(x_*,t)=\int_j^{j+1}v(y,t)\,\mathrm dy,\qquad
	J_4(x_1,t)-J_4(x_2,t)=\operatorname{osc}_{[j,j+1]}J_4(\cdot,t).
\end{align*}
Since $J_4(x_1,t)\ge J_4(x_*,t)\ge J_4(x_2,t)$, \eqref{eq:u-L2-P} gives, if \eqref{5} holds,
\begin{align*}
	\int_{v(x_1,t)}^{v(x_*,t)}\frac{\mu(r)}{r}\,\mathrm dr
	\le\int_{x_1}^{x_*}u(y,t)\,\mathrm dy\le C,\qquad
	\int_{v(x_*,t)}^{v(x_2,t)}\frac{\mu(r)}{r}\,\mathrm dr
	\le\int_{x_*}^{x_2}u(y,t)\,\mathrm dy\le C,
\end{align*}
and if \eqref{6} holds,
\begin{align*}
	\mu(1)\log\frac{v(x_*,t)}{v(x_1,t)}\le C,\qquad
	\mu(1)\log\frac{v(x_2,t)}{v(x_*,t)}\le C.
\end{align*}
By \eqref{5}, \eqref{eq:cell-P}, and the bounds above, we obtain
\begin{align}\label{eq:vx1-vx2}
	v(x_1,t)\ge C^{-1},\qquad v(x_2,t)\le C.
\end{align}

For any $A_1>1$ with $v(x_1,t)\le A_1v(x_2,t)$, \eqref{eq:u-L2-P} and \eqref{eq:vx1-vx2} yield
\begin{align}\label{200}
	\operatorname{osc}_{[j,j+1]}J_4(\cdot,t)
	\le C+\int_{(A_1C)^{-1}}^{A_1C}\frac{\mu(r)}{r}\,\mathrm dr
\end{align}
if \eqref{5} holds, and
\begin{align}\label{eq:osc-thresh-6}
	\operatorname{osc}_{[j,j+1]}J_4(\cdot,t)
	\le C+\mu(1)\log A_1
\end{align}
if \eqref{6} holds.

By \eqref{eq:osc-P-small}, we choose $A_1>1$ independent of $N,h,T$ such that
\begin{align}\label{eq:A1-theta}
	2\theta(x,t)\le A_1\theta(y,t),\qquad x,y\in\Omega,\; J_3(t)\le d_1.
\end{align}
If \eqref{200} fails in case \eqref{5}, or \eqref{eq:osc-thresh-6} fails in case \eqref{6}, then $v(x_1,t)>A_1v(x_2,t)$, and for $J_3(t)\le d_1$, \eqref{eq:osc-P-small}, \eqref{eq:vx1-vx2}, and \eqref{eq:A1-theta} yield
\begin{align}\label{201}
	R\left(\frac{\theta(x_1,t)}{v(x_1,t)}-\frac{\theta(x_2,t)}{v(x_2,t)}\right)
	\le-\frac{R\theta(x_2,t)}{2v(x_2,t)}\le-C^{-1}.
\end{align}
Under the same condition, choosing $d_1>0$ and then $h>0$ sufficiently small and combining \eqref{3}, \eqref{eq:osc-P-small}, and \eqref{201}, we obtain a constant $\gamma>0$ independent of $N,h,T$ such that
\begin{align}\label{eq:P-press-small}
	\left(P+\frac{1}{2}|\mathbf b|^2\right)(x_1,t)-\left(P+\frac{1}{2}|\mathbf b|^2\right)(x_2,t)
	\le-C^{-1}+C\sqrt{d_1}+C_Nh
	\le-2\gamma.
\end{align}
For $J_3(t)>d_1$, combining \eqref{3}, \eqref{eq:theta-b-P}, and \eqref{eq:vx1-vx2} and applying Young's inequality gives
\begin{align}\label{eq:P-press-large}
	\left(P+\frac{1}{2}|\mathbf b|^2\right)(x_1,t)-\left(P+\frac{1}{2}|\mathbf b|^2\right)(x_2,t)
	&\le C\bigl(\|\theta(\cdot,t)\|_{L^\infty(\Omega)}
	+\|\theta(\cdot,t)\|_{L^\infty(\Omega)}^4+\|\mathbf b(\cdot,t)\|_{L^\infty(\Omega)}^2\bigr)\nonumber\\
	&\le C\bigl(1+J_3(t)\bigr),
\end{align}
while \eqref{eq:comparison-entropy} yields, for every interval $I\subset[t_1,T]$,
\begin{align}\label{eq:I3-large-int}
	\bigl|\{\tau\in I:\,J_3(\tau)>d_1\}\bigr|\le d_1^{-1}C_0,\qquad
	\int_{\{\tau\in I:\,J_3(\tau)>d_1\}}\bigl(1+J_3(\tau)\bigr)\,\mathrm d\tau
	\le(1+d_1^{-1})C_0.
\end{align}

In case \eqref{5}, let $I=[r,t]\subset[t_1,T]$ be an interval on which \eqref{200} fails, with $r=t_1$ or equality in \eqref{200} at $r$. Integrating \eqref{eq:osc-I5-dt} over $I$ and using \eqref{eq:u-L2-P} and \eqref{eq:P-press-small}--\eqref{eq:I3-large-int}, we get
\begin{align}\label{eq:osc-J4-5}
	\operatorname{osc}_{[j,j+1]}J_4(\cdot,t)
	\le\operatorname{osc}_{[j,j+1]}J_4(\cdot,r)
	+C\int_{\{\tau\in I:\,J_3(\tau)>d_1\}}\bigl(1+J_3(\tau)\bigr)\,\mathrm d\tau\le C.
\end{align}

In case \eqref{6}, we choose $\delta_0>0$ depending on $N$ such that $\delta_0\max_{N^{-1}\le r\le C_N}|\log r|\le\log 2$. By \eqref{eq:mu-log}, we obtain
\begin{align}\label{eq:mu-close}
	\frac{1}{2}\mu(1)\le\mu(\theta)\le 2\mu(1),\qquad
	|\mu(\theta)-\mu(1)|\le C_N\delta_0.
\end{align}
For any $I=[r,t]\subset[t_1,T]$, applying the Cauchy--Schwarz inequality on each subinterval with \eqref{eq:state-range}, \eqref{203}, and \eqref{eq:mu-close}, we obtain
\begin{align}\label{eq:visc-err}
	\int_I\left\|\frac{\bigl(\mu(1)-\mu(\theta)\bigr)u_x}{v}\right\|_{L^\infty(\Omega)}\,\mathrm d\tau
	&\le C_N\delta_0\sum_{k=0}^{\lfloor t-r\rfloor}\left(\int_{r+k}^{\min\{r+k+1,t\}}\|u_x\|_{L^\infty(\Omega)}^2\,\mathrm d\tau\right)^{\frac{1}{2}}\nonumber\\
	&\le C_N\delta_0(1+|I|).
\end{align}

Let $I=[r,t]\subset[t_1,T]$ be an interval on which \eqref{eq:osc-thresh-6} fails, with $r=t_1$ or equality in \eqref{eq:osc-thresh-6} at $r$. Integrating \eqref{eq:osc-I5-dt-6} over $I$ with \eqref{eq:P-press-small}--\eqref{eq:I3-large-int} and \eqref{eq:visc-err}, we obtain, for $2C_N\delta_0\le\min\{1,\gamma\}$,
\begin{align}\label{eq:osc-J4-6}
	\operatorname{osc}_{[j,j+1]}J_4(\cdot,t)-\operatorname{osc}_{[j,j+1]}J_4(\cdot,r)
	&\le-2\gamma\bigl|\{\tau\in I:\,J_3(\tau)\le d_1\}\bigr|+C+2C_N\delta_0(1+|I|)\nonumber\\
	&\le-2\gamma|I|+2\gamma d_1^{-1}C_0+C+2C_N\delta_0(1+|I|)\nonumber\\
	&\le-\gamma|I|+C+1.
\end{align}
Combining \eqref{5}, \eqref{eq:cell-P}, \eqref{eq:u-L2-P}, \eqref{eq:osc-J4-5}, and \eqref{eq:osc-J4-6}, we deduce that
\begin{align}\label{eq:v-bound-P}
	\operatorname{osc}_{[j,j+1]}\log v(\cdot,t)\le C,\qquad
	C^{-1}\le v(x,t)\le C,\qquad (x,t)\in\Omega\times[t_1,T].
\end{align}

To derive the lower bound on $\theta$, we drop the nonnegative transverse dissipation terms in \eqref{24}, complete the square in $u_x$, and use \eqref{5} or \eqref{eq:mu-close} together with \eqref{eq:v-bound-P} to obtain, on $\{\theta\le1\}$,
\begin{align}\label{202}
	(c_v+4av\theta^3)\theta_t-\left(\frac{\kappa(\theta)\theta_x}{v}\right)_x
	&\ge\frac{\mu}{v}u_x^2-\left(\frac{R\theta}{v}+\frac{4a}{3}\theta^4\right)u_x\nonumber\\
	&\ge-\frac{v}{4\mu}\left(\frac{R\theta}{v}+\frac{4a}{3}\theta^4\right)^2
	\ge-C(c_v+4av\theta^3)\theta^2.
\end{align}
For any $t\in[t_1,T]$, \eqref{eq:I3-large-int} supplies $t_0\in[t_1,t]$ satisfying
\begin{align*}
	\max\left\{t_1,\,t-1-\frac{C_0}{d_1}\right\}\le t_0\le t,\qquad
	t_0=t_1\quad\text{or}\quad J_3(t_0)\le d_1.
\end{align*}
By \eqref{eq:osc-P-small} and the lower bound on $\theta$ at $t=t_1$, there exists a constant $k_2>0$ independent of $N,h,T,t$ such that
\begin{align*}
	0<k_2\le\min\Bigl\{1,\,\theta_+,\,\inf_{x\in\Omega}\theta(x,t_0)\Bigr\}.
\end{align*}
Since $\tau\mapsto\bigl(k_2^{-1}+C(\tau-t_0)\bigr)^{-1}$ is independent of $x$, satisfies $\frac{\mathrm d}{\mathrm d\tau}\bigl(k_2^{-1}+C(\tau-t_0)\bigr)^{-1}=-C\bigl(k_2^{-1}+C(\tau-t_0)\bigr)^{-2}$, and lies in $(0,\min\{1,\theta_+\}]$ for $\tau\ge t_0$, applying the comparison principle to \eqref{202} on $\Omega\times[t_0,t]$ with \eqref{9}--\eqref{10} yields
\begin{align*}
	\theta(x,t)\ge\frac{1}{k_2^{-1}+C(t-t_0)}
	\ge\frac{1}{k_2^{-1}+C(1+C_0/d_1)},
\end{align*}
which, together with \eqref{eq:v-bound-P}, establishes \eqref{206} and completes the proof.
\end{proof}

Using \eqref{206} from Lemma~\ref{lem:pointwise}, we next derive uniform dissipation and higher-order estimates. Shifting $t_1$ to $0$, we fix a constant $k_0>\max\{4,2\theta_+\}$ so that \eqref{eq:state-range} gives, for sufficiently small $C_Nh$,
\begin{align*}
	k_0>\max\bigl\{4,\,2\|\theta_P\|_{L^\infty(\Omega\times[0,T])}\bigr\}.
\end{align*}

\begin{lemma}\label{lem:low-order}
Under the hypotheses of Lemma~\ref{lem:pointwise} for \eqref{206}, there exists a constant $C>0$, with the same dependence as in \eqref{206}, such that for every interval $I\subset[0,T]$ with $|I|\le1$, we have
\begin{align}\label{210}
	\int_I\left(\int_\Omega\frac{\kappa(\theta)\theta_x^2}{v\theta^2}\,\mathrm dx
	+\|(u_x,\mathbf w_x,\mathbf b_x)\|_{L^2(\Omega)}^2
	+\bigl(1+\|\theta\|_{L^\infty(\Omega)}^2\bigr)^2\right)\mathrm d\tau\le C.
\end{align}
\end{lemma}

\begin{proof}
Splitting $(u_x,\mathbf w_x,\mathbf b_x,\theta_x)$ into $(u,\mathbf w,\mathbf b,\theta)_{P,x}$ and $l_x$ and applying Young's inequality with \eqref{140}, \eqref{eq:state-range}, \eqref{eq:comparison-entropy}, \eqref{206}, and $|I|\le1$, we obtain, for sufficiently small $h>0$ depending on $N$,
\begin{align}\label{208}
	\int_I\!\int_\Omega\left(\frac{\kappa(\theta)\theta_x^2}{v\theta^2}
	+\frac{\mu u_x^2+\lambda|\mathbf w_x|^2+\nu|\mathbf b_x|^2}{v\theta}\right)\mathrm dx\,\mathrm d\tau
	&\le 2\int_I J_3(\tau)\,\mathrm d\tau+C_N\int_I\|P_x\|_{L^2(\Omega)}^2\,\mathrm d\tau\nonumber\\
	&\le C+C_Nh^2\le C.
\end{align}

Multiplying \eqref{24} by $(k_0^{-1}-\theta^{-1})_+$, integrating by parts over $\Omega$ with \eqref{9}--\eqref{10}, and using \eqref{2}$_1$, we obtain
\begin{align}\label{eq:heat-k0}
	&\frac{\mathrm d}{\mathrm dt}\int_\Omega\!\int_{k_0}^{\theta}(c_v+4avy^3)(k_0^{-1}-y^{-1})_+\,\mathrm dy\,\mathrm dx
	+\int_{\{\theta>k_0\}}\frac{\kappa(\theta)\theta_x^2}{v\theta^2}\,\mathrm dx\nonumber\\
	&\quad=\int_\Omega(k_0^{-1}-\theta^{-1})_+\frac{\mu u_x^2+\lambda|\mathbf w_x|^2+\nu|\mathbf b_x|^2}{v}\,\mathrm dx
	+\int_{\{\theta>k_0\}}\left[\frac{R}{v}\left(1-\frac{\theta}{k_0}\right)
	+\frac{a}{3}\left(k_0^3-\frac{\theta^4}{k_0}\right)\right]u_x\,\mathrm dx.
\end{align}

Using \eqref{4}, \eqref{9}--\eqref{10}, \eqref{86}, \eqref{eq:comparison-entropy}, \eqref{206}, and $k_0>2\|\theta_P\|_{L^\infty(\Omega\times[0,T])}$, and applying the Cauchy--Schwarz inequality after integrating $\partial_x\bigl((\theta^2-k_0^2)_+\bigr)$ over $[x,\infty)$, we obtain
\begin{gather}
	\int_{\{\theta>k_0\}}(1+\theta^4)\,\mathrm dx
	+\|(v,u,\mathbf b,\mathbf w)-(v,u,\mathbf b,\mathbf w)_P\|_{L^2(\Omega)}^2\le C,\nonumber\\
	\|(\theta-k_0)_+\|_{L^\infty(\Omega)}^2\le\|(\theta^2-k_0^2)_+\|_{L^\infty(\Omega)}
	\le 2\left(\int_\Omega\frac{\kappa(\theta)\theta_x^2}{v\theta^2}\,\mathrm dx\right)^{\frac{1}{2}}
	\left(\int_{\{\theta>k_0\}}\frac{v\theta^4}{\kappa(\theta)}\,\mathrm dx\right)^{\frac{1}{2}}
	\le C\left(\int_\Omega\frac{\kappa(\theta)\theta_x^2}{v\theta^2}\,\mathrm dx\right)^{\frac{1}{2}}.\label{209}
\end{gather}

By \eqref{206} and \eqref{209}, the time-derivative integral in \eqref{eq:heat-k0} satisfies
\begin{align}\label{eq:heat-en-bdd}
	0\le\int_\Omega\!\int_{k_0}^{\theta}(c_v+4avy^3)(k_0^{-1}-y^{-1})_+\,\mathrm dy\,\mathrm dx
	\le C\int_{\{\theta>k_0\}}(1+\theta^4)\,\mathrm dx\le C,
\end{align}
and we have
\begin{align}\label{eq:heat-ux-coeff}
	\int_{\{\theta>k_0\}}\left|\frac{R}{v}\left(1-\frac{\theta}{k_0}\right)
	+\frac{a}{3}\left(k_0^3-\frac{\theta^4}{k_0}\right)\right|^2\mathrm dx
	&\le C\bigl(1+\|(\theta-k_0)_+\|_{L^\infty(\Omega)}^4\bigr)\int_{\{\theta>k_0\}}(1+\theta^4)\,\mathrm dx\nonumber\\
	&\le C\left(1+\int_\Omega\frac{\kappa(\theta)\theta_x^2}{v\theta^2}\,\mathrm dx\right).
\end{align}

By \eqref{4}--\eqref{6}, \eqref{206}, and \eqref{eq:mu-close}, we have
\begin{align}\label{eq:k0-lower}
	C^{-1}\le\mu\le C,\qquad \kappa(\theta)\ge C^{-1},\qquad
	k_0\bigl((k_0^{-1}-\theta^{-1})_++\theta^{-1}\bigr)\ge1.
\end{align}
Integrating \eqref{eq:heat-k0} over $I$, adding \eqref{208}, and applying the Cauchy--Schwarz and Young inequalities together with \eqref{eq:heat-en-bdd}--\eqref{eq:k0-lower} and $|I|\le1$, we get
\begin{align*}
	\int_I\|(u_x,\mathbf w_x,\mathbf b_x)\|_{L^2(\Omega)}^2\,\mathrm d\tau
	&\le C+C\int_I\!\int_\Omega\frac{\kappa(\theta)\theta_x^2}{v\theta^2}\,\mathrm dx\,\mathrm d\tau
	+C\int_I\left(1+\int_\Omega\frac{\kappa(\theta)\theta_x^2}{v\theta^2}\,\mathrm dx\right)^{\frac{1}{2}}\|u_x\|_{L^2(\Omega)}\,\mathrm d\tau\\
	&\le C+\frac{1}{2}\int_I\|(u_x,\mathbf w_x,\mathbf b_x)\|_{L^2(\Omega)}^2\,\mathrm d\tau,
\end{align*}
which gives $\int_I\|(u_x,\mathbf w_x,\mathbf b_x)\|_{L^2(\Omega)}^2\,\mathrm d\tau\le C$. Moreover, \eqref{209} yields
\begin{align*}
	\bigl(1+\|\theta\|_{L^\infty(\Omega)}^2\bigr)^2\le C\left(1+\int_\Omega\frac{\kappa(\theta)\theta_x^2}{v\theta^2}\,\mathrm dx\right),
\end{align*}
which, together with \eqref{208} and $\int_I\|(u_x,\mathbf w_x,\mathbf b_x)\|_{L^2(\Omega)}^2\,\mathrm d\tau\le C$, establishes \eqref{210} and completes the proof.
\end{proof}

Using \eqref{206} and \eqref{210} from Lemmas~\ref{lem:pointwise} and \ref{lem:low-order}, we next establish uniform $L^2(\Omega)$ gradient bounds on $(v,u,\mathbf w,\mathbf b)$ together with higher-order dissipation estimates on unit time intervals.

\begin{lemma}\label{lem:gradients}
Under the hypotheses of Lemma~\ref{lem:low-order}, let $h>0$ and, in \eqref{6}, $\delta_0>0$ be sufficiently small depending on $N$. If there exists a constant $C_1>0$ independent of $N,h,T$ such that
\begin{gather*}
	\bigl\|(v,u,\mathbf w,\mathbf b,\theta)(\cdot,0)-(v,u,\mathbf w,\mathbf b,\theta)_P(\cdot,0)\bigr\|_{H^1(\Omega)}\le C_1,\\
	\sup_{0\le t\le T}\|(u-u_-+\sigma(v-v_-))_P(\cdot,t)\|_{L^2(\Omega)}\le C_1,
\end{gather*}
then there exists a constant $C>0$ independent of $N,h,T$ such that
\begin{align}\label{207}
	&\sup_{0\le t\le T}\|(v_x,u_x,\mathbf w_x,\mathbf b_x)(\cdot,t)\|_{L^2(\Omega)}^2
	+\sup_{\substack{I\subset[0,T]\\ |I|\le1}}\int_I\Bigg(
	\left\|\partial_x\left(\frac{\mu u_x}{v},\frac{\lambda\mathbf w_x}{v},
	\frac{\nu\mathbf b_x}{v}\right)\right\|_{L^2(\Omega)}^2\nonumber\\
	&\qquad\qquad
	+\int_\Omega\frac{\kappa(\theta)(\theta-k_0)_+^6\theta_x^2}{v}\,\mathrm dx
	+\|(u_x,\mathbf w_x,\mathbf b_x)\|_{L^\infty(\Omega)}^2\Bigg)\,\mathrm d\tau\le C,
\end{align}
where $C$ depends only on $C_1$ and the quantities in \eqref{206}.
\end{lemma}

\begin{proof}
We set $l_0=u-u_-+\sigma(v-v_-)$. If \eqref{5} holds, we define
\begin{align}\label{211}
	\psi=\frac{\mu(v)v_x}{v}-l_0,
\end{align}
and if \eqref{6} holds, we define
\begin{align}\label{eq:psi-6}
	\psi=\frac{v_x}{v}-\frac{l_0}{\mu(\theta)}.
\end{align}
By \eqref{2}$_1$--\eqref{2}$_2$, if \eqref{5} holds, we have
\begin{align}\label{212}
	\psi_t=\left(P+\frac{1}{2}|\mathbf b|^2\right)_x-\sigma u_x,
\end{align}
and if \eqref{6} holds, we have
\begin{align}\label{eq:psi-t-6}
	\psi_t=\frac{1}{\mu(\theta)}\left[\left(P+\frac{1}{2}|\mathbf b|^2\right)_x-\sigma u_x\right]
	-\frac{\mu'(\theta)\theta_x u_x}{\mu(\theta)v}
	+\frac{l_0\mu'(\theta)\theta_t}{\mu(\theta)^2}.
\end{align}

From \eqref{3}, we obtain
\begin{align}\label{eq:press-x}
	\left(P+\frac{1}{2}|\mathbf b|^2\right)_x
	=-\frac{R\theta}{v^2}v_x+\left(\frac{R}{v}+\frac{4a}{3}\theta^3\right)\theta_x
	+\mathbf b\cdot\mathbf b_x.
\end{align}
Substituting \eqref{211} into the first term of \eqref{eq:press-x} after multiplying \eqref{212} by $\psi$ and integrating over $\Omega$, if \eqref{5} holds, we obtain
\begin{align*}
	-\int_\Omega\frac{R\theta}{v\mu(v)}(\psi+l_0)\psi\,\mathrm dx,
\end{align*}
and substituting \eqref{eq:psi-6} into \eqref{eq:psi-t-6} in the same way, if \eqref{6} holds, we obtain
\begin{align*}
	-\int_\Omega\frac{R\theta}{v\mu(\theta)}\left(\psi+\frac{l_0}{\mu(\theta)}\right)\psi\,\mathrm dx.
\end{align*}
By \eqref{5}--\eqref{6}, \eqref{206}, and \eqref{eq:mu-close}, there exists a constant $\alpha_v>0$ such that $\frac{R\theta}{v\mu}\ge2\alpha_v$. Moreover, combining \eqref{206}, \eqref{209}, \eqref{211}, and \eqref{eq:psi-6} with $\sup_{0\le t\le T}\|(l_0)_P(\cdot,t)\|_{L^2(\Omega)}\le C_1$ yields
\begin{align}\label{eq:l0-vx}
	\|l_0\|_{L^2(\Omega)}\le\|l_0-(l_0)_P\|_{L^2(\Omega)}+\|(l_0)_P\|_{L^2(\Omega)}\le C,\qquad
	\|v_x\|_{L^2(\Omega)}^2\le C\bigl(1+\|\psi\|_{L^2(\Omega)}^2\bigr).
\end{align}

Splitting $\Omega$ into $\{\theta\le2k_0\}$ and $\{\theta>2k_0\}$, where $\theta\le2(\theta-k_0)_+$, and using \eqref{4} and \eqref{206}, we deduce that
\begin{align}\label{eq:theta-x-I67}
	\int_\Omega\left(\frac{R}{v}+\frac{4a}{3}\theta^3\right)^2\theta_x^2\,\mathrm dx
	\le C\int_\Omega\frac{\kappa(\theta)\theta_x^2}{v\theta^2}\,\mathrm dx
	+C\int_\Omega\frac{\kappa(\theta)(\theta-k_0)_+^6\theta_x^2}{v}\,\mathrm dx.
\end{align}
Applying the Gagliardo--Nirenberg inequality together with \eqref{eq:state-range} and \eqref{209}, we get
\begin{align}\label{eq:b-linfty-g}
	\|\mathbf b\|_{L^\infty(\Omega)}
	\le\|\mathbf b_P\|_{L^\infty(\Omega)}
	+\bigl(2\|\mathbf b-\mathbf b_P\|_{L^2(\Omega)}\|(\mathbf b-\mathbf b_P)_x\|_{L^2(\Omega)}\bigr)^{\frac{1}{2}}
	\le C\bigl(1+\|(u_x,\mathbf w_x,\mathbf b_x)\|_{L^2(\Omega)}^{\frac{1}{2}}\bigr).
\end{align}

Multiplying \eqref{212} or \eqref{eq:psi-t-6} by $\psi$, integrating over $\Omega$, and applying the Cauchy--Schwarz and Young inequalities together with \eqref{206}, \eqref{eq:mu-close}, and \eqref{eq:press-x}--\eqref{eq:b-linfty-g}, we obtain, with $\delta_0=0$ in \eqref{5},
\begin{align}\label{213}
	\frac{1}{2}\frac{\mathrm d}{\mathrm dt}\|\psi\|_{L^2(\Omega)}^2
	+\frac{\alpha_v}{2}\|\psi\|_{L^2(\Omega)}^2
	&\le C\int_\Omega\frac{\kappa(\theta)\theta_x^2}{v\theta^2}\,\mathrm dx
	+C\int_\Omega\frac{\kappa(\theta)(\theta-k_0)_+^6\theta_x^2}{v}\,\mathrm dx\nonumber\\
	&\quad+C\left(1+\int_\Omega\frac{\kappa(\theta)\theta_x^2}{v\theta^2}\,\mathrm dx+\|(u_x,\mathbf w_x,\mathbf b_x)\|_{L^2(\Omega)}^2\right)
	\bigl(1+\|(u_x,\mathbf w_x,\mathbf b_x)\|_{L^2(\Omega)}^2\bigr)\nonumber\\
	&\quad+C\delta_0\|\psi\|_{L^2(\Omega)}
	\bigl(\|\theta_x\|_{L^2(\Omega)}\|u_x\|_{L^\infty(\Omega)}
	+\|l_0\|_{L^\infty(\Omega)}\|\theta_t\|_{L^2(\Omega)}\bigr).
\end{align}
By \eqref{2}$_1$ and \eqref{2}$_4$, we have
\begin{align*}
	\mathbf b_t=\frac{1}{v}\left[\mathbf w_x+\left(\frac{\nu\mathbf b_x}{v}\right)_x-u_x\mathbf b\right].
\end{align*}
Multiplying \eqref{2}$_2$, \eqref{2}$_3$, and the above equation by $-\bigl(\frac{\mu u_x}{v}\bigr)_x$, $-\bigl(\frac{\lambda\mathbf w_x}{v}\bigr)_x$, and $-\bigl(\frac{\nu\mathbf b_x}{v}\bigr)_x$, respectively, integrating by parts over $\Omega$ with \eqref{9}--\eqref{10}, and summing the three identities, we obtain
\begin{align}\label{215}
	&\frac{1}{2}\frac{\mathrm d}{\mathrm dt}\int_\Omega
	\frac{\mu u_x^2+\lambda|\mathbf w_x|^2+\nu|\mathbf b_x|^2}{v}\,\mathrm dx
	+\left\|\left(\frac{\mu u_x}{v}\right)_x\right\|_{L^2(\Omega)}^2
	+\left\|\left(\frac{\lambda\mathbf w_x}{v}\right)_x\right\|_{L^2(\Omega)}^2
	+\int_\Omega\frac{1}{v}\left|\left(\frac{\nu\mathbf b_x}{v}\right)_x\right|^2\mathrm dx\nonumber\\
	&\quad=\int_\Omega\left(\frac{\mu u_x}{v}\right)_x\left(P+\frac{1}{2}|\mathbf b|^2\right)_x\mathrm dx
	-\int_\Omega\left(\frac{\lambda\mathbf w_x}{v}\right)_x\cdot\mathbf b_x\,\mathrm dx
	+\int_\Omega\frac{1}{v}\left(\frac{\nu\mathbf b_x}{v}\right)_x\cdot(u_x\mathbf b-\mathbf w_x)\,\mathrm dx\nonumber\\
	&\qquad+\frac{1}{2}\int_\Omega\left(\frac{\mu}{v}\right)_tu_x^2\,\mathrm dx
	-\frac{1}{2}\int_\Omega\frac{u_x(\lambda|\mathbf w_x|^2+\nu|\mathbf b_x|^2)}{v^2}\,\mathrm dx.
\end{align}
By \eqref{206} and \eqref{eq:mu-close}, we note that
\begin{align*}
	C^{-1}\|(u_x,\mathbf w_x,\mathbf b_x)\|_{L^2(\Omega)}^2
	\le\frac{1}{2}\int_\Omega\frac{\mu u_x^2+\lambda|\mathbf w_x|^2+\nu|\mathbf b_x|^2}{v}\,\mathrm dx
	\le C\|(u_x,\mathbf w_x,\mathbf b_x)\|_{L^2(\Omega)}^2.
\end{align*}

To justify the integration by parts in \eqref{215}, we note from \eqref{9}--\eqref{10} that $u_t(0,t)=0$, $\mathbf w_t(0,t)=\mathbf0$, and
\begin{align*}
	\mathbf b_x(0,t)=\mathbf0\qquad\text{or}\qquad\mathbf b_t(0,t)=\mathbf0,
\end{align*}
so the boundary terms at $x=0$ vanish under time mollification. On any bounded interior interval $J\subset(0,T)$, for any component $\tilde\varphi$ of $(u_x,\mathbf w_x,\mathbf b_x,\theta_x)$ with time mollification $\tilde\varphi^\epsilon$, applying the Gagliardo--Nirenberg inequality with \eqref{203} and \eqref{eq:state-linfty} yields
\begin{align*}
	\int_J\|\tilde\varphi\|_{L^6(\Omega)}^6\,\mathrm d\tau
	\le 4\|\tilde\varphi\|_{L^\infty(J;L^2(\Omega))}^4\int_J\|\tilde\varphi_x\|_{L^2(\Omega)}^2\,\mathrm d\tau\le C_N.
\end{align*}
Applying H\"older's inequality, we obtain, as $\epsilon\to0$,
\begin{align*}
	\|\tilde\varphi^\epsilon-\tilde\varphi\|_{L^4(J\times\Omega)}
	&\le\|\tilde\varphi^\epsilon-\tilde\varphi\|_{L^2(J\times\Omega)}^{\frac{1}{4}}\|\tilde\varphi^\epsilon-\tilde\varphi\|_{L^6(J\times\Omega)}^{\frac{3}{4}}\to0,\\
	\bigl\|(\mu/v)_t\bigl((\tilde\varphi^\epsilon)^2-\tilde\varphi^2\bigr)\bigr\|_{L^1(J\times\Omega)}
	&\le\|(\mu/v)_t\|_{L^2(J\times\Omega)}\|\tilde\varphi^\epsilon-\tilde\varphi\|_{L^4(J\times\Omega)}\|\tilde\varphi^\epsilon+\tilde\varphi\|_{L^4(J\times\Omega)}\to0,
\end{align*}
and the remaining products in \eqref{215} converge in $L^1(J\times\Omega)$ by the same bounds.

Applying the Gagliardo--Nirenberg inequality to $\frac{\mu u_x}{v}$, $\frac{\lambda\mathbf w_x}{v}$, and $\frac{\nu\mathbf b_x}{v}$ together with \eqref{206} and \eqref{eq:mu-close}, we obtain
\begin{align}\label{217}
	\|(u_x,\mathbf w_x,\mathbf b_x)\|_{L^\infty(\Omega)}
	&\le C\left\|\left(\frac{\mu u_x}{v},\frac{\lambda\mathbf w_x}{v},\frac{\nu\mathbf b_x}{v}\right)\right\|_{L^2(\Omega)}^{\frac{1}{2}}
	\left\|\partial_x\left(\frac{\mu u_x}{v},\frac{\lambda\mathbf w_x}{v},\frac{\nu\mathbf b_x}{v}\right)\right\|_{L^2(\Omega)}^{\frac{1}{2}}\nonumber\\
	&\le C\|(u_x,\mathbf w_x,\mathbf b_x)\|_{L^2(\Omega)}^{\frac{1}{2}}
	\left\|\partial_x\left(\frac{\mu u_x}{v},\frac{\lambda\mathbf w_x}{v},\frac{\nu\mathbf b_x}{v}\right)\right\|_{L^2(\Omega)}^{\frac{1}{2}}.
\end{align}
Applying the Cauchy--Schwarz and Young inequalities with \eqref{206}, \eqref{eq:press-x}--\eqref{eq:b-linfty-g}, and \eqref{217}, we get, for every $\epsilon>0$,
\begin{align}\label{eq:flux-rhs}
	&\left|\int_\Omega\left(\frac{\mu u_x}{v}\right)_x\left(P+\frac{1}{2}|\mathbf b|^2\right)_x\mathrm dx\right|\nonumber\\
	&\quad\le\epsilon\left\|\partial_x\left(\frac{\mu u_x}{v},\frac{\lambda\mathbf w_x}{v},\frac{\nu\mathbf b_x}{v}\right)\right\|_{L^2(\Omega)}^2
	+C_\epsilon\|\theta\|_{L^\infty(\Omega)}^2\bigl(1+\|\psi\|_{L^2(\Omega)}^2\bigr)\nonumber\\
	&\qquad+C_\epsilon\left(\int_\Omega\frac{\kappa(\theta)\theta_x^2}{v\theta^2}\,\mathrm dx
	+\int_\Omega\frac{\kappa(\theta)(\theta-k_0)_+^6\theta_x^2}{v}\,\mathrm dx
	+\bigl(1+\|(u_x,\mathbf w_x,\mathbf b_x)\|_{L^2(\Omega)}^2\bigr)\|(u_x,\mathbf w_x,\mathbf b_x)\|_{L^2(\Omega)}^2\right),\nonumber\\
	&\left|\int_\Omega\left(\frac{\lambda\mathbf w_x}{v}\right)_x\cdot\mathbf b_x\,\mathrm dx\right|
	+\left|\int_\Omega\frac{1}{v}\left(\frac{\nu\mathbf b_x}{v}\right)_x\cdot(u_x\mathbf b-\mathbf w_x)\,\mathrm dx\right|\nonumber\\
	&\quad\le\epsilon\left\|\partial_x\left(\frac{\mu u_x}{v},\frac{\lambda\mathbf w_x}{v},\frac{\nu\mathbf b_x}{v}\right)\right\|_{L^2(\Omega)}^2
	+C_\epsilon\bigl(1+\|(u_x,\mathbf w_x,\mathbf b_x)\|_{L^2(\Omega)}^2\bigr)\|(u_x,\mathbf w_x,\mathbf b_x)\|_{L^2(\Omega)}^2.
\end{align}
Moreover, using \eqref{2}$_1$ and \eqref{217} and applying Young's inequality gives, for every $\epsilon>0$,
\begin{align}\label{eq:cubic-flux}
	C\|u_x\|_{L^\infty(\Omega)}\|(u_x,\mathbf w_x,\mathbf b_x)\|_{L^2(\Omega)}^2
	&\le C\|(u_x,\mathbf w_x,\mathbf b_x)\|_{L^2(\Omega)}^{\frac{5}{2}}
	\left\|\partial_x\left(\frac{\mu u_x}{v},\frac{\lambda\mathbf w_x}{v},\frac{\nu\mathbf b_x}{v}\right)\right\|_{L^2(\Omega)}^{\frac{1}{2}}\nonumber\\
	&\le\epsilon\left\|\partial_x\left(\frac{\mu u_x}{v},\frac{\lambda\mathbf w_x}{v},\frac{\nu\mathbf b_x}{v}\right)\right\|_{L^2(\Omega)}^2
	+C_\epsilon\|(u_x,\mathbf w_x,\mathbf b_x)\|_{L^2(\Omega)}^{\frac{10}{3}}.
\end{align}

In case \eqref{6}, \eqref{206} and \eqref{eq:mu-close} yield $|\mu'(\theta)|\le C\delta_0$. Applying the Cauchy--Schwarz inequality with \eqref{203} and \eqref{eq:state-linfty}, we obtain, for every interval $I\subset[0,T]$ with $|I|\le1$ and sufficiently small $\delta_0>0$ depending on $N$,
\begin{align}\label{214}
	&\int_I C\delta_0\Bigl[\|\psi\|_{L^2(\Omega)}\bigl(\|\theta_x\|_{L^2(\Omega)}\|u_x\|_{L^\infty(\Omega)}
	+\|l_0\|_{L^\infty(\Omega)}\|\theta_t\|_{L^2(\Omega)}\bigr)\nonumber\\
	&\qquad\qquad+\|\theta_t\|_{L^2(\Omega)}\|u_x\|_{L^2(\Omega)}\|u_x\|_{L^\infty(\Omega)}\Bigr]\,\mathrm d\tau
	\le C_N\delta_0\le 1.
\end{align}
Substituting \eqref{eq:flux-rhs}--\eqref{eq:cubic-flux} into \eqref{215} and choosing $\epsilon>0$ sufficiently small, we obtain a constant $\alpha_F>0$ such that, with $\delta_0=0$ in \eqref{5},
\begin{align}\label{218}
	&\frac{1}{2}\frac{\mathrm d}{\mathrm dt}\int_\Omega
	\frac{\mu u_x^2+\lambda|\mathbf w_x|^2+\nu|\mathbf b_x|^2}{v}\,\mathrm dx
	+\alpha_F\left\|\partial_x\left(\frac{\mu u_x}{v},\frac{\lambda\mathbf w_x}{v},\frac{\nu\mathbf b_x}{v}\right)\right\|_{L^2(\Omega)}^2\nonumber\\
	&\quad\le C\bigl(1+\|\theta\|_{L^\infty(\Omega)}^2\bigr)\|\psi\|_{L^2(\Omega)}^2
	+C\int_\Omega\frac{\kappa(\theta)(\theta-k_0)_+^6\theta_x^2}{v}\,\mathrm dx\nonumber\\
	&\qquad+C\left(1+\int_\Omega\frac{\kappa(\theta)\theta_x^2}{v\theta^2}\,\mathrm dx
	+\|(u_x,\mathbf w_x,\mathbf b_x)\|_{L^2(\Omega)}^2\right)
	\bigl(1+\|(u_x,\mathbf w_x,\mathbf b_x)\|_{L^2(\Omega)}^2\bigr)\nonumber\\
	&\qquad+C\delta_0\Bigl[\|\psi\|_{L^2(\Omega)}\bigl(\|\theta_x\|_{L^2(\Omega)}\|u_x\|_{L^\infty(\Omega)}
	+\|l_0\|_{L^\infty(\Omega)}\|\theta_t\|_{L^2(\Omega)}\bigr)\nonumber\\
	&\qquad\qquad+\|\theta_t\|_{L^2(\Omega)}\|u_x\|_{L^2(\Omega)}\|u_x\|_{L^\infty(\Omega)}\Bigr].
\end{align}
Multiplying \eqref{24} by $(\theta-k_0)_+^7$, integrating by parts over $\Omega$ with \eqref{9}--\eqref{10}, and using \eqref{2}$_1$, we obtain
\begin{align}\label{eq:hot-test}
	&\frac{\mathrm d}{\mathrm dt}\int_\Omega
	\left(\frac{c_v}{8}(\theta-k_0)_+^8+4av\int_{k_0}^{\theta}y^3(y-k_0)_+^7\,\mathrm dy\right)\mathrm dx
	+7\int_\Omega\frac{\kappa(\theta)(\theta-k_0)_+^6\theta_x^2}{v}\,\mathrm dx\nonumber\\
	&\quad=\int_\Omega\frac{(\theta-k_0)_+^7}{v}\bigl(\mu u_x^2+\lambda|\mathbf w_x|^2+\nu|\mathbf b_x|^2\bigr)\,\mathrm dx\nonumber\\
	&\qquad+\int_{\{\theta>k_0\}}\left[4a\int_{k_0}^{\theta}y^3(y-k_0)^7\,\mathrm dy
	-\left(\frac{R\theta}{v}+\frac{4a}{3}\theta^4\right)(\theta-k_0)^7\right]u_x\,\mathrm dx.
\end{align}

Integrating $\partial_x\bigl((\theta-k_0)_+^6\bigr)$ over $[x,\infty)$ using \eqref{9}--\eqref{10} and applying the Cauchy--Schwarz inequality with \eqref{4}, \eqref{206}, and \eqref{209}, we get
\begin{align}\label{eq:q6-I7}
	\|(\theta-k_0)_+\|_{L^\infty(\Omega)}^6
	&\le 6\left(\int_\Omega\frac{\kappa(\theta)(\theta-k_0)_+^6\theta_x^2}{v}\,\mathrm dx\right)^{\frac{1}{2}}
	\left(\int_{\{\theta>k_0\}}\frac{v(\theta-k_0)^4}{\kappa(\theta)}\,\mathrm dx\right)^{\frac{1}{2}}\nonumber\\
	&\le C\left(\int_\Omega\frac{\kappa(\theta)(\theta-k_0)_+^6\theta_x^2}{v}\,\mathrm dx\right)^{\frac{1}{2}}.
\end{align}
Combining \eqref{209}, \eqref{217}, and \eqref{eq:q6-I7} and applying Young's inequality, we obtain, for any $\delta,\zeta>0$,
\begin{align}\label{eq:q7-diss}
	&\int_\Omega(\theta-k_0)_+^7|(u_x,\mathbf w_x,\mathbf b_x)|^2\,\mathrm dx\nonumber\\
	&\quad\le\|(\theta-k_0)_+\|_{L^\infty(\Omega)}^3\|(u_x,\mathbf w_x,\mathbf b_x)\|_{L^\infty(\Omega)}^2
	\int_{\{\theta>k_0\}}(\theta-k_0)^4\,\mathrm dx\nonumber\\
	&\quad\le C\left(\int_\Omega\frac{\kappa(\theta)(\theta-k_0)_+^6\theta_x^2}{v}\,\mathrm dx\right)^{\frac{1}{4}}
	\|(u_x,\mathbf w_x,\mathbf b_x)\|_{L^2(\Omega)}
	\left\|\partial_x\left(\frac{\mu u_x}{v},\frac{\lambda\mathbf w_x}{v},\frac{\nu\mathbf b_x}{v}\right)\right\|_{L^2(\Omega)}\nonumber\\
	&\quad\le\delta\int_\Omega\frac{\kappa(\theta)(\theta-k_0)_+^6\theta_x^2}{v}\,\mathrm dx
	+\zeta\left\|\partial_x\left(\frac{\mu u_x}{v},\frac{\lambda\mathbf w_x}{v},\frac{\nu\mathbf b_x}{v}\right)\right\|_{L^2(\Omega)}^2
	+C(\delta,\zeta)\|(u_x,\mathbf w_x,\mathbf b_x)\|_{L^2(\Omega)}^4.
\end{align}
In the last integral of \eqref{eq:hot-test}, the bracket is bounded by $C\bigl((\theta-k_0)_+^7+(\theta-k_0)_+^{11}\bigr)$. Applying Young's inequality
\begin{align*}
	\bigl((\theta-k_0)_+^7+(\theta-k_0)_+^{11}\bigr)|u_x|
	\le(\theta-k_0)_+^7u_x^2+\frac{1}{2}\bigl((\theta-k_0)_+^7+(\theta-k_0)_+^{15}\bigr)
\end{align*}
together with \eqref{206} and \eqref{209} gives
\begin{align}\label{eq:q7-q15}
	&\int_{\{\theta>k_0\}}\bigl((\theta-k_0)^7+(\theta-k_0)^{15}\bigr)\,\mathrm dx\nonumber\\
	&\quad\le C\int_{\{k_0<\theta\le k_0+1\}}(\theta-k_0)^4\,\mathrm dx\nonumber\\
	&\qquad+C\bigl(1+\|(\theta-k_0)_+\|_{L^\infty(\Omega)}^4\bigr)\int_\Omega
	\left(\frac{c_v}{8}(\theta-k_0)_+^8+4av\int_{k_0}^{\theta}y^3(y-k_0)_+^7\,\mathrm dy\right)\mathrm dx\nonumber\\
	&\quad\le C\left(1+\int_\Omega\frac{\kappa(\theta)\theta_x^2}{v\theta^2}\,\mathrm dx\right)\left(1+\int_\Omega
	\left(\frac{c_v}{8}(\theta-k_0)_+^8+4av\int_{k_0}^{\theta}y^3(y-k_0)_+^7\,\mathrm dy\right)\mathrm dx\right).
\end{align}
Substituting \eqref{eq:q7-diss}--\eqref{eq:q7-q15} into \eqref{eq:hot-test} and choosing $\delta>0$ sufficiently small, we obtain, for every $\zeta>0$,
\begin{align}\label{219}
	&\frac{\mathrm d}{\mathrm dt}\int_\Omega
	\left(\frac{c_v}{8}(\theta-k_0)_+^8+4av\int_{k_0}^{\theta}y^3(y-k_0)_+^7\,\mathrm dy\right)\mathrm dx
	+\frac{7}{2}\int_\Omega\frac{\kappa(\theta)(\theta-k_0)_+^6\theta_x^2}{v}\,\mathrm dx\nonumber\\
	&\quad\le\zeta\left\|\partial_x\left(\frac{\mu u_x}{v},\frac{\lambda\mathbf w_x}{v},\frac{\nu\mathbf b_x}{v}\right)\right\|_{L^2(\Omega)}^2
	+C(\zeta)\left(1+\int_\Omega\frac{\kappa(\theta)\theta_x^2}{v\theta^2}\,\mathrm dx+\|(u_x,\mathbf w_x,\mathbf b_x)\|_{L^2(\Omega)}^2\right)\nonumber\\
	&\qquad\times\left(1+\|(u_x,\mathbf w_x,\mathbf b_x)\|_{L^2(\Omega)}^2+\int_\Omega
	\left(\frac{c_v}{8}(\theta-k_0)_+^8+4av\int_{k_0}^{\theta}y^3(y-k_0)_+^7\,\mathrm dy\right)\mathrm dx\right).
\end{align}

For $A_0,B_0\ge1$, we define
\begin{align*}
	J_5=\frac{1}{2}\int_\Omega\frac{\mu u_x^2+\lambda|\mathbf w_x|^2+\nu|\mathbf b_x|^2}{v}\,\mathrm dx
	+B_0\int_\Omega\left(\frac{c_v}{8}(\theta-k_0)_+^8+4av\int_{k_0}^{\theta}y^3(y-k_0)_+^7\,\mathrm dy\right)\mathrm dx.
\end{align*}
Let $C>0$ bound twice the coefficient of $\|\psi\|_{L^2(\Omega)}^2$ in \eqref{218} and the coefficients of $\int_\Omega\frac{\kappa(\theta)(\theta-k_0)_+^6\theta_x^2}{v}\,\mathrm dx$ in \eqref{213} and \eqref{218}. By \eqref{210}, we choose $A_0$, then $B_0$, and then $\zeta>0$ such that
\begin{align}\label{eq:weights}
	\frac{C}{A_0}\sup_{\substack{I\subset[0,T]\\ |I|\le1}}\int_I\bigl(1+\|\theta\|_{L^\infty(\Omega)}^2\bigr)\,\mathrm d\tau
	\le\frac{\alpha_v}{2},\qquad
	\frac{7B_0}{4}\ge C(A_0+1),\qquad
	B_0\zeta\le\frac{\alpha_F}{2}.
\end{align}
Combining \eqref{213}, \eqref{218}, and \eqref{219} with \eqref{eq:weights}, we obtain
\begin{align}\label{220}
	&J_5'\le C\bigl(1+\|\theta\|_{L^\infty(\Omega)}^2\bigr)\|\psi\|_{L^2(\Omega)}^2
	+C(A_0)\left(1+\int_\Omega\frac{\kappa(\theta)\theta_x^2}{v\theta^2}\,\mathrm dx+\|(u_x,\mathbf w_x,\mathbf b_x)\|_{L^2(\Omega)}^2\right)(1+J_5)\nonumber\\
	&\qquad+C\delta_0\Bigl[\|\psi\|_{L^2(\Omega)}\bigl(\|\theta_x\|_{L^2(\Omega)}\|u_x\|_{L^\infty(\Omega)}
	+\|l_0\|_{L^\infty(\Omega)}\|\theta_t\|_{L^2(\Omega)}\bigr)\nonumber\\
	&\qquad\qquad+\|\theta_t\|_{L^2(\Omega)}\|u_x\|_{L^2(\Omega)}\|u_x\|_{L^\infty(\Omega)}\Bigr],\nonumber\\
	&\left(\frac{A_0}{2}\|\psi\|_{L^2(\Omega)}^2+J_5\right)'
	+\alpha_v\left(\frac{A_0}{2}\|\psi\|_{L^2(\Omega)}^2+J_5\right)\nonumber\\
	&\qquad+\frac{\alpha_F}{2}\left\|\partial_x\left(\frac{\mu u_x}{v},\frac{\lambda\mathbf w_x}{v},\frac{\nu\mathbf b_x}{v}\right)\right\|_{L^2(\Omega)}^2
	+\frac{7}{4}B_0\int_\Omega\frac{\kappa(\theta)(\theta-k_0)_+^6\theta_x^2}{v}\,\mathrm dx\nonumber\\
	&\quad\le\frac{C}{A_0}\bigl(1+\|\theta\|_{L^\infty(\Omega)}^2\bigr)\left(\frac{A_0}{2}\|\psi\|_{L^2(\Omega)}^2+J_5\right)\nonumber\\
	&\qquad+C(A_0)\left(1+\int_\Omega\frac{\kappa(\theta)\theta_x^2}{v\theta^2}\,\mathrm dx+\|(u_x,\mathbf w_x,\mathbf b_x)\|_{L^2(\Omega)}^2\right)(1+J_5)\nonumber\\
	&\qquad+(1+A_0)C\delta_0\Bigl[\|\psi\|_{L^2(\Omega)}\bigl(\|\theta_x\|_{L^2(\Omega)}\|u_x\|_{L^\infty(\Omega)}
	+\|l_0\|_{L^\infty(\Omega)}\|\theta_t\|_{L^2(\Omega)}\bigr)\nonumber\\
	&\qquad\qquad+\|\theta_t\|_{L^2(\Omega)}\|u_x\|_{L^2(\Omega)}\|u_x\|_{L^\infty(\Omega)}\Bigr].
\end{align}
By \eqref{206} and \eqref{209}, we have
\begin{align*}
	&\int_\Omega\left(\frac{c_v}{8}(\theta-k_0)_+^8+4av\int_{k_0}^{\theta}y^3(y-k_0)_+^7\,\mathrm dy\right)\mathrm dx\\
	&\quad\le C\int_{\{\theta>k_0\}}\bigl((\theta-k_0)^8+(\theta-k_0)^{11}\bigr)\,\mathrm dx\\
	&\quad\le C\bigl(1+\|(\theta-k_0)_+\|_{L^\infty(\Omega)}^7\bigr)\int_{\{\theta>k_0\}}(\theta-k_0)^4\,\mathrm dx
	\le C\bigl(1+\|\theta\|_{L^\infty(\Omega)}^7\bigr).
\end{align*}
Raising the resulting bound on $J_5$ to the power $\frac{4}{7}$ and applying H\"older's inequality with \eqref{206} and \eqref{210}, we obtain, for every interval $I\subset[0,T]$ with $|I|\le1$,
\begin{align}\label{eq:I9-47}
	\int_I J_5^{\frac{4}{7}}\,\mathrm d\tau\le C(A_0).
\end{align}
By \eqref{206}, \eqref{209}, \eqref{211}, \eqref{eq:psi-6}, and the initial bound at $t=0$, we also have
\begin{align}\label{eq:I9-init}
	J_5(0)+\|\psi(0)\|_{L^2(\Omega)}^2\le C(A_0).
\end{align}

Let $0<\rho_1\le1$ and $t\in[0,T]$. If $t<\rho_1$, we set $\tau_1=0$; if $t\ge\rho_1$, \eqref{eq:I9-47} yields $\tau_1\in[t-\rho_1,t]$ with $J_5(\tau_1)\le\bigl(C(A_0)/\rho_1\bigr)^{\frac{7}{4}}$. Applying the Cauchy--Schwarz inequality with \eqref{210}, we obtain
\begin{align*}
	\int_{\tau_1}^t\bigl(1+\|\theta\|_{L^\infty(\Omega)}^2\bigr)\,\mathrm dr
	\le\sqrt{t-\tau_1}\left(\int_{\tau_1}^t\bigl(1+\|\theta\|_{L^\infty(\Omega)}^2\bigr)^2\,\mathrm dr\right)^{\frac{1}{2}}
	\le C\sqrt{\rho_1}.
\end{align*}
Applying Gr\"onwall's inequality to the first inequality in \eqref{220} over $[\tau_1,t]$ together with \eqref{210}, \eqref{214}, and \eqref{eq:I9-init}, we deduce that
\begin{align}\label{221}
	J_5(t)\le C(A_0,\rho_1)+C(A_0)\sqrt{\rho_1}\sup_{0\le r\le t}\left(\frac{A_0}{2}\|\psi(r)\|_{L^2(\Omega)}^2+J_5(r)\right).
\end{align}

For $0\le r\le t\le T$, writing $[r,t]=\bigcup_{k=0}^{\lfloor t-r\rfloor}[r+k,\min\{r+k+1,t\}]$, we obtain from \eqref{eq:weights} that
\begin{align*}
	\int_r^t\left(-\alpha_v+\frac{C\bigl(1+\|\theta(\tau)\|_{L^\infty(\Omega)}^2\bigr)}{A_0}\right)\mathrm d\tau
	\le-\alpha_v(t-r)+\bigl(\lfloor t-r\rfloor+1\bigr)\frac{\alpha_v}{2}
	\le-\frac{\alpha_v}{2}(t-r)+\frac{\alpha_v}{2}.
\end{align*}
Applying this integrating factor to the second inequality in \eqref{220} and summing over unit intervals using \eqref{210}, \eqref{214}, and \eqref{eq:I9-init}, we obtain
\begin{align}\label{222}
	\sup_{0\le r\le t}\left(\frac{A_0}{2}\|\psi(r)\|_{L^2(\Omega)}^2+J_5(r)\right)
	\le C(A_0)\left(1+\sup_{0\le r\le t}J_5(r)\right).
\end{align}
Substituting \eqref{222} into \eqref{221} and choosing $\rho_1>0$ sufficiently small so that the coefficient of $\sup_{0\le r\le t}J_5(r)$ is at most $\frac{1}{2}$, we get
\begin{align*}
	\sup_{0\le r\le t}J_5(r)\le C+\frac{1}{2}\sup_{0\le r\le t}J_5(r),
\end{align*}
which, together with \eqref{222}, yields $\sup_{0\le t\le T}\bigl(J_5(t)+\|\psi(t)\|_{L^2(\Omega)}^2\bigr)\le C$. Integrating the second inequality in \eqref{220} over $I\subset[0,T]$ with $|I|\le1$ using \eqref{210} and \eqref{214}, and combining the result with \eqref{eq:l0-vx} and \eqref{217}, we obtain \eqref{207}.
\end{proof}

Combining \eqref{207} from Lemma~\ref{lem:gradients} with \eqref{206} and \eqref{210}, we next obtain a uniform upper bound on $\theta$ and a uniform $L^2(\Omega)$ bound on $\theta_x$, completing the uniform relative $H^1(\Omega)$ and pointwise estimates.

\begin{lemma}\label{lem:temperature}
Under the hypotheses of Lemma~\ref{lem:gradients}, there exists a constant $C>0$ independent of $N,h,T$ such that
\begin{align}\label{226}
	&\sup_{0\le t\le T}\Bigl(
	\bigl\|(v,u,\mathbf w,\mathbf b,\theta)(\cdot,t)-(v,u,\mathbf w,\mathbf b,\theta)_P(\cdot,t)\bigr\|_{H^1(\Omega)}\nonumber\\
	&\qquad\quad+\|v^{-1}(\cdot,t)\|_{L^\infty(\Omega)}
	+\|\theta^{-1}(\cdot,t)\|_{L^\infty(\Omega)}\Bigr)\le C.
\end{align}
\end{lemma}

\begin{proof}
Dividing \eqref{24} by $c_v+4av\theta^3$ and using \eqref{206} and \eqref{eq:mu-close}, we obtain
\begin{align}\label{223}
	\theta_t-\frac{1}{c_v+4av\theta^3}\left(\frac{\kappa(\theta)\theta_x}{v}\right)_x
	\le C\|(u_x,\mathbf w_x,\mathbf b_x)\|_{L^\infty(\Omega)}^2
	+C\|u_x\|_{L^\infty(\Omega)}\theta.
\end{align}

Let $t\in[0,T]$. If $t<1$, we set $t_0=0$; if $t\ge1$, we choose $t_0\in[t-1,t]$ from \eqref{210} on $[t-1,t]$. Applying the Sobolev inequality at $t=0$ together with \eqref{4}, \eqref{206}, \eqref{210}, and Lemma~\ref{lem:gradients}, we obtain in both cases
\begin{align}\label{eq:temp-t0}
	0\le t-t_0\le 1,\qquad
	\|\theta(\cdot,t_0)\|_{L^\infty(\Omega)}
	+\int_\Omega\left.\frac{\kappa(\theta)\theta_x^2}{v\theta^2}\right|_{t=t_0}\mathrm dx\le C.
\end{align}
Applying the Cauchy--Schwarz inequality with \eqref{207} and \eqref{eq:temp-t0}, we get
\begin{align}\label{eq:ux-L1}
	\int_{t_0}^t\|u_x(\cdot,\tau)\|_{L^\infty(\Omega)}\,\mathrm d\tau
	\le(t-t_0)^{\frac{1}{2}}\left(\int_{t_0}^t\|u_x(\cdot,\tau)\|_{L^\infty(\Omega)}^2\,\mathrm d\tau\right)^{\frac{1}{2}}\le C.
\end{align}

Let $\hat\theta(\tau)$ solve
\begin{align}
	\hat\theta'(\tau)&=C\|(u_x,\mathbf w_x,\mathbf b_x)(\cdot,\tau)\|_{L^\infty(\Omega)}^2
	+C\|u_x(\cdot,\tau)\|_{L^\infty(\Omega)}\hat\theta(\tau),\qquad \tau\in[t_0,t],\nonumber\\
	\hat\theta(t_0)&=\max\bigl\{k_0,\|\theta(\cdot,t_0)\|_{L^\infty(\Omega)}\bigr\}.\label{eq:theta-ode}
\end{align}
Since $\hat\theta_x=0$ and $\hat\theta(\tau)\ge k_0>\theta_+$, applying the comparison principle to \eqref{223} and \eqref{eq:theta-ode} together with \eqref{9}--\eqref{10}, \eqref{207}, \eqref{eq:temp-t0}, and \eqref{eq:ux-L1}, we deduce that
\begin{align}\label{eq:theta-upper}
	\|\theta(\cdot,t)\|_{L^\infty(\Omega)}
	&\le\hat\theta(t)\nonumber\\
	&\le\left(\max\bigl\{k_0,\|\theta(\cdot,t_0)\|_{L^\infty(\Omega)}\bigr\}
	+C\int_{t_0}^t\|(u_x,\mathbf w_x,\mathbf b_x)(\cdot,\tau)\|_{L^\infty(\Omega)}^2\,\mathrm d\tau\right)\nonumber\\
	&\quad\times\exp\left(C\int_{t_0}^t\|u_x(\cdot,\tau)\|_{L^\infty(\Omega)}\,\mathrm d\tau\right)\le C.
\end{align}
Combining \eqref{4}, \eqref{206}, and \eqref{eq:theta-upper}, we obtain
\begin{align}\label{eq:kappa-bdd}
	C^{-1}\le\theta\le C,\qquad C^{-1}\le\kappa(\theta)\le C,\qquad |\kappa'(\theta)|\le C.
\end{align}

Multiplying \eqref{24} by $\kappa(\theta)\theta_t$, integrating by parts over $\Omega$ with \eqref{9}--\eqref{10}, and using $(\kappa(\theta)\theta_x)_t=(\kappa(\theta)\theta_t)_x$ and \eqref{2}$_1$, we derive
\begin{align}\label{224}
	&\frac{1}{2}\frac{\mathrm d}{\mathrm dt}
	\int_\Omega\frac{\kappa(\theta)^2\theta_x^2}{v}\,\mathrm dx
	+\int_\Omega\kappa(\theta)(c_v+4av\theta^3)\theta_t^2\,\mathrm dx\nonumber\\
	&\quad=\int_\Omega\frac{\kappa(\theta)\theta_t}{v}
	\left[\mu u_x^2+\lambda|\mathbf w_x|^2+\nu|\mathbf b_x|^2
	-\left(R\theta+\frac{4a}{3}v\theta^4\right)u_x\right]\mathrm dx
	-\frac{1}{2}\int_\Omega\frac{\kappa(\theta)^2\theta_x^2u_x}{v^2}\,\mathrm dx.
\end{align}

Applying Young's inequality to \eqref{224} together with \eqref{206}, \eqref{eq:mu-close}, and \eqref{eq:kappa-bdd}, we get
\begin{align}\label{eq:theta-x-diff}
	&\frac{\mathrm d}{\mathrm dt}\int_\Omega\frac{\kappa(\theta)^2\theta_x^2}{v}\,\mathrm dx
	+C^{-1}\|\theta_t\|_{L^2(\Omega)}^2\nonumber\\
	&\quad\le C\bigl(1+\|(u_x,\mathbf w_x,\mathbf b_x)\|_{L^\infty(\Omega)}^2\bigr)
	\|(u_x,\mathbf w_x,\mathbf b_x)\|_{L^2(\Omega)}^2
	+C\|u_x\|_{L^\infty(\Omega)}\int_\Omega\frac{\kappa(\theta)^2\theta_x^2}{v}\,\mathrm dx.
\end{align}

By \eqref{eq:temp-t0} and \eqref{eq:kappa-bdd}, we have
\begin{align*}
	\int_\Omega\left.\frac{\kappa(\theta)^2\theta_x^2}{v}\right|_{t=t_0}\mathrm dx
	\le C\int_\Omega\left.\frac{\kappa(\theta)\theta_x^2}{v\theta^2}\right|_{t=t_0}\mathrm dx\le C.
\end{align*}
Applying Gr\"onwall's inequality to \eqref{eq:theta-x-diff} over $[t_0,t]$ together with \eqref{206}, \eqref{207}, \eqref{eq:temp-t0}, \eqref{eq:ux-L1}, and \eqref{eq:kappa-bdd}, we deduce that
\begin{align}\label{225}
	\sup_{0\le t\le T}\int_\Omega\frac{\kappa(\theta)^2\theta_x^2}{v}\,\mathrm dx
	+\sup_{0\le t\le T}\|\theta_x(\cdot,t)\|_{L^2(\Omega)}^2\le C.
\end{align}

Applying the Sobolev inequality together with \eqref{eq:state-range}, \eqref{206}, \eqref{207}, \eqref{209}, \eqref{eq:kappa-bdd}, and \eqref{225}, we obtain
\begin{align}\label{eq:state-compact}
	\sup_{0\le t\le T}\|(v,u,\mathbf w,\mathbf b,\theta)(\cdot,t)\|_{L^\infty(\Omega)}\le C.
\end{align}

By \eqref{86}, \eqref{eq:comparison-entropy}, \eqref{206}, \eqref{eq:kappa-bdd}, and \eqref{eq:state-compact}, we get
\begin{align*}
	\|(v,u,\mathbf w,\mathbf b,\theta)-(v,u,\mathbf w,\mathbf b,\theta)_P\|_{L^2(\Omega)}^2
	\le C\|Q-P\|_{L^2(\Omega)}^2
	\le C\int_\Omega\eta(Q\mid P)\,\mathrm dx\le C.
\end{align*}
Combining this bound with $\|P_x\|_{L^2(\Omega)}\le C_Nh\le 1$, \eqref{206}, \eqref{207}, and \eqref{225}, we establish \eqref{226}.
\end{proof}

For $m\in\{2,3\}$ and fixed $A\ge1$, we set $T_0=Ah^{-m}|\log h|$ and $x_a=s_0+\sigma T_0$. With $\beta$ from \eqref{88} and a nonnegative $\tilde K\in C_c^\infty(0,1)$ of unit integral, we define
\begin{align*}
	\phi(\xi)=\int_0^\xi\bigl(1+\beta(\bar Q(r)-Q_+)\bigr)\,\mathrm dr,\qquad
	\tilde K_{h^{-m}}(r)=h^m\tilde K(h^mr),
\end{align*}
where \eqref{64} gives $\phi'(\xi)=1+O(h)$.

Let $\Gamma\in C^\infty(\mathbb R)$ have bounded first two derivatives, with $\Gamma\ge\frac{1}{10}$, $\Gamma(r)=r$ for $r\ge\frac{1}{5}$, and $\Gamma$ constant on $(-\infty,\frac{1}{10}]$. Setting $J_6=-\beta\bigl(\mathcal F(Q)-\mathcal F(Q_+)\bigr)+\beta\mathcal G(Q,Q_x)$, we obtain $\bigl(1+\beta(Q-Q_+)\bigr)_t=(J_6)_x$ from \eqref{7}, and define the coordinate $y(x,t)$ by
\begin{align}\label{165}
	y_x&=\Gamma\bigl(1+\beta(Q-Q_+)\bigr),\nonumber\\
	y_t&=\Gamma'\bigl(1+\beta(Q-Q_+)\bigr)J_6
	-\int_0^x\bigl[\Gamma''\bigl(1+\beta(Q-Q_+)\bigr)(\beta Q_x)J_6\bigr](r,t)\,\mathrm dr,\nonumber\\
	y(0,t)&=y(0,0)+\int_0^t\bigl(\Gamma'\bigl(1+\beta(Q-Q_+)\bigr)J_6\bigr)(0,\tau)\,\mathrm d\tau.
\end{align}

For a function $\varpi(x,t)$, a continuous function $\delta(t)$, and $s(T_0)=x_a$, we define
\begin{align}
	\langle\varpi\rangle_s&=\int_0^{h^{-m}}\tilde K_{h^{-m}}(r)\varpi(s+r,t)\,\mathrm dr,\nonumber\\
	S(t)&=\langle y\rangle_s-\bigl[\langle y\rangle_{x_a}(T_0)-y(x_a,T_0)\bigr],\qquad
	s'(t)=\frac{\sigma+\delta(t)-\bigl\langle\Gamma'\bigl(1+\beta(Q-Q_+)\bigr)J_6\bigr\rangle_s}{\bigl\langle\Gamma\bigl(1+\beta(Q-Q_+)\bigr)\bigr\rangle_s}.\label{175}
\end{align}
We set $\rho=y-S(t)$. For a comparison profile $P(\rho,t)$ and a smooth weight $W(\rho,t)$, we define
\begin{align*}
	J_7&=\int_\Omega W\eta(Q\mid P)\,\mathrm dx,\qquad
	p=\frac{P-Q_+}{1+\beta(P-Q_+)},\qquad
	u_*=\frac{Q-Q_+}{1+\beta(Q-Q_+)},\\
	T_P&=\mathbb I_7-p\beta,\qquad
	\mathcal G_P=\mathcal G\bigl(P,\bigl(1+\beta(P-Q_+)\bigr)P_\rho\bigr).
\end{align*}

\begin{lemma}\label{lem:coordinates}
Assume that on $[T_0,T]$, $P(\rho,t)$ and $W(\rho,t)$ satisfy
\begin{align*}
	|P-Q_+|\le Ch,\qquad 0<W\le C,\qquad W_\rho\in L^\infty,\qquad
	P_\rho\in L^\infty\bigl(T_0,T;L^2_\rho\cap L^\infty_\rho\bigr).
\end{align*}
For every continuous function $\delta$ with $|\delta(t)|\le\frac{\sigma}{8}$, \eqref{175} admits a unique local $C^1$ center $s(t)$. If on $[T_0,T]$ the strong solution satisfies $v,\theta\ge N^{-1}$ and $\|Q_x(\cdot,t)\|_{L^2(\Omega)}+\|Q(\cdot,t)-P(\rho(\cdot,t),t)\|_{L^2(\Omega)}\le N$, then by the Sobolev inequality $Q$ takes values in a compact set of positive states determined by $N$ and the fixed data. Moreover, for sufficiently small $h>0$ depending on $N$, the center $s(t)$ extends to $[T_0,T]$ with $\frac{\sigma}{2}\le s'(t)\le\frac{3\sigma}{2}$, and we have
\begin{align}
	\bigl|\langle\Gamma\bigl(1+\beta(Q-Q_+)\bigr)\rangle_s-1\bigr|
	+\bigl|\langle\Gamma'\bigl(1+\beta(Q-Q_+)\bigr)J_6\rangle_s\bigr|
	&\le C_Nh^{\frac{m}{2}}+Ch,\label{176}\\
	y(x,t)-S(t)\le-\frac{s(t)-2}{10}+C_Nh^{-m}
	&\le-ct,\qquad 0\le x\le 2,\; t\ge T_0.\label{177}
\end{align}
Moreover, in \eqref{103}, the error from replacing $(\rho_t,\rho_x)$ by $\bigl(J_6-S',1+\beta(Q-Q_+)\bigr)$ is bounded by
\begin{align}\label{170}
	C_N\bigl(\|W_\rho\|_{L^\infty_\rho}+\|P_\rho\|_{L^\infty_\rho}+\|P_\rho\|_{L^2_\rho}\bigr)J_3(t).
\end{align}
Finally, if $p_t+\partial_\rho\bigl[F(p)-\sigma p-T_P\mathcal G_P\bigr]=\partial_\rho R_1+R_0$ with $R_1=0$ near $x=0$, then for $T_0\le t\le T$,
\begin{align}
	&\left|\int_{T_0}^t\!\int_\Omega W(Q-P)^TD^2\eta(P)\bigl(1+\beta(P-Q_+)\bigr)T_P^{-1}(\partial_\rho R_1+R_0)\,\mathrm dx\,\mathrm d\tau\right|\nonumber\\
	&\quad\le C_N\sup_{T_0\le\tau\le t}\bigl(1+\|W_\rho(\tau)\|_{L^\infty_\rho}+\|P_\rho(\tau)\|_{L^\infty_\rho}+\|P_\rho(\tau)\|_{L^2_\rho}\bigr)\nonumber\\
	&\qquad\times\int_{T_0}^t\bigl(\|R_1(\tau)\|_{L^2_\rho}+\|R_0(\tau)\|_{L^2_\rho}\bigr)\,\mathrm d\tau.\label{185}
\end{align}
\end{lemma}

\begin{proof}
Since $\tilde K_{h^{-m}}\in C_c^\infty(0,h^{-m})$, $\Gamma\ge\frac{1}{10}$, and the strong solution satisfies \eqref{eq:X}, the right-hand side of \eqref{175} is continuous in $t$ and locally Lipschitz in $s$, so \eqref{175} admits a unique local $C^1$ center $s(t)$. Subtracting the values at $P$ in the averages of \eqref{175} and applying the Cauchy--Schwarz inequality with $\|\tilde K_{h^{-m}}\|_{L^2(\mathbb R)}\le Ch^{\frac{m}{2}}$, $|P-Q_+|\le Ch$, and $\|Q-P\|_{L^2(\Omega)}+\|Q_x\|_{L^2(\Omega)}\le N$, we obtain
\begin{align*}
	&\bigl|\langle\Gamma\bigl(1+\beta(Q-Q_+)\bigr)\rangle_s-1\bigr|
	+\bigl|\langle\Gamma'\bigl(1+\beta(Q-Q_+)\bigr)J_6\rangle_s\bigr|\\
	&\quad\le C_N\|\tilde K_{h^{-m}}\|_{L^2(\mathbb R)}\bigl(\|Q-P\|_{L^2(\Omega)}+\|Q_x\|_{L^2(\Omega)}\bigr)+Ch
	\le C_Nh^{\frac{m}{2}}+Ch,
\end{align*}
which proves \eqref{176}.

Combining \eqref{175} and \eqref{176} with $|\delta(t)|\le\frac{\sigma}{8}$, we obtain, for sufficiently small $h>0$ depending on $N$,
\begin{align}\label{eq:s-speed}
	\frac{\sigma}{2}\le s'(t)\le\frac{3\sigma}{2},
\end{align}
so $s(t)$ extends to $[T_0,T]$. Since $y_x\ge\frac{1}{10}$ by \eqref{165}, combining \eqref{175} with \eqref{eq:s-speed} yields, for $0\le x\le 2$ and $t\ge T_0$,
\begin{align*}
	y(x,t)-S(t)
	&=\int_0^{h^{-m}}\tilde K_{h^{-m}}(r)\bigl(y(x,t)-y(s(t)+r,t)\bigr)\,\mathrm dr
	+\langle y\rangle_{x_a}(T_0)-y(x_a,T_0)\\
	&\le-\frac{s(t)-2}{10}+C_Nh^{-m}\le-ct,
\end{align*}
which establishes \eqref{177}.

We set $H_t=\bigl\{x\in\Omega:1+\beta(Q(x,t)-Q_+)<\frac{1}{5}\bigr\}$. By Lemma~\ref{lem:degenerate-flux}, if $H_t\ne\varnothing$, then $\|l\|_{L^\infty(\Omega)}\ge c>0$. Applying the Gagliardo--Nirenberg inequality with \eqref{140}, we get
\begin{align*}
	\|l\|_{L^\infty(\Omega)}^4
	\le 4\|l\|_{L^2(\Omega)}^2\|l_x\|_{L^2(\Omega)}^2
	\le C_NJ_3(t).
\end{align*}
Since $|P-Q_+|\le Ch$, we have $|\beta(Q-P)|\ge\frac{3}{4}-\frac{1}{5}$ on $H_t$ for sufficiently small $h>0$, and hence
\begin{align}\label{167}
	\mathbf{1}_{\{H_t\ne\varnothing\}}\le C_NJ_3(t),\qquad
	|H_t|\le C_N\|Q-P\|_{L^2(\Omega)}^2.
\end{align}

We define
\begin{align*}
	J_8(x,t)=\int_0^x\Gamma''\bigl(1+\beta(Q-Q_+)\bigr)(\beta Q_x)J_6\,\mathrm dr.
\end{align*}
Differentiating $S(t)$ in \eqref{175} and using \eqref{165}, we derive
\begin{align}\label{eq:rho-t-id}
	S'(t)&=\langle y_t\rangle_s+s'\langle y_x\rangle_s=\sigma+\delta-\langle J_8\rangle_s,\nonumber\\
	\rho_t&=J_6-S'+(\Gamma'-1)J_6-J_8
	=J_6-\sigma-\delta+(\Gamma'-1)J_6-J_8+\langle J_8\rangle_s.
\end{align}
Since $\Gamma''=\Gamma'-1=0$ outside $H_t$ and $\|Q_x\|_{L^2(\Omega)}+\|J_6\|_{L^2(H_t)}\le C_N$, applying the Cauchy--Schwarz inequality gives
\begin{align}\label{168}
	\|(\Gamma'-1)J_6\|_{L^2(\Omega)}
	+\|J_8\|_{L^\infty(\Omega)}
	+|\langle J_8\rangle_s|
	\le C_N\mathbf{1}_{\{H_t\ne\varnothing\}}.
\end{align}

In \eqref{103} with $P=P(\rho,t)$ and $W=W(\rho,t)$, the coefficients of $\rho_t$ and $\rho_x$ in the interior integrals are, respectively,
\begin{align}\label{169}
	&W_\rho\eta(Q\mid P)-WP_\rho^TD^2\eta(P)(Q-P),\nonumber\\
	&W_\rho\bigl[j(Q,P)-\bigl(D\eta(Q)-D\eta(P)\bigr)\mathcal G(Q,Q_x)\bigr]
	-WP_\rho^TD^2\eta(P)\bigl[\mathcal F(Q)-\mathcal F(P)-\mathcal G(Q,Q_x)\bigr].
\end{align}
Changing variables with $y_x\ge\frac{1}{10}$ gives
\begin{align}\label{eq:Prho-L2}
	\|P_\rho\|_{L^2(\Omega)}^2
	=\int_{\rho(0,t)}^\infty |P_\rho|^2\,\frac{\mathrm d\rho}{y_x}
	\le 10\|P_\rho\|_{L^2_\rho}^2,
\end{align}
which also holds with the wall cutoff since $0\le\tilde\chi\le1$. On the compact positive state range, \eqref{86} yields $0\le\eta(Q\mid P)\le C_N|Q-P|^2$, and we have $\|\mathcal G(Q,Q_x)\|_{L^2(\Omega)}\le C_N$ and
\begin{align}\label{eq:Gamma-diff}
	\bigl\|\Gamma\bigl(1+\beta(Q-Q_+)\bigr)-\bigl(1+\beta(Q-Q_+)\bigr)\bigr\|_{L^\infty(\Omega)}
	\le C_N\mathbf{1}_{\{H_t\ne\varnothing\}}.
\end{align}
Applying the Cauchy--Schwarz inequality to \eqref{169} together with \eqref{167}--\eqref{eq:Gamma-diff} bounds the error from replacing $(\rho_t,\rho_x)$ by $\bigl(J_6-S',1+\beta(Q-Q_+)\bigr)$ by \eqref{170}, while \eqref{eq:rho-t-id} and \eqref{168} leave the shift contribution $\delta\,\partial_S J_7$ in \eqref{103}.

Finally, let $p_t+\partial_\rho\bigl[F(p)-\sigma p-T_P\mathcal G_P\bigr]=\partial_\rho R_1+R_0$ with $R_1=0$ near $x=0$. Substituting $\mathrm dx=\mathrm d\rho/\Gamma\bigl(1+\beta(Q-Q_+)\bigr)$, integrating by parts in $\rho$, and applying the Cauchy--Schwarz inequality, we obtain
\begin{align*}
	&\left|\int_{T_0}^t\!\int_\Omega W(Q-P)^TD^2\eta(P)\bigl(1+\beta(P-Q_+)\bigr)T_P^{-1}(\partial_\rho R_1+R_0)\,\mathrm dx\,\mathrm d\tau\right|\\
	&\quad\le\int_{T_0}^t\left(
	\left\|\partial_\rho\left(\frac{W(Q-P)^TD^2\eta(P)\bigl(1+\beta(P-Q_+)\bigr)T_P^{-1}}{\Gamma\bigl(1+\beta(Q-Q_+)\bigr)}\right)\right\|_{L^2_\rho}\|R_1\|_{L^2_\rho}\right.\\
	&\qquad\qquad\left.+\left\|\frac{W(Q-P)^TD^2\eta(P)\bigl(1+\beta(P-Q_+)\bigr)T_P^{-1}}{\Gamma\bigl(1+\beta(Q-Q_+)\bigr)}\right\|_{L^2_\rho}\|R_0\|_{L^2_\rho}\right)\mathrm d\tau.
\end{align*}
By \eqref{eq:Prho-L2} together with $0<W\le C$ and $\|Q-P\|_{H^1(\Omega)}\le C_N$, the two $L^2_\rho$ norms multiplying $\|R_1\|_{L^2_\rho}$ and $\|R_0\|_{L^2_\rho}$ are bounded by $C_N\bigl(1+\|W_\rho\|_{L^\infty_\rho}+\|P_\rho\|_{L^\infty_\rho}+\|P_\rho\|_{L^2_\rho}\bigr)$, which establishes \eqref{185}.
\end{proof}

We next derive the transformed relative entropy balance from Lemma~\ref{lem:coordinates}.

\begin{lemma}\label{lem:transformed-balance}
Under the hypotheses of Lemma~\ref{lem:coordinates}, let $P=Q_-$ near $x=0$ and $P_t,W_t,P_{\rho\rho}\in L^1_{\mathrm{loc}}(T_0,T;L^2_\rho)$ at fixed $\rho$. Then we have
\begin{align}
	&P_t+\bigl(1+\beta(P-Q_+)\bigr)\bigl[D\mathcal F(P)P_\rho-(\mathcal G_P)_\rho\bigr]
	-\bigl(\sigma+\beta(\mathcal F(P)-\mathcal F(Q_+))-\beta\mathcal G_P\bigr)P_\rho\nonumber\\
	&\quad=\bigl(1+\beta(P-Q_+)\bigr)T_P^{-1}\Bigl(p_t+\partial_\rho\bigl[F(p)-\sigma p-T_P\mathcal G_P\bigr]\Bigr).\label{182}
\end{align}
Moreover, at almost every $t\in[T_0,T]$ with $H_t=\varnothing$, we have $1+\beta(Q-Q_+)\ge\frac{1}{5}$ on $\Omega$ and
\begin{align}
	&\bigl(1+\beta(Q-Q_+)\bigr)\bigl(\mathcal F(Q)-\mathcal F(P)-D\mathcal F(P)(Q-P)\bigr)
	-(Q-P)\bigl(\beta(\mathcal F(Q)-\mathcal F(P))-\sigma\beta(Q-P)\bigr)\nonumber\\
	&\quad=\bigl(1+\beta(Q-Q_+)\bigr)T_P^{-1}\bigl(F(u_*)-F(p)-D_pF(p)(u_*-p)\bigr)
	-\beta(Q-P)\bigl(D\mathcal F(P)-\sigma\mathbb I_7\bigr)(Q-P),\label{184}
\end{align}
together with
\begin{align}
	&J_7'+\int_\Omega W\partial_x\bigl(D\eta(Q)-D\eta(P)\bigr)\bigl(\mathcal G(Q,Q_x)-\mathcal G_P\bigr)\,\mathrm dx-\delta\,\partial_S J_7\nonumber\\
	&\quad=\int_\Omega W_t\eta(Q\mid P)\,\mathrm dx
	+\int_{\rho(0,t)}^\infty W_\rho\bigl[j_*(u_*,p)-\sigma\eta_*(u_*\mid p)\bigr]\,\mathrm d\rho\nonumber\\
	&\qquad-\int_{\rho(0,t)}^\infty W p_\rho^TD_p^2\eta_*(p)\bigl[F(u_*)-F(p)-D_pF(p)(u_*-p)\bigr]\,\mathrm d\rho\nonumber\\
	&\qquad+\int_\Omega W\Bigl[\bigl(1+\beta(Q-Q_+)\bigr)\bigl(D\eta(Q)-D\eta(P)\bigr)\nonumber\\
	&\qquad\qquad\qquad-\bigl(1+\beta(P-Q_+)\bigr)(Q-P)^TD^2\eta(P)\Bigr](\mathcal G_P)_\rho\,\mathrm dx\nonumber\\
	&\qquad-\int_\Omega W(Q-P)^TD^2\eta(P)\bigl(1+\beta(P-Q_+)\bigr)T_P^{-1}\Bigl(p_t+\partial_\rho\bigl[F(p)-\sigma p-T_P\mathcal G_P\bigr]\Bigr)\,\mathrm dx\nonumber\\
	&\qquad+\int_\Omega W_\rho\Bigl[\beta\mathcal G(Q,Q_x)\eta(Q\mid P)\nonumber\\
	&\qquad\qquad\qquad-\bigl(1+\beta(Q-Q_+)\bigr)\bigl(D\eta(Q)-D\eta(P)\bigr)\bigl(\mathcal G(Q,Q_x)-\mathcal G_P\bigr)\Bigr]\,\mathrm dx\nonumber\\
	&\qquad-\int_\Omega W\bigl(P_\rho^TD^2\eta(P)(Q-P)\bigr)\,\beta\bigl(\mathcal G(Q,Q_x)-\mathcal G_P\bigr)\,\mathrm dx.\label{183}
\end{align}
\end{lemma}

\begin{proof}
By \eqref{88}--\eqref{89}, we have
\begin{align*}
	p_\rho=\frac{T_PP_\rho}{1+\beta(P-Q_+)},\qquad
	F(p)-T_P\mathcal G_P=T_P\bigl[\mathcal F(P)-\mathcal F(Q_+)-\mathcal G_P\bigr],
\end{align*}
which directly yield \eqref{182}, and also \eqref{184} when $H_t=\varnothing$.

When $H_t=\varnothing$, \eqref{165} and \eqref{eq:rho-t-id} give $y_x=1+\beta(Q-Q_+)$ and $\rho_t=J_6-\sigma-\delta$, while \eqref{84} and \eqref{93} yield
\begin{align}\label{eq:eta-j-star}
	\eta_*(u_*\mid p)=\frac{\eta(Q\mid P)}{1+\beta(Q-Q_+)},\qquad
	j_*(u_*,p)=j(Q,P)-\frac{\beta\bigl(\mathcal F(Q)-\mathcal F(Q_+)\bigr)\eta(Q\mid P)}{1+\beta(Q-Q_+)}.
\end{align}
Substituting \eqref{182}, \eqref{184}, and \eqref{eq:eta-j-star} into \eqref{103} together with \eqref{38}, \eqref{102}, and $\mathcal G_P=0$ near $x=0$, and approximating in the stated spaces while preserving $P=Q_-$ and $\mathcal G_P=0$ near $x=0$, we establish \eqref{183}.
\end{proof}

To construct the evolving comparison profile in transformed coordinates for $m\in\{2,3\}$, we define the normalized coordinate along the fast profile by
\begin{align*}
	\bar Y(y)=\frac{\bigl(1+\beta(Q_--Q_+)\bigr)y}{1+\beta(q(y)-Q_+)},\qquad y\in(0,1),
\end{align*}
where \eqref{64} gives $\bar Y'(y)=1+O(h)$.

\begin{lemma}\label{lem:cubic-comparison}
Let $m=3$, $A\ge1$, and $S(T_0)=y(x_a,T_0)$. If $Q(\cdot,T_0)$ lies in a fixed compact set of positive states and $\|Q(\cdot,T_0)-q^w(\cdot,T_0)\|_{L^2(\Omega)}$ is bounded independently of $h$, then for sufficiently small $h>0$, there exists an evolving positive comparison profile $P(\rho,t)$ satisfying
\begin{align}\label{174}
	\int_\Omega\eta\bigl(Q(x,T_0)\mid P(y(x,T_0)-S(T_0),T_0)\bigr)\,\mathrm dx
	\le C\bigl\|Q(\cdot,T_0)-P\bigl(y(\cdot,T_0)-S(T_0),T_0\bigr)\bigr\|_{L^2(\Omega)}^2\le C,
\end{align}
where $C>0$ is independent of $h$, and whose uncut transformed residual decomposes as $\partial_\rho R_1+R_0$ with
\begin{align}\label{191}
	\int_{T_0}^\infty\bigl(\|R_1(\tau)\|_{L^2_\rho}+\|R_0(\tau)\|_{L^2_\rho}\bigr)\,\mathrm d\tau
	\le C\bigl(h+h^{2-\frac{m}{2}}\bigr).
\end{align}
Moreover, if $y(0,t)-S(t)<-2a_1t$ for a fixed $a_1>0$, then imposing the wall cutoff yields $P=Q_-$ near $x=0$, a transformed residual decomposition $p_t+\partial_\rho\bigl[F(p)-\sigma p-D_*(p)p_\rho\bigr]=\partial_\rho\widehat R_1+\widehat R_0$ with $\widehat R_1=0$ near $x=0$ satisfying
\begin{align}\label{eq:191-cut}
	\int_{T_0}^\infty\bigl(\|\widehat R_1(\tau)\|_{L^2_\rho}+\|\widehat R_0(\tau)\|_{L^2_\rho}\bigr)\,\mathrm d\tau
	\le C\bigl(h+h^{2-\frac{m}{2}}+h^{1-m}e^{-ch^mT_0}\bigr),
\end{align}
where $c>0$ is independent of $h$, and the uniform derivative bound
\begin{align}\label{eq:m3-Prho-unif}
	\sup_{t\ge T_0}\bigl(\|p_\rho(\cdot,t)\|_{L^2_\rho}+\|p_\rho(\cdot,t)\|_{L^\infty_\rho}
	+\|P_\rho(\cdot,t)\|_{L^2_\rho}+\|P_\rho(\cdot,t)\|_{L^\infty_\rho}\bigr)\le Ch.
\end{align}
\end{lemma}

\begin{proof}
We define $z_0(x)=\tilde z(x-\sigma T_0,T_0)$, together with $r(x)$ and $x_1(x)$ by
\begin{align}\label{eq:z0-r-x1}
	r(x)=\int_{x_a}^x\bigl(1+\beta(q(z_0(s))-Q_+)\bigr)\,\mathrm ds,\qquad
	x_1(x)=r^{-1}\bigl(y(x,T_0)-S(T_0)\bigr),
\end{align}
where \eqref{64} gives $r'(x)=1+O(h)$, so $r$ is invertible on $\mathbb R$ for sufficiently small $h>0$. By \eqref{113}, \eqref{115}, \eqref{125}, the definition of $q^w$, and the assumed bound on $\|Q(\cdot,T_0)-q^w(\cdot,T_0)\|_{L^2(\Omega)}$, we obtain
\begin{align}\label{eq:Q-qz0}
	\|Q(\cdot,T_0)-q(z_0)\|_{L^2(\Omega)}\le C.
\end{align}

Since $r(x_a)=0$, $S(T_0)=y(x_a,T_0)$, and $\Gamma\bigl(1+\beta(q(z_0)-Q_+)\bigr)=1+\beta(q(z_0)-Q_+)$ for small $h$, combining \eqref{165}, \eqref{eq:z0-r-x1}, and \eqref{eq:Q-qz0} and applying the Cauchy--Schwarz inequality gives, for $x\ge0$,
\begin{align}\label{eq:x1-diff}
	|x_1(x)-x|
	\le C|r(x_1(x))-r(x)|
	\le C\left|\int_{x_a}^x |Q(s,T_0)-q(z_0(s))|\,\mathrm ds\right|
	\le C\sqrt{|x-x_a|}.
\end{align}
For $s$ between $x$ and $x_1(x)$, applying Young's inequality to \eqref{eq:x1-diff} yields $|x-s|\le C(1+\sqrt{|s-x_a|})$, and changing the order of integration gives
\begin{align}\label{eq:z0-L1}
	\int_\Omega |z_0(x_1(x))-z_0(x)|\,\mathrm dx
	\le C\int_{\mathbb R}(-z_0'(s))\bigl(1+\sqrt{|s-x_a|}\bigr)\,\mathrm ds.
\end{align}

We choose $C>0$ so that $Y(s-x_a)\le\frac{1}{4}$ for $s\ge x_a+Ch^{-m}$. By \eqref{135} and $z_0\ge Y(\cdot-x_a)$, we have
\begin{align}\label{eq:z0-med}
	z_0^{-1}\!\left(\frac{1}{2}\right)\ge x_a,\qquad
	\frac{1}{4}\left(z_0^{-1}\!\left(\frac{1}{2}\right)-x_a-Ch^{-m}\right)_+\le d_0\le Ch^{-m}.
\end{align}
Integrating $z_0'\le\tilde p(z_0)$ from $z_0^{-1}(\frac{1}{2})$ and using \eqref{63}, \eqref{eq:z0-med}, and $\int_{\mathbb R}(-z_0'(s))\,\mathrm ds=1$, we deduce that
\begin{align}\label{eq:z0-mom}
	\int_{\mathbb R}|s-x_a|(-z_0'(s))\,\mathrm ds
	&\le\left|z_0^{-1}\!\left(\frac{1}{2}\right)-x_a\right|
	+\int_{-\infty}^{z_0^{-1}(1/2)}(1-z_0)\,\mathrm ds
	+\int_{z_0^{-1}(1/2)}^\infty z_0\,\mathrm ds\nonumber\\
	&\le Ch^{-m}.
\end{align}
Applying the Cauchy--Schwarz inequality to \eqref{eq:z0-L1} and \eqref{eq:z0-mom} together with $0\le z_0\le 1$ and $|q_y|\le Ch$ from \eqref{64}, we obtain
\begin{align}\label{172}
	\|q(z_0(x_1))-q(z_0)\|_{L^2(\Omega)}
	&\le Ch\left(\int_\Omega |z_0(x_1(x))-z_0(x)|\,\mathrm dx\right)^{1/2}\nonumber\\
	&\le Ch\bigl(1+h^{-\frac{m}{2}}\bigr)^{1/2}\le Ch^{\frac{1}{4}}.
\end{align}

Next, we define $z_*$ and $p_*$ by
\begin{align}\label{eq:zstar-pstar}
	z_*(r(x))=\bar Y(z_0(x)),\qquad
	p_*(\bar Y(y))=\frac{\bar Y'(y)\tilde p(y)}{1+\beta(q(y)-Q_+)}.
\end{align}
Differentiating \eqref{eq:zstar-pstar} and using \eqref{109} and \eqref{eq:z0-r-x1} gives
\begin{align}\label{173}
	(z_*)_r-p_*(z_*)=\frac{\bar Y'(z_0)}{b\bigl(1+\beta(q(z_0)-Q_+)\bigr)}\tilde F(x-\sigma T_0,T_0)\le0.
\end{align}
Squaring \eqref{173}, integrating over $\mathbb R$, and using $\|\tilde F(\cdot,T_0)\|_{L^2(\mathbb R)}^2\le bM(T_0)$ from \eqref{113} and \eqref{115}, we get
\begin{align}\label{eq:zstar-L2}
	\|(z_*)_r-p_*(z_*)\|_{L^2_r}\le C\sqrt{M(T_0)}.
\end{align}

To evolve the matched profile, we define
\begin{align}\label{eq:Dstar-qstar}
	D_*(p)=\bigl(1+\beta(P-Q_+)\bigr)^2T_PD(P)T_P^{-1},\qquad
	\widetilde Y=\bar Y(Y),\qquad
	h_*=\frac{h}{1+\beta(Q_--Q_+)},
\end{align}
where by \eqref{122} the stationary wave in $\rho=\phi(\xi)$ satisfies $F(p)-\sigma p=T_P\mathcal G_P=D_*(p)p_\rho$ and is parametrized as $q_*(\widetilde Y)$ with $\ell q_*(\widetilde Y)=h_*\widetilde Y$. Differentiating with respect to $\widetilde Y$ and using \eqref{106}, \eqref{120}, \eqref{eq:Dstar-qstar}, $\bar Y'=1+O(h)$, $\bar Y''=O(h)$, and $1+\beta(P-Q_+)=1+O(h)$, we obtain
\begin{align}\label{187}
	(q_*)_{\widetilde Y}&=h_*r_{\mathrm f}+O(h^2),\qquad
	|(q_*)_{\widetilde Y\widetilde Y}|\le Ch^2,\nonumber\\
	-p_*(\widetilde Y)&=\frac{a_0\gamma_3}{b_0}h^3\widetilde Y(1-\widetilde Y^3)(1+O(h)),\qquad
	|p_*'|\le Ch^m,
\end{align}
where $a_0=r_{\mathrm f}^TD^2\eta(Q_+)r_{\mathrm f}$ and
\begin{align*}
	b_0=\frac{1}{v_+\theta_+}\bigl[D_Q(u,\mathbf w,\mathbf b,\theta)(Q_+)r_{\mathrm f}\bigr]^T
	\operatorname{diag}\!\left(\left.\mu\right|_{Q_+},\lambda,\lambda,\nu,\nu,\frac{\kappa(\theta_+)}{\theta_+}\right)
	D_Q(u,\mathbf w,\mathbf b,\theta)(Q_+)r_{\mathrm f}.
\end{align*}
Since $D_*(0)=D(Q_+)$, we have $b=b_0/a_0$. Starting from $\widetilde Y(\rho,T_0)=z_*(\rho)$, we solve
\begin{align}\label{188}
	\widetilde Y_t=(J_9)_\rho,\qquad
	J_9=b\bigl[\widetilde Y_\rho-p_*(\widetilde Y)\bigr],\qquad
	k=-\widetilde Y_\rho.
\end{align}
By \eqref{113} and \eqref{173}, the initial data at $T_0$ satisfy
\begin{align*}
	0\le-J_9(\cdot,T_0)\le CM(T_0)\sqrt{\widetilde Y(\cdot,T_0)\bigl(1-\widetilde Y(\cdot,T_0)\bigr)},\qquad
	\|J_9(\cdot,T_0)\|_{H^1_\rho}\le C.
\end{align*}
Applying \eqref{112} and \eqref{114} to \eqref{188} with $M_*(T_0)=CM(T_0)$, and using \eqref{113}, we obtain
\begin{align}
	0\le-J_9&\le M_*(t)\sqrt{\widetilde Y(1-\widetilde Y)},\qquad
	k\ge|p_*(\widetilde Y)|,\qquad
	\|k\|_{L^\infty_\rho}\le C\bigl(h^m+M_*(t)\bigr),\label{189}\\
	\sup_{t\ge T_0}M_*(t)&\le\frac{C}{\sqrt{T_0}}.\label{190}
\end{align}
By \eqref{eq:z0-r-x1}, \eqref{173}, and \eqref{188}, we have $J_9\bigl(r(x),T_0\bigr)=\frac{\bar Y'(z_0(x))}{r'(x)}\tilde F(x-\sigma T_0,T_0)$, and differentiating in $\rho$ yields
\begin{align*}
	(J_9)_\rho\bigl(r(x),T_0\bigr)
	=\frac{1}{r'(x)}\partial_x\!\left(\frac{\bar Y'(z_0(x))}{r'(x)}\right)\tilde F(x-\sigma T_0,T_0)
	+\frac{\bar Y'(z_0(x))}{r'(x)^2}\tilde F_\xi(x-\sigma T_0,T_0).
\end{align*}
Using $r'=1+O(h)$, $|\bar Y'|+|\bar Y''|+|z_0'|\le C$, and \eqref{113}, \eqref{115}, \eqref{129}, and \eqref{142}, we change variables $\mathrm d\rho=r'(x)\,\mathrm dx$ to obtain
\begin{align*}
	\|(J_9)_\rho(\cdot,T_0)\|_{L^2_\rho}+\|(J_9)_\rho(\cdot,T_0)\|_{L^\infty_\rho}\le C.
\end{align*}
From \eqref{188}, $J_9$ solves $(J_9)_t=b(J_9)_{\rho\rho}-bp_*'(\widetilde Y)(J_9)_\rho$ with $\|p_*'\|_{L^\infty}\le Ch^m$ by \eqref{187}. Applying \eqref{117}, \eqref{129}, and \eqref{142} to \eqref{188} on $[T_0,\infty)$ yields \eqref{116}, \eqref{118}, \eqref{128}, and \eqref{143} with $J_9$ in place of $\tilde F$ and $\widetilde Y_\rho$ in place of $\tilde z_\xi$.

Using Duhamel's formula with the heat kernel $H_{b\tau'}$ in \eqref{110}, $\|\partial_\rho H_{b\tau'}\|_{L^1(\mathbb R)}\le C(\tau')^{-\frac{1}{2}}$, and Young's convolution inequality for $p\in\{2,\infty\}$, we obtain on $[T_0,T_0+1]$
\begin{align*}
	\sup_{0\le\tau'\le1}\|(J_9)_\rho(\cdot,T_0+\tau')\|_{L^p_\rho}
	\le\|(J_9)_\rho(\cdot,T_0)\|_{L^p_\rho}
	+Ch^m\sup_{0\le\tau'\le1}\|(J_9)_\rho(\cdot,T_0+\tau')\|_{L^p_\rho}.
\end{align*}
For every $t_2\ge T_0$, \eqref{189} together with $|J_9|\le bk$ and $\int_{\mathbb R}k\,\mathrm d\rho=1$ gives $\|J_9(\cdot,t_2)\|_{L^2_\rho}+\|J_9(\cdot,t_2)\|_{L^\infty_\rho}\le C$. Applying Duhamel's formula on $[t_2,t_2+1]$ with $\int_0^{\tau'}(\tau'-\tilde\tau)^{-\frac{1}{2}}\tilde\tau^{-\frac{1}{2}}\,\mathrm d\tilde\tau=\pi$ yields, for $p\in\{2,\infty\}$,
\begin{align*}
	\sup_{0<\tau'\le1}\sqrt{\tau'}\,\|(J_9)_\rho(\cdot,t_2+\tau')\|_{L^p_\rho}
	\le C\|J_9(\cdot,t_2)\|_{L^p_\rho}
	+Ch^m\sup_{0<\tau'\le1}\sqrt{\tau'}\,\|(J_9)_\rho(\cdot,t_2+\tau')\|_{L^p_\rho}.
\end{align*}
Absorbing the last terms for sufficiently small $h>0$ and evaluating the second inequality at $\tau'=1$ give
\begin{align}\label{eq:J9-rho-unif}
	\sup_{t\ge T_0}\bigl(\|(J_9)_\rho(\cdot,t)\|_{L^2_\rho}+\|(J_9)_\rho(\cdot,t)\|_{L^\infty_\rho}\bigr)\le C.
\end{align}

Since $\ell\bigl(\frac{1}{b}D_*(0)r_{\mathrm f}-r_{\mathrm f}\bigr)=0$, there exists $n_*\in\mathbb R^7$ with $|n_*|\le Ch$ solving
\begin{align}\label{eq:nstar}
	\bigl(D_pF(0)-c_{\mathrm f}(Q_+)\mathbb I_7\bigr)n_*=h_*\left(\frac{1}{b}D_*(0)r_{\mathrm f}-r_{\mathrm f}\right).
\end{align}
We define $p^a=q_*(\widetilde Y)+n_*J_9$. Using \eqref{121} with $\tilde n_y=0$, $q_*$, $p_*$, $J_9$, and $D_*$ in place of $q$, $\tilde p$, $\tilde F$, and $D$, we obtain
\begin{align}\label{eq:pa-res}
	p^a_t+\partial_\rho\bigl[F(p^a)-\sigma p^a-D_*(p^a)p^a_\rho\bigr]=\partial_\rho R_1+R_0,
\end{align}
where
\begin{align*}
	R_1&=-\bigl[D_*(p^a)-D_*(q_*)\bigr](q_*)_{\widetilde Y}\widetilde Y_\rho,\\
	R_0&=-(q_*)_{\widetilde Y\widetilde Y}\widetilde Y_\rho J_9-bn_*p_*'(\widetilde Y)(J_9)_\rho\\
	&\quad+\partial_\rho\biggl[\left((q_*)_{\widetilde Y}-\frac{1}{b}D_*(q_*)(q_*)_{\widetilde Y}\right)J_9+F(p^a)-F(q_*)-\sigma n_*J_9\\
	&\qquad\qquad+\bigl(b\mathbb I_7-D_*(p^a)\bigr)n_*(J_9)_\rho\biggr].
\end{align*}
By \eqref{187}, \eqref{188}, \eqref{190}, and \eqref{eq:nstar}, the analogues of \eqref{132} and \eqref{eq:Jdiff-L1} hold for $p^a$, together with
\begin{align*}
	|R_1|\le Ch^2k|J_9|,\qquad
	\bigl|-(q_*)_{\widetilde Y\widetilde Y}\widetilde Y_\rho J_9-bn_*p_*'(\widetilde Y)(J_9)_\rho\bigr|\le Ch^2k|J_9|+Ch^{m+1}|(J_9)_\rho|.
\end{align*}
Combining these bounds with \eqref{116}, \eqref{128}, \eqref{eq:Jdiff-L1}, and \eqref{eq:pa-res}, we deduce \eqref{191}.

To impose the wall boundary value, we define
\begin{align}\label{eq:p-cutoff}
	p=\frac{Q_--Q_+}{1+\beta(Q_--Q_+)}
	+\tilde\chi(\rho+a_1t)\left(p^a-\frac{Q_--Q_+}{1+\beta(Q_--Q_+)}\right),\qquad
	P=Q_++\frac{p}{1-\beta p}.
\end{align}
At $T_0$, combining \eqref{165}, \eqref{173}, \eqref{eq:zstar-L2}, and $|n_*|\le Ch$ yields
\begin{align}\label{eq:nstar-T0}
	\bigl\|n_*J_9\bigl(y(\cdot,T_0)-S(T_0),T_0\bigr)\bigr\|_{L^2(\Omega)}
	\le Ch\|(z_*)_r-p_*(z_*)\|_{L^2_r}\le Ch\sqrt{M(T_0)}.
\end{align}
By \eqref{eq:z0-r-x1}, $r(x_a)=0$ and $r'=1+O(h)$ imply that $x-\sigma T_0\le-\frac{a_1}{3}T_0$ when $r(x)\le2-a_1T_0$. Repeating the proof of \eqref{125} with $\frac{a_1}{12}$ in place of $\frac{\sigma}{2}$ gives $1-\tilde z(\xi,t)\le C\exp\bigl(c(\xi+\frac{a_1}{12}t)\bigr)$ for a constant $c>0$ independent of $h$. By \eqref{113}, \eqref{165}, and \eqref{173}, we obtain
\begin{align}\label{eq:cutoff-T0}
	&\left\|\bigl(1-\tilde\chi(\rho+a_1T_0)\bigr)\left(p^a(\rho,T_0)-\frac{Q_--Q_+}{1+\beta(Q_--Q_+)}\right)\right\|_{L^2(\Omega)}^2\nonumber\\
	&\quad\le Ch^2\int_{-\infty}^{-\frac{a_1}{3}T_0}e^{c(\xi+\frac{a_1}{12}T_0)}\,\mathrm d\xi
	\le Ch^2e^{-\frac{ca_1}{4}T_0},
\end{align}
where $\rho=y(x,T_0)-S(T_0)=r(x_1(x))$ and we changed variables to $x_1$ using $y_x\ge\frac{1}{10}$ and $r'=1+O(h)$. Combining \eqref{86}, \eqref{eq:Q-qz0}, \eqref{172}, \eqref{eq:p-cutoff}, \eqref{eq:nstar-T0}, and \eqref{eq:cutoff-T0} on the common compact positive state range yields \eqref{174}.

For $t\ge T_0$, integrating \eqref{188} with $\|J_9\|_{L^1_\rho}\le b$ conserves the signed mass of $\widetilde Y$, and integrating $\widetilde Y_\rho\le p_*(\widetilde Y)$ from $\widetilde Y^{-1}(\frac{1}{2},t)$ yields $L^1$ tails of size $Ch^{-m}$, so as in \eqref{eq:z0-med}--\eqref{eq:z0-mom} we obtain
\begin{align}\label{192}
	\left|\widetilde Y^{-1}\!\left(\frac{1}{2},t\right)\right|\le Ch^{-m},\qquad
	\sup_{\rho\le-a_1t+3}\bigl(1-\widetilde Y+|J_9|+k\bigr)\le Ce^{-ch^mt}.
\end{align}
Multiplying $(J_9)_t=b(J_9)_{\rho\rho}-bp_*'(\widetilde Y)(J_9)_\rho$ from \eqref{188} by $\chi_1(\rho+a_1t)^2J_9$, integrating over $\mathbb R$, and applying Young's inequality with \eqref{192} on $\operatorname{supp}\chi_1$ as in \eqref{125}, we deduce that
\begin{align}\label{193}
	\int_j^{j+1}\!\int_{0<\rho+a_1\tau<2}|(J_9)_\rho|^2\,\mathrm d\rho\,\mathrm d\tau
	\le Ce^{-ch^mj},\qquad j\ge T_0,
\end{align}
with the same bound on $[T_0,\lfloor T_0\rfloor+1]$.

Using \eqref{12}, \eqref{eq:pa-res}, and \eqref{eq:p-cutoff}, we obtain $p_t+\partial_\rho\bigl[F(p)-\sigma p-D_*(p)p_\rho\bigr]=\partial_\rho\widehat R_1+\widehat R_0$, where
\begin{align*}
	\widehat R_1&=\tilde\chi(\rho+a_1t)R_1+\bigl[F(p)-\sigma p-D_*(p)p_\rho\bigr]
	-\tilde\chi(\rho+a_1t)\bigl[F(p^a)-\sigma p^a-D_*(p^a)p^a_\rho\bigr],\\
	\widehat R_0&=\tilde\chi(\rho+a_1t)R_0+a_1\tilde\chi'(\rho+a_1t)\left(p^a-\frac{Q_--Q_+}{1+\beta(Q_--Q_+)}\right)\\
	&\quad+\tilde\chi'(\rho+a_1t)\bigl[F(p^a)-\sigma p^a-D_*(p^a)p^a_\rho-R_1\bigr].
\end{align*}
By \eqref{12} and \eqref{eq:p-cutoff}, both $\widehat R_1-\tilde\chi R_1$ and $\widehat R_0-\tilde\chi R_0$ are supported in $0<\rho+a_1t<2$, and $\widehat R_1=0$ for $\rho+a_1t\le0$. On $0<\rho+a_1t<2$, using $|n_*|\le Ch$, \eqref{192}, and \eqref{193} and applying the Cauchy--Schwarz inequality over each unit time interval, we obtain
\begin{align}\label{194}
	\int_{T_0}^\infty\bigl(\|\widehat R_1-\tilde\chi R_1\|_{L^2_\rho}+\|\widehat R_0-\tilde\chi R_0\|_{L^2_\rho}\bigr)\,\mathrm d\tau
	\le Ch\sum_{j\ge\lfloor T_0\rfloor}e^{-ch^mj}
	\le Ch^{1-m}e^{-ch^mT_0}
	=Ch^{1-m+cA}.
\end{align}
Combining \eqref{191} with \eqref{194} gives \eqref{eq:191-cut}. Moreover, differentiating $p^a=q_*(\widetilde Y)+n_*J_9$ gives $p^a_\rho=-(q_*)_{\widetilde Y}k+n_*(J_9)_\rho$, where $|(q_*)_{\widetilde Y}|+|n_*|\le Ch$ and $\|k\|_{L^2_\rho}^2\le\|k\|_{L^\infty_\rho}\int_{\mathbb R}k\,\mathrm d\rho\le C$ by \eqref{189}--\eqref{190}. Together with \eqref{eq:p-cutoff}, \eqref{192}, and \eqref{eq:J9-rho-unif}, this yields \eqref{eq:m3-Prho-unif}. Finally, if $y(0,t)-S(t)<-2a_1t$, then $\rho+a_1t<0$ near $x=0$, so \eqref{eq:p-cutoff} gives $P=Q_-$ and $\widehat R_1=0$ near $x=0$.
\end{proof}

Using Lemma~\ref{73}, we next derive a weighted coercivity inequality on a half-line with a reduced diffusion weight on a set of finite measure.

\begin{lemma}\label{lem:weighted}
Let $i\in\{1,2,3\}$, $\rho_0\in\mathbb R$, $Y_0\in(0,1]$, $b_N\in(0,1]$, and $d_h>0$. Let $\hat Y:(\rho_0,\infty)\to(0,Y_0)$ be locally absolutely continuous and strictly decreasing, and let $G\subset(\rho_0,\infty)$ be measurable with $G^c=(\rho_0,\infty)\setminus G$, satisfying
\begin{gather*}
	\lim_{\rho\to\rho_0^+}\hat Y(\rho)=Y_0,\qquad
	\lim_{\rho\to\infty}\hat Y(\rho)=0,\\
	-\hat Y_\rho\ge d_h\hat Y(1-\hat Y^i),\qquad
	d_h\le Ch^i,\qquad
	|G^c|\le C_1
\end{gather*}
for constants $C,C_1>0$ independent of $h$, with $C$ also independent of $C_1,b_N$. Then there exist constants $c_0,C_0>0$ independent of $C_1,b_N,h$ such that for every bounded, locally absolutely continuous function $\alpha$ on $(\rho_0,\infty)$ with $\alpha_\rho\in L^2(\rho_0,\infty)$ and for sufficiently small $h>0$ depending on $C_1,b_N$,
\begin{align}
	&\int_{\rho_0}^\infty(\mathbf{1}_G+b_N\mathbf{1}_{G^c})|\alpha_\rho|^2\,\mathrm d\rho
	+C_0d_h\left(\frac{1}{Y_0}\int_0^{Y_0}\alpha\bigl(\hat Y^{-1}(y)\bigr)\,\mathrm dy\right)^2\nonumber\\
	&\quad-d_h\int_0^{Y_0}\left(\frac{i(i+1)}{2}y^{i-1}+\frac{5}{4}\mathbf{1}_{\{i=2\}}\right)\alpha\bigl(\hat Y^{-1}(y)\bigr)^2\,\mathrm dy\nonumber\\
	&\quad\ge c_0b_N\int_{\rho_0}^\infty|\alpha_\rho|^2\,\mathrm d\rho
	+\frac{c_0d_h}{Y_0}\int_0^{Y_0}\alpha\bigl(\hat Y^{-1}(y)\bigr)^2\,\mathrm dy.\label{178}
\end{align}
\end{lemma}

\begin{proof}
We define
\begin{align*}
	g(\rho)=\alpha(\rho)-\int_{\rho_0}^\rho\mathbf{1}_{G^c}(r)\alpha_\rho(r)\,\mathrm dr,
\end{align*}
so that $g_\rho=\mathbf{1}_G\alpha_\rho$. Using $-\hat Y_\rho\ge d_h\hat Y(1-\hat Y^i)$, changing variables $y=\hat Y(\rho)$, and applying the Cauchy--Schwarz inequality, we obtain
\begin{align}
	\|\alpha-g\|_{L^\infty(\rho_0,\infty)}^2&\le|G^c|\int_{G^c}|\alpha_\rho|^2\,\mathrm d\rho,\nonumber\\
	\int_G|\alpha_\rho|^2\,\mathrm d\rho&\ge d_h\int_0^{Y_0}y(1-y^i)\bigl|\partial_y\bigl(g(\hat Y^{-1}(y))\bigr)\bigr|^2\,\mathrm dy.\label{179}
\end{align}
Since $-\hat Y_\rho$ is bounded below by a positive constant on every compact subinterval of $(0,Y_0)$, the inverse $\hat Y^{-1}$ is locally Lipschitz on $(0,Y_0)$, and \eqref{179} shows that $y\mapsto g\bigl(\hat Y^{-1}(y)\bigr)$ is bounded, locally absolutely continuous on $(0,Y_0)$, and satisfies the integrability assumption of Lemma~\ref{73}.

Applying \eqref{82} for $i=1,3$ and \eqref{83} for $i=2$ to $y\mapsto g\bigl(\hat Y^{-1}(y)\bigr)$ with the constant $C\ge1$ from Lemma~\ref{73}, multiplying by $d_h$, and adding $(1-C^{-1})\Bigl(\int_G|\alpha_\rho|^2\,\mathrm d\rho-d_h\int_0^{Y_0}y(1-y^i)\bigl|\partial_y\bigl(g(\hat Y^{-1}(y))\bigr)\bigr|^2\,\mathrm dy\Bigr)\ge0$ from \eqref{179}, we obtain
\begin{align}
	&\int_{\rho_0}^\infty(\mathbf{1}_G+b_N\mathbf{1}_{G^c})|\alpha_\rho|^2\,\mathrm d\rho
	+Cd_h\left(\frac{1}{Y_0}\int_0^{Y_0}g\bigl(\hat Y^{-1}(y)\bigr)\,\mathrm dy\right)^2\nonumber\\
	&\quad-d_h\int_0^{Y_0}\left(\frac{i(i+1)}{2}y^{i-1}+\frac{5}{4}\mathbf{1}_{\{i=2\}}\right)g\bigl(\hat Y^{-1}(y)\bigr)^2\,\mathrm dy\nonumber\\
	&\quad\ge C^{-1}\int_G|\alpha_\rho|^2\,\mathrm d\rho
	+b_N\int_{G^c}|\alpha_\rho|^2\,\mathrm d\rho
	+\frac{C^{-1}d_h}{Y_0}\int_0^{Y_0}g\bigl(\hat Y^{-1}(y)\bigr)^2\,\mathrm dy.\label{eq:g-coerc}
\end{align}
Applying Young's inequality, for every $\epsilon\in(0,1)$, we have
\begin{align}
	|g^2-\alpha^2|&\le\epsilon\alpha^2+(1+\epsilon^{-1})\|\alpha-g\|_{L^\infty(\rho_0,\infty)}^2,\nonumber\\
	\left(\frac{1}{Y_0}\int_0^{Y_0}g\bigl(\hat Y^{-1}(y)\bigr)\,\mathrm dy\right)^2
	&\le2\left(\frac{1}{Y_0}\int_0^{Y_0}\alpha\bigl(\hat Y^{-1}(y)\bigr)\,\mathrm dy\right)^2+2\|\alpha-g\|_{L^\infty(\rho_0,\infty)}^2.\label{180}
\end{align}

Since $\frac{i(i+1)}{2}y^{i-1}+\frac{5}{4}\mathbf{1}_{\{i=2\}}\le6$ and $Y_0\in(0,1]$, we choose $\epsilon\in(0,1)$ depending only on $C$ in \eqref{eq:g-coerc} such that $(6+C^{-1})\epsilon\le\frac{1}{2}C^{-1}$. Substituting \eqref{179} and \eqref{180} into \eqref{eq:g-coerc} and choosing $h>0$ sufficiently small depending on $C_1,b_N$ so that
\begin{align*}
	\bigl(2C+(6+C^{-1})(1+\epsilon^{-1})\bigr)d_h|G^c|\le\frac{b_N}{2},
\end{align*}
we obtain \eqref{178} with $C_0=2C$ and $c_0=\min\bigl\{\frac{1}{2}C^{-1},\frac{1}{2}\bigr\}$ since $b_N\le1$.
\end{proof}

We now establish the large-time weighted relative entropy estimates on $[T_0,T]$ for $m\in\{1,2,3\}$, where $Q$ satisfies \eqref{eq:state-range} along the local center and $h>0$ is chosen sufficiently small depending on $N$ after fixing the parameters of the center. For $m=1$ and fixed constants $K,L>0$, we set
\begin{gather}
	T_0=h^{-1}|\log h|,\qquad
	s(T_0)=s_0+\sigma T_0,\qquad
	P(x,t)=q\bigl(x,s(t)\bigr),\nonumber\\
	W(x,t)=1+Lh\bigl(1-Y(x-s(t))\bigr),\qquad
	s'(t)=\sigma-\tilde\chi(1+t-T_0)Kh^{-1}\partial_s J_7,\label{eq:center-m1}
\end{gather}
where $q$ is given by \eqref{99}.

\begin{lemma}\label{lem:linear}
Let $m=1$. There exist constants $K,c>0$ independent of $N,h,T$ and constants $L,c_N>0$ independent of $h,T$ such that \eqref{eq:center-m1} admits a unique local $C^1$ center $s(t)$, which under \eqref{eq:state-range} extends to $[T_0,T]$ with $\frac{\sigma}{2}\le s'(t)\le\frac{3\sigma}{2}$ and satisfies, for all $t\in[T_0,T]$,
\begin{align}\label{235}
	&J_7(t)+c\int_{T_0}^t\Bigl(J_3(\tau)+h|s'(\tau)-\sigma|^2\Bigr)\,\mathrm d\tau\nonumber\\
	&\quad+c_Nh\int_{T_0}^t\!\int_2^\infty\bigl(-Y'(x-s(\tau))\bigr)|Q-P|^2\,\mathrm dx\,\mathrm d\tau
	\le J_7(T_0)+1.
\end{align}
\end{lemma}

\begin{proof}
Differentiating $J_7$ with respect to $s$ at fixed $Q$ gives
\begin{align}\label{227}
	\partial_s J_7=-\int_\Omega W_x\eta(Q\mid P)\,\mathrm dx
	+\int_\Omega W\tilde\chi\bar Q'(x-s)^TD^2\eta(P)(Q-P)\,\mathrm dx.
\end{align}
By \eqref{64}, \eqref{65}, \eqref{eq:center-m1}, and \eqref{227}, $\partial_s J_7$ is locally Lipschitz in $s$, so \eqref{eq:center-m1} admits a unique local $C^1$ center $s(t)$, and for sufficiently small $h>0$,
\begin{align}\label{eq:m1-center-est}
	-(s'-\sigma)\partial_s J_7&=\tilde\chi(1+t-T_0)Kh^{-1}|\partial_s J_7|^2\ge K^{-1}h|s'-\sigma|^2,\nonumber\\
	|\partial_s J_7|&\le C_{N,L}h^{\frac{3}{2}},\qquad
	s'(T_0)=\sigma,\qquad
	\frac{\sigma}{2}\le s'(t)\le\frac{3\sigma}{2},
\end{align}
where $s(t)$ thus extends to $[T_0,T]$.

Since $W_s=-W_x$, integrating $-W\bigl(D\eta(Q)-D\eta(P)\bigr)\mathcal G(P,P_x)_x$ by parts in \eqref{103} yields
\begin{align}
	&\frac{\mathrm d}{\mathrm dt}J_7(t)
	+\int_\Omega W\partial_x\bigl(D\eta(Q)-D\eta(P)\bigr)
	\bigl[\mathcal G(Q,Q_x)-\mathcal G(P,P_x)\bigr]\,\mathrm dx
	-(s'-\sigma)\partial_s J_7\nonumber\\
	&\quad=\int_\Omega W_x\Bigl[j(Q,P)-\sigma\eta(Q\mid P)
	-\bigl(D\eta(Q)-D\eta(P)\bigr)\bigl(\mathcal G(Q,Q_x)-\mathcal G(P,P_x)\bigr)\Bigr]\,\mathrm dx\nonumber\\
	&\qquad-\int_\Omega W P_x^TD^2\eta(P)
	\bigl[\mathcal F(Q)-\mathcal F(P)-D\mathcal F(P)(Q-P)\bigr]\,\mathrm dx\nonumber\\
	&\qquad+\int_\Omega W\bigl[D\eta(Q)-D\eta(P)-(Q-P)^TD^2\eta(P)\bigr]\mathcal G(P,P_x)_x\,\mathrm dx\nonumber\\
	&\qquad-\int_\Omega W(Q-P)^TD^2\eta(P)
	\bigl[\sigma P_s+\mathcal F(P)_x-\mathcal G(P,P_x)_x\bigr]\,\mathrm dx,\label{104}
\end{align}
where the wall terms vanish by \eqref{102}.

On $[0,2]$, decomposing the diffusive flux difference in \eqref{104} as in \eqref{146} yields the $[0,2]$ contribution to $J_3$ together with remainders controlled by $|P_x|\le Che^{-chs}$ and $|W_x|\le C_Lh^2e^{-chs}$ from \eqref{63}--\eqref{64} and \eqref{100}. Applying Young's inequality bounds all remaining terms in \eqref{104} on $[0,2]$ by $\epsilon J_3+C_{N,L,\epsilon}he^{-chs}$ for every $\epsilon\in(0,1)$, while \eqref{eq:m1-center-est} with $s(T_0)\ge\sigma h^{-1}|\log h|$ yields
\begin{align}\label{eq:m1-cutoff-int}
	\int_{T_0}^t he^{-chs(\tau)}\,\mathrm d\tau
	\le\frac{2}{c\sigma}e^{-chs(T_0)}\le\frac{2}{c\sigma}h^{c\sigma}.
\end{align}

On $[2,\infty)$, we have $P(x,t)=\bar Q(x-s)=q\bigl(Y(x-s)\bigr)$, $W_x=Lh\bigl(-Y'(x-s)\bigr)$, and $P_x=-q_y\bigl(Y(x-s)\bigr)\bigl(-Y'(x-s)\bigr)$, with $Y_0=Y(2-s)\ge\frac{1}{2}$ for small $h$. By \eqref{63}--\eqref{65},
\begin{align*}
	|P_x|+|W_x|\le C_Lh\bigl(-Y'(x-s)\bigr),\qquad
	|\partial_x\mathcal G(P,P_x)|\le Ch^2\bigl(-Y'(x-s)\bigr),\qquad
	\|Y'\|_{L^\infty(\mathbb R)}\le Ch.
\end{align*}
Using \eqref{38} and \eqref{146} and applying Young's inequality to the diffusion remainders in \eqref{104} on $[2,\infty)$, we obtain
\begin{align}
	&C_N\int_2^\infty\bigl(|P_x|+|W_x|\bigr)|Q-P||l_x|\,\mathrm dx
	+C_N\int_2^\infty\bigl(|W_x||P_x|+|\partial_x\mathcal G(P,P_x)|\bigr)|Q-P|^2\,\mathrm dx\nonumber\\
	&\quad\le\epsilon J_3+C_{N,L,\epsilon}h^2\int_2^\infty\bigl(-Y'(x-s)\bigr)|Q-P|^2\,\mathrm dx.\label{eq:m1-diff-rem}
\end{align}
The remaining flux integrals in \eqref{104} on $[2,\infty)$ combine as
\begin{align}\label{228}
	\int_2^\infty\bigl(-Y'(x-s)\bigr)\Bigl(Lh\bigl[j(Q,P)-\sigma\eta(Q\mid P)\bigr]
	+Wq_y^TD^2\eta(P)\bigl[\mathcal F(Q)-\mathcal F(P)-D\mathcal F(P)(Q-P)\bigr]\Bigr)\,\mathrm dx.
\end{align}

We set $G=\{x\ge2:|Q(x,t)-P(x,t)|<d\}$ and $G^c=[2,\infty)\setminus G$ for $d>0$ to be chosen small. On $G$, we decompose $Q-P=ar_{\mathrm f}(P)+\hat n$ with $\ell_{\mathrm f}(P)\hat n=0$ and $\ell_{\mathrm f}(P)r_{\mathrm f}(P)=1$. By \eqref{11} and \eqref{38}, at $Q=P$ we have
\begin{align}\label{eq:m1-decomp}
	D_Q(j-\sigma\eta)=0,&\qquad
	D_Q^2(j-\sigma\eta)=D^2\eta(P)\bigl(D\mathcal F(P)-\sigma\mathbb I_7\bigr),\nonumber\\
	\hat n^TD^2\eta(P)\bigl(D\mathcal F(P)-\sigma\mathbb I_7\bigr)\hat n\le -c|\hat n|^2,&\qquad
	r_{\mathrm f}(P)^TD^2\eta(P)\bigl(D\mathcal F(P)-\sigma\mathbb I_7\bigr)\hat n=0,\nonumber\\
	\ell D^2\mathcal F(Q_+)[r_{\mathrm f},r_{\mathrm f}]=2\gamma_1,&\qquad
	\mathcal F(Q)-\mathcal F(P)-D\mathcal F(P)(Q-P)\nonumber\\
	&\qquad=\frac{1}{2}D^2\mathcal F(P)[Q-P,Q-P]+O(|Q-P|^3).
\end{align}

With $b_0$ from \eqref{187}, we define the fast projection of $l$ by
\begin{align}\label{eq:alpha-def}
	\alpha=\frac{1}{b_0v_+\theta_+}\bigl[D_Q(u,\mathbf w,\mathbf b,\theta)(Q_+)r_{\mathrm f}\bigr]^T
	\operatorname{diag}\!\left(\left.\mu\right|_{Q_+},\lambda,\lambda,\nu,\nu,\frac{\kappa(\theta_+)}{\theta_+}\right)l.
\end{align}
Since $q_y=h(r_{\mathrm f}+O(h))$ by \eqref{106} and $l=aD_Q(u,\mathbf w,\mathbf b,\theta)(Q_+)r_{\mathrm f}+O\bigl((h+d)|a|+|\hat n|\bigr)$ on $G$, Taylor's formula with \eqref{eq:m1-decomp} and \eqref{eq:alpha-def} yields, on $G$,
\begin{align}\label{229}
	j(Q,P)-\sigma\eta(Q\mid P)&\le -c|\hat n|^2+C(h+d)a^2,\nonumber\\
	\Bigl|q_y^TD^2\eta(P)\bigl[\mathcal F(Q)-\mathcal F(P)-D\mathcal F(P)(Q-P)\bigr]-a_0\gamma_1ha^2\Bigr|
	&\le Ch\bigl[(h+d)a^2+|a||\hat n|+|\hat n|^2\bigr],\nonumber\\
	|\alpha-a|&\le C\bigl[(h+d)|a|+|\hat n|\bigr].
\end{align}
At $l=0$, we have $j(Q,P)=0$ and $\eta(Q\mid P)\ge c_N|Q-P|^2$ by \eqref{86}, where $c_N>0$ is independent of $d$. By compactness, for each $d>0$ there exists $\rho_N(d)>0$ such that on $G^c$ with $|l|\le\rho_N(d)$,
\begin{align}\label{230}
	j(Q,P)-\sigma\eta(Q\mid P)&\le -c_N|Q-P|^2,\nonumber\\
	\Bigl|Wq_y^TD^2\eta(P)\bigl[\mathcal F(Q)-\mathcal F(P)-D\mathcal F(P)(Q-P)\bigr]\Bigr|&\le C_Nh|Q-P|^2.
\end{align}

When $\|l\|_{L^\infty(\Omega)}>\rho_N(d)$, applying the Gagliardo--Nirenberg inequality together with \eqref{140} gives, for sufficiently small $h>0$,
\begin{align}\label{eq:m1-large-l}
	&\rho_N(d)^4<\|l\|_{L^\infty(\Omega)}^4\le4\|l\|_{L^2(\Omega)}^2\|l_x\|_{L^2(\Omega)}^2\le C_NJ_3,\nonumber\\
	&h\int_2^\infty\bigl(-Y'(x-s)\bigr)|Q-P|^2\,\mathrm dx\le C_Nh^2\le c_NJ_3,\nonumber\\
	&\int_2^\infty\bigl(-Y'(x-s)\bigr)\Bigl|Lh(j-\sigma\eta)+Wq_y^TD^2\eta(P)\bigl[\mathcal F(Q)-\mathcal F(P)-D\mathcal F(P)(Q-P)\bigr]\Bigr|\,\mathrm dx\nonumber\\
	&\quad\le C_{N,L}h\le\frac{1}{4}J_3.
\end{align}

When $\|l\|_{L^\infty(\Omega)}\le\rho_N(d)$, using $W=1+O(Lh)$, applying Young's inequality to $|a||\hat n|$, and substituting \eqref{229} and \eqref{230} into \eqref{228}, we obtain, for $d,h$ sufficiently small,
\begin{align}\label{231}
	&\int_2^\infty\bigl(-Y'(x-s)\bigr)\Bigl(Lh\bigl[j(Q,P)-\sigma\eta(Q\mid P)\bigr]
	+Wq_y^TD^2\eta(P)\bigl[\mathcal F(Q)-\mathcal F(P)-D\mathcal F(P)(Q-P)\bigr]\Bigr)\,\mathrm dx\nonumber\\
	&\quad\le a_0\gamma_1h\int_2^\infty\bigl(-Y'(x-s)\bigr)\alpha^2\,\mathrm dx
	+\epsilon h\int_G\bigl(-Y'(x-s)\bigr)a^2\,\mathrm dx\nonumber\\
	&\qquad-cLh\int_G\bigl(-Y'(x-s)\bigr)|\hat n|^2\,\mathrm dx
	-c_NLh\int_{G^c}\bigl(-Y'(x-s)\bigr)|Q-P|^2\,\mathrm dx.
\end{align}

Applying the Cauchy--Schwarz inequality to \eqref{eq:alpha-def} gives
\begin{align}\label{eq:m1-alpha-grad}
	b_0|\alpha_x|^2
	&=b_0^{-1}\left|\frac{1}{v_+\theta_+}\bigl[D_Q(u,\mathbf w,\mathbf b,\theta)(Q_+)r_{\mathrm f}\bigr]^T
	\operatorname{diag}\!\left(\left.\mu\right|_{Q_+},\lambda,\lambda,\nu,\nu,\frac{\kappa(\theta_+)}{\theta_+}\right)l_x\right|^2\nonumber\\
	&\le\frac{1}{v_+\theta_+}l_x^T
	\operatorname{diag}\!\left(\left.\mu\right|_{Q_+},\lambda,\lambda,\nu,\nu,\frac{\kappa(\theta_+)}{\theta_+}\right)l_x,
\end{align}
so the integrand of $J_3$ is at least $\bigl(1-C(d+h)\bigr)b_0|\alpha_x|^2$ on $G$ and at least $c_N|\alpha_x|^2$ on $G^c$. By \eqref{63} and \eqref{eq:state-range}, we have
\begin{align*}
	|G^c|\le d^{-2}\|Q-P\|_{L^2(\Omega)}^2\le C_Nd^{-2},\qquad
	-Y'(x-s)\ge(1-Ch)\frac{a_0\gamma_1}{b_0}hY(x-s)\bigl(1-Y(x-s)\bigr).
\end{align*}
Applying \eqref{178} with $i=1$, $\rho_0=2$, and $\hat Y(x)=Y(x-s)$ after reserving a fixed small fraction of $J_3$, using \eqref{eq:m1-alpha-grad}, and changing variables $y=Y(x-s)$ in the $(0,Y_0)$ integrals, we deduce, for $d,h$ sufficiently small,
\begin{align}\label{232}
	J_3-a_0\gamma_1h\int_2^\infty\bigl(-Y'(x-s)\bigr)\alpha^2\,\mathrm dx
	&\ge cJ_3+ch\int_2^\infty\bigl(-Y'(x-s)\bigr)\alpha^2\,\mathrm dx\nonumber\\
	&\quad-C_0h\left(\frac{1}{Y_0}\int_2^\infty\bigl(-Y'(x-s)\bigr)\alpha\,\mathrm dx\right)^2,
\end{align}
where by \eqref{179} and $Ch|G^c|\le\frac{b_N}{2}$ for small $h$, the constants $c,C_0>0$ in \eqref{232} are independent of $N,d,h$.

For $Ld\le1$, we have
\begin{align*}
	\int_{G^c}\bigl(-Y'(x-s)\bigr)\,\mathrm dx&\le Ch|G^c|\le C_Nd^{-2}h,\qquad
	\sup_{[0,2]}\bigl(-Y'(x-s)\bigr)\le Che^{-chs},\\
	h^{-1}\int_G|W_x|\eta(Q\mid P)\,\mathrm dx&\le CLd\int_G\bigl(-Y'(x-s)\bigr)|Q-P|\,\mathrm dx.
\end{align*}
Combining \eqref{227} with \eqref{229} and applying the Cauchy--Schwarz inequality on $G^c$ gives
\begin{align}\label{233}
	\left|h^{-1}\partial_s J_7+a_0\int_2^\infty\bigl(-Y'(x-s)\bigr)\alpha\,\mathrm dx\right|
	&\le C_L(h+d)\int_G\bigl(-Y'(x-s)\bigr)|a|\,\mathrm dx
	+C\int_G\bigl(-Y'(x-s)\bigr)|\hat n|\,\mathrm dx\nonumber\\
	&\quad+C_{N,L}d^{-1}\sqrt{h}\left(\int_{G^c}\bigl(-Y'(x-s)\bigr)|Q-P|^2\,\mathrm dx\right)^{\frac{1}{2}}
	+C_{N,L}he^{-chs}.
\end{align}
Squaring \eqref{233}, using $Y_0\ge\frac{1}{2}$, applying the Cauchy--Schwarz inequality with $\int_2^\infty\bigl(-Y'(x-s)\bigr)\,\mathrm dx\le1$, and choosing $K>0$ sufficiently large in terms of $C_0,a_0$, we obtain
\begin{align}\label{234}
	C_0h\left(\frac{1}{Y_0}\int_2^\infty\bigl(-Y'(x-s)\bigr)\alpha\,\mathrm dx\right)^2
	&\le\frac{K}{2h}|\partial_s J_7|^2
	+C_{K,L}(h+d)^2h\int_G\bigl(-Y'(x-s)\bigr)a^2\,\mathrm dx\nonumber\\
	&\quad+C_Kh\int_G\bigl(-Y'(x-s)\bigr)|\hat n|^2\,\mathrm dx\nonumber\\
	&\quad+C_{N,L,K}d^{-2}h^2\int_{G^c}\bigl(-Y'(x-s)\bigr)|Q-P|^2\,\mathrm dx
	+C_{N,L,K}h^3e^{-2chs}.
\end{align}

On $[T_0,T_0+1]$, applying the Cauchy--Schwarz inequality gives
\begin{align}\label{eq:m1-turnon}
	C_0h\left(\frac{1}{Y_0}\int_2^\infty\bigl(-Y'(x-s)\bigr)\alpha\,\mathrm dx\right)^2
	\le\frac{C_0h}{Y_0}\int_2^\infty\bigl(-Y'(x-s)\bigr)\alpha^2\,\mathrm dx
	\le C_Nh\|Y'\|_{L^\infty(\mathbb R)}\|l\|_{L^2(\Omega)}^2\le C_Nh^2.
\end{align}
On $G$, \eqref{229} yields $a^2\le C(\alpha^2+|\hat n|^2)$. Choosing $\epsilon>0$ small and $L>0$ large depending on $N,K$, then $d>0$ small depending on $K,L$, and finally $h>0$ small depending on $N,K,L,d,\epsilon$, we combine \eqref{eq:m1-center-est}--\eqref{104}, \eqref{eq:m1-diff-rem}, and \eqref{eq:m1-large-l}--\eqref{eq:m1-turnon} to obtain
\begin{align*}
	&\frac{\mathrm d}{\mathrm dt}J_7(t)+c\bigl(J_3(t)+h|s'(t)-\sigma|^2\bigr)
	+c_Nh\int_2^\infty\bigl(-Y'(x-s(t))\bigr)|Q-P|^2\,\mathrm dx\\
	&\quad\le C_{N,L,\epsilon}he^{-chs(t)}+C_Nh^2\mathbf{1}_{[T_0,T_0+1]}(t).
\end{align*}
Integrating over $[T_0,t]$ and using \eqref{eq:m1-cutoff-int} yields \eqref{235}.
\end{proof}

For $m=3$, we fix $A\ge1$ sufficiently large, choose a constant $a_1>0$ so that \eqref{177} gives $y(0,t)-S(t)<-2a_1t$ for $t\ge T_0$, and let $P(\rho,t)$ be the comparison profile from Lemma~\ref{lem:cubic-comparison} with $\widetilde Y$ and $k$ given by \eqref{188}. In $J_7$ and \eqref{175}, for fixed constants $K_1,L>0$, we set
\begin{align*}
	W(\rho,t)=1+Lh\bigl(1-\widetilde Y(\rho,t)\bigr),\qquad
	\delta(t)=-K_1h\,\partial_S J_7.
\end{align*}

\begin{lemma}\label{lem:cubic}
Let $m=3$. There exist constants $K_1,c>0$ independent of $N,h,T$ and constants $L,c_N>0$ independent of $h,T$ such that \eqref{175} admits a unique local $C^1$ center $s(t)$. Under \eqref{eq:state-range}, $s(t)$ extends to $[T_0,T]$ with $\frac{\sigma}{2}\le s'(t)\le\frac{3\sigma}{2}$ and satisfies, for all $t\in[T_0,T]$,
\begin{align}\label{251}
	&J_7(t)+c\int_{T_0}^t\Bigl(J_3(\tau)+h^{-1}|\delta(\tau)|^2\Bigr)\,\mathrm d\tau\nonumber\\
	&\quad+c_Nh^3\int_{T_0}^t\!\int_{2-a_1\tau}^\infty k|Q-P|^2\,\mathrm d\rho\,\mathrm d\tau
	\le J_7(T_0)+1.
\end{align}
\end{lemma}

\begin{proof}
Differentiating $J_7$ with respect to $S$ at fixed $Q$ and $y$, we obtain
\begin{align}\label{236}
	\partial_S J_7
	=-\int_\Omega W_\rho\eta(Q\mid P)\,\mathrm dx
	+\int_\Omega W P_\rho^TD^2\eta(P)(Q-P)\,\mathrm dx.
\end{align}
By \eqref{189}--\eqref{190} and \eqref{eq:m3-Prho-unif}, we have
\begin{align*}
	\|p_\rho\|_{L^2_\rho}+\|p_\rho\|_{L^\infty_\rho}
	+\|P_\rho\|_{L^2_\rho}+\|P_\rho\|_{L^\infty_\rho}\le Ch,\qquad
	\|W_\rho\|_{L^\infty_\rho}\le C_Lh.
\end{align*}
Using $y_x\ge\frac{1}{10}$ from \eqref{165} and \eqref{86}, and applying the Cauchy--Schwarz inequality to \eqref{236}, we derive that
\begin{align*}
	|\partial_S J_7|
	&\le\|W_\rho\|_{L^\infty_\rho}\|\eta(Q\mid P)\|_{L^1(\Omega)}
	+C_N\|P_\rho\|_{L^2_\rho}\|Q-P\|_{L^2(\Omega)}
	\le C_{N,L}h,\\
	|\delta|&\le C_{N,K_1,L}h^2.
\end{align*}

For every shift $\tau_0\in\mathbb R$, the fundamental theorem of calculus and Minkowski's integral inequality yield
\begin{align*}
	\|P_\rho(\cdot+\tau_0,t)-P_\rho(\cdot,t)\|_{L^2_\rho}
	&\le|\tau_0|\|P_{\rho\rho}(\cdot,t)\|_{L^2_\rho},\\
	\|W_\rho(\cdot+\tau_0,t)-W_\rho(\cdot,t)\|_{L^2_\rho}
	&\le|\tau_0|\|W_{\rho\rho}(\cdot,t)\|_{L^2_\rho}.
\end{align*}
From \eqref{188}, we have $\widetilde Y_{\rho\rho}=p_*'(\widetilde Y)\widetilde Y_\rho+b^{-1}(J_9)_\rho$, so \eqref{128} and \eqref{187} imply $P_{\rho\rho},W_{\rho\rho}\in L^1_{\mathrm{loc}}(T_0,T;L^2_\rho)$. Differentiating $S$ in \eqref{175} with respect to $s$ gives
\begin{align*}
	\frac{1}{10}\le\partial_s S
	=\bigl\langle\Gamma\bigl(1+\beta(Q-Q_+)\bigr)\bigr\rangle_s\le C_N.
\end{align*}
Using these translation bounds in \eqref{236} and differentiating the smooth averaging kernel $\tilde K_{h^{-3}}$ in \eqref{175}, we bound the local Lipschitz constant of $\partial_S J_7$ with respect to $s$ by
\begin{align*}
	C_{N,L}\bigl(1+\|P_{\rho\rho}\|_{L^2_\rho}+\|W_{\rho\rho}\|_{L^2_\rho}\bigr).
\end{align*}
Moreover, the coefficients of \eqref{175} are continuous in $t$ because
\begin{align*}
	Q\in C_tH^1_{\mathrm{loc}},\qquad
	Z_x\in C_tL^2,\qquad
	P_\rho,W_\rho\in C_tL^2_\rho.
\end{align*}
Hence \eqref{175} and \eqref{236} admit a unique local $C^1$ center $s(t)$ with $s(T_0)=x_a$. Under \eqref{eq:state-range}, by Lemma~\ref{lem:coordinates} and \eqref{176}, $s(t)$ extends to $[T_0,T]$ with
\begin{align*}
	|\delta(t)|\le C_{N,K_1,L}h^2\le\frac{\sigma}{8},\qquad
	\frac{\sigma}{2}\le s'(t)\le\frac{3\sigma}{2}.
\end{align*}
The same argument applies for $P=P(\rho)$ independent of $t$ with $\delta=-K_1\partial_S J_7$.

For $\rho\ge2-a_1t$, we have $\tilde\chi(\rho+a_1t)=1$ in \eqref{eq:p-cutoff}, so \eqref{188} and \eqref{189} give
\begin{align}\label{237}
	\|k\|_{L^\infty_\rho}\le C\bigl(h^3+M_*(t)\bigr),\qquad
	p_\rho=-(q_*)_{\widetilde Y}k+n_*(J_9)_\rho,\qquad
	W_t=-Lh(J_9)_\rho,
\end{align}
where the identity for $W_t$ holds everywhere. Applying \eqref{114} and \eqref{143} to $M_*$ and $J_9$, and using \eqref{189} together with $T_0=Ah^{-3}|\log h|$ for sufficiently large $A\ge1$, we obtain
\begin{align}\label{238}
	h\int_{T_0}^\infty\|(J_9)_\rho\|_{L^\infty_\rho}\,\mathrm d\tau
	&\le Ch(1+|\log h|)=o(1),\qquad
	\int_{T_0}^\infty\|(J_9)_\rho\|_{L^\infty_\rho}^2\,\mathrm d\tau\le C,\nonumber\\
	h\int_{T_0}^\infty e^{-ch^3\tau}\,\mathrm d\tau
	&\le Ch^{-2}e^{-ch^3T_0}=o(1),\qquad
	\int_{T_0}^\infty M_*\|k\|_{L^\infty_\rho}\,\mathrm d\tau\le C(1+|\log h|).
\end{align}
By \eqref{192}, the weight omitted on $\rho<2-a_1t$ satisfies
\begin{align*}
	\int_{\rho(0,t)}^{2-a_1t}k\,\mathrm d\rho
	=\widetilde Y\bigl(\rho(0,t),t\bigr)-\widetilde Y(2-a_1t,t)
	\le1-\widetilde Y(2-a_1t,t)\le Ce^{-ch^3t}.
\end{align*}
On the time set $E_0=\{t\in[T_0,T]:H_t=\varnothing\}$, by \eqref{eq:p-cutoff}, \eqref{192}, \eqref{237}, and \eqref{238}, we obtain
\begin{align*}
	&\int_{E_0}\left|\int_\Omega W_t\eta(Q\mid P)\,\mathrm dx
	+\int_{\rho(0,t)}^{2-a_1t}W_\rho\bigl[j_*(u_*,p)-\sigma\eta_*(u_*\mid p)\bigr]\,\mathrm d\rho\right|\mathrm dt\\
	&\quad+\int_{E_0}\left|\int_{\rho(0,t)}^\infty W\bigl(p_\rho+\mathbf{1}_{[2-a_1t,\infty)}(q_*)_{\widetilde Y}k\bigr)^TD_p^2\eta_*(p)\right.\\
	&\qquad\qquad\qquad\left.\times\bigl[F(u_*)-F(p)-D_pF(p)(u_*-p)\bigr]\,\mathrm d\rho\right|\mathrm dt=o(1).
\end{align*}

Using $\mathcal G_P=(\mathbb I_7-p\beta)^{-1}D_*(p)p_\rho$ from \eqref{eq:Dstar-qstar}, together with $\widetilde Y_{\rho\rho}=p_*'(\widetilde Y)\widetilde Y_\rho+b^{-1}(J_9)_\rho$, \eqref{187}, \eqref{189}, \eqref{192}, and \eqref{eq:p-cutoff}, we obtain
\begin{align}
	&\Bigl|\mathcal G_P-\tilde\chi(\rho+a_1t)\bigl(\mathbb I_7-q_*(\widetilde Y)\beta\bigr)^{-1}D_*\bigl(q_*(\widetilde Y)\bigr)(q_*)_{\widetilde Y}\widetilde Y_\rho\Bigr|\nonumber\\
	&\quad\le C\bigl(h|(J_9)_\rho|+h^2M_*k+he^{-ch^3t}\bigr),\nonumber\\
	&\Bigl|\partial_\rho\Bigl(\tilde\chi(\rho+a_1t)\bigl(\mathbb I_7-q_*(\widetilde Y)\beta\bigr)^{-1}D_*\bigl(q_*(\widetilde Y)\bigr)(q_*)_{\widetilde Y}\widetilde Y_\rho\Bigr)\Bigr|\nonumber\\
	&\quad\le C\bigl(h^2k^2+h^4k+h|(J_9)_\rho|+he^{-ch^3t}\bigr),\label{eq:m3-GP-diff}
\end{align}
where both terms in the first inequality vanish near $x=0$. When $H_t=\varnothing$, applying the Cauchy--Schwarz inequality yields
\begin{align}\label{eq:m3-L1-IBP}
	\left\|\partial_\rho\left(W\Bigl(D\eta(Q)-D\eta(P)-\frac{1+\beta(P-Q_+)}{1+\beta(Q-Q_+)}(Q-P)^TD^2\eta(P)\Bigr)\right)\right\|_{L^1_\rho}
	\le C_{N,L}.
\end{align}
Integrating by parts in $\rho$ on $E_0$ with \eqref{eq:m3-GP-diff}--\eqref{eq:m3-L1-IBP}, and using $k\le b^{-1}M_*+Ch^3$ from \eqref{187} and \eqref{189} together with \eqref{238}, we derive that
\begin{align*}
	&\int_{E_0}\left|\int_\Omega W\Bigl[\bigl(1+\beta(Q-Q_+)\bigr)\bigl(D\eta(Q)-D\eta(P)\bigr)\right.\\
	&\qquad\qquad\left.-\bigl(1+\beta(P-Q_+)\bigr)(Q-P)^TD^2\eta(P)\Bigr](\mathcal G_P)_\rho\,\mathrm dx\right|\mathrm dt\\
	&\quad\le C_{N,L}h^4\int_{E_0}\!\int_\Omega k|Q-P|^2\,\mathrm dx\,\mathrm dt+o(1).
\end{align*}

When $H_t=\varnothing$, $P_x=\bigl(1+\beta(Q-Q_+)\bigr)P_\rho$ yields
\begin{align}\label{239}
	\mathcal G(P,P_x)-\mathcal G_P=D(P)\bigl(\beta(Q-P)\bigr)P_\rho,
\end{align}
and hence
\begin{align}\label{240}
	|\mathcal G(Q,Q_x)-\mathcal G_P|\le C_N\bigl(|l_x|+|P_\rho||Q-P|\bigr),\qquad
	|\mathcal G(Q,Q_x)|\le C_N\bigl(|l_x|+|P_\rho|\bigr).
\end{align}
By \eqref{237}, \eqref{239}, and \eqref{240}, for any $\epsilon>0$, applying Young's inequality in \eqref{183} gives
\begin{align*}
	&\int_\Omega W\partial_x\bigl(D\eta(Q)-D\eta(P)\bigr)\bigl(\mathcal G(Q,Q_x)-\mathcal G_P\bigr)\,\mathrm dx\\
	&\quad\ge(1-\epsilon)J_3-C_{N,L}h^2\int_\Omega k^2|Q-P|^2\,\mathrm dx
	-C_{N,L}h^2\bigl(\|(J_9)_\rho\|_{L^\infty_\rho}^2+e^{-2ch^3t}\bigr),\\
	&\left|\int_\Omega W_\rho\Bigl[\beta\mathcal G(Q,Q_x)\eta(Q\mid P)
	-\bigl(1+\beta(Q-Q_+)\bigr)\bigl(D\eta(Q)-D\eta(P)\bigr)\bigl(\mathcal G(Q,Q_x)-\mathcal G_P\bigr)\Bigr]\mathrm dx\right|\\
	&\qquad+\left|\int_\Omega W\bigl(P_\rho^TD^2\eta(P)(Q-P)\bigr)\,\beta\bigl(\mathcal G(Q,Q_x)-\mathcal G_P\bigr)\,\mathrm dx\right|\\
	&\quad\le\epsilon J_3+C_{N,L}h^2\int_\Omega k^2|Q-P|^2\,\mathrm dx
	+C_{N,L}h^2\bigl(\|(J_9)_\rho\|_{L^\infty_\rho}^2+e^{-2ch^3t}\bigr),
\end{align*}
where the last terms integrate over $[T_0,T]$ to $o(1)$ by \eqref{238}.

By \eqref{185}, \eqref{eq:191-cut}, and \eqref{237} with $Lh\le1$, we also obtain for $A>2/c$
\begin{align*}
	&\int_{T_0}^T\left|\int_\Omega W(Q-P)^TD^2\eta(P)\bigl(1+\beta(P-Q_+)\bigr)T_P^{-1}
	\Bigl(p_t+\partial_\rho\bigl[F(p)-\sigma p-T_P\mathcal G_P\bigr]\Bigr)\,\mathrm dx\right|\mathrm dt\\
	&\quad\le C_N\bigl(h^{\frac{1}{2}}+h^{-2}e^{-ch^3T_0}\bigr)=o(1).
\end{align*}

Let $\rho_N>0$ be sufficiently small depending on $N$. By Lemma~\ref{lem:degenerate-flux} and $|P-Q_+|\le Ch$, for sufficiently small $h>0$,
\begin{align*}
	\|l\|_{L^\infty(\Omega)}\le\rho_N
	\quad\Longrightarrow\quad
	1+\beta(Q-Q_+)\ge\frac{1}{5},\qquad
	H_t=\varnothing,\qquad
	\Gamma\bigl(1+\beta(Q-Q_+)\bigr)=1+\beta(Q-Q_+).
\end{align*}
When $\|l\|_{L^\infty(\Omega)}>\rho_N$, applying the Gagliardo--Nirenberg inequality yields, for sufficiently small $h>0$,
\begin{align}\label{241}
	J_3\ge c_N\|l\|_{L^\infty(\Omega)}^4\ge c_N\rho_N^4,\qquad
	C_{N,L}h\le\epsilon J_3.
\end{align}
Using $(\mathcal G_P)_x=\Gamma\bigl(1+\beta(Q-Q_+)\bigr)(\mathcal G_P)_\rho$ and $\Gamma\bigl(1+\beta(P-Q_+)\bigr)=1+\beta(P-Q_+)$, and applying the Cauchy--Schwarz inequality, we obtain
\begin{align*}
	\Bigl|\Gamma\bigl(1+\beta(Q-Q_+)\bigr)\bigl(D\eta(Q)-D\eta(P)\bigr)-\bigl(1+\beta(P-Q_+)\bigr)(Q-P)^TD^2\eta(P)\Bigr|&\le C_N|Q-P|^2,\\
	\left\|\partial_\rho\left(W\Bigl(D\eta(Q)-D\eta(P)-\frac{1+\beta(P-Q_+)}{\Gamma\bigl(1+\beta(Q-Q_+)\bigr)}(Q-P)^TD^2\eta(P)\Bigr)\right)\right\|_{L^1_\rho}&\le C_{N,L}.
\end{align*}
Substituting \eqref{182} into \eqref{103} and using \eqref{102}, \eqref{170}, \eqref{185}, \eqref{eq:191-cut}, \eqref{eq:m3-GP-diff}, and \eqref{241}, we bound all remaining terms in \eqref{103}, including
\begin{align*}
	\int_\Omega\bigl|W\bigl(\beta(Q-P)\bigr)(Q-P)^TD^2\eta(P)\bigl(D\mathcal F(P)-\sigma\mathbb I_7\bigr)P_\rho\bigr|\,\mathrm dx
	\le C_{N,L}h\le\epsilon J_3,
\end{align*}
up to time-integrable errors of size $o(1)$.

When $\|l\|_{L^\infty(\Omega)}\le\rho_N$, we have $H_t=\varnothing$ and $\Gamma\bigl(1+\beta(Q-Q_+)\bigr)=1+\beta(Q-Q_+)$. Substituting \eqref{237} into \eqref{183} and using \eqref{238}, the leading flux integrand per unit $k\,\mathrm d\rho$ on $[2-a_1t,\infty)$ is
\begin{align*}
	Lh\bigl[j_*(u_*,p)-\sigma\eta_*(u_*\mid p)\bigr]
	+W(q_*)_{\widetilde Y}^TD_p^2\eta_*(p)\bigl[F(u_*)-F(p)-D_pF(p)(u_*-p)\bigr].
\end{align*}
For a small constant $d>0$, we set
\begin{align*}
	G=\{\rho\ge2-a_1t:|Q-P|<d\},\qquad
	G^c=[2-a_1t,\infty)\setminus G.
\end{align*}
By Lemma~\ref{lem:degenerate-flux}, choosing $\rho_N=\rho_N(d)>0$ sufficiently small yields
\begin{align}\label{242}
	\frac{\sigma+\beta\bigl(\mathcal F(Q)-\mathcal F(Q_+)\bigr)}{1+\beta(Q-Q_+)}\ge c_N>0,
\end{align}
where $c_N>0$ is independent of $d$. Since $j(Q,P)=0$ at $l=0$, combining \eqref{86}, \eqref{eq:eta-j-star}, and \eqref{242} gives, on $G^c$ for sufficiently small $\rho_N(d)>0$ and $Lh\le1$,
\begin{align}\label{eq:m3-Gc}
	j_*(u_*,p)-\sigma\eta_*(u_*\mid p)&\le-c_N|Q-P|^2,\nonumber\\
	\bigl|W(q_*)_{\widetilde Y}^TD_p^2\eta_*(p)\bigl[F(u_*)-F(p)-D_pF(p)(u_*-p)\bigr]\bigr|&\le C_Nh|Q-P|^2.
\end{align}
Taking $L>0$ sufficiently large depending on $N$ in \eqref{eq:m3-Gc} yields, on $G^c$,
\begin{align}\label{eq:m3-Gc-comb}
	&Lh\bigl[j_*(u_*,p)-\sigma\eta_*(u_*\mid p)\bigr]
	+W(q_*)_{\widetilde Y}^TD_p^2\eta_*(p)\bigl[F(u_*)-F(p)-D_pF(p)(u_*-p)\bigr]\nonumber\\
	&\quad\le -c_NLh|Q-P|^2.
\end{align}

On $G$, we decompose $u_*$ along the fast integral curve $R$ through $p$ using $\ell,r$ from Lemma~\ref{lem:degenerate-flux}:
\begin{align*}
	u_*=R(a)+n,\qquad
	R(0)=p,\qquad
	R'(\varsigma)=r\bigl(R(\varsigma)\bigr),\qquad
	\ell(p)n=0,
\end{align*}
where $r(0)=r_{\mathrm f}$. We define the scalar projection
\begin{align}\label{eq:m3-alpha}
	\alpha=\frac{1}{b_0v_+\theta_+}\bigl[D_Q(u,\mathbf w,\mathbf b,\theta)(Q_+)r_{\mathrm f}\bigr]^T
	\operatorname{diag}\!\left(\left.\mu\right|_{Q_+},\lambda,\lambda,\nu,\nu,\frac{\kappa(\theta_+)}{\theta_+}\right)l,
\end{align}
so Taylor expansion around $p$ with $|p|\le Ch$ yields
\begin{align}\label{eq:m3-alpha-a}
	|\alpha-a|\le C\bigl[(h+d)|a|+|n|\bigr],\qquad
	|a|\le C(|l|+|n|).
\end{align}

To evaluate the relative flux along $R$, we project \eqref{96} onto $\ell(p_H)$ along the transformed fast Hugoniot curve $p_H(z)$ with speed $\sigma_H(z)$ and $z=\ell(0)p_H(z)$, obtaining
\begin{align}\label{243}
	\bigl(\lambda_{\mathrm f}(p_H)-\sigma_H\bigr)\ell(p_H)p_H'=\sigma_H'\ell(p_H)p_H.
\end{align}
Since $z=\ell(Q_H-Q_+)\bigl(1+O(|z|)\bigr)$, Lemma~\ref{50} gives $\sigma_H(z)=c+\gamma_3z^3+O(z^4)$ and $\frac{\ell(p_H)p_H}{\ell(p_H)p_H'}=z+O(z^2)$, so \eqref{243} yields
\begin{align*}
	\lambda_{\mathrm f}\bigl(p_H(z)\bigr)
	=\sigma_H(z)+\sigma_H'(z)\frac{\ell(p_H)p_H}{\ell(p_H)p_H'}
	=c+4\gamma_3z^3+O(z^4).
\end{align*}
By \eqref{66}, \eqref{97}, \eqref{187}, and \eqref{189}, the base point $p=q_*(\widetilde Y)+n_*J_9$ lies within $O(h^4+hM_*)$ of $p_{\mathrm r}(h_*\widetilde Y)$, and the tangent normalization changes by $1+O(h+|a|)$, so
\begin{align}\label{eq:m3-speed}
	\Bigl|\frac{\mathrm d}{\mathrm d\varsigma}\lambda_{\mathrm f}\bigl(R(\varsigma)\bigr)-12\gamma_3(h_*\widetilde Y+\varsigma)^2\Bigr|
	\le C\bigl[(h+|\varsigma|)^3+hM_*\bigr].
\end{align}
Using $D_pF(R)R'=\lambda_{\mathrm f}(R)R'$, we obtain
\begin{align}\label{244}
	&\ell(p)\bigl[F(R(a))-F(p)-D_pF(p)(R(a)-p)\bigr]\nonumber\\
	&\quad=\int_0^a\ell(p)\bigl[D_pF(R(\varsigma))-D_pF(p)\bigr]R'(\varsigma)\,\mathrm d\varsigma\nonumber\\
	&\quad=\int_0^a\bigl(\lambda_{\mathrm f}(R(\varsigma))-\lambda_{\mathrm f}(p)\bigr)\ell(p)R'(\varsigma)\,\mathrm d\varsigma,
\end{align}
where $\ell(p)R'(\varsigma)=1+O(h+|a|)$ by \eqref{91}. By \eqref{65}, \eqref{187}, and \eqref{189}, we also have
\begin{align*}
	(q_*)_{\widetilde Y}^TD_p^2\eta_*(p)
	=h_*(a_0+O(h))\ell(p)+O\bigl(h(h^3+hM_*)\bigr).
\end{align*}

Substituting \eqref{eq:m3-speed} into \eqref{244} and using $|\sigma-c|\le Ch^3$ along $R$, we obtain
\begin{align}\label{eq:m3-R-flux}
	&W(q_*)_{\widetilde Y}^TD_p^2\eta_*(p)\bigl[F(R(a))-F(p)-D_pF(p)(R(a)-p)\bigr]\nonumber\\
	&\quad\le a_0h_*\gamma_3\bigl[6(h_*\widetilde Y)^2a^2+4h_*\widetilde Ya^3+a^4\bigr]\nonumber\\
	&\qquad+Ch\bigl[(h+|a|)^3+hM_*\bigr]a^2+C(h^4+h^2M_*)|u_*-p|^2,\nonumber\\
	&\bigl|j_*(R(a),p)-\sigma\eta_*(R(a)\mid p)\bigr|
	\le C\bigl[(h+|a|)^3+hM_*\bigr]a^2.
\end{align}
On $G$, from $|p|\le C_0h$ and $\ell(p)(u_*-p)=\ell(p)(R(a)-p)$ with $\ell(p)r(p)=1$, we have
\begin{align*}
	|a|\le C|Q-P|\le Cd\le\varsigma_0,\qquad
	0<h\le h_0,
\end{align*}
for sufficiently small $d,h>0$, where $\varsigma_0,h_0$ are given by Lemma~\ref{lem:degenerate-flux}. Applying \eqref{94}--\eqref{95} and Young's inequality bounds the terms in $n$ on $G$ by
\begin{align}\label{eq:m3-n-terms}
	&-cLh|n|^2+Ch|a|(h+|a|)|n|
	+CLh\Bigl(|a|\bigl[(h+|a|)^3+hM_*\bigr]+a^2(h+|a|)\Bigr)|n|\nonumber\\
	&\quad\le-\frac{c}{2}Lh|n|^2+CL^{-1}h^3a^2+C_Lha^4+C_L(h^4+h^2M_*)a^2.
\end{align}

By \eqref{190}, \eqref{192}, and \eqref{237}, for sufficiently small $h>0$, we set
\begin{align*}
	Y_0=\widetilde Y(2-a_1t,t)\ge\frac{1}{2},\qquad
	\|k\|_{L^\infty_\rho}=o(h).
\end{align*}
When $\epsilon h<\|l\|_{L^\infty(\Omega)}\le\rho_N(d)$, applying the Gagliardo--Nirenberg inequality, Young's inequality, and \eqref{eq:m3-alpha-a} yields
\begin{align}
	J_3&\ge c_N\|l\|_{L^\infty(\Omega)}^4\ge c_N\epsilon^4h^4,\nonumber\\
	C_Lh^3\int_Ga^2k\,\mathrm d\rho&\le C_{N,L}h^3\|k\|_{L^\infty_\rho}=o(h^4),\nonumber\\
	\int_G\bigl(h^2|a|^3+ha^4\bigr)k\,\mathrm d\rho
	&\le\int_G\bigl(h^3a^2+2ha^4\bigr)k\,\mathrm d\rho
	\le o(h^4)+Ch\|l\|_{L^\infty(\Omega)}^4+Chd^2\int_G|n|^2k\,\mathrm d\rho.\label{245}
\end{align}
By \eqref{eq:m3-R-flux}--\eqref{245}, for sufficiently small $d,h>0$, we obtain
\begin{align*}
	&\int_G\Bigl(Lh\bigl[j_*(u_*,p)-\sigma\eta_*(u_*\mid p)\bigr]
	+W(q_*)_{\widetilde Y}^TD_p^2\eta_*(p)\bigl[F(u_*)-F(p)-D_pF(p)(u_*-p)\bigr]\Bigr)k\,\mathrm d\rho\\
	&\quad\le\epsilon J_3-\frac{c}{4}Lh\int_G|n|^2k\,\mathrm d\rho+C_Lh^2M_*\int_G|u_*-p|^2k\,\mathrm d\rho.
\end{align*}

When $\|l\|_{L^\infty(\Omega)}\le\epsilon h$, by \eqref{eq:m3-alpha-a} we have
\begin{align*}
	|a|>2C\epsilon h\quad\Longrightarrow\quad |a|\le2C|n|,\qquad
	|a^2-\alpha^2|\le C\bigl[(h+d)a^2+|a||n|+|n|^2\bigr].
\end{align*}
Combining \eqref{eq:Dstar-qstar}, \eqref{eq:m3-R-flux}, and \eqref{eq:m3-n-terms}, and applying Young's inequality with $d\le\epsilon$, we obtain on $G$
\begin{align}\label{246}
	&Lh\bigl[j_*(u_*,p)-\sigma\eta_*(u_*\mid p)\bigr]
	+W(q_*)_{\widetilde Y}^TD_p^2\eta_*(p)\bigl[F(u_*)-F(p)-D_pF(p)(u_*-p)\bigr]\nonumber\\
	&\quad\le6a_0\gamma_3h^3\widetilde Y^2\alpha^2
	+C\bigl(C_L\epsilon+L^{-1}+C_Lh\bigr)h^3a^2
	-cLh|n|^2+C_Lh^2M_*|u_*-p|^2.
\end{align}
By \eqref{238}, the last term of \eqref{246} satisfies
\begin{align*}
	C_Lh^2\int_{T_0}^T\!\int_G M_*|u_*-p|^2k\,\mathrm d\rho\,\mathrm dt
	\le C_{N,L}h^2\bigl(1+|\log h|\bigr)=o(1).
\end{align*}

When $H_t=\varnothing$, applying the Cauchy--Schwarz inequality to \eqref{eq:m3-alpha} with $\mathrm d\rho=\bigl(1+\beta(Q-Q_+)\bigr)\mathrm dx$ yields
\begin{align}\label{247}
	\frac{1+\beta(Q-Q_+)}{v\theta}l_\rho^T
	\operatorname{diag}\!\left(\mu,\lambda,\lambda,\nu,\nu,\frac{\kappa(\theta)}{\theta}\right)l_\rho
	\ge\begin{cases}
		\bigl(1-C(d+h)\bigr)b_0|\alpha_\rho|^2,&\rho\in G,\\
		c_N|\alpha_\rho|^2,&\rho\in G^c.
	\end{cases}
\end{align}
By \eqref{187} and \eqref{189}, we have
\begin{align*}
	-\widetilde Y_\rho=k\ge(1-Ch)\frac{a_0\gamma_3}{b_0}h^3\widetilde Y(1-\widetilde Y^3).
\end{align*}
Applying \eqref{178} in Lemma~\ref{lem:weighted} with $i=3$, $\hat Y(\rho)=\widetilde Y(\rho,t)$, and $\rho_0=2-a_1t$ to \eqref{247} gives, for sufficiently small $d,h>0$,
\begin{align}\label{248}
	&J_3-6a_0\gamma_3h^3\int_{2-a_1t}^\infty\widetilde Y^2\alpha^2k\,\mathrm d\rho\nonumber\\
	&\quad\ge cJ_3+ch^3\int_{2-a_1t}^\infty\alpha^2k\,\mathrm d\rho
	-C_0h^3\left(\frac{1}{Y_0}\int_{2-a_1t}^\infty\alpha k\,\mathrm d\rho\right)^2.
\end{align}
Next, we estimate the mean term in \eqref{248}. When $H_t=\varnothing$, by \eqref{eq:eta-j-star} and \eqref{88}--\eqref{89}, we have
\begin{align*}
	\eta_*(u_*\mid p)=\frac{\eta(Q\mid P)}{1+\beta(Q-Q_+)},\qquad
	p_\rho^TD_p^2\eta_*(p)(u_*-p)=\frac{P_\rho^TD^2\eta(P)(Q-P)}{1+\beta(Q-Q_+)}.
\end{align*}
On $G^c$, using $|Q-P|\ge d$ and $\|Q-P\|_{L^2(\Omega)}\le C_N$ yields
\begin{align}\label{250}
	\int_{G^c}k\,\mathrm d\rho
	\le\|k\|_{L^\infty_\rho}\int_{G^c}\frac{|Q-P|^2}{d^2}\,\mathrm d\rho
	\le C_Nd^{-2}\|k\|_{L^\infty_\rho}.
\end{align}
Substituting the preceding identities together with \eqref{eq:m3-alpha-a}, \eqref{237}, \eqref{192}, and \eqref{250} into \eqref{236}, using $Ld\le1$ on $G$, and applying the Cauchy--Schwarz inequality, we obtain
\begin{align}\label{249}
	&\left|h_*^{-1}\partial_S J_7+a_0\int_{2-a_1t}^\infty\alpha k\,\mathrm d\rho\right|\nonumber\\
	&\quad\le C_L(d+h)\int_G|a|k\,\mathrm d\rho+C\int_G|n|k\,\mathrm d\rho
	+C_{N,L}d^{-1}\sqrt{\|k\|_{L^\infty_\rho}}
	\left(\int_{G^c}|Q-P|^2k\,\mathrm d\rho\right)^{1/2}\nonumber\\
	&\qquad+C_{N,L}\bigl(\|(J_9)_\rho\|_{L^2_\rho}+e^{-ch^3t}\bigr).
\end{align}
By \eqref{118} applied to $J_9$ on $[T_0,\infty)$ and \eqref{238}, we have
\begin{align}\label{eq:m3-J9-L2}
	h^3\int_{T_0}^\infty\bigl(\|(J_9)_\rho\|_{L^2_\rho}^2+e^{-2ch^3\tau}\bigr)\,\mathrm d\tau=o(1).
\end{align}

Squaring \eqref{249} and applying the Cauchy--Schwarz and Young inequalities with $\frac{1}{2}\le Y_0=\int_{2-a_1t}^\infty k\,\mathrm d\rho\le1$ and \eqref{eq:Dstar-qstar} yield, for sufficiently large $K_1>0$ independent of $N,L,h,T$,
\begin{align}\label{eq:m3-mean-sq}
	C_0h^3\left(\frac{1}{Y_0}\int_{2-a_1t}^\infty\alpha k\,\mathrm d\rho\right)^2
	&\le\frac{K_1h}{2}|\partial_S J_7|^2
	+C_{K_1,L}h^3(d+h)^2\int_Ga^2k\,\mathrm d\rho
	+C_{K_1}h^3\int_G|n|^2k\,\mathrm d\rho\nonumber\\
	&\quad+C_{N,K_1,L}d^{-2}h^3\|k\|_{L^\infty_\rho}\int_{G^c}|Q-P|^2k\,\mathrm d\rho\nonumber\\
	&\quad+C_{N,K_1,L}h^3\bigl(\|(J_9)_\rho\|_{L^2_\rho}^2+e^{-2ch^3t}\bigr).
\end{align}
With $\delta=-K_1h\,\partial_S J_7$, we have
\begin{align}\label{eq:m3-delta-id}
	-\delta\,\partial_S J_7=K_1h|\partial_S J_7|^2=\frac{|\delta|^2}{K_1h}.
\end{align}
We choose $K_1>0$ large independent of $N,h,T$ and $L>0$ large depending on $N,K_1$, then successively small $\epsilon,d,\rho_N(d),h>0$ satisfying
\begin{align*}
	d\le\epsilon,\qquad Ld\le1,\qquad Cd\le\varsigma_0,\qquad Lh\le1,\qquad \epsilon h<\rho_N(d),\qquad h\le h_0.
\end{align*}

When $\|l\|_{L^\infty(\Omega)}\le\epsilon h$, using $a^2+|Q-P|^2\le C(\alpha^2+|n|^2)$ on $G$ from \eqref{eq:m3-alpha-a} and combining \eqref{183}, \eqref{eq:m3-Gc-comb}, \eqref{246}, \eqref{248}, \eqref{eq:m3-mean-sq}, and \eqref{eq:m3-delta-id}, we obtain
\begin{align*}
	&J_7'+c\bigl(J_3+h^{-1}|\delta|^2\bigr)
	+c_Nh^3\int_{2-a_1t}^\infty k|Q-P|^2\,\mathrm d\rho\\
	&\quad\le C_{N,K_1,L}h^3\bigl(\|(J_9)_\rho\|_{L^2_\rho}^2+e^{-2ch^3t}\bigr)\\
	&\qquad+C_{N,L}h\bigl(\|(J_9)_\rho\|_{L^\infty_\rho}+h\|(J_9)_\rho\|_{L^\infty_\rho}^2+hM_*\|k\|_{L^\infty_\rho}+e^{-ch^3t}\bigr)
\end{align*}
up to the residual bounded by \eqref{185} and \eqref{eq:191-cut}.

When $\epsilon h<\|l\|_{L^\infty(\Omega)}\le\rho_N(d)$, \eqref{190} and \eqref{237} give
\begin{align*}
	h^3\int_{2-a_1t}^\infty k|Q-P|^2\,\mathrm d\rho
	\le C_Nh^3\bigl(h^3+T_0^{-\frac{1}{2}}\bigr)=o(h^4),
\end{align*}
which is absorbed by $J_3\ge c_N\epsilon^4h^4$ in \eqref{245}, so the same differential inequality holds by \eqref{183}, \eqref{eq:m3-Gc-comb}, \eqref{245}, and \eqref{eq:m3-delta-id}.

When $\|l\|_{L^\infty(\Omega)}>\rho_N(d)$, \eqref{236} and \eqref{237} yield $|\partial_S J_7|\le C_{N,L}h$, and hence
\begin{align*}
	h^{-1}|\delta|^2+h^3\int_{2-a_1t}^\infty k|Q-P|^2\,\mathrm d\rho
	\le C_{N,K_1,L}h^3,
\end{align*}
which is absorbed by $J_3\ge c_N\rho_N(d)^4$ in \eqref{241}, so \eqref{103}, \eqref{182}, \eqref{185}, \eqref{eq:191-cut}, \eqref{241}, and \eqref{eq:m3-delta-id} again give the same differential inequality. Integrating over $[T_0,t]$ across all three cases with \eqref{238} and \eqref{eq:m3-J9-L2} yields \eqref{251}.
\end{proof}

For $m=2$, we fix $A\ge1$ sufficiently large and choose a constant $a_1>0$ so that \eqref{177} gives $y(0,t)-S(t)<-2a_1t$ for $t\ge T_0$. We define
\begin{align}\label{252}
	P_\infty(\rho)=\bar Q\bigl(\phi^{-1}(\rho)\bigr),\qquad
	\widetilde Y(\rho)=\bar Y\bigl(Y(\phi^{-1}(\rho))\bigr),\qquad
	k(\rho)=-\widetilde Y_\rho(\rho),
\end{align}
and obtain $p(\rho,t)$ and $P(\rho,t)$ from \eqref{eq:p-cutoff} with $J_9=0$ and $p^a=q_*(\widetilde Y)$. In $J_7$ and \eqref{175}, for fixed constants $K_1,L>0$, we set
\begin{align*}
	W(\rho)=1+Lh\bigl(1-\widetilde Y(\rho)\bigr),\qquad
	Y_0=\widetilde Y(2-a_1t),\qquad
	\delta(t)=-K_1\partial_S J_7.
\end{align*}

\begin{lemma}\label{lem:quadratic}
Let $m=2$, and assume that \eqref{226} holds at $t=T_0$ with $P=q^w$ for a constant independent of $N,h,T$. There exist constants $K_1,c,C>0$ independent of $N,h,T$ and constants $L,c_N>0$ independent of $h,T$ such that \eqref{175} admits a unique local $C^1$ center $s(t)$. Under \eqref{eq:state-range}, $s(t)$ extends to $[T_0,T]$ with $\frac{\sigma}{2}\le s'(t)\le\frac{3\sigma}{2}$ and satisfies, for all $t\in[T_0,T]$,
\begin{align}\label{289}
	J_7(t)+c\int_{T_0}^t\Bigl(J_3(\tau)+|\delta(\tau)|^2\Bigr)\,\mathrm d\tau
	+c_Nh^2\int_{T_0}^t\!\int_{2-a_1\tau}^\infty k|Q-P|^2\,\mathrm d\rho\,\mathrm d\tau
	\le C.
\end{align}
\end{lemma}

\begin{proof}
By \eqref{175} and \eqref{236}, the unique local $C^1$ center $s(t)$ extends to $[T_0,T]$ as in Lemma~\ref{lem:cubic}. Using \eqref{63}, \eqref{106}, \eqref{187} with $m=2$, and \eqref{252}, we obtain
\begin{align}\label{253}
	(1-Ch)\frac{a_0\gamma_2}{b_0}h^2\widetilde Y(1-\widetilde Y^2)\le k\le Ch^2\widetilde Y(1-\widetilde Y^2),\qquad
	|(\log k)_\rho|\le Ch^2.
\end{align}

At $t=T_0$, \eqref{226} gives $\frac{1}{10}\le y_x(\cdot,T_0)\le C$, while $\rho\bigl(s(T_0),T_0\bigr)=0$, \eqref{63}, and \eqref{253} yield
\begin{align}
	&\bigl\|\bar Q(\cdot-s(T_0))-\mathbf{1}_{(0,s(T_0))}Q_--\mathbf{1}_{(s(T_0),\infty)}Q_+\bigr\|_{L^2(\Omega)}^2\nonumber\\
	&\quad+\bigl\|P\bigl(\rho(\cdot,T_0),T_0\bigr)-\mathbf{1}_{(0,s(T_0))}Q_--\mathbf{1}_{(s(T_0),\infty)}Q_+\bigr\|_{L^2(\Omega)}^2\nonumber\\
	&\quad\le Ch^2\int_{\mathbb R}e^{-ch^2|x-s(T_0)|}\,\mathrm dx\le C.\label{254}
\end{align}
Combining \eqref{86}, \eqref{eq:wall-translate} with $m=2$, \eqref{226}, and \eqref{254} yields, for $Lh\le1$,
\begin{align}\label{eq:m2-init-J7}
	J_7(T_0)
	\le C\bigl\|Q(\cdot,T_0)-P\bigl(\rho(\cdot,T_0),T_0\bigr)\bigr\|_{L^2(\Omega)}^2
	\le C\bigl(\|Q(\cdot,T_0)-q^w(\cdot,T_0)\|_{L^2(\Omega)}^2+1\bigr)\le C.
\end{align}

Since $P_\infty$ is stationary, the residual in \eqref{182} vanishes on $\rho\ge2-a_1t$. On $\rho\le2-a_1t$, \eqref{63} and \eqref{252} give
\begin{align}\label{eq:m2-strip-decay}
	|P_\infty-Q_-|+|(P_\infty)_\rho|+|(P_\infty)_{\rho\rho}|+k\le Che^{-ch^2t},
\end{align}
so \eqref{185} bounds the cutoff residual integral over $[T_0,T]$ by $C_Nh^{-1}e^{-ch^2T_0}=o(1)$ for fixed $A\ge1$ with $cA>1$ and $\sigma A>2$. Since $\int_{\mathbb R}k\,\mathrm d\rho=1$, combining \eqref{236}, \eqref{253}, and \eqref{eq:m2-strip-decay} yields
\begin{align*}
	\|P_\rho\|_{L^2_\rho}\le Ch\sqrt{\|k\|_{L^\infty_\rho}}+Che^{-ch^2t}\le Ch^2,\qquad
	|\partial_S J_7|\le C_{N,L}h^2.
\end{align*}

As in Lemma~\ref{lem:cubic}, on $G=\{\rho\ge2-a_1t:|Q-P|<d\}$ we decompose
\begin{align*}
	u_*=R(a)+n,\qquad R(0)=p=q_*(\widetilde Y),\qquad R'(\varsigma)=r\bigl(R(\varsigma)\bigr),\qquad \ell(p)n=0.
\end{align*}
Differentiating $F(p_H)=\sigma_Hp_H$ with respect to $z=\ell(0)p_H(z)$ gives
\begin{align}\label{255}
	\bigl(D_pF(p_H)-\sigma_H\mathbb I_7\bigr)p_H'=\sigma_H'p_H=O(z^2).
\end{align}
Inverting $D_pF-\sigma_H\mathbb I_7$ on $\ker\ell(p_H)$ in \eqref{255}, integrating over $[0,z]$, and combining \eqref{243} with Lemma~\ref{50}, we obtain
\begin{align}\label{256}
	|p_H(z)-p_{\mathrm r}(z)|&\le C|z|^3,\qquad
	\sigma_H(z)=c+\gamma_2z^2+O(|z|^3),\nonumber\\
	\lambda_{\mathrm f}\bigl(p_H(z)\bigr)
	&=\sigma_H(z)+\sigma_H'(z)\frac{\ell(p_H)p_H}{\ell(p_H)p_H'}
	=c+3\gamma_2z^2+O(|z|^3).
\end{align}
By \eqref{65}, \eqref{91}, and \eqref{256}, we have
\begin{align*}
	|p-p_{\mathrm r}(h_*\widetilde Y)|\le Ch^3,\qquad
	\ell(p)R'(\varsigma)=1+O(h+|\varsigma|),\qquad
	(q_*)_{\widetilde Y}^TD_p^2\eta_*(p)=h_*(a_0+O(h))\ell(p)+O(h^3).
\end{align*}
Substituting \eqref{256} and the preceding relations into \eqref{244} yields
\begin{align}\label{257}
	&W(q_*)_{\widetilde Y}^TD_p^2\eta_*(p)\bigl[F(R(a))-F(p)-D_pF(p)(R(a)-p)\bigr]\nonumber\\
	&\quad=a_0h_*\gamma_2(3h_*\widetilde Y+a)a^2+O\bigl(h(h+|a|)^2a^2+h^3|n|^2\bigr).
\end{align}

On $G$, for $Cd\le\varsigma_0$ and $0<h\le h_0$ from Lemma~\ref{lem:degenerate-flux}, applying \eqref{94}--\eqref{95} and Young's inequality with $|\lambda_{\mathrm f}(R(\varsigma))-\sigma|\le C(h+|\varsigma|)^2$ yields
\begin{align}\label{258}
	&-cLh|n|^2+Ch|a|(h+|a|)|n|+CLh\bigl[|a|(h+|a|)^2+a^2(h+|a|)\bigr]|n|\nonumber\\
	&\quad\le-\frac{c}{2}Lh|n|^2+CL^{-1}(h^3a^2+ha^4)+C_Lh(h^3a^2+a^4),\nonumber\\
	&Lh\bigl|j_*(R(a),p)-\sigma\eta_*(R(a)\mid p)\bigr|\le C_Lh(h+|a|)^2a^2.
\end{align}
When $H_t=\varnothing$, \eqref{239}--\eqref{240}, \eqref{253}, and \eqref{eq:m2-strip-decay} bound the diffusive and $(\mathcal G_P)_\rho$ errors in \eqref{183} by
\begin{align*}
	\epsilon J_3+C_{N,L}h^3\int_{2-a_1t}^\infty k|Q-P|^2\,\mathrm d\rho+C_{N,L}he^{-ch^2t}.
\end{align*}

Let $M_1>0$ be a large constant to be chosen. For $M_1h<\|l\|_{L^\infty(\Omega)}\le\rho_N(d)$, \eqref{eq:m3-Gc-comb} holds on $G^c$, and applying the Gagliardo--Nirenberg inequality with \eqref{eq:m3-alpha-a} and \eqref{253} gives
\begin{align*}
	J_3\ge c_N\|l\|_{L^\infty(\Omega)}^4,\qquad
	\int_{2-a_1t}^\infty k|Q-P|^2\,\mathrm d\rho\le C_Nh^2,\qquad
	|a|\le C\bigl(\|l\|_{L^\infty(\Omega)}+|n|\bigr).
\end{align*}
Combining \eqref{257}--\eqref{258} with $C_Lh\|l\|_{L^\infty(\Omega)}^4\le C_{N,L}hJ_3$, we bound the remaining fast terms on $G$ by
\begin{align}\label{259}
	\frac{C_{N,L}h^3\bigl(h+\|l\|_{L^\infty(\Omega)}\bigr)}{J_3}
	\le C_{N,L}\left(\frac{h^4}{\|l\|_{L^\infty(\Omega)}^4}+\frac{h^3}{\|l\|_{L^\infty(\Omega)}^3}\right)
	\le C_{N,L}\bigl(M_1^{-4}+M_1^{-3}\bigr).
\end{align}

When $\|l\|_{L^\infty(\Omega)}\le M_1h$, let $\alpha$ be defined by \eqref{eq:m3-alpha}. On $G$ with $|a|\le CM_1h$, applying the mean value theorem to $\varsigma\mapsto h(3h\widetilde Y+\varsigma)\varsigma^2$ together with \eqref{eq:m3-alpha-a} gives
\begin{align*}
	\Bigl|\frac{\mathrm d}{\mathrm d\varsigma}\bigl[h(3h\widetilde Y+\varsigma)\varsigma^2\bigr]\Bigr|
	=|6h^2\widetilde Y\varsigma+3h\varsigma^2|\le C_{M_1}h^2(|a|+|\alpha|),\qquad
	|a-\alpha|\le C\bigl[(h+|a|)|a|+|n|\bigr].
\end{align*}
Using \eqref{eq:Dstar-qstar} and applying Young's inequality yield, on $G$ with $|a|\le CM_1h$,
\begin{align}\label{260}
	\Bigl|a_0h_*\gamma_2(3h_*\widetilde Y+a)a^2-a_0\gamma_2h^2\Bigl(3\widetilde Y+\frac{\alpha}{h}\Bigr)\alpha^2\Bigr|
	\le(\epsilon+C_{M_1,\epsilon}h)h^2a^2+C_{M_1,\epsilon}h^2|n|^2.
\end{align}
On the remaining parts of $[2-a_1t,\infty)$, \eqref{eq:m3-alpha-a} and $|\alpha|\le CM_1h$ give
\begin{align*}
	|a|>CM_1h\ \text{on }G&\quad\Longrightarrow\quad |a|\le C|n|,\\
	a_0\gamma_2h^2\int_{G^c}\Bigl|3\widetilde Y+\frac{\alpha}{h}\Bigr|\alpha^2k\,\mathrm d\rho
	&\quad\le C_{M_1}d^{-2}h^4\int_{G^c}k|Q-P|^2\,\mathrm d\rho.
\end{align*}

We split the cubic factor using
\begin{align}\label{261}
	3\widetilde Y+\frac{\alpha}{h}
	\le3\widetilde Y+\frac{5}{4}+\left(\widetilde Y+\frac{\alpha}{h}-\frac{5}{4}\right)_+.
\end{align}
Retaining a fixed fraction of $J_3$ and applying \eqref{178} in Lemma~\ref{lem:weighted} with $i=2$, $\hat Y=\widetilde Y$, and $\rho_0=2-a_1t$ to \eqref{247} and \eqref{253}, we obtain
\begin{align}\label{eq:m2-spec}
	&J_3-a_0\gamma_2h^2\int_{2-a_1t}^\infty\left(3\widetilde Y+\frac{5}{4}\right)\alpha^2k\,\mathrm d\rho\nonumber\\
	&\quad\ge cJ_3+ch^2\int_{2-a_1t}^\infty\alpha^2k\,\mathrm d\rho
	-C_0h^2\left(\frac{1}{Y_0}\int_{2-a_1t}^\infty\alpha k\,\mathrm d\rho\right)^2.
\end{align}
Squaring \eqref{249} with $J_9=0$, multiplying by $h^2$, and applying the Cauchy--Schwarz and Young inequalities with \eqref{eq:Dstar-qstar}, \eqref{250}, \eqref{253}, and \eqref{eq:m2-strip-decay} give, for sufficiently large $K_1>0$ independent of $N,L,h,T$,
\begin{align}\label{262}
	C_0h^2\left(\frac{1}{Y_0}\int_{2-a_1t}^\infty\alpha k\,\mathrm d\rho\right)^2
	&\le\frac{K_1}{2}|\partial_S J_7|^2
	+C_{K_1,L}(d+h)^2h^2\int_Ga^2k\,\mathrm d\rho
	+C_{K_1}h^2\int_G|n|^2k\,\mathrm d\rho\nonumber\\
	&\quad+C_{N,K_1,L}d^{-2}h^4\int_{G^c}k|Q-P|^2\,\mathrm d\rho
	+C_{N,K_1,L}h^2e^{-2ch^2t}.
\end{align}

With $\delta=-K_1\partial_S J_7$, we have $-\delta\,\partial_S J_7=K_1|\partial_S J_7|^2=K_1^{-1}\delta^2$. We fix $K_1>0$ large independent of $N,h,T$, $L>0$ large depending on $N,K_1$, small $\epsilon,d,\rho_N(d)>0$, $M_1>0$ large depending on $N,L$, and $h>0$ small so that
\begin{align*}
	Ld\le1,\qquad Cd\le\varsigma_0,\qquad Lh\le1,\qquad h\le h_0.
\end{align*}
Combining \eqref{103}, \eqref{183}, \eqref{241}, \eqref{eq:m3-Gc-comb}, \eqref{eq:m2-strip-decay}, \eqref{257}--\eqref{262}, and \eqref{eq:m2-spec} across the three regimes yields
\begin{align}\label{263}
	&J_7'+c\bigl(J_3+\delta^2\bigr)+c_Nh^2\int_{2-a_1t}^\infty k|Q-P|^2\,\mathrm d\rho\nonumber\\
	&\quad+c_Nh\,\mathbf{1}_{\{\|l\|_{L^\infty(\Omega)}\le M_1h\}}\int_{2-a_1t}^\infty\bigl(\mathbf{1}_G|n|^2+\mathbf{1}_{G^c}|Q-P|^2\bigr)k\,\mathrm d\rho\nonumber\\
	&\quad\le Ch^2\mathbf{1}_{\{\|l\|_{L^\infty(\Omega)}\le M_1h\}}\int_{2-a_1t}^\infty\left(\widetilde Y+\frac{\alpha}{h}-\frac{5}{4}\right)_+\alpha^2k\,\mathrm d\rho
	+C_{N,L}he^{-ch^2t},
\end{align}
where $c,C>0$ are independent of $N,L,M_1,h,T$.

To estimate the positive-part integral in \eqref{263}, for $t_0\ge T_0$ we introduce the rescaled moving coordinates
\begin{align*}
	\hat\xi=h^2\bigl[x-s(t_0)-\sigma(t-t_0)\bigr],\qquad
	\tau=h^4(t-t_0),\qquad
	\hat\xi_b(\tau)=-h^2\bigl[s(t_0)+\sigma(t-t_0)\bigr],
\end{align*}
where $\hat\xi_b(\tau)\to-\infty$ uniformly in $t_0\ge T_0$ as $h\to0^+$. We define
\begin{align}\label{264}
	a_{\mathrm f}&=h^{-1}\ell(Q-Q_+),\qquad
	j_{\mathrm f}=h^{-3}\ell\bigl[\mathcal F(Q)-\mathcal F(Q_+)-\sigma(Q-Q_+)-\mathcal G(Q,Q_x)\bigr],\nonumber\\
	j_\beta&=h^{-2}\beta\bigl[\mathcal F(Q)-\mathcal F(Q_+)-\sigma(Q-Q_+)-\mathcal G(Q,Q_x)\bigr].
\end{align}
Multiplying \eqref{7} by $h^{-1}\ell$ and by $\beta$ yields
\begin{align}\label{265}
	(a_{\mathrm f})_\tau=-(j_{\mathrm f})_{\hat\xi},\qquad
	\bigl(\beta(Q-Q_+)\bigr)_\tau=-(j_\beta)_{\hat\xi}.
\end{align}

On every unit interval $I\subset[\hat\xi_b(\tau),\infty)$, using $\mathrm d\hat\xi=h^2\,\mathrm dx$ and $\|P-Q_+\|_{L^\infty(\Omega)}\le Ch$ gives
\begin{align}\label{266}
	\int_I|h^{-1}(Q-Q_+)|^2\,\mathrm d\hat\xi\le2\|Q-P\|_{L^2(\Omega)}^2+C,\qquad
	\|h^{-1}(Z-Z_+)\|_{L^2(I)}\le C_N.
\end{align}
Since $\frac{1}{10}\le y_x\le C_N$ and $|(y-S)(s(t_0),t_0)|\le C_Nh^{-2}$, integrating the exponential tails of $P$ at $t=t_0$ yields
\begin{align}\label{267}
	\int_0^{s(t_0)}|Q-Q_-|^2\,\mathrm dx+\int_{s(t_0)}^\infty|Q-Q_+|^2\,\mathrm dx
	\le C_N\bigl(\|Q-P\|_{L^2(\Omega)}^2+1\bigr)\le C_N,
\end{align}
where at $t_0=T_0$ the right-hand side is bounded by a constant $C>0$ independent of $N,h,T$ by \eqref{226} and \eqref{254}.

For $i\in\mathbb Z$ and a constant $D_0>0$, we set $\vartheta_i(\hat\xi)=(1+e^{i-\hat\xi})^{-1}$ and define
\begin{align*}
	J_{10,i}(\tau)=h^{-2}\int_{\hat\xi_b(\tau)}^\infty\bigl(1+\vartheta_i(\hat\xi)\bigr)
	\Bigl[\bigl(1-\vartheta_0(\hat\xi)\bigr)\eta(Q\mid Q_-)+D_0\vartheta_0(\hat\xi)\eta(Q\mid Q_+)\Bigr]\mathrm d\hat\xi.
\end{align*}
We also set
\begin{align*}
	J_{11}(Q,Q_\pm)&=j(Q,Q_\pm)-\sigma\eta(Q\mid Q_\pm),\\
	r_\pm&=r_{\mathrm f}(Q_\pm),\qquad
	\ell_\pm=\ell_{\mathrm f}(Q_\pm),\qquad
	n_\pm=(\mathbb I_7-r_\pm\ell_\pm)(Q-Q_\pm).
\end{align*}
Differentiating $J_{11}(Q,Q_\pm)$ at $Q=Q_\pm$ with \eqref{38}, $|c_{\mathrm f}(Q_\pm)-\sigma|\le Ch^2$, and $|Dc_{\mathrm f}(Q_\pm)r_\pm|\le Ch$ yields
\begin{align}\label{269}
	DJ_{11}(Q_\pm,Q_\pm)&=0,\nonumber\\
	D^2J_{11}(Q_\pm,Q_\pm)&=D^2\eta(Q_\pm)\bigl(D\mathcal F(Q_\pm)-\sigma\mathbb I_7\bigr),\nonumber\\
	D^2J_{11}(Q_\pm,Q_\pm)[r_\pm,r_\pm]&=\bigl(c_{\mathrm f}(Q_\pm)-\sigma\bigr)r_\pm^TD^2\eta(Q_\pm)r_\pm=O(h^2),\nonumber\\
	D^2J_{11}(Q_\pm,Q_\pm)[n_\pm,n_\pm]&\le-c|n_\pm|^2,\nonumber\\
	D^3J_{11}(Q_\pm,Q_\pm)[r_\pm,r_\pm,r_\pm]&=\bigl(c_{\mathrm f}(Q_\pm)-\sigma\bigr)D^3\eta(Q_\pm)[r_\pm,r_\pm,r_\pm]\nonumber\\
	&\quad+2r_\pm^TD^2\eta(Q_\pm)D^2\mathcal F(Q_\pm)[r_\pm,r_\pm]=O(h).
\end{align}
Near $Q_\pm$, since $(r_\pm)_u\ne0$, applying Young's inequality gives
\begin{align*}
	|Q-Q_\pm|\le C(|Z-Z_\pm|+|n_\pm|),\qquad
	h|Z-Z_\pm|^3\le\frac{1}{2}\bigl(h^2|Z-Z_\pm|^2+|Z-Z_\pm|^4\bigr).
\end{align*}
Away from $Q_\pm$, $Z=Z_\pm$ implies $J_{11}(Q,Q_\pm)=-\sigma\eta(Q\mid Q_\pm)<0$ and $|n_\pm|>0$, while $|J_{11}(Q,Q_\pm)|\le C_N|Z-Z_\pm|^4$ for $|Z-Z_\pm|\ge c_N$. Applying Young's inequality to \eqref{269} and using compactness, we deduce that
\begin{align}\label{268}
	J_{11}(Q,Q_\pm)&\le-c_N|n_\pm|^2+C_N\bigl(|Z-Z_\pm|^4+h^2|Z-Z_\pm|^2\bigr),\nonumber\\
	|J_{11}(Q,Q_\pm)|&\le C_N\bigl(|n_\pm|^2+|Z-Z_\pm|^4+h^2|Z-Z_\pm|^2\bigr).
\end{align}

Integrating the spatial flux by parts in the relative entropy balance for $J_{10,i}$ yields
\begin{align*}
	h^{-4}\int_{\hat\xi_b(\tau)}^\infty\Bigl\{\bigl[(1+\vartheta_i)(1-\vartheta_0)\bigr]_{\hat\xi}J_{11}(Q,Q_-)
	+D_0\bigl[(1+\vartheta_i)\vartheta_0\bigr]_{\hat\xi}J_{11}(Q,Q_+)\Bigr\}\mathrm d\hat\xi,
\end{align*}
together with the diffusive and boundary terms. At $\hat\xi=\hat\xi_b(\tau)$, $\hat\xi_b'(\tau)=-\sigma h^{-2}$ and \eqref{102} leave only the $Q_+$ boundary flux, whose physical-time magnitude is bounded by
\begin{align*}
	C_Ne^{-h^2[s(t_0)+\sigma(t-t_0)]}\bigl(1+|Z_x(0,t)|\bigr).
\end{align*}
On every unit interval $I_0$ in $t$, applying the trace and Cauchy--Schwarz inequalities with \eqref{203} gives
\begin{align*}
	\int_{I_0}|Z_x(0,t)|^2\,\mathrm dt
	\le2\sup_{I_0}\|Z_x\|_{L^2(\Omega)}\left(\int_{I_0}\|Z_{xx}\|_{L^2(\Omega)}^2\,\mathrm dt\right)^{\frac{1}{2}}\le C_N.
\end{align*}
Applying the Cauchy--Schwarz inequality on unit intervals and summing over $[t_0,\infty)$ bounds the total wall contribution to $J_{10,i}$ by
\begin{align}\label{eq:m2-wall-trace}
	C_Ne^{-h^2s(t_0)}\sum_{j=0}^\infty e^{-\sigma h^2j}
	\le C_Nh^{-2}e^{-h^2s(t_0)}
	\le C_Nh^{-2+\sigma A}=o(1).
\end{align}

The coefficients multiplying $\vartheta_0'$ and $\vartheta_i'$, respectively, are
\begin{align}\label{270}
	(1+\vartheta_i)\bigl(D_0J_{11}(Q,Q_+)-J_{11}(Q,Q_-)\bigr),\qquad
	(1-\vartheta_0)J_{11}(Q,Q_-)+D_0\vartheta_0J_{11}(Q,Q_+),
\end{align}
where the projections $n_\pm$ satisfy
\begin{align*}
	|n_--n_+|\le Ch(|Q-Q_+|+h),\qquad
	|n_-|^2\le 2|n_+|^2+Ch^2(|Q-Q_+|^2+h^2).
\end{align*}
Since $(r_{\mathrm f})_u\ne0$, expanding near $Q_+$ and using compactness away from $Q_+$ together with \eqref{38} give
\begin{align}\label{271}
	|Q-Q_+|\le C_N(|n_+|+|Z-Z_+|),\qquad
	\bigl|\bigl(D\eta(Q)-D\eta(Q_\pm)\bigr)\mathcal G(Q,Q_x)\bigr|\le C_N|Z-Z_\pm||Z_x|.
\end{align}
Choosing $D_0>0$ sufficiently large depending on $N$ so that $D_0J_{11}(Q,Q_+)-J_{11}(Q,Q_-)$ retains a negative multiple of $|n_+|^2$ by \eqref{268}, and substituting \eqref{268} and \eqref{271} into \eqref{270} in the relative entropy balance for $J_{10,i}$, we obtain
\begin{align*}
	&J_{10,i}'+c_N\int_{\hat\xi_b(\tau)}^\infty|h^{-1}Z_{\hat\xi}|^2\,\mathrm d\hat\xi
	+c_N\int_{\hat\xi_b(\tau)}^\infty(\vartheta_0'+\vartheta_i')|h^{-2}n_+|^2\,\mathrm d\hat\xi\\
	&\quad\le C_N\int_{\hat\xi_b(\tau)}^\infty(\vartheta_0'+\vartheta_i')
	\Bigl[1+|h^{-1}(Z-Z_+)|^4+\bigl(1+|h^{-1}(Z-Z_+)|\bigr)|h^{-1}Z_{\hat\xi}|\Bigr]\mathrm d\hat\xi
\end{align*}
up to the wall flux bounded in \eqref{eq:m2-wall-trace}. Applying the Sobolev inequality on successive unit intervals $I\subset[\hat\xi_b(\tau),\infty)$ together with \eqref{266} yields
\begin{align*}
	\sup_I|h^{-1}(Z-Z_+)|^2+\int_I|h^{-1}(Z-Z_+)|^4\,\mathrm d\hat\xi
	\le C_N\bigl(1+\|h^{-1}Z_{\hat\xi}\|_{L^2(I)}\bigr).
\end{align*}

For fixed $T_*>0$ and terminal rescaled time $\tau_1^h\in[0,T_*]$, integrating over $[0,\tau_1^h]$ with \eqref{267} and \eqref{eq:m2-wall-trace} and applying Young's inequality yield
\begin{align}\label{272}
	\sup_{\tau\in[0,\tau_1^h],\,i\in\mathbb Z}J_{10,i}(\tau)
	+\int_0^{\tau_1^h}\!\int_{\hat\xi_b(\tau)}^\infty|h^{-1}Z_{\hat\xi}|^2\,\mathrm d\hat\xi\,\mathrm d\tau
	+\sup_{i\in\mathbb Z}\int_0^{\tau_1^h}\!\int_{[i,i+1]\cap(\hat\xi_b(\tau),\infty)}|h^{-2}n_+|^2\,\mathrm d\hat\xi\,\mathrm d\tau
	\le C_{N,T_*}.
\end{align}
By \eqref{266} on $|\hat\xi|<1$ and \eqref{272} on $|\hat\xi|\ge1$, we obtain
\begin{align*}
	\int_0^{s(t_0)+\sigma(t-t_0)}|Q-Q_-|^2\,\mathrm dx
	+\int_{s(t_0)+\sigma(t-t_0)}^\infty|Q-Q_+|^2\,\mathrm dx\le C_{N,T_*}.
\end{align*}
Combining this with \eqref{267} at $t$ and $\ell(Q_--Q_+)=h$ gives
\begin{align}\label{eq:m2-shift-drift}
	h^2\bigl|s(t)-s(t_0)-\sigma(t-t_0)\bigr|
	\le C|Q_--Q_+|^2\bigl|s(t)-s(t_0)-\sigma(t-t_0)\bigr|
	\le C_{N,T_*}.
\end{align}

We take a sequence $h\to0^+$ on a fixed side of the fast Hugoniot curve with $\tau_1^h\to\tau_1\in[0,T_*]$. Along a subsequence, the reference states and fast eigenvectors converge with $u_+\to0$ by \eqref{12}, and
\begin{align*}
	b&=\ell D_{(u_x,\mathbf w_x,\mathbf b_x,\theta_x)}\mathcal G(Q_+)\,D_Q(u,\mathbf w,\mathbf b,\theta)(Q_+)r_{\mathrm f}\\
	&=\bigl(v_+\theta_+\,r_{\mathrm f}^TD^2\eta(Q_+)r_{\mathrm f}\bigr)^{-1}
	\bigl[D_Q(u,\mathbf w,\mathbf b,\theta)(Q_+)r_{\mathrm f}\bigr]^T\\
	&\quad\times\operatorname{diag}\!\left(\left.\mu\right|_{Q_+},\lambda,\lambda,\nu,\nu,\frac{\kappa(\theta_+)}{\theta_+}\right)
	D_Q(u,\mathbf w,\mathbf b,\theta)(Q_+)r_{\mathrm f}\\
	&\ge c.
\end{align*}
For any fixed $\Lambda_0>0$, we set $\mathcal K=[-\Lambda_0,\Lambda_0]\times[0,\tau_1^h]$ and $\mathcal K_+=[-\Lambda_0-1,\Lambda_0+1]\times[0,\tau_1^h]$. By $s(t_0)\ge ch^{-2}|\log h|$, the wall $\hat\xi_b(\tau)$ lies outside $[-\Lambda_0-1,\Lambda_0+1]$ for all $\tau\in[0,\tau_1^h]$ and sufficiently small $h>0$. Covering $[-\Lambda_0-1,\Lambda_0+1]$ by finitely many unit intervals, \eqref{272} yields on $\mathcal K_+$
\begin{align}\label{273}
	\|h^{-1}n_+\|_{L^2(\mathcal K_+)}\le C_{N,T_*,\Lambda_0}h,\qquad
	\|h^{-1}n_+\|_{L^4(\mathcal K_+)}^4
	\le\|n_+\|_{L^\infty(\mathcal K_+)}^2\int_{\mathcal K_+}|h^{-2}n_+|^2\,\mathrm d\hat\xi\,\mathrm d\tau\le C_{N,T_*,\Lambda_0}.
\end{align}
Applying the Sobolev inequality together with \eqref{266}, \eqref{271}, \eqref{272}, and \eqref{273}, we obtain
\begin{align}\label{eq:m2-L6-L4}
	\|h^{-1}(Z-Z_+)\|_{L^6(\mathcal K_+)}+\|a_{\mathrm f}\|_{L^4(\mathcal K_+)}\le C_{N,T_*,\Lambda_0}.
\end{align}

We define the differentiated viscous projection
\begin{align*}
	V_{\mathrm f}=\frac{\ell D_{(u_x,\mathbf w_x,\mathbf b_x,\theta_x)}\mathcal G(Q_+)(Z-Z_+)}{bh}.
\end{align*}
Expanding $Z(Q)$ at $Q_+$ and using $\ell D_{(u_x,\mathbf w_x,\mathbf b_x,\theta_x)}\mathcal G(Q_+)\,D_Q(u,\mathbf w,\mathbf b,\theta)(Q_+)r_{\mathrm f}=b$ give
\begin{align*}
	\bigl|h^{-1}(Z-Z_+)-a_{\mathrm f}D_Q(u,\mathbf w,\mathbf b,\theta)(Q_+)r_{\mathrm f}\bigr|
	+|V_{\mathrm f}-a_{\mathrm f}|
	\le C_N\bigl(h^{-1}|n_+|+h^{-1}|Q-Q_+|^2\bigr).
\end{align*}
Taking the $L^2(\mathcal K_+)$ norm and using \eqref{271}, \eqref{273}, and \eqref{eq:m2-L6-L4}, we derive that
\begin{align}\label{274}
	\bigl\|h^{-1}(Z-Z_+)-a_{\mathrm f}D_Q(u,\mathbf w,\mathbf b,\theta)(Q_+)r_{\mathrm f}\bigr\|_{L^2(\mathcal K_+)}
	+\|V_{\mathrm f}-a_{\mathrm f}\|_{L^2(\mathcal K_+)}\le C_{N,T_*,\Lambda_0}h.
\end{align}

At $Q=Q_+$, for every $\tilde Q\in\mathbb R^7$, \eqref{87}--\eqref{88} yield
\begin{align}
	&D_Q\!\left\{\bigl(1+\beta(Q-Q_+)\bigr)\ell\bigl[\mathcal F(Q)-\mathcal F(Q_+)\bigr]
	-\bigl(c+\beta(\mathcal F(Q)-\mathcal F(Q_+))\bigr)\ell(Q-Q_+)\right\}\nonumber\\
	&\quad=\ell\bigl(D\mathcal F(Q_+)-c\mathbb I_7\bigr)=0,\nonumber\\
	&D_Q^2\!\left\{\bigl(1+\beta(Q-Q_+)\bigr)\ell\bigl[\mathcal F(Q)-\mathcal F(Q_+)\bigr]
	-\bigl(c+\beta(\mathcal F(Q)-\mathcal F(Q_+))\bigr)\ell(Q-Q_+)\right\}[r_{\mathrm f},\tilde Q]\nonumber\\
	&\quad=\ell D^2\mathcal F(Q_+)[r_{\mathrm f},\tilde Q]-\beta\bigl(D\mathcal F(Q_+)-c\mathbb I_7\bigr)\tilde Q=0,\label{275}
\end{align}
including $\tilde Q=r_{\mathrm f}$ since $Dc_{\mathrm f}(Q_+)r_{\mathrm f}=0$. Along the Hugoniot curve, $Q_--Q_+=hr_{\mathrm f}+O(h^2)$ implies that the quadratic term in the expansion is $O(h^4)$, while \eqref{11} gives
\begin{align*}
	&\bigl(1+\beta(Q_--Q_+)\bigr)\ell\bigl[\mathcal F(Q_-)-\mathcal F(Q_+)\bigr]
	-\bigl(c+\beta(\mathcal F(Q_-)-\mathcal F(Q_+))\bigr)\ell(Q_--Q_+)\\
	&\quad=(\sigma-c)h=\gamma_2h^3+O(h^4),
\end{align*}
so the pure fast cubic coefficient equals $\gamma_2$. Applying the Cauchy--Schwarz inequality with \eqref{271}, \eqref{273}, and \eqref{eq:m2-L6-L4} yields
\begin{align}
	&h^{-3}\int_{\mathcal K_+}|n_+|^2\,\mathrm d\hat\xi\,\mathrm d\tau
	+h^{-3}\int_{\mathcal K_+}|Q-Q_+|^4\,\mathrm d\hat\xi\,\mathrm d\tau\le C_{N,T_*,\Lambda_0}h,\nonumber\\
	&h^{-1}\int_{\mathcal K_+}|a_{\mathrm f}|^2|n_+|\,\mathrm d\hat\xi\,\mathrm d\tau
	\le h^{-1}\|a_{\mathrm f}\|_{L^4(\mathcal K_+)}^2\|n_+\|_{L^2(\mathcal K_+)}\le C_{N,T_*,\Lambda_0}h.\label{276}
\end{align}
Substituting $\mathcal G(Q,Q_x)=D_{(u_x,\mathbf w_x,\mathbf b_x,\theta_x)}\mathcal G(Q)Z_x$ and $h^{-3}Z_x=h^{-1}Z_{\hat\xi}$ into \eqref{264}, and using \eqref{274}--\eqref{276} together with the bound $\int_{\mathcal K_+}(h^{-3}|n_+|^2)^{\frac{4}{3}}\,\mathrm d\hat\xi\,\mathrm d\tau\le C_Nh^{-4}\int_{\mathcal K_+}|n_+|^2\,\mathrm d\hat\xi\,\mathrm d\tau$ for the transverse square in $j_{\mathrm f}$, we obtain
\begin{align}
	\bigl(1+\beta(Q-Q_+)\bigr)j_{\mathrm f}-a_{\mathrm f}j_\beta
	&=\gamma_2(V_{\mathrm f}^3-V_{\mathrm f})-b(V_{\mathrm f})_{\hat\xi}+o_{L^1(\mathcal K_+)}(1),\nonumber\\
	\|j_\beta\|_{L^2(\mathcal K_+)}+\|j_{\mathrm f}\|_{L^{\frac{4}{3}}(\mathcal K_+)}&\le C_{N,T_*,\Lambda_0}.\label{277}
\end{align}
Applying H\"older's inequality with \eqref{271}, \eqref{273}, \eqref{eq:m2-L6-L4}, and \eqref{277} gives
\begin{align*}
	\|\beta(Q-Q_+)j_{\mathrm f}\|_{L^1(\mathcal K_+)}
	\le\|\beta(Q-Q_+)\|_{L^4(\mathcal K_+)}\|j_{\mathrm f}\|_{L^{\frac{4}{3}}(\mathcal K_+)}
	\le C_{N,T_*,\Lambda_0}\|Q-Q_+\|_{L^4(\mathcal K_+)}\le C_{N,T_*,\Lambda_0}h.
\end{align*}

For $\omega\in(0,1)$, let $\mathcal A_\omega$ denote convolution in $\hat\xi$ with a nonnegative smooth kernel of unit integral supported in $[-\omega,\omega]$. Since $\omega<1$, \eqref{272} and \eqref{274} yield
\begin{align}\label{278}
	\|\mathcal A_\omega a_{\mathrm f}-a_{\mathrm f}\|_{L^2(\mathcal K)}
	\le2\|a_{\mathrm f}-V_{\mathrm f}\|_{L^2(\mathcal K_+)}
	+C\omega\|(V_{\mathrm f})_{\hat\xi}\|_{L^2(\mathcal K_+)}
	\le C_{N,T_*,\Lambda_0}(h+\omega).
\end{align}
For each $\omega\in(0,1)$, applying H\"older's inequality to \eqref{265} with \eqref{266} and \eqref{277} gives, for $\hat\xi\in[-\Lambda_0,\Lambda_0]$ and $0\le\tau\le\tau'\le\tau_1^h$,
\begin{align}\label{279}
	\bigl|\mathcal A_\omega a_{\mathrm f}(\hat\xi,\tau')-\mathcal A_\omega a_{\mathrm f}(\hat\xi,\tau)\bigr|
	\le C_\omega|\tau'-\tau|^{\frac{1}{4}}\|j_{\mathrm f}\|_{L^{\frac{4}{3}}(\mathcal K_+)},\qquad
	\|\partial_{\hat\xi}\mathcal A_\omega a_{\mathrm f}\|_{L^\infty(\mathcal K)}\le C_{N,\omega}.
\end{align}
When $\tau_1>0$, extending $\mathcal A_\omega a_{\mathrm f}(\hat\xi,\tau)$ constantly by $\mathcal A_\omega a_{\mathrm f}(\hat\xi,\tau_1^h)$ for $\tau\in[\tau_1^h,T_*]$, we deduce from \eqref{279} that $\mathcal A_\omega a_{\mathrm f}$ converges uniformly on $[-\Lambda_0,\Lambda_0]\times[0,T_*]$ along a subsequence. Letting $\omega\to0^+$ in \eqref{278} on $\mathbb R\times(0,\tau_1)$ and applying H\"older's inequality with \eqref{eq:m2-L6-L4}, we obtain a limit $\bar a$ satisfying, on every compact rectangle $\mathcal K_0\subset\mathbb R\times(0,\tau_1)$,
\begin{align}\label{280}
	a_{\mathrm f}\to\bar a\quad\text{in }L^2(\mathcal K_0),\qquad
	\|a_{\mathrm f}-\bar a\|_{L^3(\mathcal K_0)}
	\le\|a_{\mathrm f}-\bar a\|_{L^2(\mathcal K_0)}^{\frac{1}{3}}\|a_{\mathrm f}-\bar a\|_{L^4(\mathcal K_0)}^{\frac{2}{3}}\to0,
\end{align}
so the uniform limit of $\mathcal A_\omega a_{\mathrm f}$ equals $\mathcal A_\omega\bar a$ on $\mathbb R\times(0,\tau_1)$.

By \eqref{265} and $\beta(Q-Q_+)\to0$, we have $(j_\beta)_{\hat\xi}\to0$ in distributions, so along a subsequence \eqref{277} and \eqref{280} yield a function $\bar d\in L^2(0,\tau_1)$ such that
\begin{align*}
	j_\beta\rightharpoonup\bar d(\tau)\quad\text{in }L^2_{\mathrm{loc}},\qquad
	a_{\mathrm f}j_\beta\to\bar a\bar d(\tau)\quad\text{in distributions}.
\end{align*}
Substituting \eqref{277} into \eqref{265} and passing to the limit give
\begin{align*}
	\bar a_\tau+\bigl[\gamma_2(\bar a^3-\bar a)+\bar d(\tau)\bar a\bigr]_{\hat\xi}=b\bar a_{\hat\xi\hat\xi}.
\end{align*}
Applying the Cauchy--Schwarz inequality, the drift translation $\bar a(\hat\xi,\tau)\mapsto\bar a\bigl(\hat\xi+\int_0^\tau\bar d(\tilde\tau)\,\mathrm d\tilde\tau,\tau\bigr)$ has displacement bounded by
\begin{align*}
	\sup_{0\le\tau\le\tau_1}\left|\int_0^\tau\bar d(\tilde\tau)\,\mathrm d\tilde\tau\right|
	\le\sqrt{\tau_1}\,\|\bar d\|_{L^2(0,\tau_1)},
\end{align*}
preserves all spatial norms of $(\bar a-1)_+$, and reduces the limiting equation to $\bar a_\tau+\bigl[\gamma_2(\bar a^3-\bar a)\bigr]_{\hat\xi}=b\bar a_{\hat\xi\hat\xi}$.

By \eqref{266}, \eqref{272}, \eqref{274}, Fatou's lemma, and the Sobolev inequality, we obtain
\begin{align*}
	\bar a-(1-\vartheta_0)\in L^\infty\bigl(0,\tau_1;L^2(\mathbb R)\bigr)
	\cap L^2\bigl(0,\tau_1;H^1(\mathbb R)\bigr)
	\cap L^6\bigl((0,\tau_1)\times\mathbb R\bigr).
\end{align*}
Factoring $(\bar a^3-\bar a)-\bigl((1-\vartheta_0)^3-(1-\vartheta_0)\bigr)$ in terms of $\bar a-(1-\vartheta_0)$ yields
\begin{align*}
	(\bar a^3-\bar a)-\bigl((1-\vartheta_0)^3-(1-\vartheta_0)\bigr)\in L^2\bigl((0,\tau_1)\times\mathbb R\bigr),\qquad
	\bar a_\tau\in L^2\bigl(0,\tau_1;H^{-1}(\mathbb R)\bigr),
\end{align*}
and hence $\bar a-(1-\vartheta_0)\in C\bigl([0,\tau_1];L^2(\mathbb R)\bigr)$. By continuity of $\tau\mapsto\mathcal A_\omega\bar a(\cdot,\tau)$ up to $\tau=0$ and $\tau=\tau_1$, the uniform limit of $\mathcal A_\omega a_{\mathrm f}$ identifies the traces at $\tau=0$ and $\tau=\tau_1^h\to\tau_1$ as $\mathcal A_\omega\bar a(\cdot,0)$ and $\mathcal A_\omega\bar a(\cdot,\tau_1)$. Using lower semicontinuity in \eqref{267}, we deduce that
\begin{align*}
	\bigl\|(\bar a(0)-1)_+\bigr\|_{L^2(\mathbb R)}^2
	\le\begin{cases}
		C,&t_0=T_0,\\
		C_N,&t_0\ge T_0.
	\end{cases}
\end{align*}

On $\{\bar a>1\}$, we have
\begin{align*}
	(\bar a-1)_+\partial_{\hat\xi}\bigl[\gamma_2(\bar a^3-\bar a)\bigr]
	=\gamma_2\partial_{\hat\xi}\left((\bar a-1)_+^2+2(\bar a-1)_+^3+\frac{3}{4}(\bar a-1)_+^4\right).
\end{align*}
Testing $\bar a_\tau+\bigl[\gamma_2(\bar a^3-\bar a)\bigr]_{\hat\xi}=b\bar a_{\hat\xi\hat\xi}$ against smoothed, spatially cut-off approximations of $(\bar a-1)_+$ and applying the one-dimensional Gagliardo--Nirenberg inequality, we obtain
\begin{align}\label{281}
	&\bigl\|(\bar a(\tau)-1)_+\bigr\|_{L^2(\mathbb R)}^2
	+2b\int_0^\tau\bigl\|\partial_{\hat\xi}(\bar a(\tilde\tau)-1)_+\bigr\|_{L^2(\mathbb R)}^2\,\mathrm d\tilde\tau
	=\bigl\|(\bar a(0)-1)_+\bigr\|_{L^2(\mathbb R)}^2,\nonumber\\
	&\int_0^{\tau_1}\bigl\|(\bar a(\tilde\tau)-1)_+\bigr\|_{L^\infty(\mathbb R)}^4\,\mathrm d\tilde\tau
	\le4\sup_{0\le\tilde\tau\le\tau_1}\bigl\|(\bar a(\tilde\tau)-1)_+\bigr\|_{L^2(\mathbb R)}^2
	\int_0^{\tau_1}\bigl\|\partial_{\hat\xi}(\bar a(\tilde\tau)-1)_+\bigr\|_{L^2(\mathbb R)}^2\,\mathrm d\tilde\tau\nonumber\\
	&\quad\le\frac{2}{b}\bigl\|(\bar a(0)-1)_+\bigr\|_{L^2(\mathbb R)}^4.
\end{align}
Repeating the same test above any $\tilde a\ge1$ starting from $\tilde\tau\in(0,\tau_1)$ gives
\begin{align*}
	\bigl\|(\bar a(\tau)-\tilde a)_+\bigr\|_{L^2(\mathbb R)}^2
	\le\bigl\|(\bar a(\tilde\tau)-\tilde a)_+\bigr\|_{L^2(\mathbb R)}^2,\qquad
	\tilde\tau\le\tau\le\tau_1.
\end{align*}
Taking $\tilde a=1+\|(\bar a(\tilde\tau)-1)_+\|_{L^\infty(\mathbb R)}$ and using $L^2(\mathbb R)$ continuity yield
\begin{align*}
	\bigl\|(\bar a(\tau)-1)_+\bigr\|_{L^\infty(\mathbb R)}
	\le\bigl\|(\bar a(\tilde\tau)-1)_+\bigr\|_{L^\infty(\mathbb R)},\qquad
	\text{a.e. }\tilde\tau\in(0,\tau_1),\;\tilde\tau\le\tau\le\tau_1.
\end{align*}
Choosing $T_*>0$ sufficiently large depending on $N$ from \eqref{267}, on every full interval $\tau_1=T_*$ we deduce from \eqref{281} that
\begin{align}\label{282}
	\bigl\|(\bar a(T_*)-1)_+\bigr\|_{L^\infty(\mathbb R)}^4
	\le\frac{2}{bT_*}\bigl\|(\bar a(0)-1)_+\bigr\|_{L^2(\mathbb R)}^4
	\le\left(\frac{1}{16}\right)^4.
\end{align}
When $t_0=T_0$, the right-hand side of \eqref{281} is bounded by $C$ for every $\tau_1\in[0,T_*]$.

When the positive-part integral in \eqref{263} is nonzero, applying the Gagliardo--Nirenberg inequality yields
\begin{align*}
	\frac{1}{4}<h^{-1}\|\alpha\|_{L^\infty(\Omega)}\le CM_1,\qquad
	J_3\ge c_Nh^4.
\end{align*}
Using $\rho_{\hat\xi}=h^{-2}\Gamma\bigl(1+\beta(Q-Q_+)\bigr)$, \eqref{253}, and $\frac{1}{10}\le\Gamma\bigl(1+\beta(Q-Q_+)\bigr)\le C_N$, we obtain
\begin{align}\label{283}
	k\,\mathrm d\rho&=k\Gamma\bigl(1+\beta(Q-Q_+)\bigr)h^{-2}\,\mathrm d\hat\xi,\qquad
	k\Gamma\bigl(1+\beta(Q-Q_+)\bigr)h^{-2}\le C_N,\nonumber\\
	\frac{k(\rho(\hat\xi))\Gamma\bigl(1+\beta(Q-Q_+)\bigr)(\hat\xi)}{k(\rho(\hat\xi'))\Gamma\bigl(1+\beta(Q-Q_+)\bigr)(\hat\xi')}&\le C_N,\qquad
	|\hat\xi-\hat\xi'|\le1.
\end{align}
By \eqref{253}, \eqref{272}, and \eqref{eq:m2-shift-drift}, we choose $\Lambda>0$ sufficiently large depending on $N,M_1,T_*$ so that
\begin{align}\label{eq:m2-tail-Lambda}
	Ch^2\int_{\{\rho\ge2-a_1t:\,|\hat\xi|>\Lambda\}}\left(\widetilde Y+\frac{\alpha}{h}-\frac{5}{4}\right)_+\alpha^2k\,\mathrm d\rho
	\le C_{M_1}h^4\int_{\{\rho\ge2-a_1t:\,|\hat\xi|>\Lambda\}}k\,\mathrm d\rho
	\le\frac{c}{8}J_3.
\end{align}
On $|\hat\xi|\le\Lambda+2$, \eqref{eq:m2-shift-drift} implies $|\rho|\le C_{N,T_*,\Lambda}h^{-2}$, while $a_1h^2T_0=a_1A|\log h|\to\infty$, so $\rho\ge2-a_1t$ for sufficiently small $h>0$.

On $|\hat\xi|\le\Lambda+2$, \eqref{283} gives $|\widetilde Y_{\hat\xi}|\le C_N$. Using $h^{-1}\ell(P-Q_+)=\widetilde Y+O(h)$, expanding $a_{\mathrm f}$ and $h^{-1}\alpha$ near $0$ on $G$, and using $|a|\le CM_1h$ or $|a|\le C|n|$ on $G$, we derive that
\begin{align*}
	\bigl|a_{\mathrm f}-\widetilde Y-h^{-1}\alpha\bigr|
	\le C_{M_1}h+C_Nh^{-1}\bigl(\mathbf{1}_G|n|+\mathbf{1}_{G^c}|Q-P|\bigr).
\end{align*}
Applying $\mathcal A_\omega$ with $|\widetilde Y-\mathcal A_\omega\widetilde Y|\le C_N\omega$, Jensen's inequality for $\mathcal A_\omega$, the fundamental theorem of calculus, and \eqref{283} yields
\begin{align}\label{284}
	&\widetilde Y+\frac{\alpha}{h}
	\le\mathcal A_\omega a_{\mathrm f}+C_N\omega+C_{M_1}h
	+h^{-1}|\alpha-\mathcal A_\omega\alpha|
	+C_Nh^{-1}\mathcal A_\omega\bigl(\mathbf{1}_G|n|+\mathbf{1}_{G^c}|Q-P|\bigr),\nonumber\\
	&\int_{\{|\hat\xi|\le\Lambda\}}\Bigl(h^{-1}|\alpha-\mathcal A_\omega\alpha|
	+C_Nh^{-1}\mathcal A_\omega\bigl(\mathbf{1}_G|n|+\mathbf{1}_{G^c}|Q-P|\bigr)\Bigr)^2k\,\mathrm d\rho\nonumber\\
	&\quad\le C_N\omega^2h^{-4}J_3
	+C_Nh^{-2}\int_{2-a_1t}^\infty\bigl(\mathbf{1}_G|n|^2+\mathbf{1}_{G^c}|Q-P|^2\bigr)k\,\mathrm d\rho,
\end{align}
since Jensen's inequality with the fundamental theorem of calculus and \eqref{283} gives
\begin{align*}
	\int_{-\Lambda}^\Lambda h^{-2}|\alpha-\mathcal A_\omega\alpha|^2\,\mathrm d\hat\xi
	&\le\omega^2\int_{-\Lambda-\omega}^{\Lambda+\omega}h^{-2}|\alpha_{\hat\xi}|^2\,\mathrm d\hat\xi
	\le C_N\omega^2h^{-4}J_3,\\
	\int_{\{|\hat\xi|\le\Lambda\}}\Bigl[\mathcal A_\omega\bigl(\mathbf{1}_G|n|+\mathbf{1}_{G^c}|Q-P|\bigr)\Bigr]^2k\,\mathrm d\rho
	&\le\int_{\{|\hat\xi|\le\Lambda\}}\mathcal A_\omega\bigl(\mathbf{1}_G|n|^2+\mathbf{1}_{G^c}|Q-P|^2\bigr)k\,\mathrm d\rho\\
	&\le C_N\int_{2-a_1t}^\infty\bigl(\mathbf{1}_G|n|^2+\mathbf{1}_{G^c}|Q-P|^2\bigr)k\,\mathrm d\rho.
\end{align*}

We fix $\Lambda$ for \eqref{eq:m2-tail-Lambda}, choose $\omega\in(0,1)$ so that $C_N\omega<\frac{1}{64}$ and $C_{N,M_1}\omega^2\le\frac{c}{8}$, and take $h>0$ small enough that $C_{M_1}h<\frac{1}{64}$. For every sufficiently small $h>0$ and every $t\in[T_0+h^{-4}T_*,T]$, setting $t_0=t-h^{-4}T_*$ gives
\begin{align}\label{285}
	\sup_{|\hat\xi|\le\Lambda}\mathcal A_\omega a_{\mathrm f}(\hat\xi,T_*)\le1+\frac{1}{8}.
\end{align}
Indeed, otherwise a sequence $h\to0^+$ and terminal times violating \eqref{285} would yield, by \eqref{266}--\eqref{279} along a subsequence, uniform convergence of $\mathcal A_\omega a_{\mathrm f}$ up to $\tau=T_*$, and \eqref{282} would give
\begin{align*}
	\limsup_{h\to0^+}\sup_{|\hat\xi|\le\Lambda}\mathcal A_\omega a_{\mathrm f}(\hat\xi,T_*)
	\le1+\bigl\|(\bar a(T_*)-1)_+\bigr\|_{L^\infty(\mathbb R)}\le1+\frac{1}{16},
\end{align*}
which is preserved upon reversing the drift translation, contradicting the choice of terminal times.

For $t_0=T_0$, let $h_j\to0^+$ and $t_j\ge T_0(h_j)$ satisfy $0\le h_j^4\bigl(t_j-T_0(h_j)\bigr)\le T_*$. Along a subsequence with $\tau_1^{h_j}=h_j^4\bigl(t_j-T_0(h_j)\bigr)\to\tau_1\in[0,T_*]$, if $\tau_1=0$, then the rescaled positive-part integral in \eqref{263} over $[T_0(h_j),t_j]$ is bounded by $C_{M_1}\tau_1^{h_j}\to0$. When $\tau_1>0$, uniform convergence of $\mathcal A_\omega a_{\mathrm f}$ yields, on $[-\Lambda,\Lambda]$ and every closed subinterval of $[0,\tau_1)$,
\begin{align*}
	\mathcal A_\omega a_{\mathrm f}(\hat\xi,\tau)
	\le1+\bigl\|(\bar a(\tau)-1)_+\bigr\|_{L^\infty(\mathbb R)}+\frac{1}{64}
\end{align*}
for almost every $\tau$ and all sufficiently large $j$. When the positive-part integral in \eqref{263} is nonzero, $h^{-1}|\alpha|\le CM_1$, so we obtain
\begin{align}
	\left(\widetilde Y+\frac{\alpha}{h}-\frac{5}{4}\right)_+\frac{\alpha^2}{h^2}
	&\le C\bigl\|(\bar a(\tau)-1)_+\bigr\|_{L^\infty(\mathbb R)}^4\nonumber\\
	&\quad+C_{M_1}\Bigl(h^{-1}|\alpha-\mathcal A_\omega\alpha|
	+C_Nh^{-1}\mathcal A_\omega\bigl(\mathbf{1}_G|n|+\mathbf{1}_{G^c}|Q-P|\bigr)\Bigr)^2.\label{286}
\end{align}
Indeed, when $h^{-1}|\alpha-\mathcal A_\omega\alpha|+C_Nh^{-1}\mathcal A_\omega\bigl(\mathbf{1}_G|n|+\mathbf{1}_{G^c}|Q-P|\bigr)\le\frac{1}{32}$ and $\widetilde Y+h^{-1}\alpha>\frac{5}{4}$, \eqref{284} yields
\begin{align*}
	\bigl\|(\bar a(\tau)-1)_+\bigr\|_{L^\infty(\mathbb R)}\ge\frac{1}{32},\qquad
	0<\frac{\alpha}{h}\le C\Bigl(1+\bigl\|(\bar a(\tau)-1)_+\bigr\|_{L^\infty(\mathbb R)}\Bigr).
\end{align*}
For $t\ge T_0+h^{-4}T_*$ and $|\hat\xi|\le\Lambda$, \eqref{284}--\eqref{285} together with $C_N\omega<\frac{1}{64}$ and $C_{M_1}h<\frac{1}{64}$ give
\begin{align*}
	\widetilde Y+\frac{\alpha}{h}-\frac{5}{4}
	\le h^{-1}|\alpha-\mathcal A_\omega\alpha|
	+C_Nh^{-1}\mathcal A_\omega\bigl(\mathbf{1}_G|n|+\mathbf{1}_{G^c}|Q-P|\bigr)-\frac{3}{32},
\end{align*}
so the positive part satisfies \eqref{286} without the $\bar a$ term. By \eqref{284} and the choice of $\omega$, we obtain
\begin{align}
	&C_{M_1}h^4\int_{\{|\hat\xi|\le\Lambda\}}\Bigl(h^{-1}|\alpha-\mathcal A_\omega\alpha|
	+C_Nh^{-1}\mathcal A_\omega\bigl(\mathbf{1}_G|n|+\mathbf{1}_{G^c}|Q-P|\bigr)\Bigr)^2k\,\mathrm d\rho\nonumber\\
	&\quad\le\frac{c}{8}J_3
	+C_{N,M_1}h^2\int_{2-a_1t}^\infty\bigl(\mathbf{1}_G|n|^2+\mathbf{1}_{G^c}|Q-P|^2\bigr)k\,\mathrm d\rho.\label{287}
\end{align}

We choose $h>0$ small so that $C_{N,M_1}h^2\le\frac{c_N}{2}h$. Substituting \eqref{eq:m2-tail-Lambda}, \eqref{286}, and \eqref{287} into \eqref{263} with $h=h_j$, $\mathrm d\tau=h_j^4\,\mathrm d\tilde t$, and $Y_0\le1$, we obtain on the initial interval
\begin{align}
	&\limsup_{j\to\infty}\int_{T_0(h_j)}^{t_j}\Bigg[
	Ch_j^2\mathbf{1}_{\{\|l\|_{L^\infty(\Omega)}\le M_1h_j\}}
	\int_{2-a_1\tilde t}^\infty\left(\widetilde Y+\frac{\alpha}{h_j}-\frac{5}{4}\right)_+\alpha^2k\,\mathrm d\rho\nonumber\\
	&\qquad-\frac{c}{4}J_3
	-\frac{c_N}{2}h_j\mathbf{1}_{\{\|l\|_{L^\infty(\Omega)}\le M_1h_j\}}
	\int_{2-a_1\tilde t}^\infty\bigl(\mathbf{1}_G|n|^2+\mathbf{1}_{G^c}|Q-P|^2\bigr)k\,\mathrm d\rho
	\Bigg]_+\,\mathrm d\tilde t\nonumber\\
	&\quad\le C\int_0^{\tau_1}\bigl\|(\bar a(\tau)-1)_+\bigr\|_{L^\infty(\mathbb R)}^4\,\mathrm d\tau\le C.\label{288}
\end{align}
On the last $\tau_2>0$ units of scaled time, the rescaled positive part in \eqref{263} contributes at most $C_{M_1}\tau_2+o(1)$, so letting $\tau_2\to0^+$ with \eqref{281} at $t_0=T_0$ gives \eqref{288}.

Since \eqref{288} holds along a subsequence of every sequence of stopped initial intervals, the integral is bounded by $C+1$ for all sufficiently small $h>0$. For $t\ge T_0+h^{-4}T_*$, \eqref{eq:m2-tail-Lambda}, \eqref{285}, and \eqref{287} show that the bracket in \eqref{288} vanishes. Integrating \eqref{263} over $[T_0,t]$ with \eqref{eq:m2-init-J7}, \eqref{eq:m2-strip-decay}, and \eqref{288} yields \eqref{289}.
\end{proof}

\section{Proof of the main theorem}\label{290}

In this section, we complete the proof of Theorem~\ref{29} by combining Lemma~\ref{35} with the \textit{a priori} estimates of Section~\ref{98}. Specifically, we first construct the unique strong solution on the initial layer $[0,T_0]$ with bounds independent of $h$, next extend it globally to $[0,\infty)$ for all $m\in\{1,2,3\}$ using Lemmas~\ref{lem:linear}, \ref{lem:cubic}, and \ref{lem:quadratic}, and finally establish \eqref{30} and \eqref{eq:shift-limit} along a $C^1$ center starting from $s_0$.

We begin by closing the \textit{a priori} bounds on $[0,T_0]$ using the comparison profile $q^w$ from Lemma~\ref{lem:wall-profile}.

\begin{lemma}\label{33}
Let $A\ge1$ be fixed, and let
\begin{align*}
	T_0=\begin{cases}
		h^{-1}|\log h|,&m=1,\\
		Ah^{-m}|\log h|,&m\in\{2,3\}.
	\end{cases}
\end{align*}
Under the hypotheses of Theorem~\ref{29}, for sufficiently small $h>0$ depending on $A$ when $m\in\{2,3\}$, the problem under \eqref{9} or \eqref{10} admits a unique strong solution on $[0,T_0]$ satisfying \eqref{141}, \eqref{206}, and \eqref{226} with $P=q^w$ from Lemma~\ref{lem:wall-profile} and constants independent of $h$.
\end{lemma}

\begin{proof}
We apply Lemma~\ref{35} at $t=0$ and set $P=q^w$ from Lemma~\ref{lem:wall-profile}. By Lemma~\ref{lem:wall-profile} and \eqref{204}, $P=q^w$ takes values in a fixed compact set of positive states and satisfies
\begin{align*}
	\sup_{0\le t\le T_0}\bigl(\|P(\cdot,t)-Q_+\|_{L^\infty(\Omega)}
	+\|P_x(\cdot,t)\|_{L^2(\Omega)}
	+\|P_x(\cdot,t)\|_{L^\infty(\Omega)}\bigr)\le Ch.
\end{align*}
By \eqref{eq:wall-translate}, \eqref{113}, \eqref{115}, and $(l_0)_{q^w}=\tilde\chi\tilde n_u\tilde F$, we have
\begin{align*}
	\bigl\|(v,u,\mathbf w,\mathbf b,\theta)(\cdot,0)-(v,u,\mathbf w,\mathbf b,\theta)_{q^w}(\cdot,0)\bigr\|_{H^1(\Omega)}&\le C,\\
	\sup_{0\le t\le T_0}\|(l_0)_{q^w}(\cdot,t)\|_{L^2(\Omega)}&\le Ch\sup_{0\le t\le T_0}\|\tilde F(\cdot,t)\|_{L^2(\mathbb R)}\le C.
\end{align*}

On any existence interval $[0,T]\subset[0,T_0]$ where the solution bounds in \eqref{eq:state-range} hold, applying the Sobolev inequality shows that $(v,u,\mathbf w,\mathbf b,\theta)$ takes values in a compact set of positive states determined by $N$ and the fixed data. Since $(v,u,\mathbf w,\mathbf b,\theta)\mapsto Q$ has bounded first derivatives on this set, we obtain
\begin{align*}
	\|Q-q^w\|_{L^2(\Omega)}&\le C_N\bigl\|(v,u,\mathbf w,\mathbf b,\theta)-(v,u,\mathbf w,\mathbf b,\theta)_{q^w}\bigr\|_{L^2(\Omega)},\\
	\|Q_x\|_{L^2(\Omega)}&\le C_N\bigl(\bigl\|\partial_x\bigl((v,u,\mathbf w,\mathbf b,\theta)-(v,u,\mathbf w,\mathbf b,\theta)_{q^w}\bigr)\bigr\|_{L^2(\Omega)}
	+\|\partial_x(v,u,\mathbf w,\mathbf b,\theta)_{q^w}\|_{L^2(\Omega)}\bigr).
\end{align*}
We choose $\widetilde N\ge N$ depending on $N$ so that $\|Q_x\|_{L^2(\Omega)}+\|Q-q^w\|_{L^2(\Omega)}\le\widetilde N$ on $[0,T]$. Applying Lemma~\ref{lem:initial-entropy} with $\widetilde N$ for sufficiently small $h>0$ depending on $\widetilde N$ and $A$ yields \eqref{141} with $W\ge1$ and $\int_\Omega W\eta(Q\mid q^w)(0)\,\mathrm dx\le C$ independent of $N,\widetilde N,h,T,A$, and hence \eqref{eq:comparison-entropy} with a constant $C_0>0$ independent of $N,\widetilde N,h,T,A$.

Applying Lemmas~\ref{lem:pointwise}, \ref{lem:low-order}, \ref{lem:gradients}, and \ref{lem:temperature} on $[0,T]$, we obtain \eqref{206} and \eqref{226} with a constant $C>0$ independent of $N,h,T$:
\begin{align*}
	&\inf_{[0,T]\times\Omega}v\ge C^{-1},\qquad
	\inf_{[0,T]\times\Omega}\theta\ge C^{-1},\\
	&\sup_{0\le t\le T}\bigl\|(v,u,\mathbf w,\mathbf b,\theta)(\cdot,t)-(v,u,\mathbf w,\mathbf b,\theta)_{q^w}(\cdot,t)\bigr\|_{H^1(\Omega)}\le C.
\end{align*}
We choose $N>2C$ larger than twice the initial and resulting data bounds, fix $\delta_0>0$ for $N$ in \eqref{6}, and take $h>0$ sufficiently small depending on $N$ and, when $m\in\{2,3\}$, on $A$. Then \eqref{206} and \eqref{226} strictly improve the two solution bounds in \eqref{eq:state-range} on $[0,T]$, while the profile bound in \eqref{eq:state-range} holds on $[0,T_0]$.

Moreover, for each fixed $h>0$, combining \eqref{64}, \eqref{eq:wall-translate}, and \eqref{204} gives
\begin{align*}
	\sup_{0\le t\le T_0}\|q^w(\cdot,t)-\bar Q(\cdot-s_0-\sigma t)\|_{H^1(\Omega)}
	\le C\bigl(h+h^{1-\frac{m}{2}}\bigr).
\end{align*}
If the maximal existence time $T_{\max}$ in $[0,T_0]$ satisfies $T_{\max}<T_0$, then on $[0,T_{\max})$ the solution satisfies \eqref{206}, \eqref{226}, and the preceding inequality, yielding uniform positive lower bounds on $v,\theta$ and a uniform bound on $\|Q(\cdot,t)-\bar Q(\cdot-s_0-\sigma t)\|_{H^1(\Omega)}$ for fixed $h>0$. Applying Lemma~\ref{35} at a time sufficiently close to $T_{\max}$ extends the solution past $T_{\max}$, a contradiction. Hence the unique strong solution exists on $[0,T_0]$ and satisfies \eqref{141}, \eqref{206}, and \eqref{226}.
\end{proof}

By Lemma~\ref{33} together with \eqref{64}, \eqref{eq:wall-translate}, \eqref{204}, and \eqref{226}, the solution at $t=T_0$ satisfies
\begin{align}\label{291}
	\|Q(\cdot,T_0)-\bar Q(\cdot-\sigma T_0-s_0)\|_{H^1(\Omega)}
	\le C\bigl(1+h^{1-\frac{m}{2}}\bigr),
\end{align}
where $C>0$ is independent of $h$. We now prove Theorem~\ref{29} by extending this solution globally beyond $T_0$ and establishing \eqref{30} and \eqref{eq:shift-limit}.

\begin{proof}[Proof of Theorem~\ref{29}]
We continue the solution of Lemma~\ref{33} beyond $T_0$. For $m=1$, let $P(x,t)=q\bigl(x,s(t)\bigr)$ and $W$ be given by \eqref{eq:center-m1}. Combining \eqref{86}, \eqref{100}, \eqref{206}, \eqref{226}, and \eqref{291} with $m=1$ yields, for $Lh\le1$,
\begin{align*}
	J_7(T_0)\le C,\qquad
	\|Q(\cdot,T_0)-P(\cdot,T_0)\|_{H^1(\Omega)}\le C,
\end{align*}
with $C>0$ independent of $N,K,L,h$. On any existence interval $[T_0,T]$ where the solution bounds in \eqref{eq:state-range} hold, \eqref{64}, \eqref{99}, and Lemma~\ref{lem:linear} give
\begin{align*}
	\|P_x\|_{L^2(\Omega)}+\|P_x\|_{L^\infty(\Omega)}\le Ch,\qquad
	\bigl(u-u_-+\sigma(v-v_-)\bigr)_P=0,
\end{align*}
together with \eqref{235} and hence \eqref{eq:comparison-entropy} on $[T_0,T]$ with a constant independent of $N,K,L,h,T$. Shifting the time origin to $T_0$ and applying Lemmas~\ref{lem:pointwise}--\ref{lem:temperature} on $[T_0,T]$ yield \eqref{206} and \eqref{226} with constants independent of $N,h,T$. Choosing $N$ larger than twice the initial and resulting data bounds and fixing $K,L,d,\delta_0,h$ as in Lemma~\ref{lem:linear} strictly improves the two solution bounds in \eqref{eq:state-range}. Since $\|P(\cdot,t)-\bar Q(\cdot-s(t))\|_{H^1(\Omega)}\le Ch$ by \eqref{100}, restarting from Lemma~\ref{35} as in Lemma~\ref{33} extends the unique strong solution to $[0,\infty)$.

For $m\in\{2,3\}$, let $P(\rho,t)$ and $W$ be given by \eqref{252} for $m=2$ with $J_9=0$, and by Lemma~\ref{lem:cubic-comparison} for $m=3$. At $t=T_0$, Lemma~\ref{33} gives \eqref{206}, \eqref{226} with $P=q^w$, $\|Q_x(\cdot,T_0)\|_{L^2(\Omega)}\le C$, and $\frac{1}{10}\le y_x(\cdot,T_0)\le C$. For $m=2$, \eqref{eq:wall-translate}, \eqref{254}, and \eqref{eq:m2-init-J7} give $J_7(T_0)\le C$ and $\|Q(\cdot,T_0)-P(\rho(\cdot,T_0),T_0)\|_{L^2(\Omega)}\le C$; for $m=3$, Lemma~\ref{33} and $S(T_0)=y(x_a,T_0)$ verify the hypotheses of Lemma~\ref{lem:cubic-comparison}, so \eqref{174} gives the same bounds. Combining these with $\|Q_x(\cdot,T_0)\|_{L^2(\Omega)}\le C$, $\frac{1}{10}\le y_x(\cdot,T_0)\le C$, and \eqref{eq:m3-Prho-unif} or \eqref{253} yields, for $Lh\le1$,
\begin{align*}
	J_7(T_0)\le C,\qquad
	\|Q(\cdot,T_0)-P(\rho(\cdot,T_0),T_0)\|_{H^1(\Omega)}\le C,
\end{align*}
with $C>0$ independent of $N,K_1,L,h$.

On any existence interval $[T_0,T]$ where the solution bounds in \eqref{eq:state-range} hold, using $P_x=P_\rho y_x$, $\mathrm d\rho=y_x\,\mathrm dx$, $\frac{1}{10}\le y_x\le C_N$, and \eqref{eq:m3-Prho-unif} or \eqref{253} gives
\begin{align*}
	\|P_x\|_{L^2(\Omega)}+\|P_x\|_{L^\infty(\Omega)}\le C_Nh.
\end{align*}
Using \eqref{eq:p-cutoff}, $\mathrm dx\le10\,\mathrm d\rho$, and \eqref{192} or \eqref{eq:m2-strip-decay}, we obtain
\begin{align}\label{294}
	\bigl\|\bigl(u-u_-+\sigma(v-v_-)\bigr)_P\bigr\|_{L^2(\Omega)}
	\le Ch\|J_9\|_{L^2_\rho}+Che^{-ch^mt}.
\end{align}
Applying Lemma~\ref{lem:cubic} for $m=3$ or Lemma~\ref{lem:quadratic} for $m=2$ yields \eqref{251} or \eqref{289}, and hence, since $W\ge1$,
\begin{align*}
	\sup_{T_0\le\tau\le T}\int_\Omega\eta(Q\mid P)(\tau)\,\mathrm dx
	+\int_{T_0}^TJ_3(\tau)\,\mathrm d\tau\le C,
\end{align*}
with $C>0$ independent of $N,h,T$. Shifting the time origin to $T_0$ and applying Lemmas~\ref{lem:pointwise}--\ref{lem:temperature} with \eqref{294} in \eqref{211} yield \eqref{206} and \eqref{226} with constants independent of $N,h,T$. Choosing $N$ larger than twice the initial and resulting data bounds, then fixing $A\ge1$ and the auxiliary parameters and small $\delta_0,h>0$ as in Lemmas~\ref{lem:cubic} and \ref{lem:quadratic} strictly improves the two solution bounds in \eqref{eq:state-range}. By \eqref{64}, \eqref{175}, \eqref{192}, and $y_x\ge\frac{1}{10}$, we obtain
\begin{align}\label{295}
	|\rho(s(t),t)|\le C_Nh^{-m},\qquad
	\|P(\rho,t)-\bar Q(\cdot-s(t))\|_{L^2(\Omega)}^2\le C_Nh^{2-m}.
\end{align}
Combining \eqref{226} and \eqref{295} gives, for each fixed shock on $[T_0,T]$,
\begin{align*}
	\|Q-\bar Q(\cdot-s)\|_{H^1(\Omega)}
	\le\|Q-P\|_{H^1(\Omega)}+C_Nh^{1-\frac{m}{2}}+\|P_x\|_{L^2(\Omega)}+\|\bar Q'\|_{L^2(\mathbb R)}
	\le C_{N,h},
\end{align*}
with $C_{N,h}$ independent of $T$. Restarting from Lemma~\ref{35} as in Lemma~\ref{33} extends the unique strong solution to $[0,\infty)$.

We now fix a shock of order $m\in\{1,2,3\}$; below, $c,C>0$ may depend on the fixed shock and the given data, but not on $t$. For $m=1$, we set $a_*=0$. By $s'(t)\ge\frac{\sigma}{2}$, \eqref{64}, and \eqref{235}, we obtain
\begin{align}
	&\|P-\bar Q(\cdot-s)\|_{H^1(\Omega)}\le Ce^{-ct},\nonumber\\
	&\int_{T_0}^\infty\left(\|(Z-Z_P)_x\|_{L^2(\Omega)}^2+|s'-\sigma|^2
	+\int_2^\infty\bigl(-Y'(x-s)\bigr)|Q-\bar Q(\cdot-s)|^2\,\mathrm dx\right)\mathrm d\tau<\infty.\label{296}
\end{align}

For $m=2$, we set $d_*=0$ and $P_\infty(\rho)=\bar Q\bigl(\phi^{-1}(\rho)\bigr)$ from \eqref{252}. For $m=3$, by \eqref{136}, \eqref{188}--\eqref{189}, and \eqref{192}, we define
\begin{align*}
	d_*&=\int_0^1\Bigl[\widetilde Y^{-1}(y,t)-\phi\bigl(Y^{-1}(\bar Y^{-1}(y))\bigr)\Bigr]\mathrm dy,\\
	\frac{\mathrm d}{\mathrm dy}\Bigl[\widetilde Y^{-1}(y,t)-\phi\bigl(Y^{-1}(\bar Y^{-1}(y))\bigr)\Bigr]
	&=\frac{|J_9|/b}{|p_*|(|p_*|+|J_9|/b)}\ge0.
\end{align*}
Applying \eqref{137}--\eqref{138} and \eqref{129} to $J_9$ with \eqref{192} at $\rho=-a_1t$, we obtain
\begin{align*}
	P_\infty(\rho)=\bar Q\bigl(\phi^{-1}(\rho-d_*)\bigr),\qquad
	\lim_{t\to+\infty}\|P(\cdot,t)-P_\infty\|_{H^1_\rho}=0.
\end{align*}

For both $m\in\{2,3\}$, using $\frac{1}{10}\le\rho_x\le C_N$ gives
\begin{align*}
	\|\partial_x(P-P_\infty)\|_{L^2(\Omega)}^2
	\le C_N\|\partial_\rho(P-P_\infty)\|_{L^2_\rho}^2\to0.
\end{align*}
On $|x-s(t)|\le\Lambda_1$ for fixed $\Lambda_1,T_1>0$, $\rho$ lies in a fixed compact interval, so $k\ge|p_*(\widetilde Y)|\ge c_{\Lambda_1}>0$ for large $t$. By \eqref{251} or \eqref{289}, we obtain
\begin{align}\label{eq:m23-loc-L2}
	\lim_{t\to+\infty}\int_{t-T_1}^t\!\int_{|x-s(\tau)|\le\Lambda_1}|Q(x,\tau)-P_\infty(\rho(x,\tau))|^2\,\mathrm dx\,\mathrm d\tau=0.
\end{align}
Setting $J_{12}=\phi^{-1}(\rho-d_*)-(x-s(t))$ and differentiating with respect to $x$ yield
\begin{align}\label{305}
	(J_{12})_x=\frac{\Gamma\bigl(1+\beta(Q-Q_+)\bigr)-\bigl(1+\beta(P_\infty(\rho)-Q_+)\bigr)}{1+\beta(P_\infty(\rho)-Q_+)}.
\end{align}
Since $\inf_{\mathbb R}\phi'>0$, there is a unique constant $a_*$ solving
\begin{align}\label{eq:a-star}
	d_*+\int_0^{h^{-m}}\tilde K_{h^{-m}}(z)\phi(z+a_*)\,\mathrm dz=\langle y\rangle_{x_a}(T_0)-y(x_a,T_0).
\end{align}
Using $\langle\rho\rangle_s=\langle y\rangle_{x_a}(T_0)-y(x_a,T_0)$ from \eqref{175}, the mean value theorem, and the Cauchy--Schwarz inequality, we obtain
\begin{align}\label{306}
	|J_{12}(s,t)-a_*|
	\le C\sup_{0\le z\le h^{-m}}|J_{12}(s+z,t)-J_{12}(s,t)|
	\le Ch^{-\frac{m}{2}}\|(J_{12})_x\|_{L^2(s,s+h^{-m})}.
\end{align}
By $\Gamma\bigl(1+\beta(P_\infty-Q_+)\bigr)=1+\beta(P_\infty-Q_+)$ and \eqref{eq:m23-loc-L2}--\eqref{306}, for every fixed $\Lambda_1,T_1>0$ we derive that
\begin{align}\label{eq:J12-loc-sup}
	\int_{t-T_1}^t\sup_{|x-s(\tau)|\le\Lambda_1}|J_{12}(x,\tau)-a_*|^2\,\mathrm d\tau
	\le C_{\Lambda_1}\int_{t-T_1}^t\!\int_{|x-s(\tau)|\le\Lambda_1+h^{-m}}|(J_{12})_x|^2\,\mathrm dx\,\mathrm d\tau\to0.
\end{align}
Writing $\phi^{-1}(\rho-d_*)=x-s+J_{12}$, on $|x-s|\le\Lambda_1$ we have
\begin{align*}
	\bigl|\partial_x\bar Z(x-s+J_{12})-\bar Z'(x-s+a_*)\bigr|
	\le\|\bar Z''\|_{L^\infty(\mathbb R)}|J_{12}-a_*|+\|\bar Z'\|_{L^\infty(\mathbb R)}|(J_{12})_x|,
\end{align*}
while outside $|x-s|\le\Lambda_1$ the $L^2$ tails of both profile derivatives vanish uniformly in $t$ as $\Lambda_1\to\infty$. Using \eqref{251} or \eqref{289}, \eqref{305}, and \eqref{eq:J12-loc-sup} for $m\in\{2,3\}$, and \eqref{296} with $a_*=0$ for $m=1$, we deduce for all $m\in\{1,2,3\}$ and every fixed $T_1>0$ that
\begin{align}\label{307}
	\lim_{t\to+\infty}\int_{t-T_1}^t\bigl\|\bigl(Z-\bar Z(\cdot-s(\tau)+a_*)\bigr)_x(\tau)\bigr\|_{L^2(\Omega)}^2\,\mathrm d\tau=0.
\end{align}

Next, we prove the decay of $Z=(u,\mathbf w,\mathbf b,\theta)$ for all $m\in\{1,2,3\}$. Let $Z_q$ denote the parabolic components of $q(\cdot,s(t)-a_*)$ in \eqref{99}. By $\frac{\sigma}{2}\le s'(t)\le\frac{3\sigma}{2}$ and \eqref{64}, we have
\begin{align*}
	\lim_{t\to+\infty}\bigl\|Z_q-\bar Z(\cdot-s+a_*)\bigr\|_{H^1(\Omega)}&=0,\\
	\|(Z_q)_{xx}\|_{L^2(\Omega)}+\|(Z_q)_t\|_{L^2(\Omega)}+\|(Z_q)_x\|_{L^\infty(\Omega)}&\le C.
\end{align*}
Testing the parabolic system for $Z-Z_q$ against $-(Z-Z_q)_{xx}$ under \eqref{205} and applying the Gagliardo--Nirenberg and Young inequalities, we obtain
\begin{align}
	\frac{\mathrm d}{\mathrm dt}\|(Z-Z_q)_x\|_{L^2(\Omega)}^2+2c\|(Z-Z_q)_{xx}\|_{L^2(\Omega)}^2
	&\le C\bigl(1+\|(Z-Z_q)_x\|_{L^\infty(\Omega)}\bigr)\|(Z-Z_q)_{xx}\|_{L^2(\Omega)}\nonumber\\
	&\le c\|(Z-Z_q)_{xx}\|_{L^2(\Omega)}^2+C.\label{297}
\end{align}
Integrating \eqref{297} over $[\tilde t,t]$ and averaging over $\tilde t\in(t-\tau_3,t)$ for $\tau_3\in(0,1]$, we get
\begin{align}\label{298}
	\|(Z-Z_q)_x(t)\|_{L^2(\Omega)}^2
	\le\tau_3^{-1}\int_{t-\tau_3}^t\|(Z-Z_q)_x(\tilde t)\|_{L^2(\Omega)}^2\,\mathrm d\tilde t+C\tau_3.
\end{align}
Letting $t\to+\infty$ in \eqref{298} using \eqref{307} and then $\tau_3\to0^+$, and applying the Gagliardo--Nirenberg inequality and \eqref{64}, we deduce for all $m\in\{1,2,3\}$ that
\begin{align}\label{eq:Z-decay}
	\lim_{t\to+\infty}\Bigl(\bigl\|\bigl(Z-\bar Z(\cdot-s(t)+a_*)\bigr)_x(t)\bigr\|_{L^2(\Omega)}
	+\bigl\|Z(\cdot,t)-\bar Z(\cdot-s(t)+a_*)\bigr\|_{L^\infty(\Omega)}\Bigr)=0.
\end{align}

We next prove that $s'(t)-\sigma\to0$ as $t\to+\infty$. By \eqref{203} and $v_t=u_x$, on every interval $I\subset[T_0,\infty)$ with $|I|\le1$ we have
\begin{align}\label{eq:Q-time-reg}
	\int_I\bigl(\|Q_t\|_{L^2(\Omega)}^2+\|Z_{xx}\|_{L^2(\Omega)}^2+\|Z_x\|_{L^\infty(\Omega)}^2\bigr)\,\mathrm d\tau\le C.
\end{align}
For $m=1$, applying the Cauchy--Schwarz inequality to \eqref{eq:Q-time-reg} and using \eqref{64}--\eqref{65} and \eqref{227}, we obtain for $0<\zeta\le1$ and $t\ge T_0+1$
\begin{align*}
	\|Q(\cdot,t+\zeta)-Q(\cdot,t)\|_{L^2(\Omega)}
	+\bigl|\partial_s J_7(s(t+\zeta),t+\zeta)-\partial_s J_7(s(t),t)\bigr|\le C\sqrt{\zeta},
\end{align*}
which together with \eqref{296} yields $\lim_{t\to+\infty}(s'(t)-\sigma)=0$.

For $m\in\{2,3\}$, using $|s'|+|y_x|\le C$, \eqref{eq:Q-time-reg}, and $\rho_t=\Gamma'J_6-\sigma-\delta-J_8+\langle J_8\rangle_s$, we derive for $0<\zeta\le1$ and every fixed $\Lambda_1>0$
\begin{align}
	\|Q(s(t+\zeta)+\cdot,t+\zeta)-Q(s(t)+\cdot,t)\|_{L^2(-\Lambda_1,\Lambda_1)}&\le C_{\Lambda_1}\sqrt{\zeta},\nonumber\\
	\|J_{12}(s(t+\zeta)+\cdot,t+\zeta)-J_{12}(s(t)+\cdot,t)\|_{L^2(-\Lambda_1,\Lambda_1)}&\le C_{\Lambda_1}\zeta.\label{308}
\end{align}
Combining \eqref{eq:m23-loc-L2}, \eqref{eq:J12-loc-sup}, and \eqref{308}, we obtain
\begin{align}\label{eq:m23-loc-t-L2}
	\lim_{t\to+\infty}\Bigl(\|Q(\cdot+s(t),t)-\bar Q(\cdot+a_*)\|_{L^2(-\Lambda_1,\Lambda_1)}
	+\|J_{12}(\cdot+s(t),t)-a_*\|_{L^2(-\Lambda_1,\Lambda_1)}\Bigr)=0.
\end{align}
Letting $t\to+\infty$ on $|x-s|\le\Lambda_1$ in \eqref{236} using \eqref{eq:m23-loc-t-L2} and then letting $\Lambda_1\to\infty$, we get
\begin{align*}
	\lim_{t\to+\infty}\partial_S J_7(S(t),t)=0,\qquad
	\lim_{t\to+\infty}\delta(t)=0.
\end{align*}
By \eqref{eq:Z-decay} and Lemma~\ref{lem:degenerate-flux}, for sufficiently large $t$ we have on $\Omega$
\begin{align*}
	1+\beta(Q-Q_+)\ge\frac{1}{5},\qquad
	\Gamma\bigl(1+\beta(Q-Q_+)\bigr)=1+\beta(Q-Q_+),\qquad
	\Gamma'\bigl(1+\beta(Q-Q_+)\bigr)=1.
\end{align*}
By \eqref{26} and \eqref{88}, we have
\begin{align*}
	\beta\bigl(\mathcal F(\bar Q)-\mathcal F(Q_+)\bigr)-\beta\mathcal G(\bar Q,\bar Q')=\sigma\beta(\bar Q-Q_+).
\end{align*}
Passing to the limit in \eqref{175} on $0\le x-s\le h^{-m}$ using \eqref{eq:Z-decay} and \eqref{eq:m23-loc-t-L2}, we obtain for $m\in\{2,3\}$
\begin{align*}
	s'(t)-\sigma
	=\frac{\delta(t)+\bigl\langle\beta\bigl(\mathcal F(Q)-\mathcal F(Q_+)\bigr)-\beta\mathcal G(Q,Q_x)-\sigma\beta(Q-Q_+)\bigr\rangle_s}{\langle1+\beta(Q-Q_+)\rangle_s}\to0.
\end{align*}
Thus, for all $m\in\{1,2,3\}$, we have
\begin{align}\label{eq:shift-speed-limit}
	\lim_{t\to+\infty}\bigl(s'(t)-\sigma\bigr)=0.
\end{align}

We next prove the decay of $v-V$ for all $m\in\{1,2,3\}$, where $\bar Q=(V,U,\bar{\mathbf w},\bar{\mathbf b},\Theta)$ is evaluated at $x-s(t)+a_*$. Subtracting the longitudinal momentum equations, we obtain
\begin{align*}
	(u-U)_t=\partial_x\left[\frac{\mu u_x}{v}-\frac{\mu|_{\bar Q}U'}{V}
	-P(v,\theta)+P(V,\Theta)-\frac{|\mathbf b|^2-|\bar{\mathbf b}|^2}{2}\right]+(s'-\sigma)U'.
\end{align*}
For $L_1>0$, let $\mathcal A_{L_1}(u-U)$ denote the spatial average of $u-U$ against a smooth unit-integral kernel supported on $(0,L_1)$ scaled from a fixed kernel. Since the bracket above is uniformly bounded in $L^2(\Omega)$, we have
\begin{align*}
	\|(u-U)-\mathcal A_{L_1}(u-U)\|_{L^2(\Omega)}&\le CL_1\|(u-U)_x\|_{L^2(\Omega)},\\
	\|\partial_t\mathcal A_{L_1}(u-U)\|_{L^2(\Omega)}&\le CL_1^{-1}+C|s'-\sigma|.
\end{align*}
Integrating the second inequality above over $[t-T_1,t]$ for fixed $T_1>0$, letting $t\to+\infty$ using \eqref{eq:Z-decay}, \eqref{eq:Q-time-reg}, and \eqref{eq:shift-speed-limit}, and then letting $L_1\to\infty$, we obtain
\begin{align}
	\lim_{t\to+\infty}\sup_{\tau\in[t-T_1,t]}\|(u-U)(t)-(u-U)(\tau)\|_{L^2(\Omega)}&=0,\nonumber\\
	\lim_{t\to+\infty}\sup_{\tau\in[t-T_1,t]}\left\|\frac{(u-U)(t)}{\mu(\theta(t))}-\frac{(u-U)(\tau)}{\mu(\theta(\tau))}\right\|_{L^2(\Omega)}&=0,\label{299}
\end{align}
where the second limit holds under \eqref{6}.

Using $v_t=u_x$, $U'=-\sigma V'$, and the longitudinal momentum equations, we obtain under \eqref{5}
\begin{align}
	&\partial_t\left[\partial_x\int_V^v\frac{\mu(r)}{r}\,\mathrm dr-(u-U)\right]
	+\frac{R\theta}{v\mu(v)}\partial_x\int_V^v\frac{\mu(r)}{r}\,\mathrm dr\nonumber\\
	&\quad=\left(\frac{R\Theta}{V^2}-\frac{R\theta\mu(V)}{v\mu(v)V}\right)V'
	+\left(\frac{R}{v}+\frac{4a}{3}\theta^3\right)(\theta-\Theta)_x
	+\left[\frac{R}{v}-\frac{R}{V}+\frac{4a}{3}(\theta^3-\Theta^3)\right]\Theta'\nonumber\\
	&\qquad+\mathbf b\cdot(\mathbf b-\bar{\mathbf b})_x
	+(\mathbf b-\bar{\mathbf b})\cdot\bar{\mathbf b}'
	+(s'-\sigma)\left[\left(\frac{\mu(V)V'}{V}\right)'-U'\right],\label{300}
\end{align}
and under \eqref{6}
\begin{align}
	&\partial_t\left[\partial_x\log\frac{v}{V}-\frac{u-U}{\mu(\theta)}\right]
	+\frac{R\theta}{v\mu(\theta)}\partial_x\log\frac{v}{V}\nonumber\\
	&\quad=\frac{1}{\mu(\theta)}\left(\frac{R\Theta}{V^2}-\frac{R\theta}{vV}\right)V'
	+\frac{1}{\mu(\theta)}\left(\frac{R}{v}+\frac{4a}{3}\theta^3\right)(\theta-\Theta)_x
	+\frac{1}{\mu(\theta)}\left[\frac{R}{v}-\frac{R}{V}+\frac{4a}{3}(\theta^3-\Theta^3)\right]\Theta'\nonumber\\
	&\qquad+\frac{\mathbf b}{\mu(\theta)}\cdot(\mathbf b-\bar{\mathbf b})_x
	+\frac{\mathbf b-\bar{\mathbf b}}{\mu(\theta)}\cdot\bar{\mathbf b}'
	+\left(\frac{\mu(\Theta)}{\mu(\theta)}-1\right)\left(\frac{U'}{V}\right)'
	+\frac{\Theta'U'}{\mu(\theta)}\left(\frac{\mu'(\Theta)}{V}-\frac{\mu'(\theta)}{v}\right)\nonumber\\
	&\qquad-\frac{\mu'(\theta)}{\mu(\theta)v}\bigl[(\theta-\Theta)_xu_x+\Theta'(u-U)_x\bigr]
	+(s'-\sigma)\left((\log V)''-\frac{U'}{\mu(\theta)}\right)
	+\frac{\mu'(\theta)}{\mu(\theta)^2}\theta_t(u-U).\label{301}
\end{align}

We fix $T_1>0$ and set $I=[t-T_1,t]$. By \eqref{eq:Z-decay}, \eqref{eq:Q-time-reg}, and the Cauchy--Schwarz inequality, we obtain
\begin{align}
	\int_I\|(\theta-\Theta)_xu_x\|_{L^2(\Omega)}\,\mathrm d\tau
	&\le\sup_I\|(\theta-\Theta)_x\|_{L^2(\Omega)}\int_I\|u_x\|_{L^\infty(\Omega)}\,\mathrm d\tau\to0,\nonumber\\
	\int_I\|\theta_t(u-U)\|_{L^2(\Omega)}\,\mathrm d\tau
	&\le\sup_I\|u-U\|_{L^\infty(\Omega)}\int_I\|\theta_t\|_{L^2(\Omega)}\,\mathrm d\tau\to0,\label{302}
\end{align}
and uniform continuity of $\mu'$ yields $\lim_{t\to+\infty}\|\mu'(\theta)-\mu'(\Theta)\|_{L^\infty(\Omega)}=0$.

For $m=1$, using \eqref{63}--\eqref{65}, we have
\begin{align*}
	\bigl(|\bar Q'(x-s)|+|\bar Q''(x-s)|\bigr)^2\le C\bigl(-Y'(x-s)\bigr).
\end{align*}
Splitting $\Omega$ into $(0,2)$ and $[2,\infty)$, using \eqref{64} and \eqref{296}, and applying the Cauchy--Schwarz inequality, we deduce for $m=1$ that
\begin{align*}
	\lim_{t\to+\infty}\int_I\bigl\|(Q-\bar Q)\bigl(|\bar Q'|+|\bar Q''|\bigr)\bigr\|_{L^2(\Omega)}\,\mathrm d\tau=0.
\end{align*}
For $m\in\{2,3\}$, the same limit follows from \eqref{eq:m23-loc-t-L2} on $|x-s|\le\Lambda_1$ and \eqref{64} outside $|x-s|\le\Lambda_1$ by letting $t\to+\infty$ and then $\Lambda_1\to\infty$.

Under \eqref{5} or \eqref{6}, we denote the left-hand side of \eqref{300} or \eqref{301} by $(W_v-U_v)_t+\varrho W_v$, where $\varrho=\frac{R\theta}{v\mu}\ge c>0$. Combining \eqref{eq:Z-decay}, \eqref{eq:shift-speed-limit}, and \eqref{302} with the limit above, we obtain
\begin{align*}
	\lim_{t\to+\infty}\int_{t-T_1}^t\bigl\|(W_v-U_v)_t+\varrho W_v\bigr\|_{L^2(\Omega)}\,\mathrm d\tau=0.
\end{align*}
Multiplying $(W_v-U_v)_t+\varrho W_v$ by $\exp\bigl(-\int_\tau^t\varrho(x,\tilde t)\,\mathrm d\tilde t\bigr)$, subtracting $U_v(t)$ from $U_v(\tau)$, and integrating by parts over $[t-T_1,t]$, we obtain
\begin{align}
	\|W_v(t)\|_{L^2(\Omega)}
	&\le Ce^{-cT_1}+(1+CT_1)\sup_{\tau\in[t-T_1,t]}\|U_v(t)-U_v(\tau)\|_{L^2(\Omega)}\nonumber\\
	&\quad+\int_{t-T_1}^t\|(W_v-U_v)_t+\varrho W_v\|_{L^2(\Omega)}\,\mathrm d\tau.\label{303}
\end{align}
Letting $t\to+\infty$ in \eqref{303} using \eqref{299} and the limit above, and then letting $T_1\to\infty$, we get $\lim_{t\to+\infty}\|W_v(t)\|_{L^2(\Omega)}=0$.

Since the primitive $\int_V^v\frac{\mu(r)}{r}\,\mathrm dr$ under \eqref{5} or $\log\frac{v}{V}$ under \eqref{6} is uniformly bounded in $L^2(\Omega)$ with spatial derivative $W_v$, applying the Gagliardo--Nirenberg inequality gives
\begin{align*}
	\lim_{t\to+\infty}\|v(\cdot,t)-V(\cdot-s(t)+a_*)\|_{L^\infty(\Omega)}=0.
\end{align*}
Rewriting $W_v$ yields, under \eqref{5} and \eqref{6} respectively,
\begin{align}
	(v-V)_x&=\frac{v}{\mu(v)}W_v+\left(\frac{v\mu(V)}{V\mu(v)}-1\right)V',\nonumber\\
	(v-V)_x&=vW_v+\left(\frac{v}{V}-1\right)V'.\label{304}
\end{align}
Using \eqref{304} together with $\|W_v(t)\|_{L^2(\Omega)}\to0$ and $\|v-V\|_{L^\infty(\Omega)}\to0$, we obtain
\begin{align*}
	\lim_{t\to+\infty}\|(v-V)_x(t)\|_{L^2(\Omega)}=0.
\end{align*}
Combining these limits with \eqref{eq:Z-decay} and applying H\"older's inequality for $2<p<\infty$, we obtain \eqref{30} with $\widetilde s(t)$ replaced by $s(t)-a_*$ for all $m\in\{1,2,3\}$.

Finally, to match the initial center $s_0$, we define
\begin{align}\label{eq:final-center}
	\widetilde s(t)=\begin{cases}
		s_0+\sigma t,&0\le t\le T_0,\\
		\bigl[1-\tilde\chi(1+t-T_0)\bigr](s_0+\sigma t)+\tilde\chi(1+t-T_0)\bigl[s(t)-a_*\bigr],&t\ge T_0.
	\end{cases}
\end{align}
By \eqref{eq:shift-speed-limit} and the cutoff properties of $\tilde\chi$, we have $\widetilde s\in C^1([0,\infty))$ and
\begin{align*}
	\widetilde s(0)=s_0,\qquad
	\widetilde s(t)=s(t)-a_*\ \text{for }t\ge T_0+1,\qquad
	\lim_{t\to+\infty}\bigl(\widetilde s'(t)-\sigma\bigr)=0,
\end{align*}
which yields \eqref{eq:shift-limit}. Since $[T_0,T_0+1]$ contributes only a finite $H^1(\Omega)$ error, this completes the proof of \eqref{30} and Theorem~\ref{29}.
\end{proof}

\appendix
\section{Uniform $L^2$ bounds and a family with cubic contact}\label{app:cubic}

In this appendix, we analyze the dependence on the shock strength $h$ of the $L^2(\Omega)$ distance between the solution and a translated shock profile as stated in Remark~1.1. Specifically, we first establish an $L^2(\Omega)$ bound uniform in $t$ and $h$ for $m\in\{1,2\}$ using the center $\widetilde s$ in \eqref{eq:final-center}, and then construct a family of wall-compatible fast shocks with $m=3$ for which no continuous center starting at $s_0$ yields such a uniform bound.

We begin by proving the uniform $L^2(\Omega)$ bound in the linear and quadratic contact cases $m\in\{1,2\}$.

\begin{proposition}\label{prop:uniform-L2}
Under the hypotheses of Theorem~\ref{29} with $m\in\{1,2\}$, let the initial bounds and reference data be fixed, and let $\widetilde s$ be defined by \eqref{eq:final-center}. Then there exists a constant $C>0$, independent of $t$ and $h$, such that for every sufficiently weak compatible shock,
\begin{align}\label{eq:uniform-L2}
	\sup_{t\ge0}\bigl\|(v-V,u-U,\mathbf w-\bar{\mathbf w},\mathbf b-\bar{\mathbf b},\theta-\Theta)(t)\bigr\|_{L^2(\Omega)}\le C,
\end{align}
where the shock profiles are evaluated at $x-\widetilde s(t)$.
\end{proposition}

\begin{proof}[Proof of Proposition~\ref{prop:uniform-L2}]
On $[0,T_0]$, since $\widetilde s(t)=s_0+\sigma t$ by \eqref{eq:final-center}, \eqref{eq:wall-translate} and \eqref{226} yield
\begin{align*}
	\|Q(\cdot,t)-\bar Q(\cdot-\widetilde s(t))\|_{L^2(\Omega)}
	\le C\bigl(1+h^{1-\frac{m}{2}}\bigr)\le C.
\end{align*}

For $t\ge T_0$, \eqref{86} together with \eqref{235} for $m=1$ or \eqref{289} for $m=2$ gives
\begin{align*}
	\|Q(\cdot,t)-P(\cdot,t)\|_{L^2(\Omega)}\le C.
\end{align*}
Using \eqref{100} for $m=1$ and \eqref{295} for $m=2$, we obtain for $t\ge T_0$
\begin{align*}
	\|P(\cdot,t)-\bar Q(\cdot-s(t))\|_{L^2(\Omega)}\le C,
\end{align*}
where $P$ is evaluated at $\rho(\cdot,t)$ when $m=2$.

When $m=1$, we have $a_*=0$. When $m=2$, using $d_*=0$, $0<c\le\phi'\le C$, $\phi(0)=0$, and $\|y_x(\cdot,T_0)\|_{L^\infty(\Omega)}\le C$, we deduce from \eqref{eq:a-star} that
\begin{align*}
	|a_*|\inf_{\mathbb R}\phi'
	\le\left|\langle y\rangle_{x_a}(T_0)-y(x_a,T_0)-\int_0^{h^{-2}}\tilde K_{h^{-2}}(z)\phi(z)\,\mathrm dz\right|
	\le Ch^{-2}.
\end{align*}

On $[T_0,T_0+1]$, \eqref{227} for $m=1$ or \eqref{176} for $m=2$ gives $|s(t)-s_0-\sigma t|\le C$. Combining this with \eqref{eq:final-center} and $|a_*|\le Ch^{-m}$ yields
\begin{align*}
	|\widetilde s(t)-s(t)|&\le C(1+h^{-m}),&&t\in[T_0,T_0+1],\\
	|\widetilde s(t)-s(t)|&=|a_*|\le Ch^{-m},&&t\ge T_0+1.
\end{align*}
By \eqref{64}, for every $\tau_4\in\mathbb R$ we have
\begin{align*}
	\|\bar Q(\cdot-\tau_4)-\bar Q\|_{L^2(\mathbb R)}^2
	\le2\|\bar Q-Q_+\|_{L^\infty(\mathbb R)}|\tau_4|\,\|\bar Q'\|_{L^1(\mathbb R)}
	\le Ch^2|\tau_4|.
\end{align*}

Taking $\tau_4=\widetilde s(t)-s(t)$ and using $h^{2-m}\le1$ for $m\in\{1,2\}$, we obtain
\begin{align*}
	\sup_{t\ge0}\|Q(\cdot,t)-\bar Q(\cdot-\widetilde s(t))\|_{L^2(\Omega)}\le C,
\end{align*}
where $C>0$ is independent of $t$ and $h$. By \eqref{206} and \eqref{226}, this implies \eqref{eq:uniform-L2}.
\end{proof}

In contrast to Proposition~\ref{prop:uniform-L2}, the uniform $L^2(\Omega)$ bound fails in the cubic contact case $m=3$. We next construct an explicit family of wall-compatible fast shocks with $m=3$ for which every continuous center starting from $s_0$ incurs an $L^2(\Omega)$ error of order at least $h^{-1/2}$.

\begin{proposition}\label{31}
There exist fixed positive constants $R,c_v,a,\mu,\lambda,\nu,\kappa$ and a family of wall-compatible compressive fast shock profiles of order $m=3$ with $v_+=\theta_+=1$, fixed $\mathbf b_+\ne\mathbf0$, and $h\to0^+$ such that the following holds. For any fixed $s_0>0$, there exist smooth positive initial data under \eqref{9} or \eqref{10} at $H^1(\Omega)$ distance at most $Ch$ from $\bar Q(\cdot-s_0)$, and constants $\alpha_0,c_*>0$ independent of $h$, such that every strong solution on $[0,\alpha_0 h^{-3}]$ and every continuous function $s:[0,\alpha_0 h^{-3}]\to\mathbb R$ with $s(0)=s_0$ satisfy
\begin{align}\label{32}
	\sup_{0\le t\le\alpha_0 h^{-3}}
	\bigl\|(v-V(\cdot-s(t)),u-U(\cdot-s(t)))(t)\bigr\|_{L^2(\Omega)}
	\ge c_*h^{-\frac{1}{2}}.
\end{align}
\end{proposition}

\begin{proof}[Proof of Proposition~\ref{31}]
To obtain cubic contact in \eqref{54}, we take positive constant transport coefficients $\mu,\lambda,\nu,\kappa$ and set
\begin{align*}
	v_+=\theta_+=1,\qquad
	\frac{c_v}{R}=\frac{1}{50},\qquad
	\frac{4a}{3R}=\frac{1}{100}.
\end{align*}

Let $f$ and $g$ be given by \eqref{eq:fg-def}. By \eqref{eq:isentrope-log}, along the isentrope we have $v\theta_v=-\theta g$ and $vf_v=f(1-3g)$. Differentiating $P$ with $\hat F_0(f)=1+\frac{f}{4}$, we obtain
\begin{align*}
	\partial_v^n P&=R\theta v^{-1-n}\hat F_n(f),\\
	\hat F_{n+1}&=f(1-3g)\hat F_n'-(1+n+g)\hat F_n.
\end{align*}
Evaluating at $f=\frac{1}{100}$ gives
\begin{align*}
	\hat F_1=-\frac{10701}{500},\quad
	\hat F_2=-\frac{2879659}{12500},\quad
	\hat F_3=\frac{399849611}{156250},\quad
	\hat F_4=\frac{1279604106459}{781250}.
\end{align*}

We choose $\hat d$, $R$, and $\mathbf b_+\ne\mathbf0$ by
\begin{align*}
	\hat d=1+\frac{4\hat F_2}{\hat F_3},\qquad
	R=\frac{1}{\hat d\bigl[-\hat F_1-(1-\hat d)\hat F_2/3\bigr]},\qquad
	|\mathbf b_+|^2=-\frac{R\hat F_2(1-\hat d)^2}{3}.
\end{align*}
Then $0<\hat d<1$, $R>0$, $|\mathbf b_+|^2>0$, and $\hat d^{-1}=-R\hat F_1+|\mathbf b_+|^2/(1-\hat d)$, so \eqref{51} yields $c=\hat d^{-1/2}>1$ on the fast branch. Evaluating the derivatives of $\mathcal R_c$ in \eqref{54} at $v=1$, we get
\begin{align*}
	\mathcal R_c''(1)&=R\hat F_2+\frac{3|\mathbf b_+|^2}{(1-\hat d)^2}=0,\\
	\mathcal R_c'''(1)&=R\hat F_3-\frac{12|\mathbf b_+|^2}{(1-\hat d)^3}=0,\\
	\mathcal R_c^{(4)}(1)&=R\hat F_4+\frac{60|\mathbf b_+|^2}{(1-\hat d)^4}>0.
\end{align*}
By \eqref{55}--\eqref{58}, it follows that
\begin{align*}
	\sigma(v)-c=-C(v-1)^3+O\bigl((v-1)^4\bigr),
\end{align*}
so $v_-<1$ defines a strict compressive fast Lax branch with $m=3$.

For any shock satisfying \eqref{12} and \eqref{13}, shifting $(u_\pm,\mathbf w_\pm)\mapsto(u_\pm-u_-,\mathbf w_\pm-\mathbf w_-)$ with $(v_\pm,\theta_\pm,\mathbf b_\pm,\sigma)$ fixed yields \eqref{eq:left-state} and preserves \eqref{12}$_1$--\eqref{12}$_4$ and \eqref{13}. Under this shift, the change in \eqref{12}$_5$ is
\begin{align}
	&-u_-\left(\sigma(u_+-u_-)-P(v_+,\theta_+)+P(v_-,\theta_-)
	-\frac{|\mathbf b_+|^2-|\mathbf b_-|^2}{2}\right)\nonumber\\
	&\quad-\mathbf w_-\cdot\bigl(\sigma(\mathbf w_+-\mathbf w_-)+\mathbf b_+-\mathbf b_-\bigr)=0,\label{23}
\end{align}
which vanishes by \eqref{12}$_2$ and \eqref{12}$_3$. Using \eqref{53} and \eqref{23}, we obtain a wall-compatible branch with $u_-=0$, $\mathbf w_-=\mathbf0$, and
\begin{align*}
	u_+=-\sigma(1-v_-),\qquad
	\mathbf b_-=\mathbf b_+\frac{1-\sigma^{-2}}{v_--\sigma^{-2}},\qquad
	\mathbf w_+=\frac{\mathbf b_--\mathbf b_+}{\sigma},
\end{align*}
which satisfies \eqref{20} and \eqref{21}.

Since the volume component of $r_{\mathrm f}$ is nonzero, \eqref{25}, \eqref{62}, \eqref{64}, and \eqref{66} yield
\begin{align*}
	V(0)-v_-=\frac{v_+-v_-}{2}+O(h^2),\qquad
	|V(-s_0)-V(0)|\le Cs_0h^4,
\end{align*}
and hence, using $U=-\sigma(V-v_-)$,
\begin{align}\label{309}
	\|V'\|_{L^\infty(\mathbb R)}+\|U'\|_{L^\infty(\mathbb R)}\le Ch^4,\qquad
	|U(-s_0)|\ge ch.
\end{align}
We choose $q(\cdot,s_0)$ in \eqref{99} as initial data, which satisfies \eqref{9} and \eqref{10} and lies at $H^1(\Omega)$ distance at most $Ch$ from $\bar Q(\cdot-s_0)$ by \eqref{100}.

For $\Lambda_2\ge1$ and any $\varphi_0\in C_c^\infty([0,1))$, testing $v_t=u_x$ at $x=\Lambda_2 z_1$ against $\varphi_0$ under $u(0,t)=0$ and integrating over $[0,t]$, we obtain
\begin{align}\label{311}
	\int_0^1\bigl[v(\Lambda_2 z_1,t)-v(\Lambda_2 z_1,0)\bigr]\varphi_0(z_1)\,\mathrm dz_1
	=-\frac{1}{\Lambda_2}\int_0^t\!\int_0^1 u(\Lambda_2 z_1,\tau)\varphi_0'(z_1)\,\mathrm dz_1\,\mathrm d\tau.
\end{align}
Applying the Cauchy--Schwarz inequality and \eqref{309}, we obtain for $0\le t\le\Lambda_2$
\begin{align}
	&\left|\int_0^1\bigl[v(\Lambda_2 z_1,t)-V(-s(t))\bigr]\varphi_0(z_1)\,\mathrm dz_1\right|
	+\left|\int_0^1\bigl[u(\Lambda_2 z_1,t)-U(-s(t))\bigr]\varphi_0(z_1)\,\mathrm dz_1\right|\nonumber\\
	&\quad\le C_{\varphi_0}\left(\Lambda_2^{-\frac{1}{2}}\sup_{0\le\tau\le\Lambda_2}
	\bigl\|(v-V(\cdot-s(\tau)),u-U(\cdot-s(\tau)))(\tau)\bigr\|_{L^2(\Omega)}+h^4\Lambda_2\right).\label{310}
\end{align}

We first choose $\varphi_0\in C_c^\infty([0,1))$ satisfying
\begin{align*}
	\varphi_0(0)=0,\qquad
	\int_0^1\varphi_0(z_1)\,\mathrm dz_1=1,\qquad
	\int_0^1\varphi_0'(z_1)\,\mathrm dz_1=0.
\end{align*}
Subtracting $U(-s(\tau))$ from $u$ in \eqref{311}, applying \eqref{310} to $\varphi_0$ and $\varphi_0'$, and using $U=-\sigma(V-v_-)$, we obtain
\begin{align*}
	&\sup_{0\le t\le\Lambda_2}\Bigl(\bigl|V(-s(t))-V(-s_0)\bigr|+\bigl|U(-s(t))-U(-s_0)\bigr|\Bigr)\\
	&\quad\le C\left(\Lambda_2^{-\frac{1}{2}}\sup_{0\le\tau\le\Lambda_2}
	\bigl\|(v-V(\cdot-s(\tau)),u-U(\cdot-s(\tau)))(\tau)\bigr\|_{L^2(\Omega)}+h^4\Lambda_2\right).
\end{align*}

We next choose $\varphi_0\in C_c^\infty([0,1))$ satisfying
\begin{align*}
	\varphi_0(0)=1,\qquad
	\int_0^1\varphi_0(z_1)\,\mathrm dz_1=0,\qquad
	\int_0^1\varphi_0'(z_1)\,\mathrm dz_1=-1.
\end{align*}
Applying \eqref{310} in \eqref{311} at $t=\Lambda_2$, we obtain
\begin{align*}
	\left|\frac{1}{\Lambda_2}\int_0^{\Lambda_2}U(-s(\tau))\,\mathrm d\tau\right|
	\le C\left(\Lambda_2^{-\frac{1}{2}}\sup_{0\le\tau\le\Lambda_2}
	\bigl\|(v-V(\cdot-s(\tau)),u-U(\cdot-s(\tau)))(\tau)\bigr\|_{L^2(\Omega)}+h^4\Lambda_2\right).
\end{align*}

Combining the last two inequalities with \eqref{309} and taking $\Lambda_2=\alpha_0 h^{-3}$, we get
\begin{align*}
	ch\le|U(-s_0)|
	\le C\left(\alpha_0^{-\frac{1}{2}}h^{\frac{3}{2}}\sup_{0\le\tau\le\alpha_0 h^{-3}}
	\bigl\|(v-V(\cdot-s(\tau)),u-U(\cdot-s(\tau)))(\tau)\bigr\|_{L^2(\Omega)}+\alpha_0 h\right).
\end{align*}
Choosing $\alpha_0>0$ so that $C\alpha_0\le\frac{c}{2}$ yields \eqref{32} with $c_*=\frac{c\sqrt{\alpha_0}}{2C}$.
\end{proof}

Finally, for the cubic family of Proposition~\ref{31} with $T_0=Ah^{-3}|\log h|$ as in Lemma~\ref{33} and fixed initial bounds, we show that for sufficiently small $h>0$,
\begin{align}\label{292}
	\inf_{s\in\mathbb R}\|v(\cdot,T_0)-V(\cdot-s)\|_{L^2(\Omega)}\ge ch^{-\frac{1}{2}}.
\end{align}

Let $\tilde z$ be the scalar profile in Lemma~\ref{lem:wall-profile}, and we define $\widehat z(\zeta,\tau)=\tilde z(h^{-3}\zeta,h^{-6}\tau)$. By \eqref{109}, $\widehat z$ satisfies
\begin{align*}
	\widehat z_\tau=b\widehat z_{\zeta\zeta}-bh^{-3}\tilde p(\widehat z)_\zeta.
\end{align*}
Using total variation $1$ of $\widehat z(\cdot,\tau)$ and $\|h^{-3}\tilde p(\widehat z)_\zeta\|_{L^1(\mathbb R)}\le C$ from \eqref{106}, together with $\|\widehat z(\cdot-\tilde\zeta,0)-\widehat z(\cdot,0)\|_{L^1(\mathbb R)}\le|\tilde\zeta|$ in the heat-kernel representation, we obtain
\begin{align}\label{293}
	\|\widehat z(\cdot,\tau)-\widehat z(\cdot,0)\|_{L^1(\mathbb R)}\le C(\sqrt\tau+\tau).
\end{align}

We choose $d_2>0$ so that $4Cd_2\le\frac{1}{8}$. By \eqref{62}--\eqref{63}, \eqref{106}, and \eqref{109}, we have $\widehat z(\cdot,0)\to1$ uniformly on $[-2d_2,-d_2]$ and $|\widehat z(\cdot,0)-\frac{1}{2}|\le 2Cd_2+Ch^3s_0$ on $[d_2,2d_2]$. Taking $\tau=h^6 T_0\to0$ in \eqref{293}, we obtain for sufficiently small $h>0$
\begin{align*}
	\frac{1}{d_2}\int_{-2d_2}^{-d_2}\widehat z(\zeta,\tau)\,\mathrm d\zeta
	-\frac{1}{d_2}\int_{d_2}^{2d_2}\widehat z(\zeta,\tau)\,\mathrm d\zeta\ge\frac{1}{3}.
\end{align*}

For every $s\in\mathbb R$, \eqref{106} bounds the corresponding difference of averages of $Y(h^{-3}\zeta-s)$ by $4Cd_2$. Subtracting the two differences and applying the Cauchy--Schwarz inequality, we obtain
\begin{align*}
	\left(\int_{[-2d_2,-d_2]\cup[d_2,2d_2]}\bigl|\widehat z(\zeta,\tau)-Y(h^{-3}\zeta-s)\bigr|^2\,\mathrm d\zeta\right)^{\frac{1}{2}}
	\ge\sqrt{\frac{d_2}{2}}\left(\frac{1}{3}-4Cd_2\right).
\end{align*}
For sufficiently small $h>0$, both intervals satisfy $x=\sigma T_0+h^{-3}\zeta>2$, where $(q^w)_v=q_v(\widehat z)$ by \eqref{120} and $|(q_v)_y|\ge ch$ by \eqref{106}. Changing variables by $\mathrm dx=h^{-3}\,\mathrm d\zeta$ and combining the resulting lower bound with \eqref{226} yields \eqref{292}.

\section*{Acknowledgments}
The authors acknowledge the use of generative AI tools in developing and checking mathematical arguments and in drafting and revising the manuscript.

\end{document}